\documentclass[11pt, a4paper,leqno]{amsart}
\usepackage{amsmath,amsthm,amscd,amssymb,amsfonts, amsbsy}
\usepackage{latexsym}
\usepackage{txfonts}
\usepackage{exscale}
\usepackage{bbm}

\usepackage[margin=1.35in]{geometry}

\usepackage[colorlinks,citecolor=red, linkcolor=red, pagebackref,hypertexnames=false]{hyperref}

\usepackage{pgf}
\usepackage{color}

\calclayout
\allowdisplaybreaks

\calclayout
\allowdisplaybreaks

\theoremstyle{plain}
\newtheorem{theorem}[equation]{Theorem}
\newtheorem{lemma}[equation]{Lemma}
\newtheorem{corollary}[equation]{Corollary}
\newtheorem{proposition}[equation]{Proposition}

\theoremstyle{plain}
\newtheorem{mytheorem}{Theorem}

\theoremstyle{definition}
\newtheorem{definition}[equation]{Definition}

\newtheorem{example}[equation]{Example}

\theoremstyle{remark}
\newtheorem{remark}[equation]{Remark}

\numberwithin{equation}{section}

\newcommand{\RR}{{\mathbb{R}}}
\newcommand{\ZZ}{{\mathbb{Z}}}
\newcommand{\eps}{\varepsilon}

\newcommand{\dist}{\operatorname{dist}}

\newcommand{\dv}{\operatorname{div}}
\def\Cap{\mathop{\operatorname{Cap}_2}\nolimits}

\newcommand{\re}{\mathbb{R}}
\newcommand{\rn}{\mathbb{R}^n}

\newcommand{\ree}{\mathbb{R}^{n+1}}
\newcommand{\N}{\mathbb{N}}

\newcommand{\dd}{\mathbb{D}}

\newcommand{\om}{\Omega}

\newcommand{\F}{\mathcal{F}}

\newcommand{\M}{\mathcal{M}}
\newcommand{\LL}{\mathcal{L}}

\newcommand{\W}{\mathcal{W}}

\newcommand{\sbf}{{\bf S}}

\newcommand{\NN}{\mathfrak{N}}
\newcommand{\pom}{\partial\Omega}

\newcommand{\hm}{\omega}

\newcommand{\vp}{\varphi}

\newcommand{\ttm}{{\tt m}}

\newcommand{\tu}{\tilde{u}}

\renewcommand{\P}{\mathcal{P}}

\newcommand{\Bb}{{\bf B}}

\renewcommand{\emptyset}{\mbox{\textup{\O}}}

\DeclareMathOperator{\supp}{supp}
\DeclareMathOperator{\ch}{ch}

\DeclareMathOperator{\diam}{diam}
\DeclareMathOperator{\Lip}{Lip}

\DeclareMathOperator{\interior}{\tt int}

\DeclareMathOperator*{\esssup}{ess\,sup}

\renewcommand*{\backref}[1]{}
\renewcommand*{\backrefalt}[4]{%
 \ifcase #1 (Not cited.)%
   \or        (Cited on page~#2.)%
    \else      (Cited on pages~#2.)%
    \fi}

\begin{document} 

	\allowdisplaybreaks[3]

\title[The Dirichlet Problem]{The Dirichlet Problem for elliptic equations with singular drift terms in rough domains}

\author[M. Akman]{Murat Akman}
\address{{Murat Akman}\\
Department of Mathematical Sciences
\\
University of Essex
\\
Colchester CO4 3SQ, United Kingdom}	\email{murat.akman@essex.ac.uk}

\author[S. Hofmann]{Steve Hofmann}

\address{{Steve Hofmann}\\
Department of Mathematics \\University of Missouri \\ Columbia, MO 65211, USA} \email{hofmanns@missouri.edu}



\begin{abstract} 
We study the $L^p$ solvability of the Dirichlet problem for second-order divergence-form elliptic operators with a singular drift, $L = -\mathrm{div}(A \nabla) + \mathbf{B} \cdot \nabla = L_0 + \mathbf{B} \cdot \nabla$, in bounded $1$-sided non-tangentially accessible domains $\Omega\subset\mathbb{R}^{n+1}$, $n\geq 2$, satisfying the uniform $2$-fatness condition. In this setting, the $n$-dimensional Hausdorff measure on $\partial\Omega$ may be locally infinite.  Given a doubling Borel measure $\mathtt{m}$ on $\partial\Omega$, we prove two perturbation results under $\mathtt{m}$-adapted Carleson conditions on $\mathbf{B}$. First, if $\omega_{L_0}\in A_\infty(\partial\Omega,d\mathtt{m})$ and $\mathbf{B}$ satisfies a certain Carleson condition, then $\omega_L\in A_\infty(\partial\Omega,d\mathtt{m})$ and $(D)_p$ is solvable for $L$ for some finite $p$. Second, if $(D)_p$ is solvable for $L_0$ and $\mathbf{B}$ satisfies a small Carleson condition together with a sufficiently small pointwise bound, then $(D)_p$ is solvable for $L$ at the same exponent. In this case the elliptic measure of $L$ also belongs to $RH_{p'}(\partial\Omega,d\mathtt{m})$ for $p'=p/(p-1)$.

We also prove boundary comparison and change of pole for $L$ under the hypotheses of the first result, under a sufficiently small pointwise bound on $\delta|\mathbf{B}|$, or for weakly divergence-free drifts with $\delta|\mathbf{B}|$ bounded. In all three cases, we show that $(D)_p$ solvability is equivalent to $\omega_L\in RH_{p'}(\partial\Omega,d\mathtt{m})$ for every $1<p<\infty$. Finally, we construct examples showing that a finite Carleson norm need not preserve the prescribed exponent $p$, even for smooth divergence-free drifts with arbitrarily small $\|\delta\mathbf{B}\|_\infty$.
\end{abstract}

\maketitle
\setcounter{tocdepth}{1}
\tableofcontents

\section{Introduction and statement of main results}\label{S:intro}

The Dirichlet problem for second order elliptic equations has been studied extensively since the 1960s in various settings. To describe this line of research, let $\Omega\subset\mathbb{R}^{n+1}$, $n\geq 2$, be an open set, and let $L_0u=-\dv(A\nabla u)$ be a second order divergence form real elliptic operator defined in $\Omega$. Here the coefficient matrix $A=(A_{i,j}(\cdot))_{i,j=1}^{n+1}$ is real (not necessarily symmetric) and uniformly elliptic, that is, there exist constants $0<\lambda\le \Lambda<\infty$ such that
\begin{align}
\label{uniellip}
\lambda |\xi|^{2} \leq \langle A(X) \xi, \xi \rangle:=\sum\limits_{i,j=1}^{n+1} A_{ij}(X)\xi_i\xi_j,
\qquad
\|A\|_{L^{\infty}(\Omega)} \leq \Lambda
\end{align}
for all $\xi\in\mathbb{R}^{n+1}$ and for almost every $X\in\Omega$. Associated with $L_0$ one can construct a family of positive Borel measures $\{\omega_{L_0}^{X}\}_{X\in\Omega}$, defined on $\pom$ with $\omega_{L_0}^X(\pom)\le 1$ for every $X\in\Omega$, so that for each $f\in C_c(\pom)$ the function
\begin{equation}\label{hm-sols}
u(X)=\int_{\pom} f(z)\,d\omega_{L_0}^{X}(z),\qquad X\in\Omega,
\end{equation}
is a weak solution of $L_0u=0$ in $\Omega$. In general, without further assumptions on $\Omega$, $u$ need not be continuous up to the boundary. Nonetheless, we regard $u$ as the solution of the continuous Dirichlet problem with boundary data $f$. 

It is now well-known that the solvability of the Dirichlet problem for $L_0$ with boundary data in $L^p$ is characterized by a reverse H\"older property of the Poisson kernel, and hence by the corresponding $A_\infty$ property of elliptic measure with respect to the fixed background measure on $\pom$ (see Definition \ref{defRHp} and Remark \ref{Dp=Ainfty}). For results in this direction, see \cite{H} and the references therein. 

The purpose of this paper is to study the Dirichlet problem with data in $L^p$, denoted $(D)_p$, for an elliptic operator with a drift term,
\begin{equation}\label{Ldef}
Lu:=-\dv(A\nabla u) \,+\, \Bb\cdot \nabla u\,=:\,L_0 u\,+\, \Bb\cdot \nabla u,
\end{equation}
where $\Bb$ satisfies certain conditions made precise below. On Lipschitz domains, the Dirichlet problem for operators of the form \eqref{Ldef} was studied by J.~L.~Lewis and the second author in \cite{HL} (see also \cite{KP} for related results) when $\Bb$ satisfies \eqref{driftCarleson}. In that setting one may use a pullback to reduce matters to the half-space $\mathbb{R}^{n+1}_+$. In the upper half-space, the $L^p$ Dirichlet problem for elliptic
operators with complex coefficients and drift terms was studied
in \cite{DP1,DP2} under Carleson measure conditions on the
coefficients and the drift.
In \cite{H25}, the second author extended this work to 
$1$-sided chord-arc domains, that is, to $1$-sided NTA domains 
whose boundary is Ahlfors regular (see Section \ref{section:prelim} 
for precise definitions). It was shown in \cite{H25} that given $L_0$ 
and $L$ as above, if the Dirichlet problem $(D)_{p_0}$ with data in
 $L^{p_0}$ is solvable for $L_0$ in a $1$-sided chord-arc domain $\Omega$, 
 then $(D)_p$ is solvable for $L$ in $\Omega$ for some finite $p$ 
 (possibly larger than $p_0$). Here $(D)_{p_0}$ and $(D)_p$ denote the problems
\[
(D)_{p_0}\left\{
\begin{array}{rl}
L_0u&=0  \textrm{ in } \Omega  \\
u\vert_{\pom}&=f\in L^{p_0}(\pom, d\sigma)\\
N_* u &\in L^{p_0}(\pom, d\sigma)\,,
\end{array} \right. \qquad
(D)_{p}\left\{
\begin{array}{rl}
Lu&=0  \textrm{ in } \Omega  \\
u\vert_{\pom}&=f\in L^p(\pom, d\sigma)
\\N_* u &\in L^p(\pom, d\sigma)\,.
\end{array} \right.
\]
Here $\sigma$ is the $n$-dimensional Hausdorff measure restricted to $\pom$, $N_*u$ is the nontangential maximal function of $u$, and the boundary trace $u\vert_{\pom}=f$ is understood in the sense of nontangential convergence with respect to $\sigma$.

Such a result may be viewed as a perturbation statement, in that $L$ inherits the solvability of $L_0$ within this regime. Perturbation questions of this type have a long history. A classical result of Littman, Stampacchia, and Weinberger \cite{LSW} states that the continuous Dirichlet problem for the Laplacian $L_0=\Delta$ is solvable if and only if it is solvable for every real elliptic operator $L_0$ of the form considered above. Here solvability means that the elliptic measure solutions \eqref{hm-sols} are continuous on $\overline{\Omega}$. Solvability in this sense is in turn equivalent to the regularity, in the sense of Wiener, of every boundary point, a condition that imposes a capacitary thickness on the complement of $\Omega$. It is therefore natural to ask whether the Ahlfors regularity assumption in \cite{H25} can be relaxed to a condition of this capacitary type. In a different direction, Dahlberg \cite{D} and Fefferman, Kenig, and Pipher \cite{FKP} initiated the Carleson perturbation theory for drift-free operators $L_0$ on Lipschitz domains with respect to surface measure $\sigma$. This perturbation theory has since been developed extensively for operators without drift in rough domains and with respect to general doubling measures $\ttm$ on $\pom$ (see \cite{AHMT_1,FP} and the references therein).

Motivated by these two lines of work, we study the Dirichlet problem $(D)_p$ for the equation $Lu=0$, with respect to an arbitrary doubling measure $\ttm$ on $\pom$,
\[
(D)_{p}\left\{
\begin{array}{rl}
Lu&=0  \textrm{ in } \Omega  \\
u\vert_{\pom}&=f\in L^p(\pom, d\ttm)
\\N_* u &\in L^p(\pom, d\ttm)\,,
\end{array} \right.
\]
in the setting of a bounded $1$-sided NTA domain $\Omega\subset\ree$ satisfying the uniform $2$-fatness condition (see Section \ref{section:prelim} for the precise definitions). The uniform $2$-fatness condition is a scale-invariant and quantitative form of the Wiener criterion. It is strictly weaker than Ahlfors regularity of $\pom$ and than the existence of exterior corkscrews. In particular, in this setting, the surface measure need not be well behaved, and may even be locally infinite. 
To the best of our knowledge, this is the first work to study
the Dirichlet problem $(D)_p$ for the equation $Lu=0$ with respect to a general doubling
measure $\ttm$ on $\pom$ in a setting where no surface measure
is available.

The central questions are therefore threefold. Suppose that $(D)_{p_0}$ is solvable for $L_0$ for some
$1<p_0<\infty$. Under what conditions on $\Bb$ is $(D)_p$
solvable for $L$ for some $1<p<\infty$? What additional
smallness assumptions on $\Bb$ allow us to preserve the
exponent $p_0$? Are these assumptions sharp?

To address these questions and present our results, we let $\delta(X):=\dist(X,\pom)$ and assume that
\begin{equation}\label{driftsize}
|\Bb(X)|\,\leq\, \sqrt{M_0} \,\delta(X)^{-1}\,,\qquad \text{a.e. } X\in \Omega\,,
\end{equation}
for some constant $M_0<\infty$. We further assume that $\Bb$ satisfies a Carleson measure condition adapted to the doubling measure $\ttm$. More precisely, we assume that
\begin{equation}\label{driftCarleson}
\|\Bb\|^2_{T^{2,\infty}(\Omega, \ttm)}\,:=\,
\sup_B \frac{1}{\ttm(B \cap \pom)} \iint_{\Omega\cap B} |\Bb(X)|^2\,\delta(X)^{1-n}\, \ttm(\Delta_X) \,dX\,\leq\, M_0 \,<\,\infty\,,
\end{equation}
where $\Delta_X := B(X, 10\delta(X)) \cap \pom$ and the supremum runs over all balls $B\subset\mathbb{R}^{n+1}$ centered on $\pom$. When $\pom$ is Ahlfors regular and $\ttm=\sigma$, the weight $\delta^{1-n}\,\sigma(\Delta_X)$ in \eqref{driftCarleson} is comparable to $\delta(X)$, as in \cite{HL,H25}.

For the large-constant theorem below, we in fact impose a slightly stronger form of \eqref{driftCarleson} on $\Bb$. We define
\begin{equation}\label{bstardef}
{\Bb_*}(X):= \esssup_{Y:\, |X-Y|<\delta(X)/4} |\Bb(Y)|\,, \qquad X\in\Omega\,,
\end{equation}
and assume that
\begin{equation}\label{driftmax}
M_1:=\|\Bb_*\|^2_{T^{2,\infty}(\Omega, \ttm)}\,:=\,
\sup_B \frac{1}{\ttm(B \cap \pom)} \iint_{\Omega\cap B} \big(\Bb_*(X)\big)^2\,\delta(X)^{1-n}\, \ttm(\Delta_X) \,dX \,<\,\infty\,.
\end{equation}
As shown in Appendix \ref{app:bstar}, condition \eqref{driftmax} implies each of \eqref{driftsize} and \eqref{driftCarleson}, with $M_0\lesssim M_1$.

We next state the first main result. 
\begin{mytheorem}\label{Tmain}
Let $\Omega\subset\ree$, $n\geq 2$, be a bounded $1$-sided NTA domain satisfying the uniform $2$-fatness condition, and let $L_0$ and $L$ be as in \eqref{Ldef}, where the coefficient matrix $A$ of $L_0$ satisfies \eqref{uniellip} and the drift term $\Bb$ satisfies \eqref{driftmax}. Let $\omega_0$ be the elliptic measure associated with $L_0$, and let $\ttm$ be a doubling measure on $\pom$. If $\omega_0\in A_{\infty}(\pom, d\ttm)$, then the associated elliptic measure $\omega$ exists and belongs to $A_{\infty}(\pom, d\ttm)$, and $(D)_p$ (with data in $L^p(\pom,d\ttm)$) is solvable for $L$ for some finite $p$. Moreover, the exponent $p$ and the $A_\infty$ and $(D)_p$ constants depend only on $n$, ellipticity, the $1$-sided NTA and uniform $2$-fatness constants of $\Omega$, $M_1$ in \eqref{driftmax}, the doubling constant of $\ttm$, and the $A_\infty(\pom, d\ttm)$ constants of $\omega_0$.
\end{mytheorem}

Thus $\omega_0\in A_{\infty}(\pom, d\ttm)$ implies that $(D)_{p_0}$ is solvable for $L_0$ for some finite $p_0$, and Theorem \ref{Tmain} guarantees that there is a finite $p$ (in general larger than $p_0$) for which $(D)_p$ is solvable for $L$. Here we consider the extension of the results of \cite{HL,H25} to a substantially broader class of domains, in which no good surface measure need exist, and we treat the drift problem for $L$ with respect to a general doubling measure $\ttm$.

Our next result focuses on preserving solvability of $(D)_p$ at a prescribed $p$. For this purpose, a smallness assumption on the drift is required. To this end, for notational convenience, we call the ``$(D)_p$ constant'' the best constant $C_p$ in
\begin{equation}\label{Dp_constant}
\|N_* u\|_{L^p(\pom,d\ttm)} \,\leq \,C_{p} \,\|f\|_{L^p(\pom,d\ttm)}\,,
\end{equation}
where $u$ is the solution of $(D)_p$ with data $f\in L^p(\pom,d\ttm)$. Unlike Theorem \ref{Tmain}, which uses the locally maximized drift $\Bb_*$ in \eqref{driftmax}, to preserve solvability of $(D)_p$ at a fixed $p$ we only require $\Bb$ itself to satisfy the \emph{small} Carleson measure condition
\begin{equation}\label{driftCarlesonSmall}
    \|\Bb\|^2_{T^{2,\infty}(\Omega, \ttm)} := \sup_B \frac{1}{\ttm(B \cap \pom)} \iint_{\Omega\cap B} |\Bb(Y)|^2\,\delta(Y)^{1-n} \,
\ttm(\Delta_Y) \,dY \leq \epsilon_p\,,
\end{equation}
where $\Delta_Y := B(Y, 10\delta(Y)) \cap \pom$, together with
\begin{equation}\label{smallptwise}
|\Bb(X)| \leq \eps_0\,\delta(X)^{-1}\,, \qquad \text{for almost every } X\in\Omega\,,
\end{equation}
where $\eps_0>0$ depends only on $n$, ellipticity, and the $1$-sided NTA and uniform $2$-fatness constants of $\Omega$ (independent of $p$, $\ttm$, and $L_0$). A sufficiently small value of \eqref{driftmax} implies both \eqref{driftCarlesonSmall} and \eqref{smallptwise} (see Appendix \ref{app:bstar}). Under these hypotheses, we obtain our second main result.

\begin{mytheorem}\label{TRHp_main}
Let $\Omega\subset\mathbb{R}^{n+1}$, $n\geq 2$, be a bounded $1$-sided NTA domain satisfying the uniform $2$-fatness condition, and let $L_0$ and $L$ be as in \eqref{Ldef}, where the coefficient matrix $A$ of $L_0$ satisfies \eqref{uniellip}. Let $\ttm$ be a doubling measure on $\pom$. Suppose that $(D)_p$ is solvable (with data in $L^p(\pom,d\ttm)$) for $L_0$, for some $1 < p < \infty$. Then there exist constants $\eps_0>0$ (depending only on $n$, ellipticity, and the $1$-sided NTA and uniform $2$-fatness constants of $\Omega$) and $\epsilon_p > 0$ (depending only on $n$, $p$, the $(D)_p$ constant for $L_0$, and the structural constants of $\Omega$, $L_0$, and $\ttm$), such that if $\Bb$ satisfies \eqref{driftCarlesonSmall} and \eqref{smallptwise}, then $(D)_p$ is solvable for $L$.
Moreover, the elliptic measure $\omega_L$ of $L$ belongs to $RH_q(\pom,d\ttm)$ for $q=p/(p-1)$ in the sense of Definition~\ref{defRHp}.
\end{mytheorem}

To the best of our knowledge, Theorem \ref{TRHp_main} is new
even for smooth bounded domains with $\ttm=\sigma$.

Let us make some remarks on Theorems~\ref{Tmain} and~\ref{TRHp_main}. Theorem \ref{Tmain} transfers solvability of the Dirichlet problem from $L_0$ to $L$ for some finite exponent, and Theorem \ref{TRHp_main} preserves solvability at a prescribed exponent $p$ under the smallness assumptions \eqref{driftCarlesonSmall} and \eqref{smallptwise}, together with the reverse H\"older class $RH_q(\pom, d\ttm)$ for $q = p/(p-1)$.  
A natural next question concerns this duality relationship between 
$p$ and $q$: is it true in general that 
solvability of $(D)_p(\pom, d\ttm)$ for a given $p$ is equivalent
to the property that elliptic measure $\hm_L$ belongs to the precise 
 reverse H\"older class $RH_q(\pom, d\ttm)$, with $q = p/(p-1)$?
For drift-free operators $L_0$, this equivalence follows from the change-of-pole formula of Lemma \ref{lemmapolechange} (see Remark \ref{Dp=Ainfty}). By contrast, in Section \ref{sec:closing} we deduce $\hm_L \in RH_q(\pom, d\ttm)$ for Theorem \ref{TRHp_main} directly from the local perturbation estimates of Section \ref{S:RHp}, without using a change-of-pole formula for $L$. To obtain the converse implication in Remark \ref{Dp=Ainfty} for $L$ itself, we establish the boundary comparison principle of Lemma \ref{lem:drift-comparison} and a change-of-pole formula for $L$ under the pointwise smallness bound \eqref{smallptwise}, under the assumptions of Theorem \ref{Tmain}, and for weakly divergence-free drifts $\Bb$ with $\delta|\Bb|$ bounded but not necessarily small. Recall that $\Bb$ is weakly divergence-free in $\Omega$ if
\begin{equation}\label{eq:divfree}
\iint_\Omega \Bb(Y) \cdot \nabla\vp(Y) \, dY \,=\, 0\,, \qquad \forall\, \vp \in C_0^\infty(\Omega)\,.
\end{equation}
Under \eqref{eq:divfree}, the formal adjoint $L^*$ keeps the same drift form as $L$ and both bilinear forms are coercive, which explains why the weakly divergence-free case is accessible without smallness of the drift. In $1$-sided chord-arc domains, boundary comparison and change of pole for divergence-free form-bounded drifts were proved in \cite[Lemma 8.8 and Corollary 8.13]{MPDec}.  In our setting, we apply \cite[Theorem 5.1]{Hara} to prove
boundary comparison for $L$ and then follow the proof of
\cite[Corollary 8.13]{MPDec} to obtain \eqref{eq:polechangeL}. 
Our third main result records the adjoint structure, continuous Dirichlet solvability, and the change-of-pole formula for $L$ in this setting.

\begin{mytheorem}\label{T:divfree}
Let $\Omega \subset \ree$, $n \geq 2$, be a bounded $1$-sided NTA domain satisfying the uniform $2$-fatness condition, and let $L_0$ and $L$ be as in \eqref{Ldef}, where the coefficient matrix $A$ of $L_0$ satisfies \eqref{uniellip} and the drift $\Bb$ satisfies \eqref{driftsize} with $M := \|\delta\Bb\|_{L^\infty(\Omega)} < \infty$.

\smallskip

\noindent (a) If $\Bb$ satisfies \eqref{eq:divfree}, then the formal adjoint of $L$ coincides weakly in $\Omega$ with the drift operator $L^* = -\dv(A^{\tt T}\nabla) - \Bb \cdot \nabla$ and the bilinear forms of both $L$ and $L^*$ are coercive on the space $Y^{1,2}_0(\Omega)$ of Definition \ref{Y12and120}.

\smallskip

\noindent (b) Suppose that one of the following three conditions holds.
\begin{enumerate}
\item[(i)] The drift $\Bb$ satisfies \eqref{smallptwise} with $\eps_0 > 0$ sufficiently small, depending only on $n$, ellipticity, and the $1$-sided NTA and uniform $2$-fatness constants of $\Omega$.
\item[(ii)] The hypotheses of Theorem \ref{Tmain} hold.
\item[(iii)] The drift $\Bb$ satisfies \eqref{eq:divfree}.
\end{enumerate}
Then the continuous Dirichlet problem of Definition \ref{Dc} is solvable for $L$, and the associated elliptic measure $\hm^X$ 
satisfies $\hm^X(\pom) = 1$ for every $X \in \Omega$ and 
\begin{equation}\label{eq1.Bourgain}
\hm^{X_B}(B \cap \pom) \geq c > 0
\end{equation}
uniformly for every ball $B = B(x, r)$ centered on $\pom$ with $0 < r < \diam(\pom)$ and every corkscrew point $X_B$ relative to $B$. 
Moreover, for every ball $B = B(x, r)$ centered on $\pom$, every corkscrew point $X_B$ relative to $B$, every Borel set $E \subset \Delta := B \cap \pom$, and every $X \in \Omega \setminus 2B$, we have
\begin{equation}\label{eq:polechangeL}
\frac{\hm^X(E)}{\hm^X(\Delta)} \,\approx\, \hm^{X_B}(E)\,,
\quad\text{and}\quad
\frac{d\hm^X}{d\hm^{X_B}}(z) \,\approx\, \hm^X(\Delta)
\qquad \text{for $\hm^{X_B}$-almost every } z \in \Delta\,.
\end{equation}
The implicit constants in \eqref{eq:polechangeL} depend only on $n$, the ellipticity constants of $A$, and the $1$-sided NTA and uniform $2$-fatness constants of $\Omega$ in case \textup{(i)}, additionally on $M$ in case \textup{(iii)}, and additionally on $M_1$ in \eqref{driftmax}, the doubling constant of $\ttm$, and the $A_\infty(\pom, d\ttm)$ constants of $\hm_0$ in case \textup{(ii)}.
\end{mytheorem}

As a consequence of (b) of Theorem \ref{T:divfree} we obtain a complete reverse H\"older characterization of $L^p$ solvability for $L$. Suppose that one of the conditions \textup{(i)}, \textup{(ii)}, or \textup{(iii)} in (b) of Theorem \ref{T:divfree} holds, and let $\ttm$ be a doubling measure on $\pom$ (in the sense of Definition \ref{defdouble}). Then for every $1 < p < \infty$ and its conjugate exponent $q = p/(p-1)$, we have
\[
(D)_p(\pom, d\ttm)\ \text{is solvable for } L
\quad\Longleftrightarrow\quad
\hm_L \in RH_q(\pom, d\ttm)\,.
\]
In particular, solvability of $(D)_p(\pom, d\ttm)$ for $L$ implies solvability of $(D)_{p-\varepsilon}(\pom, d\ttm)$ for $L$ for some $0 < \varepsilon < p - 1$. Moreover, if we fix a pole $X_0 \in \Omega$ with $\delta(X_0) \approx \diam(\pom)$, then $\hm_L^{X_0}$ is a doubling measure on $\pom$ and $(D)_p(\pom, d\hm_L^{X_0})$ is solvable for $L$ for every $1 < p < \infty$ (see the last part of Section~\ref{sec:divfree}).  Notice that the reference measure here is $d\hm_L^{X_0}$ itself rather than the elliptic measure $d\hm_0 := d\hm_{L_0}^{X_0}$ of $L_0$.  

As a corollary of Theorems \ref{Tmain} and \ref{TRHp_main}, we obtain perturbation results for $\hm_L$ with respect to the elliptic measure $\hm_0 := \hm_{L_0}^{X_0}$.  Indeed, by Harnack's inequality, Lemma \ref{lemmadouble}, and Lemma \ref{lemmapolechange}, $\hm_0$ is doubling on $\pom$ and satisfies $\hm_{L_0} \in RH_q(\pom, d\hm_0)$ for every $1 < q < \infty$, so $(D)_p(\pom, d\hm_0)$ is solvable for $L_0$ for all $1 < p < \infty$ by Remark \ref{Dp=Ainfty}.  We can apply Theorems \ref{Tmain} and \ref{TRHp_main} with $\ttm = \hm_0$ to see that if $\Bb_*$ satisfies \eqref{driftmax} with $\ttm = \hm_0$, then $\hm_L \in A_\infty(\pom, d\hm_0)$ and $(D)_p(\pom, d\hm_0)$ is solvable for $L$ for some finite $p$. Moreover, for every $1 < p < \infty$, if $\Bb$ satisfies \eqref{smallptwise} and \eqref{driftCarlesonSmall} with $\ttm = \hm_0$ and $\epsilon_p > 0$ sufficiently small, then $(D)_p(\pom, d\hm_0)$ is solvable for $L$ and $\hm_L \in RH_q(\pom, d\hm_0)$ for $q = p/(p-1)$.

We also clarify the role of the local doubling property of the elliptic measure $\hm$ across our main results. Under the small pointwise drift bound \eqref{smallptwise} of Theorem \ref{TRHp_main}, local doubling of $\hm$ follows directly from Lemma \ref{lemmadouble} by passing to the weak limit. Under the large-drift hypotheses of Theorem \ref{Tmain}, Section \ref{Sgeneral} establishes $\hm \in \text{weak-}A_\infty(\pom, d\ttm)$ without assuming that $\hm$ is doubling. In Appendix \ref{doublingforhm}, we prove uniform CFMS estimates for the truncated approximations of $L$ and a posteriori local doubling for $\hm$, and we use this doubling property to upgrade $\text{weak-}A_\infty(\pom, d\ttm)$ to $A_\infty(\pom, d\ttm)$ in Theorem \ref{Tmain}. Alternatively, the change-of-pole formula in case \textup{(ii)} of (b) in Theorem \ref{T:divfree} gives the doubling property of $\hm$ directly, as explained at the end of Section \ref{sec:divfree}.

With the help of an LLM (Google's Gemini Neon), we constructed two examples in Appendix \ref{app:sharpness} to show how
the size of the drift affects the solvability exponent. In Example
\ref{ex:radial-sharpness}, we take $\mu=\hm_{-\Delta}^{X_0}$ and the
radial drift $\Bb_b(X)=bX/|X|^2$. This example shows that the exponent
in Theorem \ref{Tmain} cannot be chosen independently of $M_1$.
It also gives $\epsilon_p\lesssim(p-1)^2$ as $p\downarrow1$ in
Theorem \ref{TRHp_main}. Even with $p$ fixed, $\epsilon_p$ can tend
to zero for weighted measures with uniformly bounded doubling constants.

In Example \ref{ex:mp-iterated}, we modify the divergence-free drift
in \cite[Theorem 9.4]{MPDec}. In this example,  the authors observe that the elliptic
measure is singular with respect to surface measure and the Carleson
norm is infinite \cite[Remark 9.47]{MPDec}. In our example, the
domain lies in $\re^{3}$ with a boundary that is not $2$-Ahlfors
regular, while $\Bb$ satisfies \eqref{driftmax} with
$\ttm=\hm_{-\Delta}^{X_0}$ and $\|\delta\Bb\|_\infty$ can be
arbitrarily small.  In contrast to the example of \cite{MPDec}, we have 
$\hm_L\in A_\infty(\pom,d\ttm)$. Moreover, \eqref{eq:polechangeL} holds.
Yet we show that $(D)_p(\pom,d\ttm)$ fails for the prescribed
exponent $p$.

At the end of Appendix \ref{app:mp-example}, we use the drift in
\cite[Theorem 9.4]{MPDec} without the cutoff and compare $L$ with $L^*$.
The two operators differ only in the sign of the drift.
For each operator, Theorem \ref{T:divfree} gives $(D)_p$ solvability
for every $1<p<\infty$ when we use its own elliptic measure at a fixed pole.
Yet on a flat boundary disk, the two elliptic measures are mutually singular.
We show that no single doubling measure with full support on $\pom$
gives $(D)_p$ solvability for both operators, even if we allow a
different exponent for each.

The paper is organized as follows. In Section \ref{section:prelim}, we set up notation, definitions, and the dyadic and sawtooth tools.
In Section \ref{S:Estimates_Green}, we develop the basic PDE estimates, including Hardy inequalities, interior and boundary Caccioppoli and Moser bounds, boundary H\"older continuity and the Carleson estimate, the construction of elliptic measure (first in the small-constant case and then by truncation in general), and Green function estimates of CFMS type. In Section \ref{S:aux} we prove an auxiliary perturbation theorem in a small constant case, Theorem \ref{Tauxsmall}, following the scheme of \cite{FKP} and \cite{AHMT_1}. Section \ref{section2key} contains the two lemmas required for the extrapolation, namely a stopping time lemma adapted to the Carleson condition \eqref{driftmax} and a lemma transferring square function bounds to sawtooth domains. In Section \ref{s:BLlemma} we prove our extension of the criterion of Bennewitz and Lewis \cite{BL}, Lemma \ref{BLlemma}. In Section \ref{Sgeneral} we carry out the extrapolation argument for Theorem \ref{Tmain}. In Section \ref{S:RHp} we prove the $(D)_p$ solvability in Theorem \ref{TRHp_main}, following the perturbation method of \cite{FKP}. In Section \ref{sec:divfree} we prove the boundary comparison principle of Lemma \ref{lem:drift-comparison}, Theorem \ref{T:divfree}, and Section \ref{sec:closing} completes the reverse H\"older estimate in Theorem \ref{TRHp_main} and records closing remarks on the Green function.
Appendix \ref{Appendix} contains the implications \eqref{driftmax} $\Rightarrow$ \eqref{driftsize} and \eqref{driftCarleson}, the proof that the (weak) reverse H\"older property implies solvability of $(D)_p$, and the a posteriori doubling property of $\omega_L$ (Appendix \ref{doublingforhm}). Appendix \ref{app:sharpness} gives the sharpness examples for Theorems \ref{Tmain} and \ref{TRHp_main}, together with a remark showing that $L$ and $L^*$ need not admit a common doubling measure for which both Dirichlet problems are solvable.

\subsection*{Acknowledgements}
The first author began working on this project when \cite{H25} was posted to arXiv in February 2025, and both authors have collaborated on it since the second author delivered a talk at PDEs @ Essex in June 2025. By early summer 2026, we had proved Theorems \ref{Tmain}
and \ref{TRHp_main}, including the preservation of $(D)_p$
solvability at the same exponent $p$, but with a weaker
reverse H\"older conclusion. Namely, we could only conclude
that $(D)_p$ solvability implies $\hm_L\in RH_q$ for some
$q>1$, not necessarily dual to $p$.  In September 2026, we improved the presentation and refined several arguments in Appendix \ref{Appendix}. We became aware of \cite{MPDec} in October 2026 and of \cite{Hara} in early November 2026, and using these two articles we obtained Theorem~\ref{T:divfree}.  
The second author thanks Toby Nguyen and Justin Stumpf for a helpful
conversation concerning the proof of the pole change formula in
\cite{MPDec}, and in particular for their independent observation
concerning the role of \eqref{eq1.Bourgain} in that argument.
This observation arose in connection with a separate project
currently being written up by Nguyen and Stumpf.
A manuscript will appear soon.

The first author also saw the example in \cite{MPDec} and wanted to adapt it to show the sharpness of Theorems \ref{Tmain} and \ref{TRHp_main}. In early December 2026, the first author used Google's Gemini Neon to construct two examples in Appendix \ref{app:sharpness}. We have checked all the calculations and proofs to confirm that they are correct.   As regards AI use:  The authors used AI only to construct the aforementioned examples in Appendix \ref{app:sharpness}, 
but did not use AI to prove any of the main theorems \ref{Tmain} ,\ref{TRHp_main}, and \ref{T:divfree}.

\section{Preliminaries}
\label{section:prelim}

\subsection{Notation and conventions}

\begin{list}{$\bullet$}{\leftmargin=0.4cm  \itemsep=0.2cm}
	
		\item We use the letters $c,C$ to denote harmless positive constants, not necessarily the same at each occurrence, which depend only on dimension and the constants appearing in the hypotheses of the theorems (which we refer to as the ``allowable parameters''). We shall also sometimes write $a\lesssim b$ and $a \approx b$ to mean, respectively, that $a \leq Cb$ and $0<c\leq a/b\leq C$, where the constants $c$ and $C$ are as above, unless explicitly noted to the contrary. Unless otherwise specified, upper case constants are greater than $1$ and lower case constants are smaller than $1$. On some occasions, it is important to keep track of the dependence on a given parameter $\gamma$. In that case, we write $a\lesssim_\gamma b$ or $a\approx_\gamma b$ to emphasize that the implicit constants in the inequalities depend on $\gamma$.
		
	\item  Our ambient space is $\ree$, $n\ge 2$. 
	
	\item Given $E\subset\ree$ we write $\diam(E)=\sup_{x,y\in E}|x-y|$ to denote its diameter.
	
	\item Given a domain $\Omega \subset \ree$, we shall
	use lower case letters $x,y,z$, etc., to denote points on $\partial \Omega$, and capital letters
	$X,Y,Z$, etc., to denote generic points in $\ree$ (especially those in $\ree\setminus \pom$).
	
	\item The open $(n+1)$-dimensional Euclidean ball of radius $r$ will be denoted
	$B(x,r)$ when the center $x$ lies on $\partial \Omega$, or $B(X,r)$ when the center
	$X \in \ree\setminus \pom$.  A {\it surface ball} is denoted
	$\Delta(x,r):= B(x,r) \cap\pom$, and unless otherwise specified it is implicitly assumed that $x\in\pom$.
	
	\item If $\pom$ is bounded, it is always understood (unless otherwise specified) that all surface balls have radii controlled by the diameter of $\pom$, that is, if $\Delta=\Delta(x,r)$ then $r\lesssim \diam(\pom)$. Note that in this way $\Delta=\pom$ if $\diam(\pom)<r\lesssim \diam(\pom)$.	
	
	\item For $X \in \ree$, we set $\delta(X):= \dist(X,\pom)$.
	
	\item We let $\mathcal{H}^n$ denote the $n$-dimensional Hausdorff measure. 
	
	\item For a Borel set $A\subset \ree$, we let $\mathbf{1}_A$ denote the usual
	indicator function of $A$, i.e. $\mathbf{1}_A(X) = 1$ if $X\in A$, and $\mathbf{1}_A(X)= 0$ if $X\notin A$.
	
	\item We shall use the letter $I$ (and sometimes $J$)
	to denote a closed $(n+1)$-dimensional Euclidean cube with sides
	parallel to the coordinate axes, and we let $\ell(I)$ denote the side length of $I$.
	We use $Q$ to denote  dyadic ``cubes''
	on $E$ or $\partial \Omega$.  The
	latter exist as a consequence of Lemma \ref{lemma:dyadiccubes} below.

\end{list}

\subsection{Some definitions}\label{ssdefs} 

\begin{definition}[\bf Corkscrew condition]\label{def1.cork}
	Following \cite{JK}, we say that an open set $\Omega\subset \ree$
	satisfies the {\it corkscrew condition} if for some uniform constant $0<C_0<1$ and
	for every $x\in \pom$ and $0<r<\diam(\pom)$, if we write $\Delta:=\Delta(x,r)$, there is a ball
	$B(X_\Delta,C_0r)\subset B(x,r)\cap\Omega$.  The point $X_\Delta\in \Omega$ is called
	a {\it corkscrew point relative to} $\Delta$ (or, relative to $B$). We note that  we may allow
	$r<C\diam(\pom)$ for any fixed $C$, simply by adjusting the constant $C_0$.
	We say that $\Omega$ satisfies the {\em exterior corkscrew condition} if
 $\Omega_{ext}:= \ree\setminus \overline{\Omega}$ 
	contains a corkscrew ball relative to $B(x,r)$ for every $x\in\pom$ and $0<r<\diam(\pom)$.
\end{definition}

\begin{definition}[\bf Harnack chain condition]\label{def1.hc}
Again following \cite{JK}, we say
	that $\Omega$ satisfies the {\it Harnack chain condition} if there are uniform constants $C_1,C_2>1$ such that for every pair of points $X, X'\in \Omega$
	there is a chain of balls $B_1, B_2, \dots, B_N\subset \Omega$ with $N \leq  C_1(2+\log_2^+ \Pi)$ 
	where
	\begin{equation}\label{cond:Lambda}
	\Pi:=\frac{|X-X'|}{\min\{\delta(X), \delta(X')\}}.
	\end{equation} 
such that $X\in B_1$, $X'\in B_N$, $B_k\cap B_{k+1}\neq\emptyset$ for $k=1,\ldots, N-1$ and for every $1\le i\le N$
	\begin{equation}\label{preHarnackball}
	C_2^{-1} \diam(B_i) \leq \dist(B_i,\pom) \leq C_2 \diam(B_i).
	\end{equation}
	The chain of balls is called a {\it Harnack chain}.
\end{definition}

We note that in the context of the previous definition if $\Pi\le 1$ we can trivially form the Harnack chain $B_1=B(X,3\delta(X)/5)$ and $B_2=B(X', 3\delta(X')/5)$ where \eqref{preHarnackball} holds with $C_2=3$. Hence the Harnack chain condition is non-trivial only when $\Pi> 1$.

\begin{definition}[\bf 1-sided NTA and NTA domains]\label{def1.1nta}
	We say that a domain $\Omega$ is a {\it 1-sided non-tangentially accessible domain} (1-sided NTA for short)  if it satisfies both the corkscrew and Harnack chain conditions.
	Furthermore, we say that $\Omega$ is a {\it non-tangentially accessible domain}	(NTA  domain for short)	if it is a 1-sided NTA domain and if, in addition, $\Omega$ satisfies the exterior corkscrew condition.
\end{definition}
\begin{remark} 
	In the literature, 1-sided NTA domains are also called \textit{uniform domains}. 
\end{remark}

\begin{definition}[\bf Ahlfors  regular]\label{def1.ADR}
	We say that a closed set $E \subset \ree$ is {\it $n$-dimensional Ahlfors regular} (AR for short) if
	there is some uniform constant $C_1>1$ such that
	\begin{equation} \label{eq1.ADR}
	C_1^{-1}\, r^n \leq \mathcal{H}^n(E\cap B(x,r)) \leq C_1\, r^n,\qquad x\in E, \quad 0<r<\diam(E).
	\end{equation}
\end{definition}

\begin{definition}\label{defdouble} {\bf (Doubling)} We say that a nonzero positive Radon measure $\ttm$ with full support on
$\pom$ is {\em doubling} (with doubling constant $N_{db}$), if
for every surface ball $\Delta\subset \pom$,
we have
\[
\ttm(2\Delta)\,\leq\, N_{db} \,\ttm(\Delta)\,.
\]
\end{definition}

\begin{definition}[\bf 1-sided CAD and CAD]\label{defi:CAD}
A domain $\Omega$ is called a \emph{1-sided chord-arc domain} (1-sided CAD) if it is a 1-sided NTA domain with AR boundary. A \emph{chord-arc domain} (CAD) is an NTA domain with AR boundary.
\end{definition}

We next recall the definition of the $2$-capacity of a set.  Given an open set $D\subset \ree$ and a compact set $K\subset D$  we define the capacity of $K$ relative to $D$ as 
\[
\Cap(K, D)=\inf\left\{\iint_{D} |\nabla v(X)|^2 dX:\, \, v\in C^{\infty}_{0}(D),\, v(X)\geq  1 \mbox{ in }K\right\}.
\]

\begin{definition}[\textbf{Uniform 2-fatness condition}]\label{def-fatness}
	An open set $\Omega$ is said to satisfy the \textit{uniform 2-fatness condition} if there exists a uniform constant $c_1>0$ such that
\begin{equation}\label{eqn:uniform-2-fatness-condition}
	\frac{\Cap(\overline{B(x,r)}\setminus \Omega, B(x,2r))}{\Cap(\overline{B(x,r)}, B(x,2r))} \geq c_1
\end{equation}
	for all $x\in \pom$ and $0<r<\diam(\pom)$.
\end{definition}

The uniform 2-fatness condition is also known as the capacity density condition as studied by Lewis in \cite{L}. Using \cite[Example 2.12]{HKM} one has that 
\begin{equation}\label{cap-Ball}
\Cap(\overline{B(x,r)}, B(x,2r))\approx r^{n-1}, \qquad \mbox{for all $x\in\ree$ and $r>0$},
\end{equation}
and hence the uniform 2-fatness condition is a quantitative Wiener regularity, in particular every $x\in\pom$ is Wiener regular. 

\begin{remark}\label{rem:thickness_characterization}
It is a well-known result in potential theory that the existence of an exterior corkscrew point for every boundary ball implies the uniform 2-fatness condition. Moreover, due to Lehrb\"ack (see \cite[Theorem 1]{Le}), a closed set $E \subset \re^{n+1}$ satisfies the uniform 2-fatness condition if and only if it is uniformly $\lambda$-thick for some exponent $\lambda > n-1$. That is, there exists a constant $C > 0$ and $\lambda > n-1$ such that the $\lambda$-dimensional Hausdorff content satisfies the density bound
\begin{equation}\label{eq:Hausdorff_thickness}
\mathcal{H}^\lambda_\infty (E \cap B(x, r)) \ge C r^\lambda\,, \qquad \forall x \in E, \,\, 0<r<\diam(E)\,.
\end{equation}

In view of this result, it can be seen easily that any $n$-Ahlfors regular set $E$ is automatically $n$-thick. Since $n > n-1$, such boundaries are always uniformly 2-fat. Thus, our reliance on the uniform 2-fatness condition allows our results to apply to domains whose boundaries are significantly more irregular or porous than those satisfying Ahlfors regularity.
\end{remark}

\begin{definition}\label{Y12and120} ($Y^{1,2}$, $W^{1,2}$ {\bf and} $Y^{1,2}_0$, 
$W^{1,2}_0$).
As usual, $W^{1,2}(\Omega):=\{f\in L^{2}(\Omega): \nabla f \in L^2(\Omega)\}$,
endowed with the norm $\|f\|_{W^{1,2}(\Omega)}:= \|f\|_{L^2(\Omega)} +
\|\nabla f\|_{L^2(\Omega)}$, and $W^{1,2}_0(\Omega)$ is the completion of
$C_0^\infty(\Omega)$ in the $W^{1,2}(\Omega)$ norm.

Also as usual, in $\re^d$ set $2^*:= 2d/(d-2)$, thus for us, $d=n+1$ and so
\begin{align}
\label{2starupdown}
       2^* = \frac{2(n+1)}{n-1}, \quad 2_* = \frac{2(n+1)}{n+3}. 
\end{align}
Then 
$Y^{1,2}(\Omega):=\{f\in L^{2^*}(\Omega): \nabla f \in L^2(\Omega)\}$, with norm
\[
\|f\|_{Y^{1,2}(\Omega)} \,:= \,\|f\|_{L^{2^*}(\Omega)}\, +\, 
\|\nabla f\|_{L^{2}(\Omega)}\,.
\]
We let $Y^{1,2}_0(\Omega)$ denote the completion of $C_0^\infty(\Omega)$ in the 
$Y^{1,2}(\Omega)$ norm.  
\end{definition}

\begin{definition}\label{conentmaxdef} {\bf (Non-tangential approach regions and maximal functions)}.
Given $z\in \pom$, we define the non-tangential approach region (``cone") with vertex at $z$ by
\begin{equation}\label{eqconedef}
\Gamma(z) := \{Y\in\Omega: |z-Y|< 10\delta(Y)\}\,,
\end{equation}
and for a measurable function $H$ defined in $\Omega$, let
\begin{equation}\label{eqntmaxdef}
N_*H(z):= \sup_{Y\in\Gamma(z)} |H(Y)|\,,
\end{equation}
denote the non-tangential maximal function of $H$.
\end{definition}

\begin{definition}\label{DLp}
{\bf (Dirichlet problem with data in $L^p$ with respect to $\ttm$)}. 
 \begin{center}
$(D)_p\left\{ \begin{array}{rl}Lu&=0  \textrm{ in } \Omega  \\
u\vert_{\pom}&=f\in L^p(\pom, d\ttm)
\\N_* u &\in L^p(\pom, d\ttm)\,,
\end{array} \right.$
\end{center} 
We say that $(D)_p$ is solvable for $L$ if the continuous Dirichlet problem is solvable for $L$ (Definition~\ref{Dc}) and there exists a constant $C_p > 0$ such that for every $f \in C(\pom)$, the corresponding solution $u$ satisfies
\[
\|N_*u\|_{L^p(\pom,d\ttm)}\le C_p\|f\|_{L^p(\pom,d\ttm)}.
\]
By density of $C(\pom)$ in $L^p(\pom,d\ttm)$, this a priori estimate gives for every $f\in L^p(\pom,d\ttm)$ a weak solution $u$ of $Lu=0$ in $\Omega$ that converges nontangentially to $f$ at $\ttm$-almost every point of $\pom$ and satisfies the same $L^p$ estimate.
\end{definition}

\begin{definition}\label{Dc}
{\bf Continuous Dirichlet problem}. We say that the continuous Dirichlet problem is \emph{solvable} for $L$, if for every $f\in C(\pom)$, there is a (unique) $u\in C(\overline\Omega)$ solving the equation $(D)$ below, with $u=f$ on $\pom$ in the pointwise sense.

 \begin{center} 
$(D)\left\{ \begin{array}{rl}Lu&\!\!=0  \textrm{ in } \Omega  \\
u\vert_{\pom}&\!\!=f \in C(\pom)
\\ u&\!\!\in C(\overline{\Omega})\,.
\end{array} \right.$
\end{center} 
\end{definition}

\begin{definition}\label{deflocalAinfty} ({\bf $A_\infty$ and weak-$A_\infty$ for elliptic measure}).  Let $\ttm$ be a doubling measure on $\pom$.
We say that elliptic measure $\hm$ is (locally) in weak-$A_\infty$ on $\pom$, with respect to
$\ttm$, and we write $\hm\in \text{weak-}A_\infty(\pom, d\ttm)$,
if there are uniform positive constants $C$ and $s$
such that for every ball $B=B(x,r)$ centered on $\pom$,
with radius $r<\diam(\pom)/4$, and associated surface ball $\Delta=B\cap\pom$,
\begin{equation}\label{eq1.localwainfty}
\hm^X (E) \leq C \left(\frac{\ttm(E)}{\ttm(\Delta)}\right)^{\! s}\,\hm^X (2\Delta)\,,
\qquad \forall \, X\in\om\setminus 4B\,, \,\,\forall \mbox{ Borel } E\subset \Delta\,.
\end{equation}
Equivalently, for every ball $B$ and surface ball $\Delta=B\cap\pom$ as above,
and for each point $X\in\om\setminus 4B$, $\hm^X\in \text{weak-}A_\infty(\Delta, d\ttm)$ with uniformly controlled weak-$A_\infty$ constants, meaning that \eqref{eq1.localwainfty} holds uniformly with $\Delta$ replaced by $\Delta'=B'\cap\pom$ and $E\subset \Delta'$, for all $B'\subset B$ and all $X\in \Omega\setminus 4B$.

If, in addition, for every such ball $B$ and every $X \in \Omega \setminus 4B$, $\hm^X$ satisfies the local doubling property $\hm^X(2\Delta') \lesssim \hm^X(\Delta')$ uniformly for all $\Delta' = B' \cap \pom$ with $B' \subset B$, then we say that $\hm$ belongs (locally) to $A_\infty$ on $\pom$ with respect to $\ttm$, and we write $\hm \in A_\infty(\pom, d\ttm)$.
\end{definition}

\begin{definition}[Reverse H\"older and $A_\infty$ classes]\label{defRHp}
	Fix $\Delta_0=B_0\cap \pom$ where $B_0=B(x_0,r_0)$ with $x_0\in\pom$ and $0<r_0<\diam(\pom)$. Given $p$, $1<p<\infty$, we say that $\omega_L\in RH_p(\Delta_0,d\ttm)$, provided that $\omega\ll \ttm$ on $\Delta_0$, and there exists $C\geq 1$ such that 
\begin{align*}
	\left(\fint_{\Delta}k^p(y) d\ttm(y)\right)^{\frac1p} 
	\leq 
	C 
	\fint_{\Delta} k(y)d\ttm(y),
\end{align*}
	for every $\Delta=B\cap \partial\Omega$ where $B\subset B(x_0,r_0)$, $B=B(x,r)$ with  $x\in \partial\Omega$, $0<r<\diam(\partial\Omega)$ where $k:=k^X=\frac{d\hm^X}{d\ttm}$ for every $X\in \Omega\setminus 4B$. The infimum of the constants $C$ as above is denoted by $[\omega]_{RH_p(\Delta_0,d\ttm)}$. 
	
	Similarly, we say that $\omega\in RH_p(\pom,d\ttm)$ provided that for every $\Delta_0=\Delta(x_0,r_0)$ with $x_0\in\pom$ and $0<r_0<\diam(\pom)$ one has $\omega\in RH_p(\Delta_0,d\ttm)$ uniformly on $\Delta_0$, that is, 
	\[
	[\omega]_{RH_p(\pom,d\ttm)}
	:=\sup_{\Delta_0} [\omega]_{RH_p(\Delta_0,d\ttm)}<\infty.
	\]
	Finally,
	\[
	A_\infty(\Delta_0,d\ttm)=\bigcup_{p>1} RH_p(\Delta_0,d\ttm)
	\quad\mbox{and}\quad
	A_\infty(\partial\Omega,d\ttm)=\bigcup_{p>1} RH_p(\partial\Omega,d\ttm)
	.\]
\end{definition}

\begin{remark}\label{rem:weakAinfty_doubling}
In view of Definition \ref{deflocalAinfty} and Definition \ref{defRHp}, if $\hm \in \text{weak-}A_{\infty}(\pom, d\ttm)$ and $\hm^X$ satisfies the local doubling property $\hm^X(2\Delta') \lesssim \hm^X(\Delta')$ uniformly for every ball $B = B(x, r)$ centered on $\pom$ with $r < \diam(\pom)/4$, every $X \in \Omega \setminus 4B$, and every $\Delta' = B' \cap \pom$ with $B' \subset B$, then $\hm \in A_\infty(\pom, d\ttm)$, and in particular $\hm \in RH_q(\pom, d\ttm)$ for some $q > 1$.
\end{remark}

\begin{remark}\label{Dp=Ainfty}
A weak reverse H\"older condition for $k^X=d\hm^X/d\ttm$ with exponent $q=p/(p-1)$ implies solvability of $(D)_p$. This is shown in \cite{H,HLe} when $\Omega$ is an open set with Ahlfors regular boundary, and we prove this implication in our setting in Appendix \ref{DpRHq}. For $L_0$, solvability of $(D)_p$ also gives the reverse H\"older condition by change of pole. We do not assume that converse for $L$ in the perturbation proofs of Sections \ref{Sgeneral} and \ref{S:RHp}, and we establish it under the hypotheses of (b) in Theorem \ref{T:divfree} in Section \ref{sec:divfree}.
\end{remark}

\subsection{Existence of a dyadic grid}\label{ss-dyadic}

In this section we introduce a dyadic grid on a closed set, of the type first constructed by M.~Christ \cite{C} and by T.~Hyt\"onen and A.~Kairema \cite{HK}. The two constructions yield grids with the same properties. We use the version stated in \cite{HK} which has already been used in this setting in \cite{AHMT_1,AHMT_2}. We record its properties here for completeness.

\begin{lemma}[\textbf{Existence and properties of the ``dyadic grid''}]\label{lemma:dyadiccubes}
Let $E\subset\re^{n+1}$ be a closed set. Then there exists a constant $C\ge 1$ depending just on $n$ such that for each $k\in\mathbb{Z}$ there is a collection of Borel sets  (called ``cubes'')
	$$
	\mathbb{D}_k:=\big\{Q_j^k\subset E:\ j\in\mathfrak{J}_k\big\},
	$$
	where $\mathfrak{J}_k$ denotes some (possibly finite) index set depending on $k$ satisfying:
	\begin{list}{$(\theenumi)$}{\usecounter{enumi}\leftmargin=1cm \labelwidth=1cm \itemsep=0.2cm \topsep=.2cm \renewcommand{\theenumi}{\alph{enumi}}}
		\item $E=\bigcup_{j\in \mathfrak{J}_k}Q_j^k$ for each $k\in\mathbb{Z}$.
		\item If $m\le k$ then either $Q_j^k \subset Q_i^m$ or $Q_i^m\cap Q_j^k=\emptyset$.
		\item For each $k\in\mathbb{Z}$, $j\in\mathfrak{J}_k$, and $m<k$, there is a unique $i\in\mathfrak{J}_m $ such that $Q_j^k\subset Q_i^m$.
		\item For each  $k\in\mathbb{Z}$, $j\in\mathfrak{J}_k$ there is $x_j^k\in E$ such that
		\[B(x_j^k, C^{-1}2^{-k})\cap E\subset Q_j^k \subset B(x_j^k, C 2^{-k})\cap E.\]
	\end{list}
\end{lemma}

\begin{proof}
We first note that $E$ is geometric doubling. That is, there exists $N$ depending just on $n$ such that for every $x\in E$ and $r>0$ one can cover the surface ball $B(x,r)\cap E$ with at most $N$ surface balls of the form $B(x_i,r/2)\cap E$ with $x_i\in E$ ---observe that geometric doubling for $E$ is inherited from the corresponding property on $\ree$ and that is why $N$ depends only on $n$ and it is independent of $E$. Besides, letting $\eta=\frac1{16}$, for every $k\in \ZZ$ it is easy to find a countable collection $\{x_j^k\}_{j\in \mathfrak{J}_k}\subset E$ such that
\[
|x_j^k-x_{j'}^k|\ge \eta^k, \qquad j,j'\in\mathfrak{J}_k,\ j\neq j'.
\qquad
\min_{j\in\mathfrak{J}_k} |x-x^k_{j}|<\eta^k, \qquad\forall\,x\in E.
\]
Invoking then \cite{HK} on $E$ with the Euclidean distance and $c_0=C_0=1$ one can construct a family of dyadic cubes associated with these families of points, say $\mathfrak{D}_k$ for $k\in\ZZ$. These satisfy $(a)$--$(d)$ in the statement with the only difference that we have to replace $2^{-k}$ by $\eta^{k}$ in $(d)$. 

At this point we follow the argument in  \cite[Proof of Proposition 2.12]{HMMM} with $\eta=\frac1{16}$. For any $k\in\ZZ$ we set $\dd_j=\mathfrak{D}_{k}$ for every $4k\le j<4(k+1)$. It is straightforward to show that properties $(a)$, $(b)$ and $(c)$ for the families $\dd_k$ follow at once from those for the families $\mathfrak{D}_k$. Regarding  $(d)$, let $Q^i\in \dd_j$ and let $k\in\ZZ$ such that $4k\le j<4(k+1)$ so that $Q^i\in\dd_j=\mathfrak{D}_k$. Writing $x^i\in E$ for the corresponding point associated with $Q^i\in\mathfrak{D}_k$ and invoking $(d)$ for $\mathfrak{D}_k$ we conclude
\[
B(x^i, {C}^{-1} 2^{-j})\cap E
\subset
B(x^i, C^{-1} \eta^{k})\cap E
\subset
Q^i
\subset 
B(x^i, C\eta ^{k})\cap E
\subset 
B(x^i, 16C 2^{-j})\cap E,
\]
hence $(d)$ holds.  
\end{proof}

A few remarks are in order concerning this lemma.  Note that by construction,  within the same generation (that is, within each $\dd_k$) the cubes are pairwise disjoint (hence, there are no repetitions). On the other hand, repetitions are allowed in the different generations, that is, one could have that $Q\in\dd_k$ and $Q'\in\dd_{k-1}$ agree. Then, although $Q$ and $Q'$ are the same set,  as cubes we understand that they are different. In short, it is then understood that $\dd$ is an indexed collection of sets where repetitions of sets are allowed in the different generations but not within the same generation. With this in mind, we can give a proper definition of the ``length'' of a cube (this concept has no geometric meaning for the moment). For every $Q\in\mathbb{D}_k$, we set $\ell(Q)=2^{-k}$, which is called the ``length'' of $Q$. Note that the ``length'' is well defined when considered on $\dd$, but it is not well-defined on the family of sets induced by $\dd$. It is important to observe that the ``length'' refers to the way the cubes are organized in the dyadic grid and in general may not have a geometrical meaning.  It is clear from $(d)$ that $\diam(Q)\lesssim \ell(Q)$ (in our setting, uniform $2$-fatness and interior corkscrews give $\diam(\Delta(x,r)) \approx r$ for $0 < r < \diam(\pom)$, so the converse $\ell(Q) \lesssim \diam(Q)$ also holds, see \cite[Remark 2.17]{AHMT_2} and Section \ref{Sgeneral}).

Let us observe that the generations run for all $k\in\ZZ$. However, as we are about to see, sometimes it is natural to truncate the generations. If $E$ is bounded and $k\in\ZZ$ is such that $\diam(E)<C^{-1}2^{-k}$, then there cannot be two distinct cubes in $\dd_k$. Thus, $\dd_k=\{Q^k\}$ with $Q^k=E$. 
Therefore, we are going to ignore those $k\in\mathbb{Z}$ such that $2^{-k}\gtrsim\diam(E)$. Hence, we shall denote by $\mathbb{D}(E)$ the collection of all relevant $Q_j^k$, i.e., $\mathbb{D}(E):=\bigcup_k\mathbb{D}_k$, where, if $\diam(E)$ is finite, the union runs over those $k\in\mathbb{Z}$ such that $2^{-k}\lesssim\diam(E)$. 

In what follows given $B=B(x,r)$ with $x\in E$ we will denote $\Delta=\Delta(x,r)=B\cap E$. We write $\Xi=2C^2$, with $C$ being the constant in Lemma \ref{lemma:dyadiccubes}, which is purely dimensional. For $Q\in\mathbb{D}(E)$ we will set $k(Q)=k$ if $Q\in\mathbb{D}_k$. Property $(d)$ implies that for each cube $Q\in\mathbb{D}$, there exist $x_Q\in E$ and $r_Q$, with $\Xi^{-1}\ell(Q)\leq r_Q\leq\ell(Q)$ (indeed $r_Q= (2C)^{-1}\ell(Q)$), such that
    \begin{equation}\label{deltaQ}
    \Delta(x_Q,2r_Q)\subset Q\subset\Delta(x_Q,\Xi r_Q).
    \end{equation} 
    We shall denote these balls and surface balls by
    \begin{equation}\label{cube-ball}
    B_Q:=B(x_Q,r_Q),\qquad\Delta_Q:=\Delta(x_Q,r_Q),
    \end{equation}
    \begin{equation}\label{deltaQ3}
    \widetilde{B}_Q:=B(x_Q,\Xi r_Q),\qquad\widetilde{\Delta}_Q:=\Delta(x_Q,\Xi r_Q),
    \end{equation}
    and we shall refer to the point $x_Q$ as the ``center'' of $Q$.
    
Let $Q\in\dd_k$ and consider  the family of its dyadic children $\{Q'\in \dd_{k+1}: Q'\subset Q\}$. Note that for any two distinct children $Q', Q''$, one has $|x_{Q'}-x_{Q''}|\ge r_{Q'}=r_{Q''}=r_Q/2$, otherwise $x_{Q''}\in Q''\cap \Delta_{Q'}\subset Q''\cap Q'$, contradicting the fact that $Q'$ and $Q''$ are disjoint. Also $x_{Q'}, x_{Q''}\in Q\subset \widetilde\Delta_Q$, hence by the geometric doubling property we have a purely dimensional bound for the number of such $x_{Q'}$ and hence the number of dyadic children of a given dyadic cube is uniformly bounded.

Because identical sets can appear in different generations of $\dd(\pom)$, we understand the dyadic inclusion $Q' \subset Q$ for cubes $Q', Q \in \dd(\pom)$ to mean both set inclusion $Q' \subseteq Q$ and generation ordering $k(Q') \geq k(Q)$ (that is, $\ell(Q') \leq \ell(Q)$). With $E=\pom$, we set
\begin{equation}\label{eq3.4a}
\dd_Q:=\left\{Q'\in\dd(\pom):Q'\subset Q\right\}\, \quad \mbox{and}\, \quad \dd:=\dd(\pom).
\end{equation}
Let us first make a standard Whitney decomposition of $\Omega$.
Let $\mathcal{W}=\W(\om)$ denote a collection
of (closed) dyadic Whitney cubes of $\om$, so that the cubes in $\mathcal{W}$
form a pairwise non-overlapping covering of $\om$, which satisfy
\begin{equation}\label{Whintey-4I}
4 \diam(I)\leq
\dist(4I,\pom)\leq \dist(I,\pom) \leq 40\diam(I)\,,\qquad \forall\, I\in \mathcal{W}\,\end{equation}
(just dyadically divide the standard Whitney cubes, as constructed in  \cite[Chapter VI]{St},
into cubes with side length 1/8 as large)
and also
$$(1/4)\diam(I_1)\leq\diam(I_2)\leq 4\diam(I_1)\,,$$
whenever $I_1$ and $I_2$ touch.

We fix a small parameter $\tau_0>0$, so that
for any $I\in \W$, and any $\tau \in (0,\tau_0]$,
the concentric dilate
\begin{equation}\label{whitney1}
I^*(\tau):= (1+\tau) I
\end{equation} 
still satisfies the Whitney property
\begin{equation}\label{whitney}
\diam I\approx \diam I^*(\tau) \approx \dist\left(I^*(\tau), \pom\right) \approx \dist(I,\pom)\,, \quad 0<\tau\leq \tau_0\,.
\end{equation}

We recall some further results from \cite{AHMT_1,AHMT_2} that will be useful in the sequel. Note that our notation differs from that of \cite{AHMT_1,AHMT_2}. In those references, the subdomains $\Omega_\sbf$ are denoted $\Omega_{\F,Q}$. In the notation of the present paper, this corresponds to $Q=Q(\sbf)$ being the maximal cube in $\sbf$, and $\F=\{Q_j\}_j$ being the collection of sub-cubes of $Q=Q(\sbf)$ that are maximal with respect to the property that $Q_j\notin\sbf$. With this correspondence in mind, we recall from \cite{AHMT_1,AHMT_2} the construction of Whitney regions, Carleson boxes (and tents), and sawtooth subdomains corresponding to a tree $\sbf$, which enjoy the following properties.

\begin{definition} ({\bf Tree (or ``stopping time tree")}).  \label{def1.tree}
A tree $\sbf\subset \dd$ is a collection of cubes such that
\begin{enumerate}
\item $\sbf$ has a unique maximal (or ``top") cube $Q(\sbf)$, i.e.,
$Q\subset Q(\sbf)$ for all $Q\in\sbf$.
\item $\sbf$ is {\em semi-coherent}, i.e., if $Q\in \sbf$, and
$Q\subset Q'\subset Q(\sbf)$, then $Q'\in\sbf$.
\end{enumerate}
\end{definition}

In the next proposition, and in the sequel, $\Omega_\sbf$ and $\pom_\sbf$ denote the sawtooth domain associated with a tree $\sbf$ and its boundary. The construction of $\Omega_\sbf$, and its basic properties, are recalled in Proposition \ref{sawtoothprop} below.

\begin{proposition}\label{prop:sawtooth-contain}  
Suppose that $\Omega$ is a
1-sided NTA domain satisfying the uniform 2-fatness condition.
Fix $Q_0\in \dd$, let $\sbf\subset \dd_{Q_0}$ be a tree with $Q(\sbf)=Q_0$, and let
$\F=\{Q_j\}_j$ denote the collection of sub-cubes of $Q_0$ that are maximal 
with respect to the property that $Q_j\notin\sbf$. Then
\begin{equation}\label{eq5.0}
Q_0\setminus \left(\cup_\F Q_j\right)
\subset Q_0\cap\pom_{\sbf}
\subset\pom\cap\pom_{\sbf}
\subset \overline{Q_0} \setminus \left(\cup_\F \,\,{\rm int}\!\left(Q_j\right)\right)\,.
\end{equation}
\end{proposition}

\begin{proof}
    A proof of this result may be found in \cite[Proposition 6.1]{HM-I}, where it is stated for $1$-sided chord-arc domains. The proof in \cite{HM-I} uses only the corkscrew and Harnack chain properties of $\Omega$ and the construction of the sawtooth (Whitney) regions $U_Q$, and in particular does not use Ahlfors regularity of $\pom$. This extends directly to the present setting and we omit the details.
\end{proof}

\begin{remark}\label{remark2.15}
Note that \eqref{eq5.0} implies in particular that 
\begin{multline}\label{eq2.16}
Q_0\cap\pom_{\sbf} = \left[Q_0
\setminus \left(\cup_\F \,\,{\rm int}\!\left(Q_j\right)\right)\right]\cap\pom_\sbf
\\[4pt]
= \left[Q_0\setminus \left(\cup_\F Q_j\right)\right] \bigcup 
\left(\pom_\sbf\cap \left(\cup_{\F}\,  \left[Q_j\setminus \interior (Q_j)\right]\right)\right)\,.
\end{multline}
\end{remark}

\begin{lemma}\label{prop5.0a}
Let $\pom\subset\ree$ be a closed set and let $\dd(\pom)$ be the dyadic grid as in Lemma \ref{lemma:dyadiccubes}. Assume that there is a Borel measure $\mu$ which is doubling, that is, there exists $C_\mu\ge 1$ such that $\mu(\Delta(x,2r))\le C_\mu  \mu(\Delta(x,r))$ for every $x\in \pom$ and $r>0$. Then $\mu(\partial Q)=0$ for every $Q\in\dd(\pom)$. Moreover, there exist $0<\tau_0<1$, $C_1$, and $\eta>0$ depending only on dimension and $C_\mu$ such that for every $\tau\in(0,\tau_0)$ and $Q\in\dd(\pom)$
\begin{equation}\label{eqn:thin-boundary}
\mu \big(\big\{x\in Q:\,\dist(x,\pom\setminus Q)\leq\tau \ell(Q)\big\}\big)
\leq C_1
\tau^\eta \mu(Q).
\end{equation}
\end{lemma}

\begin{proposition}\label{sawtoothprop} 
 Let $\Omega$ be a 1-sided NTA domain satisfying the uniform 2-fatness condition.  Then given a tree $\sbf\subset \dd(\pom)$, there is a ``sawtooth" subdomain
 $\Omega_\sbf\subset \Omega$, satisfying the following properties:
\begin{enumerate}
\item $\Omega_\sbf$ is a 1-sided NTA domain satisfying the uniform 2-fatness condition.
\smallskip
\item $\Omega_\sbf = \interior\left(\cup_{Q\in \sbf} \,U_Q\right)$, where $U_Q$ is a
 ``Whitney region" relative to $Q$.
\smallskip
\item The Whitney regions are of the form $U_Q=\cup_{I\in\W(Q)}I^*$,
where $I^*$ is the concentrically fattened version of $I$ defined above, and 
$\W(Q)\subset \W$, with
\[
\ell(Q)\approx\ell(I)\approx \dist(Q,I)\approx \dist(Q,I^*)\approx \dist(\pom,I^*)\,,
\quad \forall\, I\in\W(Q)\,.
\] 
\item For the Whitney regions, we have
\begin{equation}\label{UQprop}
\dist(U_Q,Q) \approx \dist(U_Q,\pom)\approx \diam(Q)\approx \diam(U_Q)
 \approx |U_Q|^{1/(n+1)}\,.
\end{equation}
\item The Whitney regions enjoy the bounded overlap 
property 
$$\sum_{Q\in\dd(\pom)} 1_{U_Q} (X) \lesssim 1\,,\qquad \forall\, X\in\Omega\,.$$ 
\item In the special case that $\sbf = \dd_{Q_0}$ for some $Q_0\in\dd$, we use the notation
$R_{Q_0}:= \interior\left(\cup_{Q\subset Q_0} U_{Q}\right)$, and we refer to $R_{Q_0}$ as the ``Carleson box" relative to $Q_0$.  For each $Q\in\dd$, the Carleson box $R_Q$ has the property
that there is a ball $b_Q$ concentric with $B_Q$, of radius comparable to $\ell(Q)$, such that
$R_Q\supset 2b_Q\cap\Omega$.
\item By (2) (or (6)), and (4), it follows that
\[
\diam(\Omega_{\sbf}) \lesssim \diam (Q(\sbf))\,.
\]
In particular, $\diam(R_Q) \lesssim \diam(Q)$.
\item Given a surface ball $\Delta=B\cap\pom$, where $B=B(x,r)$ is centered on $\pom$, there
is a ``Carleson Tent" $T_\Delta$ associated to $\Delta$, such that 
\[
B\cap\Omega\subset 
(5/4)B\cap\Omega \subset T_{\Delta} \subset \kappa B\cap \Omega\,,
\] 
where $(5/4)B = B(x,5r/4)$, and $\kappa B = B(x,\kappa r)$ for some sufficiently large, uniform constant $\kappa$.   Moreover,
$T_\Delta$ is a 1-sided NTA domain satisfying the uniform 2-fatness condition.
Finally, if $B'\subset B$, and $\Delta'=B'\cap\pom$, then 
$T_{\Delta'}\subset T_{\Delta}$. 
\end{enumerate}
Furthermore, all of the implicit and explicit 
constants in properties (1), (3), (4), (5), (6), (7) and (8) 
depend only on dimension and on the 1-sided NTA and the uniform 2-fatness constants of $\Omega$.
\end{proposition}
A proof of Proposition \ref{sawtoothprop} and Lemma \ref{prop5.0a} can be found in \cite[Section 2]{AHMT_2} (specifically \cite[Lemma 2.9 and Proposition 2.12]{AHMT_2}, see also \cite[Section 2]{AHMT_1}).
\begin{proposition}\cite[Proposition 3.1]{AHMT_2}\label{prop:Pi-proj}
	Let $\Omega\subset\ree$, $n\ge 2$, be a bounded 1-sided NTA domain satisfying the uniform 2-fatness condition. Fix $Q_0\in \dd $ and let $\mathcal{F}=\{Q_k\}_k \subset \mathbb{D}_{Q_0}\setminus\{Q_0\}$ be a family of pairwise disjoint dyadic cubes. There exists $Y_{Q_0}\in \Omega\cap \Omega_{\F,Q_0}$ so that
	\begin{equation}\label{eq:common-cks}
		\dist(Y_{Q_0},\pom)\approx \dist(Y_{Q_0},\pom_{\F,Q_0})\approx \ell(Q_0),
	\end{equation}
	where the implicit constants depend only on dimension, the 1-sided NTA constants, the uniform 2-fatness constant, and are independent of $Q_0$ and $\F$. 
	Additionally, for each $Q_j\in\mathcal{F}$, there is an $n$-dimensional cube $P_j\subset\pom_{\mathcal{F},Q_0}$, which is contained in a face of $I^*$ for some $I\in\mathcal{W}$, and  which satisfies
	\begin{equation}\label{eqpj}
		\ell(P_j)\approx \dist(P_j,Q_j)\approx \dist(P_j,\pom)\approx \ell(I)\approx \ell(Q_j),
	\end{equation}
	and
	\begin{equation}\label{eqn:overlap-Pj}
		\sum_{j} 1_{P_j} \lesssim 1,
	\end{equation}
	where the implicit constants depend on allowable parameters.  
\end{proposition}

Let $x^\star_j$ denote the center of the face cube $P_j$ in Proposition
\ref{prop:Pi-proj}, and let $t_j=c\ell(P_j)\approx\ell(Q_j)$, where $c>0$ is chosen so that $B(x_j^\star,t_j)\cap\pom_\sbf\subset P_j$. The following proposition can be found in the proof of Lemma 3.2 in \cite{AHMT_2}.

\begin{proposition}\cite[Lemma 3.2]{AHMT_2}\label{prop:Pj2}
Let $\Omega, Q_0, \sbf, \F$ and $P_j$ be as in Proposition \ref{prop:Pi-proj}.
For $Q_j\in\F$, let $MP_j:=B(x_j^\star,Mt_j)\cap \pom_\sbf$
be the corresponding surface ball on $\pom_\sbf$.
Then for $M$ large enough, 
there is a surface ball 
$\Delta_{\star}:=B(x_\star, t_\star)\cap \pom_\sbf$, 
with $t_\star\approx\ell(Q_0)$, and $x_\star\in \pom_{\sbf}$, 
satisfying
\begin{equation}\label{eqDstar}
\Delta_{\star}\subset \big(Q_0\cap\pom_{\sbf}\big)
\bigcup\left(\cup_{Q_j\in\F} MP_j\right)\,,
\end{equation}
where $M$ and the various implicit constants 
depend only on the 1-sided NTA and uniform 2-fatness 
constants for $\Omega$ (in particular, on the parameters 
fixed in the construction of the Whitney regions $U_Q$, and the 
sawtooth regions $\Omega_{\sbf}$).
\end{proposition}

Using this proposition, we have the following corollary.

\begin{corollary}\label{corPj}
Let $\Omega, Q_0, \sbf, \F$, $\Delta_{\star}$, $P_j$ and $MP_j$ be as in Proposition 
\ref{prop:Pj2}.  Then for a possibly larger choice of
$M$ (but still uniform, and depending only on allowable parameters), 
we have the following improvement of \eqref{eqDstar}:
\begin{equation}\label{eqDstar2}
\Delta_{\star}\subset \big(Q_0\setminus \left(\cup_\F Q_j\right)\big)
\bigcup\left(\cup_{Q_j\in\F} MP_j\right)\,.
\end{equation}
\end{corollary}
\begin{proof}
Using \eqref{eq2.16}, we need only observe that for each $j$,
\[
\pom_\sbf\cap  \left[Q_j\setminus \interior (Q_j)\right] 
\subset \pom_\sbf\cap Q_j\subset MP_j\,,
\]
by \eqref{eqpj} and the definition of $MP_j$, provided that we fix $M$ large enough.
\end{proof}


\section{Estimates for Green Functions and Elliptic Measures}
\label{S:Estimates_Green}

Unless stated otherwise, throughout this section we assume that $\Omega \subset \ree$, $n \geq 2$, is a bounded $1$-sided NTA domain satisfying the uniform $2$-fatness condition. We start by stating some regularity results. The following theorem, known as the global Hardy inequality, is due to Ancona \cite{A}, Lewis \cite{L}, and Wannebo \cite{W}. Lewis actually extended this estimate to general $p$, assuming a uniform $p$-fatness condition (where $2$ is replaced with $p$ in \eqref{eqn:uniform-2-fatness-condition}).

 \begin{theorem}[The global Hardy inequality]\label{GHardy} If $\Omega \subset \mathbb{R}^{n+1}$ satisfies the uniform 2-fatness condition, then for all $v \in C_0^\infty(\Omega)$, and by density for all $v \in W^{1,2}_0(\Omega)$ and $v \in Y^{1,2}_0(\Omega)$, we have
 \begin{equation}\label{eq:GlobalHardy}
 \iint_{\Omega} \frac{|v(Y)|^2}{\delta(Y)^2} \, dY \lesssim \iint_{\Omega} |\nabla v(Y)|^2 \, dY,
 \end{equation}
 where the implicit constant depends only on the dimension and the uniform 2-fatness constants.
 \end{theorem}

For the next lemma, for $x\in\pom$ and $r>0$ with $0<r<\diam(\pom)$, set $\Omega_{r}:= \Omega\cap B(x,r)$, and 
$\Omega_{M r}:= \Omega\cap B(x,M r)$, for $M>0$. Similarly, for $M>0$, we will write
$B_{Mr}:=B(x,Mr)$ and $\Delta_{Mr}:=\Delta(x,Mr)$, and in particular $B_r:=B(x,r)$ and $\Delta_r:=\Delta(x,r)$,
when the center $x$ is understood. 

\begin{lemma}[Local Hardy Inequality]\label{localHardy}
Let $\Omega\subset\mathbb{R}^{n+1}$ be an open set satisfying the uniform 2-fatness condition. Suppose that $u\in W^{1,2}(\Omega_{2r})$ has vanishing trace on $\Delta_{2r}:= B(x,2r)\cap\pom$, in the sense that 
$u\eta \in W_0^{1,2}(\Omega_{2r})$ for any $\eta \in C^\infty_0(B_{2r})$.  Then
\begin{equation}\label{eqHardyloc_final}
\iint_{\Omega_r} \left(\frac{u(Y)}{\delta(Y)}\right)^2 dY \lesssim \iint_{\Omega_{2r}} |\nabla u(Y)|^2 dY,
\end{equation}
where the implicit constant depends only on dimension and the uniform 2-fatness condition constant.
\end{lemma}

\begin{proof}[Proof of Lemma \ref{localHardy}]
Let $\varphi$ be a smooth bump function adapted to the ball $B(x, r)$, such that $\varphi \in C_0^\infty(B(x, 2r))$, $\varphi \equiv 1$ on $B(x, r)$, $0 \le \varphi \le 1$, and $|\nabla \varphi| \lesssim r^{-1}$. 
By the vanishing trace assumption (with $\eta=\varphi$) we have $u\varphi \in W^{1,2}_0 (\Omega_{2r})$.
Thus, by Theorem~\ref{GHardy}, we have
\begin{multline*}
\iint_{\Omega_r} \left(\frac{u(Y)}{\delta(Y)}\right)^2 dY \,\leq\, \iint_{\Omega} \left(\frac{u(Y)\varphi(Y)}{\delta(Y)}\right)^2 dY 
\lesssim\, \iint_{\Omega} |\nabla (u\varphi)|^2 dY \\[4pt]
\lesssim\, \iint_{\Omega_{2r}} |\nabla u|^2\varphi^2 dY \,+\, \iint_{\Omega_{2r}} |\nabla \varphi|^2 u^2 dY \,=:\, I + II\,,
\end{multline*}
where we have used that $\supp(\varphi)\subset B_{2r}$. Term $I$ clearly satisfies the desired bound in \eqref{eqHardyloc_final}, since $|\varphi| \le 1$.

To handle Term $II$, we use the gradient bound $|\nabla \varphi| \lesssim r^{-1}$ to obtain:
\begin{equation}\label{poinc0}
II \,\lesssim\, \frac{1}{r^2} \iint_{\Omega_{2r}} u^2 dY \,=\, \frac{1}{r^2} 
\iint_{B_{2r}} \tu^2 dY\,,
\end{equation}
where in the last step we extended $u$ by zero into the exterior $B_{2r} \setminus \Omega$, and have denoted this extension by $\tu$. The vanishing trace assumption guarantees that
\begin{equation}\label{tildeu_props}
\tu\in W^{1,2}(B_{2r})\,,\qquad \nabla \tu = (\nabla u)\mathbf 1_{\Omega}\,.
\end{equation}
Moreover, by identifying $\tu$ with its $2$-quasicontinuous representative, we see that $\tu$ vanishes quasi-everywhere on $B_{2r}\setminus\Omega$ (see \cite[Theorem 4.5]{HKM}).

We next use a Poincar{\'e} inequality involving the capacity of the vanishing
 set (see \cite[Lemma 8.11]{Mi}, \cite[Lemma 3.1]{KK} or \cite[Ch. 10]{M}). 
For the sake of self-containment, we will give a short proof
of the desired estimate, following \cite{KK}.

Set
\[
E\,:=\,\overline{B_{r}}\setminus\Omega\,,
\]
and observe that
\begin{equation}\label{uvanishesE}
\tu\,=\,0\qquad\text{quasi-everywhere on } E\,.
\end{equation}
Here quasi-everywhere (q.e. for short) means that the identity holds outside of a capacity-zero set. Let $\eta$ be a smooth bump function with
\[
\eta\in C_0^\infty(B_{7r/4})\,,\qquad \eta\equiv 1 \ \text{ on } B_{5r/4}\,,\qquad 0\le\eta\le 1\,,\qquad |\nabla\eta|\lesssim 1/r\,,
\]
so that, in particular, $\supp(\eta)$ is a compact subset of $B_{2r}$, and $\eta\equiv1$ on a neighborhood of $\overline{B_r}\supset E$.

Set $\tu_{B_{2r}}:=  \frac{1}{|B_{2r}|}\iint_{B_{2r}} \tu \,dY$, 
and by the standard Poincar\'e inequality on the ball $B_{2r}$ and \eqref{tildeu_props}, it follows that
\begin{equation}\label{poinc1}
\frac{1}{r^2} \iint_{B_{2r}} \left|\tu-\tu_{B_{2r}}\right|^2 dY\, \lesssim\,
\iint_{B_{2r}} |\nabla \tu|^2 dY \,=\, \iint_{\Omega_{2r}} |\nabla u|^2 dY\,.
\end{equation}
If $\tu_{B_{2r}}=0$, we are done, by \eqref{poinc0} and \eqref{poinc1}.  Otherwise, we may normalize, and assume without loss of generality that $\tu_{B_{2r}}=1$.  In this case, we 
define
\[
v:= \left(\tu_{B_{2r}} - \tu\right) \eta\,,
\]
and note that $v\in W^{1,2}_0(B_{2r})$, since $\tu\in W^{1,2}(B_{2r})$ and $\supp(\eta)$ is a compact subset of $B_{2r}$. Since $\eta\equiv1$ on $E$, we obtain from \eqref{uvanishesE} that
\begin{equation}\label{v=1onE}
v(Y)\,=\,\tu_{B_{2r}} - \tu(Y)\,=\,1\,,\qquad \text{for q.e. } Y\in E\,.
\end{equation}
Thus $v$ is admissible in the capacity of the compact set $E$ relative to $B_{2r}$ and it follows that
\[
\Cap\big(E,\,B_{2r}\big)\,\leq\,\iint_{B_{2r}}|\nabla v|^2\,dY\,.
\]
On the other hand, since $x\in\pom$ and $0<r<\diam(\pom)$, the uniform $2$-fatness condition \eqref{eqn:uniform-2-fatness-condition} applies at the ball $B_r$, and together with \eqref{cap-Ball} yields
\begin{equation}\label{capchain}
\Cap\big(E,\,B_{2r}\big)\,=\,\Cap\big(\overline{B_r}\setminus\Omega,\,B_{2r}\big)
\,\geq\, c_1\,\Cap\big(\overline{B_r},\,B_{2r}\big)\,\approx\, r^{\,n-1}\,\approx\,\frac{|B_{2r}|}{r^2}\,.
\end{equation}
Combining the last two displays,
\begin{equation}\label{poinc2}
\tu^2_{B_{2r}} \,=\, 1 \,\leq\, 
\frac{1}{\Cap(E, B_{2r})} \iint_{B_{2r}} |\nabla v|^2 dY
\,\lesssim \, \frac{r^2}{|B_{2r}|} \iint_{B_{2r}} |\nabla v|^2dY\,.
\end{equation}
In turn, since $\nabla v = -\eta\,\nabla\tu + \left(\tu_{B_{2r}}-\tu\right)\nabla\eta$, Young's inequality gives
\begin{multline}\label{poinc3}
\frac{1}{|B_{2r}|}\iint_{B_{2r}} |\nabla v|^2dY
\,\lesssim \,\frac{1}{|B_{2r}|} \iint_{B_{2r}} |\nabla \tu|^2 \eta^2 dY\,+\,
\frac{1}{|B_{2r}|} \iint_{B_{2r}} |\nabla \eta|^2 \left|\tu-\tu_{B_{2r}}\right|^2 dY\\[4pt]
\lesssim\, 
\frac{1}{|B_{2r}|} \iint_{B_{2r}} |\nabla \tu|^2 dY\,+\,
 \frac{r^{-2}}{|B_{2r}|} \iint_{B_{2r}} \left|\tu-\tu_{B_{2r}}\right|^2 dY
\,\lesssim \, \frac{1}{|B_{2r}|} \iint_{B_{2r}} |\nabla \tu|^2  dY \,=\,
\frac{1}{|B_{2r}|}\iint_{\Omega_{2r}} |\nabla u|^2  dY\,,
\end{multline}
where in the last two steps we have used $0\le\eta\le1$, $|\nabla\eta|\lesssim 1/r$, the Poincar\'e inequality \eqref{poinc1}, and \eqref{tildeu_props}.

Combining \eqref{poinc2} and \eqref{poinc3} gives the estimate under the normalization $\tu_{B_{2r}}=1$, and by homogeneity we obtain
\begin{equation}\label{meanbound}
\tu_{B_{2r}}^2\,\lesssim\,\frac{r^2}{|B_{2r}|}\iint_{\Omega_{2r}}|\nabla u|^2\,dY\,.
\end{equation}
Finally, by \eqref{poinc1}, \eqref{meanbound}, and $|B_{2r}|\approx r^{n+1}$,
\[
\frac{1}{r^2}\iint_{B_{2r}}|\tu|^2\,dY\,\lesssim\,\frac{1}{r^2}\iint_{B_{2r}}\left|\tu-\tu_{B_{2r}}\right|^2 dY\,+\,\frac{|B_{2r}|}{r^2}\left|\tu_{B_{2r}}\right|^2
\,\lesssim\,\iint_{\Omega_{2r}}|\nabla u|^2\,dY\,.
\]
Together with \eqref{poinc0}, this gives $II \lesssim \iint_{\Omega_{2r}}|\nabla u|^2\,dY$, which is the desired bound for term $II$. The proof is complete.
\end{proof}

The rest of this section studies operators of the form $L = -\dv A\nabla + \mathbf{B} \cdot \nabla$, which can be viewed as a perturbation of the operator $L_0 = -\operatorname{div} A\nabla$. Our primary goal is to verify that standard estimates known for solutions of $L_0 u = 0$ extend to solutions of $Lu = 0$, provided the drift term coefficient $\mathbf{B}$ satisfies the pointwise estimate \eqref{driftsize}. We do not assume the Carleson measure condition \eqref{driftCarleson} at this stage. However, certain results will require a stronger quantitative assumption on the drift, namely the ``small constant'' condition \eqref{smallptwise}, where $\varepsilon_0$ is a sufficiently small constant determined by the dimension $n$, the ellipticity constants $\lambda$ and $\Lambda$, and the $1$-sided NTA and uniform $2$-fatness constants of $\Omega$.

We also establish the solvability of the continuous Dirichlet problem and the existence of the associated elliptic measure, first under the small constant condition \eqref{smallptwise} in Subsection~\ref{ssy12}, and then by a truncation argument in Subsection~\ref{approxhm} once a uniform boundary H\"older estimate is available.

To handle both the operator $L$ and its adjoint $L^*$ simultaneously, we introduce the generalized operator:
\begin{align}
\label{Lboth}
\mathcal{L} u := -\dv(A\nabla u +\Bb_1 u) + \Bb_2 \cdot \nabla u.
\end{align}
This formulation covers both $L$ and $L^*$: setting $\Bb_1 = 0$ and $\Bb_2 = \Bb$ yields the operator $L$ and setting $\mathbf{B}_2 = 0$, $\Bb_1 = \Bb$ (and replacing $A$ by its transpose $A^{\tt \!T}$) recovers the adjoint $L^*$.

We begin by deriving standard \textit{a priori} estimates. Note that some lemmata may be known for more general settings than 1-sided NTA with uniform 2-fatness condition and for completeness, we provide the proofs here. 

\begin{lemma}[De Giorgi-Nash-Moser Estimates and Harnack's inequality]\label{Moser}
Let $\Omega\subset\ree$ be an open set, 
let $\LL$ be defined as in \eqref{Lboth}, and suppose that \eqref{driftsize} holds for
each of $\Bb_1$ and $\Bb_2$. Let $X\in\Omega$ and $r>0$.
Consider a ball $B=B(X,r)$ such that $3B \subset \Omega$.  Let
$u\in W^{1,2}(2B)$ be a weak solution of $\LL u=0$ in $2B$.  Then
\begin{equation}\label{eqMoser}
\sup_B |u|^2\,\lesssim \, \frac{1}{|2B|}\iint_{2B} |u|^2 dY\,,
\end{equation}
and 
\begin{equation}\label{eqHolder}
|u(Y)-u(Z)|\lesssim \left(\frac{|Y-Z|}{r}\right)^\alpha \sup_{2B} |u|\,,\qquad \forall\, Y,Z\in B
\end{equation}
for some $\alpha>0$. 
If in addition, $u$ is non-negative in $2B$, then
\begin{equation}\label{eqHarnack}
\sup_{B} u \,\lesssim\, \inf_B u\,.
\end{equation}
Moreover, the implicit constants and the H\"older exponent $\alpha$ depend only on dimension, ellipticity of $A$, and the constant in \eqref{driftsize}.
\end{lemma}

\begin{proof} 
Since $3B\subset \Omega$, for $Y\in 2B$, 
we have $r\leq \delta(Y)$ and therefore
$|\Bb_1(Y)| + |\Bb_2(Y)|  \lesssim r^{-1}$, for a.e. $Y\in 2B$.
By scale invariance, we may assume $r=1$, and thus we have reduced to the case
that $\|\Bb_1\|_{L^\infty(2B)} + \|\Bb_2\|_{L^\infty(2B)} \lesssim 1$.  In this form, the results stated may all be found in 
\cite[Chapter 8]{GT}.
\end{proof}

\begin{lemma}[Interior Caccioppoli's inequality]\label{Caccinterior}
Let $\Omega\subset\re^{n+1}$ be an open set, 
let $\LL$ be defined as in \eqref{Lboth}, and suppose that \eqref{driftsize} holds for
each of $\Bb_1$ and $\Bb_2$. Let $X\in\Omega$ and $r>0$. 
Consider a ball $B=B(X,r)$ such that $3B \subset \Omega$.  Let
$u$ be a $W^{1,2}$ solution of $\LL u=0$ in $2B$.  Then
\[
\iint_{B}|\nabla u|^2 dY \,\lesssim\, r^{-2} \iint_{2B} u^2 dY\,,
\]
where the implicit constant depends only on the ellipticity of $A$ and the constant in 
\eqref{driftsize}.
\end{lemma}

\begin{proof}
Let $\varphi \in C_0^\infty(2B)$ be a standard cutoff function such that $0 \leq \varphi \leq 1$, $\varphi \equiv 1$ on $B$, and $|\nabla \varphi| \lesssim r^{-1}$. We use the test function $\psi := u\varphi^2 \in W_0^{1,2}(2B)$.

By the uniform ellipticity of the matrix $A$, we have
\[
\lambda \iint_{\Omega} |\nabla u|^2 \varphi^2 \, dY \leq \iint_{\Omega} A\nabla u \cdot \nabla u \, \varphi^2 \, dY.
\]
We use $\nabla(u\varphi^2) = \varphi^2 \nabla u + 2u\varphi \nabla \varphi$ to write
\[
\nabla u \, \varphi^2 = \nabla(u\varphi^2) - 2u\varphi \nabla \varphi.
\]
Putting this into the ellipticity bound, we get
\begin{equation}\label{eq:split}
\iint_{\Omega} |\nabla u|^2 \varphi^2 \, dY \lesssim \iint_{\Omega} A\nabla u \cdot \nabla(u\varphi^2) \, dY - 2\iint_{\Omega} A\nabla u \cdot (u\varphi \nabla \varphi) \, dY =: I + II.
\end{equation}
Since $\LL u = -\dv(A\nabla u + \Bb_1 u) + \Bb_2 \cdot \nabla u = 0$ weakly in $\Omega$, we test the equation with $\psi = u\varphi^2 \in W^{1,2}_0(2B)$. This gives
\[
\iint_{\Omega} (A\nabla u + \Bb_1 u) \cdot \nabla \psi \, dY + \iint_{\Omega} (\Bb_2 \cdot \nabla u) \psi \, dY = 0.
\]
Rearranging terms and expanding $\nabla(u\varphi^2)$, we have
\begin{align*}
I &= -\iint_{\Omega} \Bb_1 u \cdot \nabla(u\varphi^2) \, dY - \iint_{\Omega} (\Bb_2 \cdot \nabla u) u\varphi^2 \, dY \\
&= -\iint_{\Omega} (\Bb_1 \cdot \nabla u) u\varphi^2 \, dY - 2\iint_{\Omega} (\Bb_1 \cdot \nabla \varphi) u^2 \varphi \, dY - \iint_{\Omega} (\Bb_2 \cdot \nabla u) u\varphi^2 \, dY.
\end{align*}
Since $3B \subset \Omega$, we have $\delta(Y) \geq r$ for every $Y \in 2B$. By \eqref{driftsize}, it follows that
\[
|\Bb_1(Y)| + |\Bb_2(Y)| \lesssim \frac{1}{\delta(Y)} \leq \frac{1}{r}, \qquad \text{for a.e. } Y \in 2B.
\]
Fix a small parameter $\gamma > 0$ to be chosen below. For $II$, we use Cauchy--Schwarz and Young's inequality with parameter $\gamma$ to obtain
\begin{align*}
|II| &\lesssim \iint_{\Omega} |\nabla u|\, |u|\, \varphi\, |\nabla \varphi| \, dY \\
&\lesssim \gamma \iint_{\Omega} |\nabla u|^2 \varphi^2 \, dY + C_\gamma \iint_{\Omega} u^2 |\nabla \varphi|^2 \, dY.
\end{align*}
For $I$, we use $|\Bb_i(Y)| \lesssim r^{-1}$ on $2B$ for $i=1,2$ and $|\nabla \varphi| \lesssim r^{-1}$. By Young's inequality again, we have
\begin{align*}
|I| &\lesssim \frac{1}{r} \iint_{\Omega} |\nabla u|\, |u|\, \varphi^2 \, dY + \frac{1}{r} \iint_{\Omega} u^2 \varphi\, |\nabla \varphi| \, dY \\
&\lesssim \gamma \iint_{\Omega} |\nabla u|^2 \varphi^2 \, dY + \frac{C_\gamma}{r^2} \iint_{2B} u^2 \, dY.
\end{align*}
We now put the bounds for $|I|$ and $|II|$ into \eqref{eq:split}. Since $|\nabla\varphi| \lesssim r^{-1}$ and $\supp\varphi \subset 2B$, we get
\[
\iint_{\Omega} |\nabla u|^2 \varphi^2 \, dY \lesssim \gamma \iint_{\Omega} |\nabla u|^2 \varphi^2 \, dY + \frac{C_\gamma}{r^2} \iint_{2B} u^2 \, dY.
\]
We choose $\gamma$ small enough, depending only on dimension and ellipticity, and hide the first term on the right in the left-hand side. Since $\varphi \equiv 1$ on $B$, we conclude that
\[
\iint_{B} |\nabla u|^2 \, dY \leq \iint_{\Omega} |\nabla u|^2 \varphi^2 \, dY \lesssim \frac{1}{r^2} \iint_{2B} u^2 \, dY.
\]
\end{proof}

\begin{remark}
    In the previous lemmas we did not assume that, for $i=1,2$, $\Bb_i$ satisfies \eqref{smallptwise}. For the next lemma, we will need this. 
\end{remark}

\begin{lemma}[Caccioppoli's inequality at the boundary]\label{Cacc}
Let $\Omega\subset\re^{n+1}$ be an open set satisfying the uniform 2-fatness condition, and consider any ball
$B=B(x,r)$, with $x\in \pom$. 
Let $\LL$ be defined as in \eqref{Lboth}, and suppose that \eqref{smallptwise} holds for
each of $\Bb_1$ and $\Bb_2$, with 
$\eps_0$ sufficiently small, depending only on dimension, the ellipticity of $A$, and the uniform 2-fatness constant.  
Set $\Omega_{r}:= \Omega\cap B(x,r)$, and
$\Omega_{2r}:= \Omega\cap B(x,2r)$, and let $u\in W^{1,2}(\Omega_{2r})$
be a solution of $\LL u=0$ in 
$\Omega_{2r}$, with vanishing trace on $2\Delta:= B(x,2r) \cap\pom$.  Then
\begin{equation}\label{eqCacc}
\iint_{\Omega_r} |\nabla u|^2 dY\,\lesssim \,\frac{1}{r^{2}} \iint_{\Omega_{2r}}u^2 dY
\end{equation}
where the implicit constants depend only on the allowable parameters.
\end{lemma}

\begin{proof}
Let $\vp \in C_0^\infty(2B)$ be a smooth cutoff function with $0 \leq \vp \leq 1$, $\vp \equiv 1$ on $B$, and $|\nabla \vp| \lesssim r^{-1}$. We take $\psi := u\vp^2 \in W^{1,2}_0(\Omega_{2r})$ as a test function for $\LL u = 0$. As in the proof of Lemma \ref{Caccinterior} (see \eqref{eq:split}), we have
\[
\iint_{\Omega} |\nabla u|^2 \vp^2 \, dY \lesssim \iint_{\Omega} A\nabla u \cdot \nabla(u\vp^2) \, dY - 2\iint_{\Omega} A\nabla u \cdot (u\vp \nabla \vp) \, dY =: I + II.
\]
For any small $\gamma > 0$, using Young's inequality together with $|\nabla \vp| \lesssim r^{-1}$ and $\supp \vp \subset 2B$, we obtain
\[
|II| \lesssim \gamma \iint_{\Omega} |\nabla u|^2 \vp^2 \, dY + C_\gamma \iint_{\Omega} u^2 |\nabla \vp|^2 \, dY \lesssim \gamma \iint_{\Omega} |\nabla u|^2 \vp^2 \, dY + \frac{C_\gamma}{r^2} \iint_{\Omega_{2r}} u^2 \, dY.
\]

To estimate $I$, we use \eqref{Lboth} and $\LL u = 0$ as in Lemma \ref{Caccinterior} to write
\[
I = -\iint_{\Omega} \Bb_1 u \cdot \nabla(u\vp^2) \, dY - \iint_{\Omega} (\Bb_2 \cdot \nabla u)\, u\vp^2 \, dY.
\]
Using \eqref{smallptwise}, expanding $\nabla(u\vp^2)$, and applying Young's inequality, we get
\begin{align*}
|I| &\lesssim \eps_0 \iint_{\Omega} \left[\frac{|u|}{\delta(Y)} \left( |\nabla u|\vp^2 + 2|u|\vp |\nabla \vp| \right) + \frac{|\nabla u|}{\delta(Y)} |u|\vp^2\right] dY \\
&\lesssim \eps_0 \iint_{\Omega} \left( |\nabla u|\vp + |u|\,|\nabla \vp| \right) \frac{|u|\vp}{\delta(Y)} \, dY \\
&\lesssim \eps_0 \left( \iint_{\Omega} |\nabla u|^2 \vp^2 \, dY + \iint_{\Omega} u^2 |\nabla \vp|^2 \, dY + \iint_{\Omega} \left(\frac{u\vp}{\delta(Y)}\right)^2 dY \right) =: \eps_0 (J_1 + J_2 + J_3).
\end{align*}
Since $u$ vanishes on $2\Delta$ and $\supp \vp \subset 2B$, extending $v := u\vp$ by zero outside $\Omega_{2r}$ gives $v \in W^{1,2}_0(\Omega)$. By Theorem~\ref{GHardy}, we bound $J_3$ by
\[
J_3 = \iint_{\Omega} \frac{|u\vp|^2}{\delta(Y)^2} \, dY \lesssim \iint_{\Omega} |\nabla(u\vp)|^2 \, dY \lesssim \iint_{\Omega} |\nabla u|^2 \vp^2 \, dY + \iint_{\Omega} u^2 |\nabla \vp|^2 \, dY = J_1 + J_2.
\]
Combining this bound with the above estimates for $|I|$ and $|II|$, we obtain
\[
\iint_{\Omega} |\nabla u|^2 \vp^2 \, dY \lesssim (\gamma + \eps_0) \iint_{\Omega} |\nabla u|^2 \vp^2 \, dY + (C_\gamma + \eps_0) \frac{1}{r^2} \iint_{\Omega_{2r}} u^2 \, dY.
\]
We pick $\gamma$ and then $\eps_0$ sufficiently small, depending only on dimension, ellipticity, and the uniform $2$-fatness constant of $\Omega$, and hide the gradient term in the left-hand side. Since $\vp \equiv 1$ on $\Omega_r$, we obtain \eqref{eqCacc}.
\end{proof}

\begin{lemma}[H\"older continuity at the boundary and Carleson's estimate]\label{proppde}
Let $\Omega\subset\re^{n+1}$ be a 1-sided NTA domain satisfying the uniform 2-fatness condition, and consider any ball
$B=B(x_0,r)$, with $x_0\in \pom$ and $0<r<\diam(\pom)$.  Set $\Omega_{r}:= \Omega\cap B(x_0,r)$, and
$\Omega_{2r}:= \Omega\cap B(x_0,2r)$.
Let $\LL$ be defined as in \eqref{Lboth}, and suppose that \eqref{smallptwise} holds for
each of $\Bb_1$ and $\Bb_2$, with 
$\eps_0$ sufficiently small.  If $u\in W^{1,2}(\Omega_{2r})$ is a non-negative 
solution to $\LL u=0$ in $\Omega_{2r}$, 
with vanishing trace on $2\Delta:= B(x_0,2r) \cap\pom$, then for some $\alpha>0$,
\begin{equation}\label{holderatbdry}
u(X) \, \lesssim \, \left(\frac{\delta(X)}{r}\right)^\alpha \sup_{ \Omega_{2r}} u\,,
\qquad \forall \, X\in \Omega_r\,,
\end{equation}
If, in addition, $u$ is a nonnegative $W^{1,2}$ solution on $\Omega\cap KB$ with zero trace on $\pom\cap KB$, for a fixed sufficiently large $K$ depending only on the 1-sided NTA constants, and if $X_B$ is a corkscrew point relative to $B=B(x_0,r)$, then
\begin{equation}\label{carleson}
\sup_{Y\in \Omega_{r}} u(Y) \lesssim u(X_B)
\end{equation}
where the implicit constants and the exponent $\alpha$ depend only on ellipticity, 
dimension, and the 1-sided NTA and uniform 2-fatness constants.
\end{lemma}

\begin{proof}
We first prove the boundary H\"older estimate \eqref{holderatbdry}. Once established, we will iterate it to deduce the Carleson estimate \eqref{carleson}.

Let $\kappa \ge 2$ be the uniform constant in (8) of Proposition~\ref{sawtoothprop}, set $\kappa_1 := 4\kappa$, and fix $M := 4\kappa_1$.

Let $X \in \Omega_r$ with $\delta(X) \le r/M$. Let $\hat{x} \in \pom$ such that $|X - \hat{x}| = \delta(X) =: \rho$.
By Moser's local boundedness estimate, we have
\begin{equation}\label{equrhobound}
u^2(X) \lesssim \rho^{-n-1} \iint_{B(X, \rho/4)} u^2 \, dY \le \rho^{-n-1} \iint_{\Omega_{5\rho/4}(\hat{x})} u^2 \, dY \lesssim \rho^{1-n} \iint_{\Omega_{5\rho}(\hat{x})} |\nabla u|^2 \, dY.
\end{equation}
Here in the second step we used $B(X,\rho/4)\subset B(\hat x,5\rho/4)$. In the third, we used $\delta(Y)<5\rho/4$ on $\Omega_{5\rho/4}(\hat x)$ and then Lemma~\ref{localHardy} applied to the ball $B(\hat x,5\rho/4)$, which is permissible since $u$ has vanishing trace on $B(\hat x,5\rho)\cap\pom\subset2\Delta$ (as $M\ge6$).
For $0 < t \le r/M$, let $T(t) := T_{\Delta_t}$ be the Carleson tent associated with the surface ball $\Delta_t := B(\hat{x}, t) \cap \pom$ given by Proposition~\ref{sawtoothprop}(8). By Proposition~\ref{sawtoothprop}(8), each $T(t)$ is a $1$-sided NTA domain satisfying the uniform $2$-fatness condition with constants independent of $t$, and we have the inclusions
\begin{align}
    \label{OtTt}
\Omega_t(\hat{x}) \subset \Omega_{5t/4} (\hat{x}) \subset T(t) \subset \Omega_{\kappa t}(\hat{x})\subset \Omega_{4\kappa t}(\hat{x}) \subset \Omega_{3r/2},
\end{align}
where the last inclusion follows from $|X - x_0| < r$, $|X - \hat{x}| = \rho \le r/M$, $t \le r/M$, and our choice $M = 4\kappa_1$.
For a fixed $t$, we compare $u$ to a solution for the operator $L_0 = -\dv(A\nabla)$. Let $v$ solve the Dirichlet problem $L_0 v = 0$ in $T(t/\kappa_1)$ with boundary data $v = u$ on $\partial T(t/\kappa_1)$, and set $w := u - v \in W^{1,2}_0(T(t/\kappa_1))$.

Since $\LL u = 0$ and $L_0 v = 0$ in $T(t/\kappa_1)$, using $w$ as a test function, it follows that
\[
\iint_{T(t/\kappa_1)} A\nabla w \cdot \nabla w \, dY = -\iint_{T(t/\kappa_1)} \Bb_1 u \cdot \nabla w \, dY - \iint_{T(t/\kappa_1)} \Bb_2 \cdot \nabla u \, w \, dY.
\]
By \eqref{uniellip}, Cauchy--Schwarz, and \eqref{smallptwise}, we obtain
\[
\iint_{T(t/\kappa_1)} |\nabla w|^2 \, dY \lesssim \eps_0 \iint_{T(t/\kappa_1)} \left( |\nabla w| \frac{|u|}{\delta} + |\nabla u| \frac{|w|}{\delta} \right) \, dY =: \eps_0 (III+IV).
\]

We estimate $III$ and $IV$ separately using Hardy inequalities. Since $w \in W^{1,2}_0(T(t/\kappa_1))$ and $T(t/\kappa_1)$ is a 1-sided NTA domain satisfying the uniform 2-fatness condition, we may apply Theorem \ref{GHardy} in $T(t/\kappa_1)$. Note that the distance $\delta'$ to $\partial T(t/\kappa_1)$ satisfies $\delta'(Y) \leq \delta(Y)$, so $1/\delta(Y) \leq 1/\delta'(Y)$. Using this and Young's inequality, we get
\begin{align*}
    IV = \iint_{T(t/\kappa_1)} |\nabla u| \frac{|w|}{\delta} \, dY &\leq \iint_{T(t/\kappa_1)} |\nabla u| \frac{|w|}{\delta'} \, dY \\
    &\lesssim \left(\iint_{T(t/\kappa_1)} |\nabla u|^2\right)^{1/2} \left(\iint_{T(t/\kappa_1)} |\nabla w|^2\right)^{1/2}\\
    &\lesssim \iint_{T(t)} |\nabla u|^2 \, dY + \iint_{T(t/\kappa_1)} |\nabla w|^2 \, dY.
\end{align*}
where we have used $T(t/\kappa_1) \subset T(t)$ in the last step.

To estimate $III$, recall from \eqref{OtTt} that $T(t/\kappa_1) \subset \Omega_{\kappa t/\kappa_1}(\hat{x})$. Since $\kappa_1 = 4\kappa$, we have $T(t/\kappa_1) \subset \Omega_{t/4}(\hat{x})$. By Cauchy--Schwarz,
\[
III = \iint_{T(t/\kappa_1)} |\nabla w| \frac{|u|}{\delta} \, dY \leq \left(\iint_{T(t/\kappa_1)} |\nabla w|^2\right)^{1/2} \left(\iint_{\Omega_{t/4}(\hat{x})} \frac{u^2}{\delta^2}\right)^{1/2}.
\]
We bound the second integral using Lemma \ref{localHardy} on $B(\hat{x}, t/4)$. Since $\Omega_t(\hat{x}) \subset T(t)$ by \eqref{OtTt}, we have
\[
III \lesssim \left(\iint_{T(t/\kappa_1)} |\nabla w|^2\right)^{1/2} \left(\iint_{\Omega_t(\hat{x})} |\nabla u|^2\right)^{1/2} \lesssim \left(\iint_{T(t/\kappa_1)} |\nabla w|^2\right)^{1/2} \left(\iint_{T(t)} |\nabla u|^2\right)^{1/2}.
\]
By Young's inequality again, it follows that
\[
III \lesssim \iint_{T(t)} |\nabla u|^2 \, dY + \iint_{T(t/\kappa_1)} |\nabla w|^2 \, dY.
\]

Combining these estimates, we obtain
\[
\iint_{T(t/\kappa_1)}|\nabla w|^2 \, dY \lesssim \eps_0 \left( \iint_{T(t)} |\nabla u|^2 \, dY + \iint_{T(t/\kappa_1)} |\nabla w|^2 \, dY \right).
\]
Since $\eps_0$ is chosen sufficiently small, we hide the term $\eps_0 \iint |\nabla w|^2$ on the left-hand side and get
\begin{equation}\label{wsmallbound}
\iint_{T(t/\kappa_1)}|\nabla w|^2 \, dY \lesssim \eps_0 \iint_{T(t)} |\nabla u|^2 \, dY.
\end{equation}  
 
For $s>0$ and $f\in W^{1,2}(\Omega_{2r})$, let
\[
\Phi(f, s) := s^{1-n} \iint_{T(s)} |\nabla f|^2.
\]
Write $a=t/(8\kappa_1)$ and choose $s$ so small that $4\kappa s<a/2$. The ball $B(\hat x,4a)\cap\Omega$ lies in $T(t/\kappa_1)$, where $v$ is a nonnegative solution of $L_0 v = 0$ with zero trace on $B(\hat x,4a)\cap\pom$. The zero extension of $v$ is a weak subsolution on $B(\hat x,4a)$ and therefore, the usual local boundedness estimate applies on the boundary. Hence, Lemma \ref{Cacc} for $L_0$ and Lemma~\ref{localHardy} give
\[
 \Phi(v,s)\lesssim s^{-n-1}\iint_{\Omega_{2\kappa s}(\hat x)} v^2
 \lesssim (s/a)^{2\alpha}\sup_{\Omega_a(\hat x)}v^2
 \lesssim (s/a)^{2\alpha}a^{-n-1}\iint_{\Omega_{2a}(\hat x)}v^2
 \lesssim (s/t)^{2\alpha}\Phi(v,t/\kappa_1).
\]

Combining the last estimate with \eqref{wsmallbound}, we deduce that for $4\kappa s<t/(16\kappa_1)$,
\begin{align*}
\Phi(u,s)\, \lesssim\, \Phi(v,s) \,+\, \Phi(w,s)
&\,\lesssim \,\left(\frac{s}{t}\right)^{2\alpha}\Phi(v,t/\kappa_1) 
\,+\, \eps_0 \left(\frac{t}{s}\right)^{n-1}\Phi(u,t)
\\
& \lesssim\, \left[\left(\frac{s}{t}\right)^{2\alpha} \,+\, \eps_0\left(\frac{t}{s}\right)^{n-1}\right]\Phi(u,t)\,.
\end{align*}
Set $\theta= s/t$. By first choosing $\theta$ sufficiently small, and then choosing $\eps_0$ depending on $\theta$, we see that for all $0<t\le r/M$
\[
\Phi(u,\theta t) \leq \frac12 \Phi(u, t)\,.
\]
If $5\rho>r/M$, \eqref{holderatbdry} follows from $\rho/r>1/(5M)$. Otherwise choose $j$ with $\theta^{j+1}r/M<5\rho\le\theta^jr/M$. We iterate $\Phi(u,\theta t)\leq\frac12\Phi(u,t)$ starting with $t=r/M$. By \eqref{equrhobound} and \eqref{OtTt}, we find that for some $\tilde{\alpha}>0$,
\begin{equation}\label{eq:u2-Phi-decay}
u^2(X) \lesssim \rho^{1-n} \iint_{\Omega_{5\rho}(\hat{x})} |\nabla u|^2 \, dY \lesssim \Phi(u,\theta^jr/M) \lesssim \left(\frac{\rho}{r}\right)^{2\tilde{\alpha}} \Phi(u, r/M)\,,
\end{equation}
where in the middle step we used $\Omega_{5\rho}(\hat x)\subset T(\theta^jr/M)$, by \eqref{OtTt}.
Moreover, by \eqref{OtTt} and Lemma \ref{Cacc},
\[
 \Phi(u, r/M) \lesssim r^{-n-1}\iint_{\Omega_{2\kappa r/M}(\hat{x})} u^2\, dY 
 \lesssim \sup_{\Omega_{2r}} u^2\,.
\]
Since we had set $\rho =\delta(X)$, the bound \eqref{holderatbdry} follows immediately.

Finally, we deduce the Carleson estimate \eqref{carleson} from \eqref{holderatbdry} by an iteration argument. For each integer $k \geq 0$, set $R_k := r(2 - 2^{-k})$, so that $R_0 = r$ and $R_k \uparrow 2r$ as $k \to \infty$, and let $S_k := \sup_{\Omega_{R_k}} u$. In fact $\sup_{\Omega_{2r}} u$ and hence each $S_k$ are finite by \eqref{eq:u2-Phi-decay} on a finite cover of $\overline{\Omega_{2r}} \cap \pom$ inside $KB$, together with Lemma \ref{Moser} away from $\pom$. Assuming $u \not\equiv 0$ on $\Omega_{R_k}$, we choose $Y_k \in \Omega_{R_k}$ with $u(Y_k) > S_k/2$, and write $d_k := \delta(Y_k)$. Let $\eps \in (0, 1/8)$ be a small constant to be chosen below.

Suppose first that $d_k \geq \eps 2^{-k} r$. Since $Y_k \in B(x_0, R_k)$ and $X_B \in B(x_0, r)$, we have $|Y_k - X_B| < 3r$, together with $\delta(X_B) \geq C_0 r$ and $d_k \geq \eps 2^{-k} r$. Therefore, we can join $Y_k$ to $X_B$ by a Harnack chain inside $\Omega \cap KB$ 
for a uniform $K$ to get
\[
 S_k/2 \leq u(Y_k) \leq C_\eps A^k u(X_B).
\]
Here $A>1$ is independent of $k$ and $\eps$, and $C_\eps$ is independent of $k$. In this case, we stop the iteration.

Suppose now that $d_k<\eps 2^{-k}r$. Choose $y_k\in\pom$ with $|Y_k-y_k|=d_k$, and set $\rho_k=2^{-k-3}r$. Since $\eps<1/8$, we have $d_k<\rho_k$ and hence $2\rho_k+d_k<4\rho_k=R_{k+1}-R_k$. As $Y_k\in B(x_0,R_k)$, the triangle inequality gives $B(y_k,2\rho_k)\cap\Omega\subset\Omega_{R_{k+1}}$. By \eqref{holderatbdry} on $B(y_k, \rho_k)$, we obtain
\[
S_k / 2 \leq u(Y_k) \leq C_1 \left( \frac{d_k}{\rho_k} \right)^{\tilde{\alpha}} \sup_{\Omega_{2\rho_k}(y_k)} u \leq C_1 \left( \frac{\eps 2^{-k} r}{2^{-k-3} r} \right)^{\tilde{\alpha}} S_{k+1} = C_1 (8\eps)^{\tilde{\alpha}} S_{k+1}.
\]
We now fix $\eps$ small enough, depending only on the $1$-sided NTA constants, the uniform $2$-fatness constant, and the H\"older decay constants, so that $\eta := 2C_1 (8\eps)^{\tilde{\alpha}} \leq (2A)^{-1}$. Then $S_k \leq \eta S_{k+1}$.

If the iteration stops at some index $k \geq 0$, then
\[
\sup_{\Omega_r} u = S_0 \leq \eta^k S_k \leq 2 C_\eps (\eta A)^k u(X_B) \leq 2 C_\eps 2^{-k} u(X_B) \leq 2 C_\eps u(X_B).
\]
If instead the second case occurs for every $k \geq 0$, then $S_0 \leq \eta^k S_k \leq \eta^k \sup_{\Omega_{2r}} u$ for all $k \geq 1$. Letting $k \to \infty$ gives $S_0 = 0$ since $\eta < 1$. In either case we have \eqref{carleson}, which completes the proof of Lemma \ref{proppde}.
\end{proof}

\subsection{Existence of $Y^{1,2}$ solutions with data in $\Lip_c(\pom)$, in the small constant case}\label{ssy12}

In this subsection, we establish the existence of solutions belonging to the space $Y^{1,2}(\Omega)$ for the Dirichlet problem with boundary data in $\Lip_c(\pom)$. Specifically, we consider the operator
\begin{equation} 
\label{LdefShmsection}
L = -\dv A\nabla + \Bb \cdot \nabla,
\end{equation}
under the assumption that the constant $\varepsilon_0$ in the drift condition \eqref{smallptwise} is sufficiently small. The initial step in our analysis is to construct solutions to the inhomogeneous Poisson-Dirichlet problem with vanishing boundary trace. We formulate this problem as follows:
\begin{equation}\label{3.18}
(\text{PD}) \quad \begin{cases}
Lw = F \in Y^{-1,2}(\Omega), \\
w \in Y_0^{1,2}(\Omega).
\end{cases}
\end{equation}
We present this construction and the associated estimates in the following lemma.

\begin{lemma}\label{lemmaPDbounds} Let $L$ be as in \eqref{LdefShmsection}, with
$|\Bb(X)|\leq \eps_0/\delta(X)$ for a.e. $X\in\Omega$.  If $\eps_0$ is small enough, depending only on the allowable parameters, then given $F\in Y^{-1,2}(\Omega)$, there is a unique solution 
$w\in Y^{1,2}_0(\Omega)$ to the problem {\em (PD)}.  Moreover,
\begin{equation}\label{wfbound3}
\|w\|_{L^{2^*}(\Omega)}\,\leq\,
\|w\|_{Y^{1,2}_0(\Omega)} \,\lesssim \,\|F\|_{Y^{-1,2}(\Omega)}\lesssim\, \|F\|_{L^{2_*}(\Omega)}\,,
\end{equation}
where the implicit constants depend only on allowable parameters. The last inequality is understood for $F\in L^{2_*}(\Omega)$.
\end{lemma}

\begin{proof}
The bilinear form associated with the operator $L$ defined in \eqref{LdefShmsection} is
\begin{equation}
    \mathfrak{B}(w, v) := \iint_{\Omega} \left( A \nabla w \cdot \nabla v + (\mathbf{B} \cdot \nabla w) v \right) \, dY.
\end{equation}
We first show that $|\mathfrak{B}(w, v)| \leq C \|w\|_{Y^{1,2}} \|v\|_{Y^{1,2}}$ for all $w, v \in Y_0^{1,2}(\Omega)$.

Using the ellipticity of $A$ and standard estimates, we have
\begin{equation}
    \left| \iint_{\Omega} A \nabla w \cdot \nabla v \, dY \right| \leq \Lambda \|\nabla w\|_{L^2(\Omega)} \|\nabla v\|_{L^2(\Omega)}.
\end{equation}
We use \eqref{smallptwise} to estimate the drift term
\begin{align*}
    \left| \iint_{\Omega} (\mathbf{B} \cdot \nabla w) v \, dY \right| &\leq \iint_{\Omega} |\mathbf{B}| |\nabla w| |v| \, dY \\
    &\leq \varepsilon_0 \iint_{\Omega} |\nabla w| \frac{|v|}{\delta} \, dY.
\end{align*}
Applying H\"older's inequality (with $p=2, q=2$) and  Theorem~\ref{GHardy}, we have
\begin{equation} \label{BilinearboundB}
   \left| \iint_{\Omega} (\mathbf{B} \cdot \nabla w) v \, dY \right| \leq \varepsilon_0 \|\nabla w\|_{L^2(\Omega)} \left\| \frac{v}{\delta} \right\|_{L^2(\Omega)} \leq \varepsilon_0 C \|\nabla w\|_{L^2(\Omega)} \|\nabla v\|_{L^2(\Omega)}.
\end{equation}
Combining these and noting that $\|\nabla u\|_{L^2(\Omega)} \leq \|u\|_{Y^{1,2}(\Omega)}$, we get
\begin{equation}
    |\mathfrak{B}(w, v)| \leq (\Lambda + \varepsilon_0 C) \|w\|_{Y^{1,2}(\Omega)} \|v\|_{Y^{1,2}(\Omega)}.
\end{equation}
Thus, $\mathfrak{B}$ is a bounded bilinear form.

We next show the coercivity of $\mathfrak{B}$. Using the ellipticity of $A$, we first see that
\begin{equation}
    \iint_{\Omega} A \nabla w \cdot \nabla w \, dY \geq \lambda \|\nabla w\|_{L^2(\Omega)}^2.
\end{equation}
Next, using the bound obtained in \eqref{BilinearboundB} with $v=w$, we get
\begin{equation}
    \left| \iint_{\Omega} (\mathbf{B} \cdot \nabla w) w \, dY \right| \leq \varepsilon_0 C \|\nabla w\|_{L^2(\Omega)}^2.
\end{equation}
This implies that $\iint (\mathbf{B} \cdot \nabla w) w \geq -\varepsilon_0 C \|\nabla w\|_{L^2(\Omega)}^2$.
Therefore:
\begin{align*}
 \mathfrak{B}(w, w) &\geq \lambda \|\nabla w\|_{L^2(\Omega)}^2 - \varepsilon_0 C \|\nabla w\|_{L^2(\Omega)}^2 \\
    &= (\lambda - \varepsilon_0 C) \|\nabla w\|_{L^2(\Omega)}^2.
\end{align*}
Since $\|w\|_{Y^{1,2}(\Omega)} \approx \|\nabla w\|_{L^2(\Omega)}$ on $Y_0^{1,2}(\Omega)$ by the Sobolev inequality, choosing $\varepsilon_0$ small enough, it follows that $\mathfrak{B}$ is coercive
\[
 \|w\|_{Y^{1,2}(\Omega)}^2  \lesssim  \mathfrak{B}(w, w).
\]
Since $\mathfrak{B}$ is bounded and coercive on the Hilbert space $Y_0^{1,2}(\Omega)$, and $F$ belongs to the dual space $Y^{-1,2}(\Omega)$, the Lax-Milgram Theorem guarantees the existence of a unique weak solution $w \in Y_0^{1,2}(\Omega)$ satisfying
\begin{equation}
\label{LM}
    \mathfrak{B}(w, v) = \langle F, v \rangle \quad \forall v \in Y_0^{1,2}(\Omega)
\end{equation}
where $ \langle \cdot, \cdot \rangle$ denotes the duality pairing of $Y_0^{1,2}(\Omega)$ and its dual $Y^{-1,2}(\Omega)$.  

Finally, we derive the estimates in \eqref{wfbound3}. Taking $v = w$ in \eqref{LM}, we have
\begin{equation}
    \mathfrak{B}(w, w) = \langle F, w \rangle.
\end{equation}
Using the coercivity lower bound, we have
\begin{equation}
    \|w\|_{Y_0^{1,2}(\Omega)}^2 \lesssim \mathfrak{B}(w, w) = \langle F, w \rangle \leq \|F\|_{Y^{-1,2}(\Omega)} \|w\|_{Y_0^{1,2}(\Omega)}.
\end{equation}
Dividing by $\|w\|_{Y^{1,2}(\Omega)}$ (assuming $w \neq 0$), we obtain
\begin{equation}
    \|w\|_{Y_0^{1,2}(\Omega)} \lesssim 
    \|F\|_{Y^{-1,2}(\Omega)}.
\end{equation}
Finally, the last inequality in \eqref{wfbound3} is the dual Sobolev embedding. That is, for $F\in L^{2_*}(\Omega)$ and $v\in Y_0^{1,2}(\Omega)$ we have $|\langle F,v\rangle|\le\|F\|_{L^{2_*}(\Omega)}\|v\|_{L^{2^*}(\Omega)}\le\|F\|_{L^{2_*}(\Omega)}\|v\|_{Y^{1,2}(\Omega)}$, so that $\|F\|_{Y^{-1,2}(\Omega)}\le\|F\|_{L^{2_*}(\Omega)}$. This completes the proof of \eqref{wfbound3}.
\end{proof}

We now present the standard construction (see, e.g., \cite[p. 5]{K}) of the solution to the Dirichlet problem with compactly supported Lipschitz boundary data. Let $f_0 \in \Lip_c(\pom)$ be given boundary data. We choose a compactly supported Lipschitz extension $f \in \Lip_c(\ree)$ such that $f|_{\pom} = f_0$. Note that since $f$ is Lipschitz and compactly supported, we have $\nabla f \in L^\infty(\Omega)$ and consequently $\nabla f \in L^2(\Omega)$.

We next check that $Lf$ belongs to the dual space $Y^{-1,2}(\Omega)$. Indeed, for any test function $\vp \in Y_0^{1,2}(\Omega)$, we have
\[
\langle Lf, \vp \rangle \,=\, \iint_{\Omega} A \nabla f \cdot \nabla \vp \, dY + \iint_{\Omega} (\Bb \cdot \nabla f)\, \vp \, dY\,,
\]
where the first integral is bounded in absolute value by $\Lambda \|\nabla f\|_{L^2(\Omega)} \|\nabla \vp\|_{L^2(\Omega)}$. For the integral involving $\Bb$, by applying \eqref{driftsize}, Cauchy--Schwarz, and Theorem \ref{GHardy} (since $\vp \in Y_0^{1,2}(\Omega)$), we get
\[
\left| \iint_{\Omega} (\Bb \cdot \nabla f)\, \vp \, dY \right| \,\lesssim\, \iint_{\Omega} |\nabla f|\, \frac{|\vp|}{\delta(Y)} \, dY \,\leq\, \|\nabla f\|_{L^2(\Omega)} \left\| \frac{\vp}{\delta} \right\|_{L^2(\Omega)} \,\lesssim\, \|\nabla f\|_{L^2(\Omega)} \|\nabla \vp\|_{L^2(\Omega)}\,.
\]
This shows that $Lf \in Y^{-1,2}(\Omega)$. By Lemma \ref{lemmaPDbounds}, there exists a unique weak solution $w \in Y_0^{1,2}(\Omega)$ of $Lw = Lf$ in $\Omega$. Setting $u := f - w \in Y^{1,2}(\Omega)$, we obtain a weak solution of $Lu = Lf - Lw = 0$ in $\Omega$ with boundary trace $u|_{\pom} = f|_{\pom} - w|_{\pom} = f_0$, and standard uniqueness arguments show that $u$ does not depend on the choice of Lipschitz extension $f$.

Let us now observe that the solutions $u$ constructed as above satisfy the weak maximum principle under the assumption that $\Bb$ satisfies \eqref{smallptwise}. We follow the argument in \cite[pp. 179-180]{GT}. Given $f \in \Lip_c(\RR^{n+1})$, let $u$ be the solution constructed above, and let $f_0 \in \Lip_c(\pom)$ denote the restriction of $f$ to $\pom$. Set $M := \sup_{\pom} f_0$, and observe that we seek to show that $(u - M)^+ = 0$ in $\Omega$. Note that since $u|_{\pom} \le M$, we have $(u - M)^+ \in Y_0^{1,2}(\Omega)$. Thus, since $\nabla u = \nabla(u - M)^+$ in the set $\{X \in \Omega : (u(X) - M)^+ \neq 0\}$, and since $Lu = 0$ in the weak sense, we have
\begin{align*}
\iint_{\Omega} |\nabla(u - M)^+|^2 dY &\approx \iint_{\Omega} A \nabla u \cdot \nabla(u - M)^+ dY \\
&= -\iint_{\Omega} \mathbf{B} \cdot \nabla u (u - M)^+ dY \\
&= -\iint_{\Omega} \mathbf{B} \cdot \nabla(u - M)^+ (u - M)^+ dY \\
&\lesssim \varepsilon_0 \iint_{\Omega} |\nabla(u - M)^+|^2 dY,
\end{align*}
where in the last step we have used \eqref{smallptwise} and Theorem~\ref{GHardy}. For $\varepsilon_0$ small enough, we see that $\nabla(u - M)^+ = 0$ in $\Omega$, and since the boundary trace of $(u - M)^+$ is zero, we have $u \le M$ in $\Omega$.

Next, we discuss continuity up to the boundary for the solutions to the Dirichlet problem constructed in Subsection~\ref{ssy12}. The following lemma will be used several times below.

\begin{lemma}\label{localCalpha}
 Let $L$ be as in \eqref{LdefShmsection}, where $\Bb$ satisfies \eqref{driftsize}.
 Suppose further that the conclusion of Lemma \ref{proppde} holds for $L$,
 and that for each $f\in \Lip_c(\pom)$, the equation $Lu=0$ has a unique solution
 $u\in Y^{1,2}(\Omega)$ (or in $W^{1,2}(\Omega)$),
 with data $u|_{\pom}=f$ in the trace sense,
 for which the weak maximum principle holds.
 Then for every compact set $K\subset \overline{\Omega}$,
 \begin{equation}\label{eqlocalCalpha}
 |u(Y) -f(x_0)|\,\leq\, C_{K,f} \,|Y-x_0|^{\alpha/2}\,,\qquad Y \in K, x_0\in\pom \,,
 \end{equation}
 where $\alpha$ is the 
 H\"older exponent in 
  \eqref{holderatbdry}, and the constant $C_{K,f}$ may depend upon $K$, $f$, $\diam(\pom)$, and allowable parameters.
 \end{lemma}
 
\begin{remark}\label{remark_no_smallness}
We remark that Lemma \ref{localCalpha} applies in the small constant case, by the construction above and Lemma \ref{proppde}.  On the other hand,
note that we do {\em not} impose smallness of the constant in \eqref{driftsize}, and in the sequel,
we shall also use Lemma \ref{localCalpha} in the absence of smallness.  The same remark applies to Corollary \ref{corlocCalpha} below.
\end{remark}

\begin{proof}[Proof of Lemma \ref{localCalpha}]
Let $f \in \Lip_c(\pom)$, let $u_f$ be the corresponding solution of $Lu=0$ with boundary data $f$, and fix $x_0 \in \pom$ and $Y \in K$. Writing $r := |Y - x_0|$, we may assume that $r$ is sufficiently small as the constant $C_{K,f}$ in \eqref{eqlocalCalpha} is allowed to depend on $K$, $f$, and $\diam(\pom)$. Choose a smooth bump function $\vp \in C_0^\infty(B(x_0, 2))$ with $0 \leq \vp \leq 1$ and $\vp \equiv 1$ on $B(x_0, 1)$, together with a cutoff $\Phi_r \in C^\infty(\ree)$ satisfying $0 \leq \Phi_r \leq 1$, $\Phi_r \equiv 0$ on $B(x_0, 2\sqrt{r})$, and $\Phi_r \equiv 1$ outside $B(x_0, 4\sqrt{r})$. Setting $\tilde{f} := f - f(x_0)\vp$ and $f_r := \tilde{f}\Phi_r$, let $u_{\tilde{f}}$ and $u_{f_r}$ denote the respective solutions with boundary data $\tilde{f}$ and $f_r$.

Note that $\tilde{f}(x) - f_r(x) = \tilde{f}(x)(1 - \Phi_r(x))$ is supported in $B(x_0, 4\sqrt{r}) \subset B(x_0, 1)$, where $\vp \equiv 1$ and hence $\tilde{f}(x) = f(x) - f(x_0)$. By the Lipschitz continuity of $f$, we therefore have
\[
|\tilde{f}(x) - f_r(x)| \,\leq\, |f(x) - f(x_0)| \,\lesssim_f\, |x - x_0| \,\leq\, 4\sqrt{r}\,, \qquad x \in \pom\,,
\]
so that by the weak maximum principle,
\begin{equation}\label{diff_est}
\sup_{\Omega} |u_{\tilde{f}} - u_{f_r}| \,\leq\, \sup_{\pom} |\tilde{f} - f_r| \,\lesssim_f\, \sqrt{r}\,.
\end{equation}
On the other hand, observe that both $|f_r|$ and $1 - \vp$ vanish on $\Delta(x_0, 2\sqrt{r}) = B(x_0, 2\sqrt{r}) \cap \pom$, since $\vp \equiv 1$ on $B(x_0, 1)$ and $4\sqrt{r} < 1$. Letting $v := 1 - u_\vp$ which is the nonnegative solution with boundary data $1 - \vp$ and noting that $|u_{f_r}| \leq u_{|f_r|}$ by the weak maximum principle. We now can apply Lemma \ref{proppde} at scale $R \approx \sqrt{r}$ to the nonnegative solutions $u_{|f_r|}$ and $v$. Since $Y \in \Omega \cap B(x_0, \sqrt{r})$ and $\delta(Y) \leq |Y - x_0| = r$ and $\sup_\Omega (u_{|f_r|} + v)$ is bounded by a constant depending only on $f$, we obtain
\[
|u_{f_r}(Y)| + |1 - u_\vp(Y)| \,\leq\, u_{|f_r|}(Y) + v(Y) \,\lesssim\, \left( \frac{\delta(Y)}{\sqrt{r}} \right)^\alpha \sup_{\Omega} (u_{|f_r|} + v) \,\lesssim_f\, \left( \frac{r}{\sqrt{r}} \right)^\alpha \,=\, r^{\alpha/2}\,.
\]
By linearity we have $u_f = u_{\tilde{f}} + f(x_0) u_\vp$. Combining \eqref{diff_est} with the previous estimate by the triangle inequality gives
\[
|u_f(Y) - f(x_0)| \,\leq\, |u_{\tilde{f}}(Y) - u_{f_r}(Y)| + |u_{f_r}(Y)| + |f(x_0)|\,|1 - u_\vp(Y)| \,\lesssim_f\, \sqrt{r} + r^{\alpha/2} \,\lesssim_f\, r^{\alpha/2}\,,
\]
since $r < 1$ and $\alpha \in (0,1]$.
\end{proof}

\begin{corollary}\label{corlocCalpha}
Let $L$ be as in \eqref{LdefShmsection}, where $\Bb$ satisfies \eqref{driftsize}. Suppose that $f \in \Lip_c(\pom)$ and $u \in W^{1,2}_{\mathrm{loc}}(\Omega)$ is a weak solution of $Lu = 0$ in $\Omega$ satisfying the maximum principle $\|u\|_{L^\infty(\Omega)} \leq \|f\|_{L^\infty(\pom)}$ and the boundary estimate \eqref{eqlocalCalpha} on every compact set $K \subset \overline{\Omega}$ for some exponent $\alpha_1 \in (0, 1]$ (in particular, this holds under the hypotheses of Lemma \ref{localCalpha}). Then
\begin{equation}\label{eqcorlocCalpha}
|u(X) - u(Y)| \,\leq\, C_{K,f}\, |X - Y|^{\alpha/4}\,,\qquad X, Y \in K\,,
\end{equation}
where $\alpha$ is the smaller of $\alpha_1$ and the interior H\"older exponent in \eqref{eqHolder}.
\end{corollary}

 \begin{proof}
 Since the constants in \eqref{eqcorlocCalpha} are allowed to depend on $K$ and $f$, we may assume that $r := |X-Y| < 1/8$ and $\delta(X), \delta(Y) < 1/2$, as larger values of $r$ are handled directly by the maximum principle and the case $\max\{\delta(X), \delta(Y)\} \geq 1/2$ follows immediately from the interior H\"older estimate \eqref{eqHolder}.
 
 Suppose first that $r \leq \frac{1}{2}\max\{\delta(X)^2, \delta(Y)^2\}$, and assume without loss of generality that $\delta(X) \geq \delta(Y)$, so that $r \leq \frac{1}{2}\delta(X)^2$ and hence $\delta(X) \geq \sqrt{2r}$. Since we also have $r \leq \delta(X)^2/2 < \delta(X)/4$, the boundary distances of $X$ and $Y$ are comparable. Applying the interior H\"older estimate \eqref{eqHolder} together with $\delta(X) \geq \sqrt{2r}$ gives
 \[
 |u(Y) - u(X)| \,\lesssim_f\, \left(\frac{|X-Y|}{\delta(X)}\right)^\alpha \,=\, \left(\frac{r}{\delta(X)}\right)^\alpha \,\leq\, \left(\frac{r}{\sqrt{2r}}\right)^\alpha \,\lesssim\, r^{\alpha/2}\,.
 \]
 
 On the other hand, suppose that $r \geq \frac{1}{2}\max\{\delta(X)^2, \delta(Y)^2\}$, so that $\delta(X) \leq \sqrt{2r}$ and $\delta(Y) \leq \sqrt{2r}$. Fix $\hat{x}, \hat{y} \in \pom$ with $\delta(X) = |X - \hat{x}|$ and $\delta(Y) = |Y - \hat{y}|$, and decompose the difference as
 \[
  |u(Y) -u(X)| \leq    |u(Y) -f(\hat{y})| + |f(\hat{y})-f(\hat{x})| + |u(X) -f(\hat{x})|=:I+II+III\,.
 \]
 We estimate terms $I$ and $III$ using \eqref{eqlocalCalpha} in Lemma \ref{localCalpha}. 
 Since \eqref{eqlocalCalpha} gives a bound in terms of $\delta^{\alpha/2}$ and we have $\delta(Y) \lesssim r^{1/2}$ and $\delta(X) \lesssim r^{1/2}$, we obtain
 \[
 I+III \lesssim_{K,f} (\delta(Y))^{\alpha/2} + (\delta(X))^{\alpha/2} \lesssim (r^{1/2})^{\alpha/2} = r^{\alpha/4}\,.
 \]
 For term $II$, we use the Lipschitz continuity of $f$. By the triangle inequality through the interior points, it follows that
 \[
 |\hat{y}-\hat{x}| \leq |\hat{y}-Y| + |Y-X| + |X-\hat{x}| = \delta(Y) + r + \delta(X)\,.
 \]
 Since $\delta(Y), \delta(X) \lesssim r^{1/2}$ and $r \le \sqrt{r}$ (as $r<1$), we have
 \[
 |\hat{y}-\hat{x}| \lesssim r^{1/2} + r + r^{1/2} \lesssim r^{1/2}\,.
 \]
 Thus, $II \lesssim_f r^{1/2}$. 

 This completes the proof. 
\end{proof}

 We next establish the solvability of the Dirichlet problem with continuous, compactly supported boundary data. As a direct consequence, we obtain the existence of the elliptic measure associated with the operator $L$ defined in \eqref{LdefShmsection}, subject to the smallness assumption \eqref{smallptwise}.

\begin{lemma}\label{hmexistssmall}
Suppose $\Omega$ is bounded. Let $L$ be as in \eqref{LdefShmsection}, and suppose that \eqref{smallptwise} holds
for $\Bb$.  If $\eps_0$ is small enough, depending only on allowable parameters, then
the continuous Dirichlet problem is solvable for the equation $Lu=0$ in $\Omega$, and
therefore elliptic measure $\hm$ exists for $L$ in $\Omega$.
\end{lemma}

\begin{proof}
Given $f \in C(\pom)$, let $\{f_m\}_m$ be a sequence in $\Lip_c(\pom)$ converging uniformly to $f$ on $\pom$, and let $u_m := u_{f_m}$ denote the corresponding solution constructed after Lemma \ref{lemmaPDbounds}. By the weak maximum principle,
\[
\|u_m - u_j\|_{L^\infty(\Omega)} \,=\, \|u_{f_m - f_j}\|_{L^\infty(\Omega)} \,\leq\, \|f_m - f_j\|_{L^\infty(\pom)}\,,
\]
so that $\{u_m\}_m$ is Cauchy in $L^\infty(\Omega)$ and therefore converges uniformly in $\Omega$ to a continuous function $u$.

To verify that $u$ is a weak solution of $Lu = 0$, we first observe that by Lemma \ref{Caccinterior}, for every compact subset $K \subset \Omega$, we have
\[
\|\nabla u_m\|_{L^2(K)} \,\leq\, C_K \|u_m\|_{L^\infty(\Omega)} \,\leq\, C_K \sup_j \|f_j\|_{L^\infty(\pom)}\,.
\]
Hence $\{\nabla u_m\}$ is uniformly bounded in $L^2_{\mathrm{loc}}(\Omega)$. By passing to a subsequence we obtain weak convergence $u_m \rightharpoonup u$ in $W^{1,2}_{\mathrm{loc}}(\Omega)$. For every test function $\Phi \in C_0^\infty(\Omega)$,  we then have
\[
0 \,=\, \iint_{\Omega} \big(A\nabla u_m \cdot \nabla\Phi + (\Bb \cdot \nabla u_m)\Phi\big) \, dY \,\longrightarrow\, \iint_{\Omega} \big(A\nabla u \cdot \nabla\Phi + (\Bb \cdot \nabla u)\Phi\big) \, dY\,.
\]
This shows that $Lu = 0$ weakly in $\Omega$.

To check that $u$ attains the boundary values $f$ continuously, fix $x \in \pom$ and $\eps > 0$. By the uniform convergence of $u_m \to u$ in $\Omega$ and $f_m \to f$ on $\pom$, we can choose an index $M \in \N$ large enough that $\|u - u_m\|_{L^\infty(\Omega)} < \eps/3$ and $\|f - f_m\|_{L^\infty(\pom)} < \eps/3$ whenever $m > M$. Fixing such an $m > M$, it follows from Lemma \ref{localCalpha} that $u_m$ is continuous up to the boundary, so there exists $\eta > 0$ such that $|u_m(Y) - f_m(x)| < \eps/3$ whenever $Y \in \Omega$ satisfies $|Y - x| < \eta$. By the triangle inequality, for all such $Y \in \Omega$ we obtain
\[
|u(Y) - f(x)| \,\leq\, |u(Y) - u_m(Y)| + |u_m(Y) - f_m(x)| + |f_m(x) - f(x)| \,<\, \eps\,.
\]
This finishes the proof that $u \in C(\overline{\Omega})$ with $u|_{\pom} = f$, and uniqueness in $C(\overline{\Omega})$ follows from \eqref{eqHarnack} by the classical maximum principle given at the beginning of Lemma \ref{hmklimit}. By passing to the limit in the maximum principle for $u_m$, we also have $\|u\|_{L^\infty(\Omega)} \leq \|f\|_{L^\infty(\pom)}$. Writing $u_f$ for the solution with boundary data $f$, for each fixed $X \in \Omega$ the map $f \mapsto u_f(X)$ is therefore a positive bounded linear functional on $C(\pom)$ of norm $1$, so the Riesz representation theorem gives a unique probability Radon measure $\hm^X$ on $\pom$ satisfying
\[
u_f(X) \,=\, \int_{\pom} f(y) \, d\hm^X(y)\,.
\]
This is the elliptic measure for $L$ in $\Omega$.
\end{proof}

In the next lemma, we suppose that $\eps_0$ is small enough that
elliptic measure exists by Lemma \ref{hmexistssmall}.

\begin{lemma}\label{Bourgainhm}  Let 
$\Omega$ be a bounded $1$-sided NTA domain satisfying the uniform $2$-fatness condition, and set $L=-\dv A \nabla +\Bb\cdot\nabla$,
where $\Bb$ satisfies \eqref{smallptwise}.
Let $\hm$ denote elliptic measure for $L$ in $\Omega$. 
If $\eps_0$ is small enough, depending only on dimension, ellipticity of $A$,
and the $1$-sided NTA and uniform $2$-fatness constants, then there is a uniform constant
$c\in(0,1)$,
with the same dependence,
such that for every $x \in \pom$ and 
every $r\in (0,\diam(\pom))$,
\begin{equation}\label{eq2.Bourgain1}
\hm^{Y} (\Delta(x,r)) \,\geq\, c \,>\, 0\,, \qquad \forall\,  Y
\in\Omega_{r/2}:= \Omega \cap B(x,r/2)\,.
\end{equation}
\end{lemma}

\begin{proof}
Let $\psi \in \Lip(\ree)$ be a cutoff function satisfying $0 \leq \psi \leq 1$, $\psi \equiv 1$ on $B(x, 3r/4)$, and $\supp \psi \subset B(x, r)$. Let $u_\psi \in Y^{1,2}(\Omega) \cap C(\overline{\Omega})$ be the solution of $Lu_\psi = 0$ in $\Omega$ with boundary data $\psi|_{\pom}$, and set $u := 1 - u_\psi$. Then $u$ is a nonnegative weak solution of $Lu = 0$ in $\Omega$ with $0 \leq u \leq 1$ and vanishing boundary trace on $\Delta(x, 3r/4)$, and by the maximum principle we have $\hm^Y(\Delta(x, r)) \geq u_\psi(Y) = 1 - u(Y)$ for every $Y \in \Omega$.

Suppose first that $Y \in \Omega_{r/2}$ satisfies $\delta(Y) \leq \eta r$, where $\eta $ is a small parameter to be chosen below. By choosing $\hat{y} \in \pom$ with $|Y - \hat{y}| = \delta(Y)$, we obtain $|\hat{y} - x| \leq |Y - x| + |Y - \hat{y}| < (1/2 + \eta)r$, so that $B(\hat{y}, r/8) \cap \pom \subset \Delta(x, 3r/4)$. We apply \eqref{holderatbdry} on $B(\hat{y}, r/16)$ to get
\[
u(Y) \,\lesssim\, \left( \frac{\delta(Y)}{r} \right)^\alpha \,\leq\, C \eta^\alpha\,.
\]
We choose $\eta$ small, depending only on $\alpha$ and the implicit constants, so that $C \eta^\alpha \leq 1/2$. With this choice of $\eta$, we conclude that
\[
\hm^Y(\Delta(x, r)) \,\geq\, 1 - u(Y) \,\geq\, \frac{1}{2}\,.
\]

Suppose now that $Y \in \Omega_{r/2}$ satisfies $\delta(Y) > \eta r$. Let $Y_0$ be a corkscrew point for $B(x, \eta r)$, so that $Y_0 \in \Omega \cap B(x, \eta r)$ and $\delta(Y_0) \approx \eta r$. Since $Y_0 \in \Omega_{r/2}$ and $\delta(Y_0) < \eta r$, the previous case gives $\hm^{Y_0}(\Delta(x, r)) \geq 1/2$. Because both $Y$ and $Y_0$ lie in $\Omega \cap B(x, r)$ at distance $\gtrsim \eta r$ from $\pom$, we can use Harnack's inequality to get 
\[
\hm^Y(\Delta(x, r)) \,\approx_{\eta}\, \hm^{Y_0}(\Delta(x, r)) \,\geq\, \frac{1}{2}\, .
\]
Hence $\hm^Y(\Delta(x, r)) \geq c(\eta) > 0$, which completes the proof of \eqref{eq2.Bourgain1}.
\end{proof}

\subsection{Existence of elliptic measure in the large constant case, and an
 approximation result}\label{approxhm}
 In this subsection, we show that there is an elliptic measure for an operator
 $L$ as in \eqref{LdefShmsection}, with $\Bb$ satisfying \eqref{driftsize}, 
provided that $L$ can be suitably approximated
 on the bounded domain $\Omega$ by operators
 \[
 L_k:= -\dv A\nabla +\Bb_k \cdot \nabla = L_0 + \Bb_k \cdot \nabla\,,
 \]
 for which the solutions satisfy the boundary H\"older continuity estimate of Lemma \ref{localCalpha} for each boundary data $f \in \Lip_c(\pom)$, with constants uniform in $k$.
 We set 
 \begin{equation}\label{bbkdef}
 \Bb_k:= \Bb 1_{\Omega_k}\,,
 \end{equation}
 where $\Omega_k=\{X\in\Omega:\delta(X)>1/k\}$.
 Then $\|\Bb_k\|_{L^\infty(\Omega)} \leq k\sqrt{M_0}$, by \eqref{driftsize}, and
 $L_k=L_0$ in the border strip $\{X\in\Omega:\delta(X)\leq 1/k\}$. 

 In the next pair of Lemmata, we let $\hm_k^X$ and $\hm^X$ denote the respective
elliptic measures, at the point $X$, for the operators $L_k$ and $L$ in $\Omega$.

 \begin{lemma}\label{hmkexists}
 Let $L$ be as in \eqref{LdefShmsection}, with $\Bb$ satisfying \eqref{driftsize}.
Define $L_k$ as above.  Then for each positive integer $k$, 
the continuous Dirichlet problem is solvable for the equation
$L_k u=0$ in $\Omega$, the solution satisfies the weak maximum principle, and consequently
elliptic measure $\hm_k$ exists for $L_k$.
 \end{lemma}

\begin{proof}
    We use a standard approximation argument. 
    
    First, consider boundary data $f\in\Lip_c(\ree)$. Since $\Bb_k$ is bounded and $\Omega$ is bounded, \cite[Lemma 4.2]{KS} gives a solution $w\in W_0^{1,2}(\Omega)$ of $L_kw=L_kf$, with constants that may depend upon $k$.
    
    Set $u := f - w$. It follows that $u \in W^{1,2}(\Omega)$ is a weak solution of $L_k u = 0$, with $u|_{\pom} = f$ in the trace sense. Then by \cite[Theorem~8.1]{GT}, the weak maximum principle holds
    \begin{equation} \label{WMPR}
        \sup_{\Omega} |u| \leq \sup_{\pom} |f|, \quad f \in \Lip_c(\ree).
    \end{equation}

    We now extend this to continuous data. Given $f \in C(\pom)$, let $\{f_m\}_m$ be a sequence in $\Lip_c(\pom)$ (with $f_m \geq 0$ when $f \geq 0$) such that $f_m \to f$ uniformly on $\pom$. Set $u_m := u_{f_m}$, the solution of the Dirichlet problem with data $f_m$ constructed above. Since these solutions satisfy the weak maximum principle \eqref{WMPR}, we have
    \[
        \|u_m - u_j\|_{L^\infty(\Omega)} = \|u_{f_m - f_j}\|_{L^\infty(\Omega)} \leq \|f_m - f_j\|_{L^\infty(\pom)}.
    \]
    Thus, $u_m$ converges uniformly in $\Omega$ to a function $u$. By Lemma~\ref{Caccinterior}, applied to differences on a finite cover of each compact subset, $u_m$ also converges in $W^{1,2}_{\text{loc}}(\Omega)$ and therefore, the limit $u$ is a weak solution of $L_k u = 0$ in $\Omega$.

    To verify that $u$ attains the boundary values $f$ continuously, recall that by construction, $L_k = L_0$ when $\delta(X) \leq 1/k$. Therefore, Lemma~\ref{proppde} and Lemma~\ref{localCalpha} apply (with constants that may depend upon $k$) to the pair $u_m$ and $f_m$. The proof of boundary continuity now follows that of Lemma~\ref{hmexistssmall} essentially verbatim. Thus, the Dirichlet problem is solvable, and by the Riesz representation theorem, the elliptic measure $\hm_k$ exists.
\end{proof}

 \begin{lemma}\label{hmklimit}
Let $L$ be as in \eqref{LdefShmsection}, with $\Bb$ satisfying \eqref{driftsize}, and define $L_k$ as above. Suppose that for each $f \in \Lip_c(\pom)$, the solutions of $L_k u_k = 0$ satisfy the boundary H\"older continuity estimate of Lemma \ref{localCalpha} on compact subsets of $\overline{\Omega}$ uniformly in $k$. Then elliptic measure $\hm$ exists for $L$, and a subsequence $\hm_{k_j}^X$ converges weakly to $\hm^X$ for every $X \in \Omega$.
\end{lemma}

\begin{proof}
Suppose $W \leq 0$ on $\pom$ and $m := \max_{\overline{\Omega}} W > 0$. Then $W(P) = m$ for some $P \in \Omega$, so $m - W$ is a nonnegative weak solution in $\Omega$ with $m - W(P) = 0$. By \eqref{eqHarnack} in Lemma \ref{Moser}, we have $m - W \equiv 0$ in $\Omega$. This contradicts continuity on $\overline{\Omega}$ and $W \leq 0$ on $\pom$. We apply this to $\pm(u_1 - u_2)$ to obtain uniqueness of the continuous Dirichlet solution in Definition \ref{Dc} and the maximum principle $\|u\|_{L^\infty(\Omega)} \leq \|f\|_{L^\infty(\pom)}$.

Fix $f \in \Lip_c(\pom)$, and for each $k$ let $u_k \in W^{1,2}(\Omega)$ solve $L_k u_k = 0$ with boundary data $f$. Then Lemma \ref{Moser} and Corollary \ref{corlocCalpha}, the family $\{u_k\}$ is equicontinuous on $\overline{\Omega}$. Moreover, by the weak maximum principle,
\[
\sup_k \|u_k\|_{L^\infty(\Omega)} \leq \|f\|_{L^\infty(\pom)}.
\]
Since $\overline{\Omega}$ is compact, the Arzel\`a--Ascoli theorem gives a subsequence $\{u_{k_j}\}$ that converges uniformly on $\overline{\Omega}$ to a function $u \in C(\overline{\Omega})$.

To verify that $Lu = 0$ weakly in $\Omega$, fix open sets $\Omega'' \Subset \Omega' \Subset \Omega$. By definition, $L_k = L$ on $\Omega'$ for all sufficiently large $k$. We cover $\Omega''$ by finitely many interior balls and apply Lemma \ref{Caccinterior} to the differences $u_{k_j} - u_{k_\ell}$. This shows that $\{u_{k_j}\}$ is Cauchy in $W^{1,2}(\Omega'')$. Hence $u_{k_j} \to u$ strongly in $W^{1,2}_{\mathrm{loc}}(\Omega)$. For any $\Phi \in C_0^\infty(\Omega)$, we have $L_{k_j} = L$ on $\supp\Phi$ for all large $j$. Passing to the limit in the weak formulation shows that $Lu = 0$ in $\Omega$.

Furthermore, for each $x \in \pom$ there exist $r_x > 0$ and a constant $C_x$ independent of $k$ such that
\[
|u_k(Y) - f(x)| \leq C_x |Y - x|^\alpha, \qquad Y \in \Omega \cap B(x, r_x).
\]
Letting $j \to \infty$ gives $|u(Y) - f(x)| \leq C_x |Y - x|^\alpha$ for all $Y \in \Omega \cap B(x, r_x)$. Thus $u(Y) \to f(x)$ as $Y \to x$, and $u \in C(\overline{\Omega})$ is the unique solution of the continuous Dirichlet problem for $L$ with data $f$. Because every subsequence of $\{u_k\}$ has a further subsequence converging uniformly on $\overline{\Omega}$ to this unique solution $u$,  $\{u_k\}$ converges uniformly on $\overline{\Omega}$ to $u$. By uniqueness and the maximum principle, the $f \mapsto u_f$ is linear and satisfies $\|u_f - u_g\|_{L^\infty(\Omega)} \leq \|f - g\|_{L^\infty(\pom)}$ on $\Lip_c(\pom)$.  It follows from uniform approximation that this extends continuous Dirichlet solvability to all $f \in C(\pom)$ as in Lemma \ref{hmexistssmall}. By the Riesz representation theorem, elliptic measure $\hm^X$ exists for $L$, and uniform approximation from $\Lip_c(\pom)$ to $C(\pom)$ gives
\[
\int_{\pom} f \, d\hm_k^X \longrightarrow \int_{\pom} f \, d\hm^X, \qquad f \in C(\pom), \quad X \in \Omega.
\]
In particular, $\hm_k^X$ converges weakly to $\hm^X$ for every $X \in \Omega$.
\end{proof}

\subsection{The Green function: existence, properties and estimates}

In this subsection we call $\Bb$ {\em qualitatively bounded} if $\Bb\in L^\infty(\Omega)$ but our estimates do not depend on $\|\Bb\|_{L^\infty}$. In particular, they apply uniformly to the truncated drifts $\Bb_k$.

\begin{lemma}[Green function existence, properties and estimates]
 \label{lemma2.green}
Let $\Omega\subset \ree$ be a bounded
1-sided NTA domain satisfying the uniform 2-fatness, and let $L=-\dv A \nabla +\Bb\cdot\nabla$.
Suppose that $\Bb$ satisfies \eqref{smallptwise}, and is {\tt qualitatively} bounded.  
Then there exists a unique Green function
$G(X,Y)$ defined on $\Omega\times\Omega\setminus \{X=Y\}$, satisfying
\begin{equation}\label{greeny12}
G(Z,\cdot), G(\cdot,Z) \in W^{1,2}(\Omega \setminus B(Z,r))\,\,\, \forall\, Z\in \Omega\,, \,r>0\,.
\end{equation}
\begin{equation}
\label{eq2.green-cont}
G(Z,\cdot)\big|_{\pom}\equiv 0\equiv
G(\cdot,Z)\big|_{\pom}\,\,\, \text{in the trace sense}\,,\,\,\, \forall \,Z\in\Omega\,.
\end{equation}
\begin{equation}
\label{eq2.green3}
G(X,Y)\geq 0\,,\qquad \forall X,Y\in\Omega\,,\, X\neq Y\,.
\end{equation}
Moreover,
setting $\mathfrak{D}F(X):= \iint_\Omega G(X,Y) F(Y) dY$ 
and $\mathfrak{D}^*F(Y):=\iint_\Omega G(X,Y) F(X) dX$,
we have 
\begin{equation}\label{LG1}
\mathfrak{D}F,\, \mathfrak{D}^*\!F\, \in W^{1,2}_0(\Omega)\,,
\quad \forall \, F\in L^{\infty}(\Omega)\,.
\end{equation}
\begin{equation}\label{LG}
L\mathfrak{D}F = F\,\, \text{\em and } \,\, L^*\mathfrak{D}^*F= F\,,
\quad \forall \, F\in L^{\infty}(\Omega)\,,
\end{equation}
in the weak sense.
In addition, for every $\Phi \in \Lip_c(\ree)$,
and $X\in\Omega$, we have
\begin{equation}\label{eq2.14}
u(X) \,-
\, \Phi(X)
=
-\iint_\Omega
\big[A^{\!\tt T}\!(Z)\nabla_Z G(X,Z) \,+\, \Bb(Z) G(X,Z)\big]\cdot\nabla\Phi(Z)\, dZ\,,
\end{equation}
where $u$ is the $W^{1,2}$ solution of $Lu=0$ with $u\lfloor_{\pom}=\Phi\lfloor_{\pom}$
in the trace sense.

Finally, if $\eps_0$ in \eqref{smallptwise} is sufficiently small, depending only
on $n$, ellipticity of $A$, and the $1$-sided NTA and uniform $2$-fatness constants, then
\begin{equation}\label{eq2.green}
|X-Y|^{1-n} \lesssim G(X,Y) \lesssim |X-Y|^{1-n}\,,\qquad |X-Y|\leq \frac12 \delta(Y)\,,
\end{equation}
where the implicit constants also depend only on the allowable parameters.  In particular,
$\eps_0$ and the implicit constants in \eqref{eq2.green} do not depend upon
the qualitative $L^\infty$ bound for $\Bb$.
\end{lemma}

\begin{proof}
    By the qualitative assumption, the existence of a unique Green function satisfying properties \eqref{greeny12}--\eqref{eq2.14} follows from the results in \cite{KS} and \cite{S} (the only assumption on $\Omega$ required in both works is that $\Omega$ be open). For Green functions with other assumptions on the lower order terms, see also \cite{Mou}. It remains to prove \eqref{eq2.green}. We first establish the right-hand inequality in \eqref{eq2.green}. Recall the standard Sobolev exponents in $\ree$ defined as in \eqref{2starupdown}
    \[
        2^* = \frac{2(n+1)}{n-1}, \quad 2_* = \frac{2(n+1)}{n+3}.
    \]
    Fix $X, Y \in \Omega$ such that $|X - Y| \leq \delta(Y)/2$. Let $r := |X - Y|$ and define two disjoint balls
    \[
        B_X := B(X, r/4), \quad B_Y := B(Y, r/4).
    \]
    We choose the source term $F := \mathbf{1}_{B_Y}$ and then solution $w$ is given by
    \[
        w(Z) = \iint_{\Omega} G(Z, \eta) F(\eta) \, d\eta = \iint_{B_Y} G(Z, \eta) \, d\eta.
    \]
    We estimate the $L^{2^*}$ norm of $w$ over the ball $B_X$.
    For $Z \in B_X$ and $\eta \in B_Y$, the distance between them is comparable to $r$. Since $Lw = 0$ in $B_X$ (as $F$ is supported in $B_Y$), and $L^* G(Z, \cdot) = 0$ in $B_Y$ (for fixed $Z \in B_X$), we may apply Harnack's inequality.  It follows that
    \[
        w(Z) \approx |B_Y| \, G(X, Y) \quad \text{for all } Z \in B_X.
    \]
    Substituting this into the left-hand side of \eqref{wfbound3} in Lemma~\ref{lemmaPDbounds}, we have
    \[
        \|w\|_{L^{2^*}(B_X)} \approx \left( \iint_{B_X} (|B_Y| G(X, Y))^{2^*} \, dZ \right)^{1/2^*} = |B_X|^{1/2^*} |B_Y| \, G(X, Y).
    \]
    For the right-hand side of \eqref{wfbound3} in Lemma~\ref{lemmaPDbounds}, we compute the norm of $F$
    \[
        \|F\|_{L^{2_*}(\Omega)} = \|\mathbf{1}_{B_Y}\|_{L^{2_*}} = |B_Y|^{1/2_*}.
    \]
    By \eqref{wfbound3} in Lemma \ref{lemmaPDbounds} and $|B_X|\approx |B_Y|\approx r^{n+1}$, we obtain
    \[
        r^{\frac{n+1}{2^*}} r^{n+1} \, G(X, Y) \lesssim r^{\frac{n+1}{2_*}}.
    \]
    Rearranging for $G(X, Y)$ and using $\frac{1}{2_*} - \frac{1}{2^*} = \frac{2}{n+1}$
    \[
        G(X, Y) \lesssim r^{(n+1)(\frac{1}{2_*} - \frac{1}{2^*} - 1)} = r^{(n+1)(\frac{2}{n+1} - 1)} = r^{1-n}.
    \]
    This proves the upper bound $G(X, Y) \lesssim |X - Y|^{1-n}$.

    We now turn to the left-hand inequality in \eqref{eq2.green}. Setting $s := |X - Y| \leq \delta(Y)/2$, we note that $\delta(X) \geq \delta(Y) - s \geq s$, and we pick a smooth cutoff function $\Phi \in C_0^\infty(\ree)$ satisfying $0 \leq \Phi \leq 1$, $\Phi \equiv 0$ on $B(X, s/4)$, $\Phi \equiv 1$ on $\overline{\Omega} \setminus B(X, s/2)$ (so that $\Phi|_{\pom} \equiv 1$), $|\nabla \Phi| \lesssim s^{-1}$ on $\Omega$, and $\supp(\nabla\Phi) \cap \Omega \subset \mathcal{A} := \{Z \in \Omega : s/4 \leq |X - Z| \leq s/2\}$. Applying the representation formula \eqref{eq2.14} to the constant solution $u \equiv 1$ with boundary data $\Phi|_{\pom} \equiv 1$, and using $\Phi(X) = 0$, we obtain
    \begin{align}
    \label{eqRiesz1}
    \begin{split}
        1 &\,=\, -\iint_{\Omega} \big[A^{\!\tt T}\!(Z)\nabla_Z G(X, Z) + \Bb(Z)G(X, Z)\big] \cdot \nabla \Phi(Z) \, dZ \\
         &\, \leq\, \iint_{\mathcal{A}} \left| A^{\!\tt T}\! \nabla_Z G(X, Z) + \Bb(Z) G(X, Z) \right| |\nabla \Phi| \, dZ\,.
         \end{split}
    \end{align}
    Since $L^* G(X, \cdot) = 0$ in $\Omega \setminus \{X\}$, covering $\mathcal{A}$ by finitely many balls $\{B_i\}_{i=1}^{l}$ such that $3B_i\subset \tilde{\mathcal{A}} := \{Z \in \Omega : s/8 \leq |X - Z| \leq 3s/4\} \subset \Omega \setminus \{X\}$ for each $i=1,\ldots,l$. Now we can apply  Lemma \ref{Caccinterior} and use \eqref{eqHarnack}, $G(X,Z)\approx G(X,Y)$ for $Z\in\tilde{\mathcal A}$ to get
    \[
        \|\nabla_Z G(X, \cdot)\|_{L^2(\mathcal{A})} \,\lesssim\, \frac{1}{s} \|G(X, \cdot)\|_{L^2(\tilde{\mathcal{A}})} \,\lesssim\, s^{-1} |\mathcal{A}|^{1/2} G(X, Y) \,\approx\, s^{\frac{n-1}{2}} G(X, Y)\,.
    \]
    Moreover, every $Z \in \mathcal{A}$ satisfies $\delta(Z) \geq \delta(X) - s/2 \geq s/2$, so \eqref{smallptwise} yields $\|\Bb\|_{L^\infty(\mathcal{A})} \leq 2\eps_0/s$. Applying Cauchy--Schwarz to \eqref{eqRiesz1} together with $|\nabla\Phi| \lesssim s^{-1}$ and $|\mathcal{A}| \approx s^{n+1}$, we find that
    \[
        1 \,\lesssim\, s^{-1} |\mathcal{A}|^{1/2} \|\nabla_Z G(X, \cdot)\|_{L^2(\mathcal{A})} + s^{-1} \frac{\eps_0}{s} |\mathcal{A}|\, G(X, Y) \,\lesssim\, (1 + \eps_0)\, s^{n-1} G(X, Y)\,.
    \]
 This gives $s^{1-n} \lesssim G(X, Y)$ and finishes the proof of \eqref{eq2.green}.
\end{proof}

Next assume the hypotheses of Lemma \ref{lemma2.green}, and suppose further that $\Bb$ is compactly supported in $\Omega$. Let $u_0 \in W^{1,2}(\Omega)$ be a locally bounded weak solution of $L_0 u_0 = 0$ in $\Omega$, and let $g$ be any measurable function on $\Omega$ satisfying $|g| \leq |\Bb|\,|\nabla u_0|$ almost everywhere in $\Omega$ so that $g \in L^2_c(\Omega)$ with $\supp g \subset \supp\Bb$. Then the unique solution $w \in W^{1,2}_0(\Omega)$ of $Lw = g$ has the continuous representative
\begin{equation}\label{eq:green-compact-forcing}
 w(P) = \iint_\Omega G(P, Z)\, g(Z) \, dZ, \qquad P \in \Omega.
\end{equation}
To prove \eqref{eq:green-compact-forcing}, we first verify that the integral converges absolutely and defines a continuous function on $\Omega$. Fix a compact set $K \subset \Omega$. For $P \in K$ and any radius $t \in (0, \dist(K, \pom)/4)$, we use \eqref{eq2.green}, Cauchy--Schwarz, and Lemma \ref{Caccinterior} for $u_0$ on $B(P, t)$ to obtain
\begin{equation}\label{eq:green-annulus}
 \iint_{t/2 < |Z-P| < t} G(P, Z)\, |g(Z)| \, dZ
 \lesssim t^{1-n} \|\Bb\|_{L^\infty(\Omega)}\, t^{\frac{n+1}{2}} \left(t^{\frac{n-1}{2}} \sup_{B(P, 2t)} |u_0|\right)
 \lesssim t\, \|\Bb\|_{L^\infty(\Omega)} \sup_{B(P, 2t)} |u_0|.
\end{equation}
Using \eqref{eq:green-annulus} with $t = 2^{-j}\rho$ and summing over $j \geq 0$ gives, for every $\rho \in (0, \dist(K, \pom)/4)$,
\[
 \iint_{|Z-P| < \rho} G(P, Z)\, |g(Z)| \, dZ \lesssim \rho\, \|\Bb\|_{L^\infty(\Omega)} \sup_{B(P, 2\rho)} |u_0|.
\]
By \eqref{greeny12}, $G(P,\cdot)\in L^2(\Omega\setminus B(P,\rho))$. Since $g\in L^2_c(\Omega)$, this and \eqref{eq:green-annulus} give $G(P,\cdot)|g|\in L^1(\Omega)$ for every $P\in\Omega$. Define
\[
 V(P)=\iint_\Omega G(P,Z)g(Z)\,dZ,\qquad
 V_\rho(P)=\iint_{\Omega\setminus B(P,\rho)} G(P,Z)g(Z)\,dZ .
\]
We prove that $V_\rho$ is continuous on $K$. The case $g=0$ is immediate, so suppose $\supp\Bb$ is nonempty. Set $r_0=\frac14\min\{\rho,\dist(K,\pom),\dist(\supp\Bb,\pom)\}$. For every $Z\in\supp\Bb$, \eqref{eq2.green} bounds $G(\cdot,Z)$ by $Cr_0^{1-n}$ on $\partial B(Z,r_0)$. The maximum principle gives the same bound on $\Omega\setminus B(Z,r_0)$. If $P_j\to P$ in $K$, then for almost every $Z\in\supp\Bb$,
\[
 \mathbf{1}_{\{|Z-P_j|\geq\rho\}}G(P_j,Z)g(Z)
 \longrightarrow \mathbf{1}_{\{|Z-P|\geq\rho\}}G(P,Z)g(Z).
\]
Indeed, $\partial B(P,\rho)$ has Lebesgue measure zero and \eqref{eqHolder} gives continuity away from $Z$. The integrands are bounded in absolute value by $Cr_0^{1-n}|g(Z)|\in L^1(\Omega)$, so $V_\rho(P_j)\to V_\rho(P)$. Summing \eqref{eq:green-annulus} gives $\sup_{P\in K}|V(P)-V_\rho(P)|\to0$ as $\rho\downarrow0$. Thus $V$ is continuous on every compact subset of $\Omega$.

We next set $g_m := g\,\mathbf{1}_{\{|g| \leq m\}}$ for $m \in \N$. Each $g_m$ is bounded and compactly supported in $\Omega$, so by \eqref{LG1}--\eqref{LG}, we have $w_m := \mathfrak{D}(g_m)\in W^{1,2}_0(\Omega)$ and solves $Lw_m = g_m$. Since $|g_m| \leq |g|$ and $g_m \to g$ pointwise, it follows that $g_m \to g$ in $L^2(\Omega)$, and hence in $L^{2_*}(\Omega)$ because $\Omega$ is bounded and $2_* < 2$. By Lemma \ref{lemmaPDbounds}, $w_m \to w$ in $Y^{1,2}_0(\Omega)$, we can extract a subsequence which converges pointwise to $w$ almost everywhere in $\Omega$. On the other hand, since $|G(P, Z) g_m(Z)| \leq G(P, Z)|g(Z)| \in L^1(\Omega)$, dominated convergence gives $w_m(P)\to V(P)$ for every $P \in \Omega$. The two limits agree almost everywhere, so $V=w$ almost everywhere in $\Omega$. Taking $V$ as the continuous representative of $w$ proves \eqref{eq:green-compact-forcing}. Note that $\|\Bb\|_{L^\infty(\Omega)}$ is used only to justify \eqref{eq:green-compact-forcing} for a fixed operator $L_k$ and does not enter any uniform estimate below.

In the next lemma, and in the sequel, we use the notation
\begin{equation}\label{DXdef}
\Delta_Y:=B\big(Y,10\delta(Y)\big)\cap\pom\,,\qquad Y\in\Omega\,.
\end{equation}
Note that $\Delta_Y$ is essentially a surface ball.  Indeed, if $\hat{y}\in \pom$ is chosen so that
$|Y-\hat{y}|=\delta(Y)$, then $\Delta(\hat{y},9\delta(Y))\subset \Delta_Y\subset 
\Delta(\hat{y},11\delta(Y))$.

For the classical CFMS estimates for operators without a drift term, see Caffarelli, Fabes, Mortola and Salsa \cite{CFMS}.

\begin{lemma}[``CFMS" estimates]\label{CFMS-estimates}
Suppose that $\Omega \subset \ree$ is a bounded $1$-sided NTA domain satisfying the uniform $2$-fatness condition, and let $L = -\operatorname{div} A\nabla + \mathbf{B} \cdot \nabla$, where $\mathbf{B}$ is qualitatively bounded and satisfies $|\mathbf{B}(Z)| \le \varepsilon_0 \delta(Z)^{-1}$. If $\varepsilon_0$ is sufficiently small, then for all $X, Y \in \Omega$ such that $|X - Y| \geq \delta(Y)/4$:
\begin{equation}\label{eqn:right-CFMS}
    G(X, Y) \lesssim \delta(Y)^{1-n} \, \omega^X(\Delta_Y),
\end{equation}
and for all $X, Y \in \Omega$ such that $X \in \Omega \setminus B(Y, 200\delta(Y))$:
\begin{equation}\label{eqn:left-CFMS}
    \omega^X(\Delta_Y) \lesssim \delta(Y)^{n-1} \, G(X, Y),
\end{equation}
where the implicit constants depend only on the allowable parameters. 
\end{lemma}

\begin{proof}
We first prove \eqref{eqn:right-CFMS}. Fix $Y \in \Omega$, set $r := \delta(Y)$, and choose $q \in \pom$ with $|Y - q| = r$. Let $\psi \in C_0^\infty(B(Y, 10r))$ be a smooth cutoff with $0 \leq \psi \leq 1$ and $\psi \equiv 1$ on $B(q, r)$, and let $u_\psi$ solve $Lu = 0$ with boundary data $\psi|_{\pom}$. At $Y' := q + (Y - q)/4$, Lemma \ref{Bourgainhm} gives $u_\psi(Y') \geq \hm^{Y'}(\Delta(q, r)) \gtrsim 1$. Applying Harnack's inequality in $B(Y, r)$ gives $u_\psi(Z) \gtrsim 1$, and \eqref{eq2.green} gives $G(Z, Y) \lesssim r^{1-n}$, for every $Z \in \partial B(Y, r/4)$. Since $G(\cdot, Y)$ vanishes on $\pom$ and $u_\psi \geq 0$, we may choose a large constant $C$ and apply the maximum principle on $\Omega \setminus \overline{B(Y, r/4)}$ to compare $G(\cdot, Y)$ with $C r^{1-n} u_\psi$. Since $u_\psi(X) \leq \hm^X(\Delta_Y)$, we get \eqref{eqn:right-CFMS}.

We next prove \eqref{eqn:left-CFMS}. Set $R := \delta(Y)$ and choose $\hat y \in \pom$ with $|Y - \hat y| = R$. For $t > 0$, write
\[
\Omega_t \,:=\, \Omega \cap B(\hat y, t)\,, \qquad \Delta_t \,:=\, B(\hat y, t) \cap \pom\,.
\]
We begin under the stronger assumption $X \notin B(Y, C_* R)$, where $C_* > 200$ is a large constant depending only on the allowable parameters. Note that $Z \mapsto G(X, Z)$ is a nonnegative weak solution of $L^* u = 0$ in $\Omega \setminus \{X\}$ with vanishing trace on $\pom$ (see \eqref{eq2.green3}). Therefore, it solves $\LL u = 0$ as in \eqref{Lboth} with $\Bb_1 = \Bb$, $\Bb_2 = 0$, and $A^{\!\tt T}$ in place of $A$. Since $\Bb$ satisfies \eqref{smallptwise}, Lemmas \ref{Moser}, \ref{Cacc}, \ref{localHardy}, and \ref{proppde} apply to $G(X, \cdot)$ on any subregion away from $X$. By the triangle inequality, we also have
\begin{equation}\label{Xfar}
|X - \hat y| \geq |X - Y| - |Y - \hat y| \geq (C_* - 1)R.
\end{equation}

Choose a smooth cutoff $\Phi \in C_0^\infty\big(B(Y, 11R)\big)$ with $0 \leq \Phi \leq 1$, $\Phi \equiv 1$ on $B(Y, 10R)$, and $|\nabla\Phi| \lesssim R^{-1}$. Then $\Phi \geq \mathbf{1}_{\Delta_Y}$ on $\pom$, and $\Phi(X) = 0$ since $|X - Y| \geq 200R > 11R$. We apply \eqref{eq2.14} to the solution with boundary data $\Phi|_{\pom}$. Since $\supp(\nabla\Phi) \subset B(Y, 11R) \subset B(\hat y, 12R)$, $|\nabla\Phi| \lesssim R^{-1}$, and $|\Bb(Z)| \leq \eps_0\,\delta(Z)^{-1}$ by \eqref{smallptwise}, we obtain
\begin{align}\label{cfms-start}
\begin{split}
\hm^X(\Delta_Y) \leq \int_{\pom}\Phi\,d\hm^X
&= -\iint_{\Omega}\big[A^{\!\tt T}(Z)\nabla_Z G(X,Z) + \Bb(Z)G(X,Z)\big]\cdot\nabla\Phi(Z)\,dZ
\\ &\lesssim \frac1R\iint_{\Omega_{12R}}\left(|\nabla_Z G(X,Z)| + \frac{G(X,Z)}{\delta(Z)}\right)dZ.
\end{split}
\end{align}
 
By the Cauchy--Schwarz inequality and $|\Omega_{12R}| \lesssim R^{n+1}$,
\begin{equation}\label{cfms-CS}
\hm^X(\Delta_Y)\,\lesssim\, R^{\frac{n-1}{2}}\left[\left(\iint_{\Omega_{12R}}|\nabla_Z G|^2\,dZ\right)^{1/2}
+\left(\iint_{\Omega_{12R}}\Big(\frac{G(X,Z)}{\delta(Z)}\Big)^{2}dZ\right)^{1/2}\right].
\end{equation}
We estimate the second term by the local Hardy inequality of Lemma \ref{localHardy}, applied on the ball $B(\hat y, 12R)$, to get
\begin{equation}\label{cfms-hardy}
\iint_{\Omega_{12R}}\Big(\frac{G(X,Z)}{\delta(Z)}\Big)^{2}dZ\,\lesssim\,\iint_{\Omega_{48R}}|\nabla_Z G(X,Z)|^2\,dZ\,,
\end{equation}
since $G(X, \cdot)$ vanishes on $\pom$, belongs to $W^{1,2}(\Omega_{48R})$, and $X \notin \Omega_{198R} \supset \Omega_{48R}$ by \eqref{Xfar}. 

Since the first term in \eqref{cfms-CS} is bounded by the same quantity, we obtain
\[
\hm^X(\Delta_Y)\,\lesssim\, R^{\frac{n-1}{2}}\left(\iint_{\Omega_{48R}}|\nabla_Z G|^2\,dZ\right)^{1/2}.
\]
By Lemma \ref{Cacc} on the ball $B(\hat y, 48R)$, we obtain
\begin{equation}\label{cfms-cacc}
\iint_{\Omega_{48R}}|\nabla_Z G|^2\,dZ\,\lesssim\,\frac{1}{R^{2}}\iint_{\Omega_{96R}}G(X,Z)^2\,dZ\,,
\end{equation}
so that
\begin{equation}\label{cfms-pre}
\hm^X(\Delta_Y)\,\lesssim\, R^{\frac{n-1}{2}}\,R^{-1}\left(\iint_{\Omega_{96R}}G(X,Z)^2\,dZ\right)^{1/2}.
\end{equation}
 
It remains to bound $\sup_{\Omega_{96R}} G(X, \cdot)$. Let $K$ be the dilation constant in Lemma \ref{proppde}. Taking $C_*$ large enough, \eqref{Xfar} implies that $X$ lies outside both $\Omega_{96KR}$ and a Harnack chain joining the corkscrew point of $B(\hat y, 96R)$ to $Y$. Since $G(X, \cdot)$ is a nonnegative adjoint solution in $\Omega_{96KR}$ vanishing on $\Delta_{96KR}$, we use \eqref{carleson} on $B(\hat y, 96R)$ and Harnack's inequality to get
\begin{equation}\label{cfms-carleson}
\sup_{\Omega_{96R}} G(X, \cdot) \lesssim G(X, Y).
\end{equation}
Combining \eqref{cfms-pre}, \eqref{cfms-carleson}, and $|\Omega_{96R}| \lesssim R^{n+1}$, we obtain
\[
\hm^X(\Delta_Y) \lesssim R^{\frac{n-1}{2}}\, R^{-1}\, R^{\frac{n+1}{2}}\, G(X, Y) = R^{n-1} G(X, Y).
\]
This proves \eqref{eqn:left-CFMS} whenever $|X - Y| \geq C_* R$. By the same argument, if $B(q, t)$ is centered on $\pom$ with corkscrew point $Y_0$ and $X \notin B(q, C_* t)$, then
\begin{equation}\label{eq:cfms-boundary-small}
 \hm^X(B(q, t) \cap \pom) \lesssim t^{n-1} G(X, Y_0).
\end{equation}
Indeed, taking a smooth cutoff $\Phi \in C_0^\infty(B(q, 2t))$ with $\Phi \equiv 1$ on $B(q, t)$ in \eqref{cfms-start}, we repeat \eqref{cfms-CS}--\eqref{cfms-carleson} with $\hat y = q$ and $R = t$, choosing $C_*$ large enough so that $X$ lies outside $B(q, 96Kt)$ and the Harnack chain connecting $Y_0$ to the corkscrew point of $B(q, 96t)$.

Finally, to reduce the assumption to $|X - Y| \geq 200R$, we cover $\Delta_Y$ by a uniformly bounded number of surface balls $B(q_i, t) \cap \pom$ of radius $t := R/(10C_*)$ with $q_i \in \Delta(\hat y, 11R)$, so that $X \notin B(q_i, C_* t)$ for each $i$. For each $i$, let $Y_i$ be a corkscrew point for $B(q_i, t)$. Then $\delta(Y_i) \approx \delta(Y) = R$ and $|Y_i - Y| < 13R$ with $|X - Y_i| > 180R$ and $|X - Y| \geq 200R$. By Definition \ref{def1.hc}, we connect $Y_i$ to $Y$ by a Harnack chain of balls $D_1, \dots, D_N \subset \Omega$ of bounded length, with $\dist(D_j, \pom) \geq c_1 R$ for a uniform constant $c_1 \in (0, 1)$. Setting $\rho := c_1 R / 32$, we refine this chain into a uniformly bounded chain of overlapping balls $E_1, \dots, E_m$ of radius $\rho$ centered in $\bigcup_{j=1}^N D_j$ joining $Y_i$ to $Y$. If no ball $E_\ell$ meets $\overline{B(X, c_1 R / 4)}$, then $2E_\ell \subset \Omega \setminus \{X\}$ for every $\ell$. Otherwise, some $E_\ell$ meets $\overline{B(X, c_1 R / 4)}$, which implies $B(X, c_1 R / 2) \subset \Omega$. Letting $\ell_1$ and $\ell_2$ be the first and last indices for which $E_\ell$ meets $\overline{B(X, c_1 R / 4)}$, we replace $E_{\ell_1 + 1}, \dots, E_{\ell_2 - 1}$ by a bounded chain of balls of radius $\rho$ centered on $\partial B(X, c_1 R / 4)$ connecting $E_{\ell_1}$ to $E_{\ell_2}$. 
So Harnack's inequality for $G(X, \cdot)$ gives $G(X, Y_i) \lesssim G(X, Y)$. Summing \eqref{eq:cfms-boundary-small} over the cover gives \eqref{eqn:left-CFMS}.
\end{proof}

\begin{lemma}\label{lemmadouble} 
Under the same hypotheses as in Lemma~\ref{CFMS-estimates}, for any ball $B=B(x,r)$, centered on $\pom$, setting $\Delta =B\cap\pom$, we have
\begin{equation}
\omega^X(2\Delta) \,\lesssim\, \omega^X(\Delta)\,,\qquad X\in\Omega\setminus 4B\,,
\end{equation}
where the implicit constant depends only on the allowable parameters.
\end{lemma}

\begin{proof}
Given a ball $B=B(x,r)$ centered on $\pom$, let $X \in \Omega \setminus 4B$. Let $M>0$ be a sufficiently large number to be fixed momentarily and let $Y$ be a corkscrew point relative to the ball $B(x, r/M)\cap \pom$.

We now cover the surface ball $2\Delta := B(x, 2r) \cap \pom$ by a collection of smaller surface balls $\mathcal{C} = \{\Delta_k\}_k$. Let $\Delta_k = B_k \cap \pom$, where each $B_k$ is centered on $\pom$ and has radius
\begin{equation}
r_{B_k} = \frac{r}{4M^2}.
\end{equation}
Since $\pom \subset \ree$, any surface ball of radius $R$ can be covered by at most $N$ surface balls of radius $R/2$, where $N$ depends only on the dimension $n$. Iterating this, we cover $2\Delta$ with balls of radius $r_{B_k}$ whose cardinality satisfies
\begin{equation}
\#(\mathcal{C}) \leq C(n)^{\log_2(2r / r_{B_k})} = C(n)^{\log_2(8M^2)} \approx C(n, M).
\end{equation}
This bound depends only on $n$ and $M$, and is independent of $\Delta$.

For each $k$, let $Y_k$ be a corkscrew point for $B_k$. Choose $M$ large enough that $\Delta_Y\subset\Delta$ and $X\notin C_*B_k$ for every $k$. Both $\delta(Y)$ and $\delta(Y_k)$ are comparable to $r$, with constants depending on $M$.

First, applying \eqref{eq:cfms-boundary-small} to $\Delta_k$, we have
\begin{equation}
\omega^X(\Delta_k) \lesssim \delta(Y_k)^{n-1} G(X,Y_k) \lesssim (r/M)^{n-1}G(X,Y_k).
\end{equation}
The points $Y$ and $Y_k$ lie in a fixed multiple of $B(x,2r)$ and have boundary distances comparable to $r/M$. Since $X \notin 4B$, the construction in the proof of Lemma \ref{CFMS-estimates} joins $Y$ and $Y_k$ by a Harnack chain in $\Omega \setminus \{X\}$ whose length depends only on $M$ and the 1-sided NTA constants. Hence Harnack's inequality for $G(X,\cdot)$ gives $G(X,Y_k) \approx G(X,Y)$. Substituting this back gives
\begin{equation}
\omega^X(\Delta_k) \lesssim (r/M)^{n-1} G(X,Y).
\end{equation}
Summing over the cover $\mathcal{C}$ and using $2\Delta \subset \bigcup \Delta_k$, it follows that
\begin{equation}
\omega^X(2\Delta) \leq \sum_k\omega^X(\Delta_k)\lesssim \#(\mathcal C)(r/M)^{n-1}G(X,Y).
\end{equation}
Since $M$ is fixed and $\#(\mathcal C) \leq C(n,M)$, we get $\omega^X(2\Delta)\lesssim r^{n-1}G(X,Y)$. Finally, we apply \eqref{eqn:right-CFMS} to $\Delta$ to get
\begin{equation}
G(X, Y) \lesssim \delta(Y)^{1-n} \omega^X(\Delta) \approx r^{1-n} \omega^X(\Delta).
\end{equation}
Combining these estimates, we get
\begin{equation}
\omega^X(2\Delta) \lesssim r^{n-1} \left( r^{1-n} \omega^X(\Delta) \right) = \omega^X(\Delta).
\end{equation}
Thus, $\omega^X(2\Delta) \lesssim \omega^X(\Delta)$.
\end{proof}

Finally, we record two results that hold for the operator $L_0 = -\dv A\nabla$.

\begin{lemma}\label{lemmaBHP}(Comparison Principle/Boundary Harnack Principle)
Let $\Omega$ be a bounded 1-sided NTA domain satisfying the uniform 2-fatness condition, let
$\Delta=B\cap\pom$ be a surface ball of radius $r<c\diam(\pom)$, and let $T_\Delta$ be the associated Carleson tent. Suppose that $u\ge0$ and $v>0$ are $W^{1,2}$ solutions of $L_0u=L_0v=0$ in $\Omega\cap K_0B$, vanishing in the trace sense on $K_0B\cap\pom$. Here $c>0$ is small and $K_0$ is large, depending only on dimension and the $1$-sided NTA and uniform $2$-fatness constants. Let $X_B$ be a corkscrew point relative to $B$. Then
\[
\sup_{X\in T_\Delta}\, \frac{u(X)}{v(X)} \,\lesssim \,\frac{u(X_B)}{v(X_B)}\,,
\]
where the implicit constant depends only on the ellipticity, dimension, 
and the 1-sided NTA and uniform 2-fatness constants.
\end{lemma}

\begin{proof}
For harmonic functions in 1-sided NTA domains, a proof of this result, under the weaker assumption that $u$ and $v$ vanish on the boundary outside a polar set, may be found in the work of Aikawa \cite[Theorem 1]{Ai}. For the operator $L_0$, this follows from \cite[Theorem 4.2]{LSC}. 
\end{proof}

\begin{lemma}\label{lemmapolechange}(Pole Change formula)
Let $\Omega$ be a bounded 1-sided NTA domain satisfying the uniform 2-fatness condition, let $B$ be a ball centred on $\pom$,  
and let $X_B$ be a corkscrew point relative to
$B$.  Let $\hm_0$ denote elliptic measure for $L_0$. Let $K_1 := 2\kappa$, where $\kappa$ is the uniform constant in (8)of Proposition \ref{sawtoothprop}.
Then for every Borel set 
$E\subset \Delta:=B\cap\pom$, we have
\[
 \frac{\omega_0^X(E)}{\omega_0^X(\Delta)}\,\approx\,\omega_0^{X_B}(E)\,,
 \qquad \forall X\in\Omega\setminus K_1B.
\]
In particular, the Radon--Nikodym derivative satisfies
\begin{equation}\label{RNderivative}
 \frac{d\omega_0^X}{d\omega_0^{X_B}}(z)\,\approx\,\omega_0^{X}(\Delta)
 \quad \text{for } \hm_0^{X_B}\text{-almost every } z \in \Delta\,.
\end{equation}
\end{lemma}

\begin{proof}
A proof of this lemma can be found in \cite[Lemma 2.47(d)]{AHMT_1}, and we obtain \eqref{RNderivative} by setting $E = \Delta' \subset \Delta$ and letting $\Delta'$ shrink to $z \in \Delta$. We also refer to \cite[Theorems 8.4 and 8.5]{AM} for the Green function comparison and change-of-pole formula for $L_0$ on 1-sided NTA domains satisfying the uniform $2$-fatness condition (which is written there as the capacity density condition), and to \cite[Section 10]{MT} for the Laplacian on 1-sided NTA domain.
\end{proof}

 \begin{remark}\label{remarkbhp_polechange}
 Note that we have stated Lemmata \ref{lemmaBHP} and \ref{lemmapolechange} only for $L_0$ (for operators with small drift in $1$-sided chord-arc domains, see \cite[Corollary 8.18]{MPDec}). In Section \ref{sec:divfree}, we establish the boundary comparison principle of Lemma \ref{lem:drift-comparison} for $L$ in our setting, for positive solutions vanishing continuously on a surface ball $\pom \cap KB$, when $\Bb$ satisfies \eqref{smallptwise}, when $\Bb$ is weakly divergence-free as in \eqref{eq:divfree}, or under the hypotheses of Theorem \ref{Tmain}. We also deduce the corresponding change-of-pole formula for $L$ in Theorem \ref{T:divfree}.
 \end{remark}

\section{Perturbation in a small constant case}
\label{S:aux}
In this section, by following \cite[Section~4]{H25}, we prove an auxiliary result in a suitable ``small constant" case,
analogous to \cite[Theorem 2.5]{FKP} and \cite[Theorem 1.4(b)]{AHMT_1}, in which we 
show that elliptic measure for $L$ belongs to $A_\infty$ with respect to $\hm_0$ on $\pom$.

In this section, we assume that $\Omega$ is a {\em bounded} 1-sided NTA domain satisfying the uniform 2-fatness, with %
$\diam(\Omega)=: r_0$. We let $\ttm$ be the fixed doubling measure on $\pom$.
We let $X_0\in\Omega$ be a fixed corkscrew point with respect to
the entire boundary, which we can view as $\Delta_{2r_0}=\pom$, where $\Delta_{2r_0}$ is any surface ball on $\pom$ of radius $2r_0$, and arbitrary centre on $\pom$. Thus
\[
\delta(X_0) \approx r_0\,.
\]
Set $L_0:= -\dv A\nabla$, $L:= L_0 + \Bb\cdot\nabla$,
let $G_0$ and $G$ denote, respectively, the Green functions for
$L_0$ and $L$ in $\Omega$, and let $\hm^X_0$ and $\hm^X$ denote the corresponding
elliptic measures, at any point $X\in \Omega$. In the special case that
$X=X_0$, we shall often simply write $\hm_0:=\hm_0^{X_0}$, and $\hm:=\hm^{X_0}$.
We first work with the Green functions and elliptic measures for the truncations of
$\Bb$, as in Subsection \ref{approxhm}. After establishing appropriate quantitative
estimates for elliptic measure that hold uniformly for all the truncations, we may then pass to the limit. 

\begin{definition}\label{epsmall}{\bf ($\eps$-smallness)} We say that
$\Bb$ is ``$\eps$-small with respect to $\hm_0$" if
\begin{equation}\label{eqepsmall1}
|\Bb(Y)| \leq \frac{\eps}{\delta(Y)}\,,\quad \text{a.e. } Y\in\Omega\,,
\end{equation}
and if for every $\Delta=B\cap\pom$,
 with $B=B(x,r)$, $x\in\pom$, $0<r<r_0$,
 \begin{equation}\label{eqepsmall2}
 \iint_{B\cap\Omega} |\Bb(Y)|^2\, G_0(X_0,Y) \,dY\, \leq\, \eps^2 \hm_0(\Delta)
 \end{equation}
 \end{definition}

Recall that, associated to any point $X\in\Omega$, we use the notation
\[
\Delta_X:=B\big(X,10\delta(X)\big)\cap\pom.
\]

\begin{definition}\label{eq:defample} {\bf ($(\mu,c_0,\theta)$-ampleness)}
Let $\mu$ be a doubling Borel measure on $\pom$,
and let $c_0,\theta\in (0,1)$. We say that a family $\nu=\{\nu^X\}_{X\in\Omega}$ of Borel measures on $\pom$ has the $(\mu,c_0,\theta)$-ampleness property if for all $X\in \Omega$ and for any Borel set $F\subset \Delta_X$,
\begin{equation}\label{eq:eqample}
\mu(F) \geq (1-\theta)\,\mu(\Delta_X) \,\implies\, \nu^X(F) \geq c_0\,.
\end{equation}
\end{definition}

We shall require the following lemma which is an extension of \cite[Lemma 2.2]{BL} to our setting. 
For the purposes of Lemma \ref{BLlemma2}, we suppose that
$L$ is an elliptic operator (possibly with a drift term)
defined on $\Omega$, for which the continuous Dirichlet problem (Definition \ref{Dc})
is solvable, the weak maximum principle holds,
and for which positive solutions satisfy Harnack's inequality.

\begin{lemma}\label{BLlemma2}
Suppose that $\Omega$ is a bounded $1$-sided NTA domain.
Let $L$ be an elliptic operator as in the previous paragraph, and let
$\hm$ denote the elliptic measure associated to $L$.
Let $\mu$ be a doubling measure on $\pom$ with doubling constant $N_{db}$. Suppose that
$\hm$ has the $(\mu,c_0,\theta)$-ampleness property for some constants $c_0,\theta\in(0,1)$.
Then there exists a constant $\eta = \eta(\theta, N_{db}, C_0) \in (0, 1)$ such that, for every $s \in (0, 1)$, there is a constant $C_s < \infty$ with the following property. For any surface ball $\Delta = B \cap \pom$, where $B = B(x, r)$ with $x \in \pom$ and $r < \tfrac{1}{2}\diam(\pom)$, and any Borel set $F \subset \Delta$ satisfying $\mu(F) \geq (1 - \eta)\,\mu(\Delta)$, we have
\begin{equation}\label{eqBL}
\hm^Z\big(\tfrac{1}{2}\Delta\big) \leq C_s\,\hm^Z(F) + s\,\hm^Z(\Delta)
\end{equation}
for every $Z \in \Omega \setminus 2B$.
\end{lemma}

\begin{proof}
We adapt the argument of \cite[Lemma 2.2]{BL} to our setting. Fix $s \in (0, 1)$ and a ball $B = B(z, r)$ with $z \in \pom$ and $r < \tfrac{1}{2}\diam(\pom)$, set $\Delta = B \cap \pom$, and let $F \subset \Delta$ be a Borel set satisfying $\mu(F) \geq (1 - \eta)\,\mu(\Delta)$. Here $\eta \in (0, 1)$ is small and $M \in \N$ is a large integer, both to be fixed below.

We partition the annulus $B(z, r) \setminus B(z, r/2)$ into $M$ disjoint shells by setting, for $k = 1, \dots, M$,
\[
\mathcal{A}_k \,:=\, \left\{Y \in \overline{\Omega} : R_{k-1} \leq |Y - z| < R_k\right\}\,, \qquad R_k \,:=\, \left(\frac{1}{2} + \frac{k}{2M}\right)r\,.
\]
Note that $R_k - R_{k-1} = \frac{r}{2M}$. We also define
\[
S_k \,:=\, \left\{ Y \in \Omega : |Y - z| = R_{k-1/2} \right\}\,, \qquad \Delta_k \,:=\, \pom \cap \mathcal{A}_k\,.
\]
We claim that for every $k \in \{1, \dots, M\}$ and every $Y \in S_k$,
\begin{equation}\label{eq:barrier}
1 \,\leq\, C_s\, \hm^Y(F) + C_1\, \hm^Y(\Delta_k)\,,
\end{equation}
where $C_1 = 1/c_0$ is independent of $M$ and $s$, while $C_s$ may depend on $M$.

To verify \eqref{eq:barrier}, suppose first that $Y \in S_k$ satisfies $\delta(Y) \geq \frac{r}{200M}$. Let $X_* \in \Omega \cap B(z, r_*)$ be a corkscrew point relative to $B(z, r_*)$ at scale $r_* := r/11$, so that $\delta(X_*) \leq |X_* - z| < r_*$. For any $q \in \Delta_{X_*} := B(X_*, 10\delta(X_*)) \cap \pom$, the triangle inequality yields
\[
|q - z| \,\leq\, |q - X_*| + |X_* - z| \,<\, 10\delta(X_*) + r_* \,<\, 11r_* \,=\, r\,,
\]
which shows that $\Delta_{X_*} \subset \Delta$. Since $\mu$ is a doubling measure on $\pom$, there is a constant $c_a \in (0, 1)$, depending only on $N_{db}$ and the corkscrew constant $C_0$, such that $\mu(\Delta) \leq c_a^{-1} \mu(\Delta_{X_*})$. Thus
\[
\mu(\Delta_{X_*} \setminus F) \leq \mu(\Delta \setminus F) \leq \eta\,\mu(\Delta) \leq \frac{\eta}{c_a}\,\mu(\Delta_{X_*}).
\]
Setting $\eta := c_a \theta$ gives $\mu(F \cap \Delta_{X_*}) \geq (1 - \theta)\mu(\Delta_{X_*})$. By \eqref{eq:eqample}, we have 
\[
\hm^{X_*}(F) \geq \hm^{X_*}(F \cap \Delta_{X_*}) \geq c_0\, .
\] 
Since $X_*, Y \in B(z, 2r)$ at distance $\gtrsim r/M$ from $\pom$, we can use Harnack's inequality to get $\hm^Y(F) \gtrsim_M \hm^{X_*}(F) \geq c_0$.  We can choose $C_s$ is  sufficiently large depending on $M$ (and so $s$) to get $C_s \hm^Y(F) \geq 1$. 

Suppose next that $Y \in S_k$ satisfies $\delta(Y) < \frac{r}{200M}$.  Applying Definition \ref{eq:defample} directly with $F = \Delta_Y$ (where the condition $\mu(\Delta_Y) \geq (1-\theta)\mu(\Delta_Y)$ holds trivially) gives $\hm^Y(\Delta_Y) \geq c_0$. Moreover, for any $q \in \Delta_Y$, the triangle inequality together with $|Y - z| = R_{k-1/2}$ and $\delta(Y) < \frac{r}{200M}$ implies
\[
R_{k-1} \,=\, R_{k-1/2} - \frac{r}{4M} \,<\, R_{k-1/2} - \frac{r}{20M} \,<\, |q - z| \,<\, R_{k-1/2} + \frac{r}{20M} \,<\, R_{k-1/2} + \frac{r}{4M} \,=\, R_k\,.
\]
Therefore, we first have $\Delta_Y \subset \Delta_k$ and then $\hm^Y(\Delta_k) \geq \hm^Y(\Delta_Y) \geq c_0$. By setting $C_1 := 1/c_0$, we conclude \eqref{eq:barrier} in both cases.

Now fix $Z \in \Omega \setminus 2B$, let $D_k$ be the connected component of $\Omega \setminus \overline{B(z, R_{k-1/2})}$ containing $Z$.

We consider the solution $\tilde{u}(X) := C_s \hm^X(F) + C_1 \hm^X(\Delta_k) - \hm^X(\tfrac{1}{2}\Delta)$ on $D_k$. On $\partial D_k \cap \Omega \subset S_k$, \eqref{eq:barrier} and $\hm^Y(\tfrac{1}{2}\Delta) \leq 1$ imply $\tilde{u}(Y) \geq 0$. As $\tfrac{1}{2}\Delta \subset B(z, r/2)$ is at distance at least $R_{k-1/2} - r/2$ from $\partial D_k \cap \pom$, the function $X \mapsto \hm^X(\tfrac{1}{2}\Delta)$ vanishes continuously on $\partial D_k \cap \pom$. Since $\hm^X(F)$ and $\hm^X(\Delta_k)$ are nonnegative in $D_k$, we have $\liminf_{D_k \ni X \to P} \tilde{u}(X) \geq 0$ for every $P \in \partial D_k$.By the minimum principle on the bounded open set $D_k$ and evaluating at $Z \in D_k$, we have
\[
\hm^Z\big(\tfrac{1}{2}\Delta\big) \,\leq\, C_s\, \hm^Z(F) + C_1\, \hm^Z(\Delta_k)\,.
\]
We sum this estimate over $k = 1, \dots, M$ and divide by $M$. Since the sets $\Delta_k \subset \Delta$ are pairwise disjoint, we obtain
\[
\hm^Z\big(\tfrac{1}{2}\Delta\big) \leq C_s\, \hm^Z(F) + \frac{C_1}{M} \sum_{k=1}^M \hm^Z(\Delta_k) \leq C_s\, \hm^Z(F) + \frac{C_1}{M}\, \hm^Z(\Delta).
\]
Note that $C_1 = 1/c_0$ is independent of $M$. We now pick $M$ large enough so that $C_1/M < s$, which fixes both $M$ and $C_s$ and finishes the proof of \eqref{eqBL}.
\end{proof}
 
Before proving the main result of this section, we prove a comparison lemma.
\begin{lemma}\label{lem:trunc-finite}
Let $\Omega$ be bounded as above, and let $L_k = L_0 + \Bb_k \cdot \nabla$. Suppose $\Bb_k$ is bounded, compactly supported in $\Omega$, and satisfies \eqref{smallptwise} with $\eps_0$ sufficiently small as in Lemma \ref{lemmaPDbounds}. Then there exists a finite constant $C_k$, depending on $k$, such that $\hm_k^Z \leq C_k \hm_0^Z$ as measures on $\pom$ for every $Z \in \Omega$.
\end{lemma}
\begin{proof}
Let $f \in \Lip(\pom)$ be nonnegative. Denote by $u_k$ and $u_0$ the solutions of $L_k u_k = 0$ and $L_0 u_0 = 0$ with boundary data $f$. Choose an open neighborhood $V \Subset \Omega$ of $\supp \Bb_k$ and a ball $B_* := B(Z_*, r_*)$ with $\overline{B(Z_*, 3r_*)} \subset \Omega \setminus \overline{V}$. Set $w := u_k - u_0 \in W^{1,2}_0(\Omega)$, so that $L_k w = -\Bb_k \cdot \nabla u_0$ weakly in $\Omega$. Since $\overline{V}$ is compact in $\Omega$, we cover $\overline{V}$ by finitely many balls compactly contained in $\Omega$ and apply Caccioppoli's and Harnack's inequalities to $u_0$. This gives $\|\nabla u_0\|_{L^2(V)} \leq C_k u_0(Z_*)$. Since $\Bb_k \in L^\infty(\Omega)$ is supported in $V$ and $2_* < 2$, H\"older's inequality gives 
\[
\|\Bb_k \cdot \nabla u_0\|_{L^{2_*}(\Omega)} \leq C_k u_0(Z_*)\, . 
\]
Applying Lemma \ref{lemmaPDbounds} and Poincar\'e's inequality on the bounded domain $\Omega$, we get
\[
\|w\|_{W^{1,2}(\Omega)} \leq C_k\, u_0(Z_*).
\]
Since $\supp \Bb_k \subset V$ is disjoint from $B(Z_*, 3r_*)$, we have $L_k = L_0$ on $B(Z_*, 3r_*)$, so $L_0 u_k = L_k u_k = 0$ and $L_0 u_0 = 0$ there, and therefore $L_0 w = L_0(u_k - u_0) = 0$ weakly in $B(Z_*, 3r_*)$.  We apply Lemma \ref{Moser} on $B_* = B(Z_*, r_*)$ to get 
\[
|w(Z_*)| \lesssim r_*^{-(n+1)/2} \|w\|_{L^2(B(Z_*, 2r_*))} \leq C_k u_0(Z_*)\,  , 
\]
and hence 
\[
u_k(Z_*) \leq u_0(Z_*) + |w(Z_*)| \leq C_k u_0(Z_*)
\]. 
We now apply Harnack's inequality to $u_k$ and $u_0$ along a finite chain of balls covering $\overline{V}$, and choosing $C_k$ sufficiently large, we have $u_k \leq C_k u_0$ on $\overline{V}$. On $\Omega \setminus \overline{V}$, both $u_k$ and $u_0$ solve $L_0 u = 0$, and $u_k \leq C_k u_0$ holds on $\partial(\Omega \setminus \overline{V})$. By the maximum principle, $u_k \leq C_k u_0$ holds throughout $\Omega$. As we have done, we can pass from nonnegative Lipschitz data to arbitrary Borel sets by uniform approximation and it follows that $\hm_k^Z \leq C_k \hm_0^Z$ for every $Z \in \Omega$.
\end{proof}

Our main result in this section is the following analogue of \cite[Theorem 2.5]{FKP} and \cite[Theorem 1.4(b)]{AHMT_1}. We keep the notation and terminology from above.

 \begin{theorem}\label{Tauxsmall}
 Let $\Omega$ be a bounded 1-sided NTA domain satisfying the uniform 2-fatness condition, with $\diam(\Omega) =r_0<\infty$. There exists a constant $\eps_0>0$, depending on dimension, ellipticity of $A$, and the 1-sided NTA and uniform 2-fatness constants, with the following property. If $\Bb$ is $\eps$-small with respect to $\hm_0:=\hm_0^{X_0}$ for some $\eps\leq \eps_0$, then $\hm\in A_\infty(\pom, d\hm_0)$ in the sense of Definitions \ref{deflocalAinfty} and \ref{defRHp} with $\ttm=\hm_0$. All constants in the $A_\infty$ condition depend only on the same allowable parameters. In particular, $\hm^{X_0}\in A_\infty(\pom,d\hm_0)$.
 \end{theorem}

\begin{proof}

We consider the sequence of operators $L_k$ with truncated drift term $\Bb_k$, as constructed in Subsection \ref{approxhm}. Observe that the smallness conditions of Definition \ref{epsmall} are satisfied by $\Bb_k$ uniformly in $k$. By Lemma \ref{hmexistssmall}, the elliptic measure $\hm_k$ associated to $L_k$ exists. Since each $\Bb_k$ is bounded (albeit with bounds depending on $k$), the qualitative conclusions of Lemmas \ref{lemma2.green}, \ref{CFMS-estimates}, and \ref{lemmadouble} are valid. Note that all quantitative estimates (both explicit and implicit) in these lemmas depend only on the allowable parameters, and thus hold uniformly in $k$. Moreover, the hypotheses of Lemma \ref{hmklimit} are satisfied.

Furthermore, Lemma \ref{lem:trunc-finite} gives $\hm_k^X\le C_k\hm_0^X$. For each fixed $X$, the Harnack inequality gives $\hm_0^X\le C(X,X_0)\hm_0^{X_0}$. Hence $h_k^X:=d\hm_k^X/d\hm_0$ belongs to $L^2(\pom,d\hm_0)$. Our strategy is to show that its $L^2$ norm bound is uniform in $k$. We may then invoke Lemma \ref{hmklimit} to pass to the limit.

For the remainder of the proof, we fix a truncation index $k \geq 1$ and denote the drift simply by $\Bb$, suppressing the subscript $k$ for notational convenience. With this convention, we can invoke Lemmas \ref{lemma2.green}, \ref{CFMS-estimates}, and \ref{lemmadouble} as necessary. Note once again that all constants appearing in our estimates below depend only on the allowable parameters and remain independent of $k$. This independence is what ultimately permits the passage to the limit.
By Lemma \ref{lemmadouble}, for $\Delta=B\cap \pom$, with $B$ centred on $\pom$, we have the doubling estimate
\begin{equation}
\hm^Z(\Delta) \,\leq \, N_1 \, \hm^Z\big(\tfrac12 \Delta\big)\,,\qquad \forall \,
Z\in \Omega \setminus 2B\,,
\end{equation}
uniformly for all $\eps\leq \eps_0$, for a sufficiently small $\eps_0>0$.

\noindent{\bf Claim}.
We claim that for all $\eps\leq \eps_0$, with $\eps_0$ sufficiently small,
\begin{equation}\label{eqclaim}
\|h^X\|_{L^2(\pom,d\hm_0)}\, \lesssim \, \hm_0(\Delta_X)^{-1/2} + \eps\,,
\end{equation}
for some uniform implicit constant depending only on $n$, the 1-sided NTA and uniform 2-fatness constants, and the ellipticity of $A$.

Let us take the claim for granted. Fix $X\in \Omega$, and let $E\subset\Delta_X$ be a Borel set satisfying
\begin{equation}\label{eq4.11}
\hm_0(E) \,\leq\, \theta \hm_0(\Delta_X)\,,
\end{equation}
where $\theta\in (0,1)$ will be chosen momentarily.
Then for all $\eps\leq \eps_0$, using H\"older's inequality and the claim \eqref{eqclaim}:
\begin{align*}
\hm^X(E) =\int_{E} h^X d\hm_0 &\,\leq\, \hm_0(E)^{1/2}\, \|h^X\|_{L^2(\pom,d\hm_0)}
\\
&\lesssim \, \hm_0(E)^{1/2} \left( \hm_0(\Delta_X)^{-1/2} + \eps \right)
\,=\, \left(\frac{\hm_0(E)}{\hm_0(\Delta_X)}\right)^{1/2} + \eps \hm_0(E)^{1/2}
\\
&\lesssim \, \theta^{1/2} + \eps \hm_0(\pom)^{1/2}.
\end{align*}
We first have $\hm_0(\pom)^{1/2}$ is bounded by a constant and second by Lemma \ref{Bourgainhm}, we have the lower bound $\hm^X(\Delta_X) \gtrsim 1$. Thus, 
\[
\hm^X(E) \,\lesssim\, \theta^{1/2} + \eps \,\lesssim\, (\theta^{1/2} + \eps) \hm^X(\Delta_X)\,.
\]
By choosing $\theta$ sufficiently small to handle the first term and then choosing $\eps_0$ sufficiently small to handle the second term, we obtain
\[
\hm^X(E) \leq \frac12 \hm^X(\Delta_X)\,.
\]
This implies that the set $F := \Delta_X \setminus E$ satisfies
\[
\hm_0(F) \geq (1-\theta)\,\hm_0(\Delta_X) \,\implies\, \hm^X(F) = \hm^X(\Delta_X) - \hm^X(E) \geq \frac12 \hm^X(\Delta_X) \geq c_0\,,
\]
where the last inequality $\hm^X(\Delta_X) \ge c_0$ holds uniformly by Lemma \ref{Bourgainhm}. This establishes that $\hm$ is $(\hm_0,c_0,\theta)$-ample.

Fixing this choice of $\theta$, and recalling that $N_1$ denotes the doubling constant for $\hm$, we may therefore apply Lemma \ref{BLlemma2}, with $\mu=\hm_0$, and with $s=1/(2N_{1})$. We deduce that there is a uniform choice of $\eta\in(0,1)$ such that for any surface ball $\Delta=B\cap\pom$ with radius less than $\frac12 \diam(\pom)$, for any Borel set $F\subset \Delta$, and for every $Z\in\Omega\setminus 2B$,
\begin{align*}
\hm_0(F)\geq (1-\eta)\, \hm_0(\Delta) \,\implies\,
\frac1{N_1}\hm^Z(\Delta)\,\leq\, \hm^Z\big(\tfrac12 \Delta\big)
&\,\leq\, C_{\!s} \hm^Z(F) + s \hm^Z(\Delta)
\\
&=\, C_{\!s} \hm^Z(F) + \frac1{2N_1} \hm^Z(\Delta)\,.
\end{align*}
Subtracting the last term from both sides, we obtain
\begin{equation}\label{eqAinfty}
\hm_0(F)\geq (1-\eta)\, \hm_0(\Delta) \,\implies\, \hm^Z(F) \gtrsim \hm^Z(\Delta)
\,,\quad \forall\, Z\in \Omega\setminus 2B\,,
\end{equation}
where the implicit constant is uniform. Since the ampleness and doubling properties are scale-invariant and hold for every surface ball on $\pom$, \eqref{eqAinfty} holds on every sub-ball $\Delta' \subset \Delta$. Combining the ampleness property with Lemma \ref{BLlemma} whose proof in Section \ref{s:BLlemma} uses only Lemma \ref{BLlemma2} and local doubling from Remark \ref{rem:weakAinfty_doubling}) we obtain $\hm^Z \in A_\infty(\Delta, d\hm_0)$ in the sense of Definitions \ref{deflocalAinfty} and \ref{defRHp} for every $Z \in \Omega \setminus 4B$. To deduce $\hm^{X_0} \in A_\infty(\pom, d\hm_0)$, we cover $\pom$ by a uniformly bounded number of surface balls $\Delta_j$ of radius $\delta(X_0)/100$ on which \eqref{eqAinfty} applies at the pole $X_0$. By Lemma \ref{Bourgainhm} and Harnack's inequality, both $\hm_0(\Delta_j)$ and $\hm^{X_0}(\Delta_j)$ have uniform positive lower bounds for each $\Delta_j$. Using the local $A_\infty$ estimate on each $\Delta_j$ and summing over $j$, we obtain $\hm^{X_0} \in A_\infty(\pom, d\hm_0)$. This proves Theorem \ref{Tauxsmall} modulo \eqref{eqclaim}.

It therefore remains to prove \eqref{eqclaim}. Let $f \in \Lip(\pom)$ be nonnegative with $\|f\|_{L^2(\pom, d\hm_0)} \leq 1$, and set
\[
u_0(X) \,=\, u_{0,f}(X) \,:=\, \int_{\pom} f \, d\hm_0^X\,, \qquad u(X) \,=\, u_f(X) \,:=\, \int_{\pom} f \, d\hm^X \,=\, \int_{\pom} f\, h^X \, d\hm_0\,.
\]
Recall that $\delta(X_0) \approx r_0 = \diam(\Omega)$ and for every $P \in \Omega$ and every nonnegative $g \in C(\pom)$ we first set $u_{0,g}(Z) := \int_{\pom} g \, d\hm_0^Z$. Then we have
\begin{equation}\label{eq:global-one-sided-baseline}
 \hm_0(\Delta_P)\, u_{0,g}(P) \,\lesssim\, u_{0,g}(X_0)\,.
\end{equation}
Indeed, set $s := \delta(P)$ and observe that on $\partial B(P, s/4)$, Harnack's inequality \eqref{eqHarnack} implies $u_{0,g} \gtrsim u_{0,g}(P)$ and \eqref{eq2.green} gives $G_0(\cdot, P) \lesssim s^{1-n}$. By the maximum principle on $\Omega \setminus \overline{B(P, s/4)}$, we obtain $u_{0,g}(X_0) \gtrsim s^{n-1} G_0(X_0, P)\, u_{0,g}(P)$ whenever $|P - X_0| \geq s/4$. If $|P - X_0| \geq 200s$, then \eqref{eqn:left-CFMS} in Lemma \ref{CFMS-estimates} immediately gives \eqref{eq:global-one-sided-baseline}. If instead $|P - X_0| < 200s$, we have $\delta(X_0) \leq s + |P - X_0| < 201s$, so that $\delta(P) \approx \delta(X_0) \approx r_0$, and Harnack's inequality together with $\hm_0(\Delta_P) \leq 1$ again implies \eqref{eq:global-one-sided-baseline}.

Applying \eqref{eq:global-one-sided-baseline} to the nonnegative solution $u_{0,f^2}(X) := \int_{\pom} f^2 \, d\hm_0^X$ of $L_0 w = 0$ in $\Omega$ with boundary data $f^2$, together with Cauchy--Schwarz, we obtain
\begin{equation}\label{u0est-}
u_0(X) \,\leq\, \left(\int_{\pom} f^2 \, d\hm_0^X\right)^{1/2} \,\lesssim\,
\|f\|_{L^2(\pom, d\hm_0)}\, \hm_0(\Delta_X)^{-1/2} \,\lesssim\, \hm_0(\Delta_X)^{-1/2}\,.
\end{equation}
In particular, if $X=X_0$, we simply have
\begin{equation}\label{u0est2}
u_0(X_0) \leq \left(\int_{\pom} f^2 d\hm_0\right)^{1/2} \leq 1\,.
\end{equation}
Observe also that by Lemma \ref{lem:trunc-finite} and Lemma \ref{Moser} (see \eqref{eqHarnack}), we have $h^X \in L^2(\pom, d\hm_0)$ and $h^X \ge 0$.  It follows from duality of $L^2$ norms that we have 
\[
\|h^X\|_{L^2(\pom, d\hm_0)} =\sup u_{f}(X)\,,
\]
where the supremum runs over all nonnegative $f\in \Lip(\pom)$ with
$\|f\|_{L^2(\pom, d\hm_0)}\leq 1$. 
Consequently, to prove \eqref{eqclaim}, it is enough to show that
\begin{equation}\label{Fest}
|u(X)-u_0(X)|\,\lesssim \,
 \eps \hm_0(\Delta_X)^{-1/2} + \eps + \eps \|h^X\|_{L^2(\pom, d\hm_0)}\,.
\end{equation}
Indeed, once \eqref{Fest} is established, we may combine it with the triangle inequality and \eqref{u0est-} to find
\[
u(X) \le u_0(X) + |u(X)-u_0(X)| \lesssim \hm_0(\Delta_X)^{-1/2} + \eps + \eps \|h^X\|_{L^2(\pom, d\hm_0)}\,.
\]
Taking the supremum over all such $f$, we obtain
\[
\|h^X\|_{L^2(\pom, d\hm_0)} \lesssim \hm_0(\Delta_X)^{-1/2} + \eps + \eps \|h^X\|_{L^2(\pom, d\hm_0)}\,.
\]
For $\eps$ sufficiently small, we hide the last term on the left-hand side to obtain \eqref{eqclaim}.

Now we focus on \eqref{Fest}. Since $u_0$ and $u$ have the same data on $\pom$, the difference $F = u_0 - u$ satisfies the inhomogeneous equation
\[
L F = L u_0 - L u = (L_0 + \Bb \cdot \nabla) u_0 - 0 = \Bb \cdot \nabla u_0 \quad \text{in } \Omega,
\]
with vanishing boundary trace. Since $\Bb_k\cdot\nabla u_0\in L^2_c(\Omega)$,  using \eqref{eq:green-compact-forcing} we have
\begin{multline*}
F(X):=\, u_0(X)-u(X) \,= \iint_\Omega G(X,Y) \Bb(Y)\cdot\nabla u_0(Y)\, dY
\\[4pt]
=\, \iint_{|X-Y| < \delta(Y)/4} ... \,\, dY 
\,+\,
\iint_{\Omega  \cap \{|X-Y| \geq \delta(Y)/4\}} ... \,\, dY 
\,=: \,I + II\,.
\end{multline*}

We first focus on $I$. With $X$ fixed, set $r=\delta(X)$. Observe that in term $I$, the condition $|X-Y| < \delta(Y)/4$ implies that $\delta(Y) \le \delta(X) + |X-Y| < r + \delta(Y)/4$, so $\delta(Y) < \frac{4}{3}r$. Similarly, $r \le \delta(Y) + |X-Y| < \frac{5}{4}\delta(Y)$, so $\delta(Y) > \frac{4}{5}r$. Consequently, $|X-Y| < \frac{1}{4}\delta(Y) < \frac{1}{3}r$.
Thus, using \eqref{eqepsmall1} which gives $|\Bb(Y)| \le \eps/\delta(Y) \approx \eps/r$ and Lemma \ref{lemma2.green}, we have
\begin{multline*}
|I| \, \lesssim \,\eps \,r^{-1} \iint_{|X-Y| < r/3} |X-Y|^{1-n}\,|\nabla u_0(Y)|\, dY
\\[4pt]
\,\lesssim \, \eps
\sum_{k= 1}^{\infty} 2^{-k}\iint_{2^{-k-1} r\,\leq|X-Y| < 2^{-k} r} (2^{-k} r)^{-n}\,|\nabla u_0(Y)|\, dY
\,=:\, \eps \sum_{k= 1}^{\infty} \,2^{-k} I_k\,.
\end{multline*} 
We now verify the bound for $I_k$. Let $r_k := 2^{-k}r$ and $B_k := B(X, r_k)$. Since $r_k \le r/2$, we have $\tfrac{3}{2}B_k \subset B(X, 3r/4)$ and $\dist(\tfrac{3}{2}B_k, \pom) \ge r/4 > 0$, so $L_0 u_0 = 0$ in $\tfrac{3}{2}B_k$. Covering $B_k$ by a uniformly bounded number of balls of radius $r_k/8$ whose concentric triples lie in $\tfrac{3}{2}B_k$, and applying Cauchy--Schwarz, Lemma \ref{Caccinterior}, and Lemma \ref{Moser} (see \eqref{eqHarnack}, noting $X \in B_k$) to $u_0$, we obtain
\begin{align*}
\iint_{B_k} |\nabla u_0| \, dY \,&\leq\, |B_k|^{1/2} \left( \iint_{B_k} |\nabla u_0|^2 \, dY \right)^{1/2}
\\[4pt]
&\lesssim\, r_k^{\frac{n+1}{2}} \left( r_k^{-2} \iint_{\frac32 B_k} |u_0|^2 \, dY \right)^{1/2}
\\[4pt]
&\lesssim\, r_k^{\frac{n-1}{2}} \left( |\frac32 B_k| \, |u_0(X)|^2 \right)^{1/2}
\approx\, r_k^{\frac{n-1}{2}} \cdot r_k^{\frac{n+1}{2}} \, u_0(X) \,=\, r_k^n \, u_0(X)\,.
\end{align*}
Substituting this back into $I_k$, we find
\[
I_k = r_k^{-n} \iint_{2^{-k-1} r\,\leq|X-Y| < 2^{-k} r} |\nabla u_0| \, dY \le r_k^{-n} \iint_{B_k} |\nabla u_0| \, dY \lesssim u_0(X)\,.
\]
Summing the geometric series $\sum 2^{-k}$, we conclude that
\[
|I| \lesssim\, \eps \,u_0(X)\,.
\]
We consider now term $II$. For notational convenience, let $\Omega^X$ denote the domain of integration in term $II$, i.e.,
$$
\Omega^X:= \{Y\in\Omega: |X-Y| \geq \delta(Y)/4\}\,,
$$
and set
$$
\Omega_0:= \{Y\in\Omega: |X_0-Y| \geq \delta(X_0)/4\}\,,\quad
\Omega^{X,X_0}:= \Omega^X\cap \Omega_0\,.
$$
We then make the further splitting
\[
II\,=\, \iint_{\Omega^{X,X_0} } \dots \,\, dY
\,+\, \iint_{\Omega^X \cap \{|X_0-Y| < \delta(X_0)/4\}} \dots \,\, dY\,=:\, II_1 + II_2\,.
\]
Observe that in the region defining $II_2$, since $|Y-X_0| < \delta(X_0)/4$, the triangle inequality implies $\delta(Y) \approx \delta(X_0)$. Furthermore, for $Y \in \Omega^X$, we have $|X-Y| \ge \delta(Y)/4 \approx \delta(X_0)/4$. By \eqref{eqn:right-CFMS} in Lemma \ref{CFMS-estimates} and the bound $\hm^X(\Delta_Y)\le 1$, we obtain $G(X,Y)\lesssim\delta(Y)^{1-n}\approx\delta(X_0)^{1-n}$.
Combining this bound with \eqref{eqepsmall1} and $\delta(Y) \approx \delta(X_0)$, which give $|\Bb(Y)| \le \eps/\delta(Y) \approx \eps/\delta(X_0)$, we obtain
\begin{align*}
|II_2| &\, \lesssim\, \eps \delta(X_0)^{-1} \delta(X_0)^{1-n} \iint_{|X_0-Y| < \delta(X_0)/4}|\nabla u_0(Y)|\, dY\,
\\
&=\, \eps \delta(X_0)^{-n} \iint_{B(X_0, \delta(X_0)/4)}|\nabla u_0(Y)|\, dY\,.
\end{align*}
Using Cauchy-Schwarz,  Lemma~\ref{Caccinterior} on the ball $B_0 := B(X_0, \delta(X_0)/4)$, and finally Harnack's inequality, we get
\begin{align*}
\iint_{B_0} |\nabla u_0| \, dY \,&\leq\, |B_0|^{1/2} \left( \iint_{B_0} |\nabla u_0|^2 \, dY \right)^{1/2}
\\[4pt]
&\lesssim\, \delta(X_0)^{\frac{n+1}{2}} \left( \delta(X_0)^{-2} \iint_{2B_0} |u_0|^2 \, dY \right)^{1/2}
\\[4pt]
&\lesssim\, \delta(X_0)^{\frac{n-1}{2}} \left( |2B_0| \, |u_0(X_0)|^2 \right)^{1/2}
\,\approx\, \delta(X_0)^n \, u_0(X_0)\,.
\end{align*}
Substituting this back into the estimate for $II_2$ and using \eqref{u0est2}, we obtain
\[
|II_2| \,\lesssim\, \eps \delta(X_0)^{-n} \cdot \delta(X_0)^n u_0(X_0) \,=\, \eps u_0(X_0) \,\lesssim\, \eps\,.
\]

We consider now term $II_1$.  In this region, by definition,  we have both $|X-Y| \ge \delta(Y)/4$ and $|X_0-Y| \ge \delta(X_0)/4$. Therefore, we can apply Lemma \ref{CFMS-estimates} to compare $G(X,Y)$ with $G_0(X_0,Y)$ to get
\begin{align}
\label{GG0H}
G(X,Y) \lesssim \frac{\hm^X(\Delta_Y)}{\hm_0(\Delta_Y)} G_0(X_0,Y)\,,
\end{align}
where $\Delta_Y = B(Y, 10\delta(Y)) \cap \pom$.
Let us verify \eqref{GG0H}. 

Consider first
$|X_0-Y|\ge 200\delta(Y)$.  In this case, using $|X-Y|\ge\delta(Y)/4$ on
$\Omega^X$,  \eqref{eqn:right-CFMS} for $G$ and \eqref{eqn:left-CFMS} for $G_0$, with pole
$X_0$ give
\[
G(X,Y)\,\lesssim\,\delta(Y)^{1-n}\hm^X(\Delta_Y)
\,\lesssim\,\frac{\hm^X(\Delta_Y)}{\hm_0(\Delta_Y)}\,G_0(X_0,Y)
\,=:\,H^X(Y)\,G_0(X_0,Y)\,.
\]
In the remaining subregion, $|X_0-Y|<200\delta(Y)$, we observe that
$\delta(X_0)\le\delta(Y)+|X_0-Y|\le(1+200)\delta(Y)$ and also
$|X_0-Y|\ge\delta(X_0)/4$. Hence
$\delta(Y)\approx\delta(X_0)\approx r_0$ and $|X_0-Y|\approx r_0$. In this
case, $G_0(X_0,Y)\gtrsim r_0^{1-n}$, by the lower bound in \eqref{eq2.green}
extended to $|X_0-Y|\approx r_0$ using Harnack inequality in
$\Omega\setminus\{X_0\}$ along with $\hm_0(\Delta_Y)\le1$. Consequently
$\delta(Y)^{1-n}\lesssim G_0(X_0,Y)/\hm_0(\Delta_Y)$, and combining
with \eqref{eqn:right-CFMS} for $G$ as before, \eqref{GG0H} holds.
Let $H^X(Y):= \frac{\hm^X(\Delta_Y)}{\hm_0(\Delta_Y)}$. Substituting \eqref{GG0H} into $II_1$, it follows that
\begin{align*}
| II_1|&\,\lesssim \,
\iint_{\Omega^{X,X_0} }
H^X(Y)\,|\Bb(Y)| \,|\nabla u_0(Y)|\, G_0(X_0,Y)\,dY
\\
&\leq\, \left(
\iint_{\Omega}
H^X(Y)^2\,|\Bb(Y)|^2 \, G_0(X_0,Y)\,dY\right)^{1/2} \left(
\iint_{\Omega_0}
|\nabla u_0(Y)|^2\, G_0(X_0,Y)\,dY\right)^{1/2}
\\&=:\, {\tt A} \cdot {\tt B}\,.
\end{align*}

We first estimate term ${\tt A}$. Recall the definition of the non-tangential maximal function $N_*$ that for $z \in \pom$, $N_* H^X(z) = \sup_{Y \in \Gamma(z)} H^X(Y)$. By definition of $H^X(Y)$, we have
\[
H^X(Y) = \frac{1}{\hm_0(\Delta_Y)} \int_{\Delta_Y} h^X \, d\hm_0 \approx \fint_{\Delta_Y} h^X \, d\hm_0\,.
\]
Consequently, by the doubling property of $\hm_0$, the non-tangential maximal function of $H^X$ satisfies
\[
N_*H^X(z)\lesssim\mathcal M_{\hm_0}h^X(z).
\]
Now consider the measure $d\mu(Y) := |\Bb(Y)|^2 G_0(X_0,Y) dY$. By the smallness hypothesis \eqref{eqepsmall2} (applied with respect to $\hm_0$), $\mu$ is a Carleson measure with respect to $\hm_0$ with norm at most $\eps^2$. We can now apply the Carleson Embedding Theorem. Since $\hm_0$ is a doubling measure, it follows that
\[
{\tt A}^2=\iint_\Omega(H^X)^2\,d\mu
\lesssim\eps^2\int_{\pom}(N_*H^X)^2\,d\hm_0 .
\]
Using this maximal function estimate and the $L^2$-boundedness of $\mathcal{M}_{\hm_0}$, we have
\[
{\tt A} \lesssim \eps \|\mathcal{M}_{\hm_0} h^X\|_{L^2(\pom, d\hm_0)} \lesssim \eps \|h^X\|_{L^2(\pom, d\hm_0)}\,.
\]

To estimate ${\tt B}$, we may assume $f \not\equiv 0$ (otherwise ${\tt B} = 0$). Recalling that $u_{0,f^2}(Z) = \int_{\pom} f^2 \, d\hm_0^Z$ is the solution of $L_0 w = 0$ in $\Omega$ with boundary data $f^2$, we normalize $f$ by $\|f\|_{L^\infty(\pom)}$ and apply \eqref{app:quadratic-energy} to $L_0$. By homogeneity, this gives
\[
\iint_\Omega G_0(X_0, Y)\, |\nabla u_0(Y)|^2 \, dY \lesssim u_{0,f^2}(X_0) - u_0(X_0)^2 \leq u_{0,f^2}(X_0) = \int_{\pom} f^2 \, d\hm_0.
\]
Hence ${\tt B} \lesssim \|f\|_{L^2(\pom, d\hm_0)} \leq 1$. Combining our bounds for ${\tt A}$ and ${\tt B}$, we obtain $|II_1| \lesssim \eps \|h^X\|_{L^2(\pom, d\hm_0)}$. Summing the estimates for $I$, $II_1$, and $II_2$, we get
\[
|u(X) - u_0(X)| \lesssim \eps\, \hm_0(\Delta_X)^{-1/2} + \eps + \eps \|h^X\|_{L^2(\pom, d\hm_0)}.
\]
This proves \eqref{Fest}. For $\eps$ sufficiently small, we hide the last term on the left-hand side to obtain \eqref{eqclaim}.

We now pass from $L_k$ to $L$. Fix $X \in \Omega$. By \eqref{eqclaim} and weak compactness in $L^2(\pom, d\hm_0)$, there is a subsequence along which
\[
h_k^X \rightharpoonup h^X \qquad \text{weakly in } L^2(\pom, d\hm_0).
\]
For every $\vp \in C(\pom)$, it follows from Lemma \ref{hmklimit} that
\[
\int_{\pom} \vp\, h_k^X \, d\hm_0 = \int_{\pom} \vp \, d\hm_k^X \longrightarrow \int_{\pom} \vp \, d\hm^X.
\]
On the other hand, weak $L^2$ convergence sends the left-hand side to $\int_{\pom} \vp\, h^X \, d\hm_0$. Therefore, $d\hm^X = h^X \, d\hm_0$. By weak lower semicontinuity of the $L^2$ norm, we obtain
\[
\|h^X\|_{L^2(\pom, d\hm_0)} \leq \liminf_{k \to \infty} \|h_k^X\|_{L^2(\pom, d\hm_0)} \lesssim \hm_0(\Delta_X)^{-1/2} + \eps.
\]
We repeat the argument after \eqref{eqclaim} together with Lemma \ref{Bourgainhm} to transfer the uniform ampleness property to $\hm$. Moreover, fix any ball $B = B(x, r)$ centered at $x \in \pom$ with $0 < r < \diam(\pom)$ and any pole $Z \in \Omega \setminus 4B$. Fix $0 < s < r$. Then $Z \in \Omega \setminus 4B(x, s)$, so Lemma \ref{lemmadouble} gives a uniform constant $C$ such that
\[
\hm_k^Z(B(x, 2s) \cap \pom) \leq C\,\hm_k^Z(B(x, s) \cap \pom) \leq C\,\hm_k^Z(\overline{B(x, s)} \cap \pom)
\]
for every $k$. By Lemma \ref{hmklimit}, the measures $\hm_k^Z$ converge weakly to $\hm^Z$. Weak convergence gives lower semicontinuity on $B(x, 2s) \cap \pom$ and upper semicontinuity on $\overline{B(x, s)} \cap \pom$. Since $\overline{B(x, s)} \subset B(x, r)$, we obtain
\begin{align*}
\hm^Z(B(x, 2s) \cap \pom)
&\leq \liminf_{k \to \infty} \hm_k^Z(B(x, 2s) \cap \pom) \\
&\leq C \limsup_{k \to \infty} \hm_k^Z(\overline{B(x, s)} \cap \pom) \\
&\leq C\,\hm^Z(\overline{B(x, s)} \cap \pom) \\ 
\leq C\,\hm^Z(B(x, r) \cap \pom).
\end{align*}
As $s \uparrow r$, the open sets $B(x, 2s) \cap \pom$ increase to $2B \cap \pom$.  It then follows that 
\[
\hm^Z(2B \cap \pom) \leq C\,\hm^Z(B \cap \pom)\, . 
\]
By Lemmas \ref{BLlemma2} and \ref{BLlemma} and Remark \ref{rem:weakAinfty_doubling}, we conclude that $\hm \in A_\infty(\pom, d\hm_0)$. This finishes the proof of Theorem \ref{Tauxsmall}.
\end{proof}

\section{Two key lemmas}\label{section2key}
In this section, following \cite{H25}, we establish two results that are central to the proof of Theorem \ref{Tmain}. The first is a stopping-time lemma which plays a crucial role in Section \ref{Sgeneral} and will enable us to use the extrapolation of Carleson measures. This bootstrapping technique, originally developed by Lewis \cite{LM} to lift the Carleson measure constant, is based on the corona construction of Carleson \cite{Car} and Carleson and Garnett \cite{CG}, and has been adapted to different settings in \cite{HL}, \cite{AHLT}, \cite{AHMTT}, \cite{HM-TAMS}, and \cite{HM-I}.

We require some additional notation. Throughout this section, let $M$ be a fixed constant, which will eventually be chosen based on the allowable parameters. Given $M\geq 2$ and a dyadic cube $Q\in\dd(\pom)$, we define the collection of neighbours
\[
\dd^M(Q):= \left\{Q'\in\dd(\pom): \frac1M\leq \frac{\ell(Q')}{\ell(Q)}\leq M\, \text{ and }
\dist(Q,Q') \leq M \diam(Q)\right\}\,,
\]
and the associated $M$-fattened Whitney region
\begin{equation}\label{UQfat}
U_Q^M=\bigcup_{Q'\in \dd^M(Q)} U_{Q'}\,.
\end{equation}
These fattened regions satisfy the bounded overlap property
\[
\sum_{Q\in\dd(\pom)} 1_{U_Q^M}(Y) \lesssim_M 1\,, \qquad \text{for all } Y\in \Omega\,.
\]
Recall that $\dd_Q$ denotes the set of dyadic sub-cubes $\{Q'\in\dd(\pom): Q'\subset Q\}$. For $x\in\pom$, we define the ``dyadic cone with aperture $M$, truncated at height $\ell(Q)$" by
\begin{equation}\label{dyadiccone}
\Upsilon^M_{Q}(x):= \bigcup_{Q'\in\dd_Q:\, x\in Q'} U_{Q'}^M\,.
\end{equation}

We further define the ``truncated dyadic-conical square function" acting on a function ${\bf F}$ by
\begin{equation}\label{dy-conesqfunction}
\mathcal{A}^M_{Q}({\bf F})^2(x)\,:=\,
\sum_{Q'\in\dd_Q}1_{Q'}(x)\iint_{U_{Q'}^M} |{\bf F}(Y)|^2 \delta(Y)^{1-n}\,dY \,,
\end{equation}
along with its ``shortened" version
\begin{equation}\label{dy-conesqfunctionshort}
\mathcal{A}^{M,short}_{Q}({\bf F})^2(x)\,:=\,
\sum_{Q'\in\dd_Q\setminus \{Q\}}1_{Q'}(x)\iint_{U_{Q'}^M} |{\bf F}(Y)|^2 \delta(Y)^{1-n}\,dY \,.
\end{equation}
For comparison, we also define
\begin{equation}\label{dy-conesqfunction2}
\mathfrak{A}_Q^M({\bf F})^2(x)\,:=\, \iint_{\Upsilon^M_{Q}(x)} |{\bf F}(Y)|^2 \delta(Y)^{1-n}\,dY\,.
\end{equation}
These two versions are comparable:
\begin{equation}\label{compare_sqfunctions}
\mathcal{A}^M_{Q}({\bf F})(x) \approx_M \mathfrak{A}_Q^M({\bf F})(x) \,,\qquad x\in \pom\,,
\end{equation}
where the implicit constants depend only on $M$ and the allowable parameters. Note that the inequality $\mathfrak{A}_Q^M({\bf F})(x)\leq \mathcal{A}^M_{Q}({\bf F})(x)$ is immediate from the definitions, while the reverse inequality follows from the bounded overlap property of the Whitney regions $U_{Q'}^M$, which guarantees that any point $Y\in \Omega$ is counted at most a bounded number of times in the sum defining $\mathcal{A}^M_{Q}({\bf F})$.

Given a tree $\sbf$ with maximal element $Q(\sbf)=Q$, we also define the dyadic square function restricted to the tree by
\begin{equation}\label{dy-treesqfunction}
\mathcal{A}^M_{\sbf}({\bf F})^2(x)\,:=\,
\sum_{Q'\in\sbf}1_{Q'}(x)\iint_{U_{Q'}^M} |{\bf F}(Y)|^2 \delta(Y)^{1-n}\,dY \,.
\end{equation}

Let $x_Q$ denote the ``center" of $Q$ as in \eqref{cube-ball}, and set $B^M_Q:= B(x_Q, CM\diam(Q))$, with $C$ large enough that $\cup_{Q'\in\dd_Q} U_{Q'}^M \subset B_Q^M$.
Then, in the special case that ${\bf F} =\Bb_*$, we have
\begin{align}\label{eqAMCM}
\fint_Q \mathcal{A}^M_{Q}(\Bb_*)^2 d\ttm \,&=\,
\frac{1}{\ttm(Q)} \int_Q \sum_{Q'\in\dd_Q}1_{Q'}(x)\iint_{U_{Q'}^M} |\Bb_*(Y)|^2 \delta(Y)^{1-n}\,dY \, d\ttm(x) \nonumber
\\
 &=\, \frac{1}{\ttm(Q)} \sum_{Q'\in\dd_Q} \ttm(Q') \iint_{U_{Q'}^M} |\Bb_*(Y)|^2 \delta(Y)^{1-n}\,dY \nonumber
\\ 
\quad &\approx_M\,\frac{1}{\ttm(Q)} \sum_{Q'\in\dd_Q} \iint_{U_{Q'}^M} |\Bb_*(Y)|^2 \delta(Y)^{1-n} \ttm(\Delta_Y) \,dY \nonumber
\\
\quad &\lesssim_M\,\frac{1}{\ttm(Q)} \iint_{B_Q^M\cap\Omega} |\Bb_*(Y)|^2 \delta(Y)^{1-n} \ttm(\Delta_Y) \,dY \nonumber
\\
 \quad &\leq \, \frac{1}{\ttm(Q)} \left[ M_1 \cdot \ttm(B_Q^M \cap \pom) \right] \nonumber
\\  \quad &\leq \, C M_1 =: M_2 \,,
\end{align}
uniformly for every $Q\in\dd(\pom)$, where $M_1$ is the constant in \eqref{driftmax}, and the implicit constants depend on $M$ and the doubling constant of $\ttm$. Here we have used Fubini in the second line, the fact that for $Y\in U_{Q'}^M$ we have $\ttm(Q')\approx\ttm(\Delta_Y)$ on the third line, sum over $U_{Q'}^M \subset B_Q^M$ and apply \eqref{driftmax} on the fifth line, doubling of $\ttm$ on the last line.

By adjusting \cite[Lemma 5.9]{H25} to our setting, we next state the stopping time lemma.

\begin{lemma}\label{lemmastoptime} Fix $M\geq 2$.
Let $Q\in \dd(\pom)$, and consider constants $a\geq 0,\, b>0$. Suppose that
\begin{equation} \label{aplusb}
\fint_{Q} \mathcal{A}^M_{Q}(\Bb_*)^2 \,d\ttm \,\leq\, (a+b)\,.
\end{equation}
Then either
\begin{equation} \label{sq-functionshortbound}
\fint_{Q} \mathcal{A}^{M,short}_{Q}(\Bb_*)^2 \,d\ttm \,\leq\, a\,,
\end{equation}
or, there is a tree $\sbf$ with maximal cube $Q(\sbf)=Q$
such that
\begin{equation} \label{sq-functionsmall}
\mathcal{A}^M_{\sbf}(\Bb_*)^2(x)
\leq 2b,\qquad \ttm\text{ \em - a.e. } \, x\in Q\,,
\end{equation}
and
\begin{equation}
\label{Corona-bad-cubes}
\sum_{Q_j \in \F_{bad}} \ttm(Q_j)
\,\leq\, \frac{a+b}{a+2b}\, \ttm(Q)\,,
\end{equation}
where
\[
\F_{bad}:=
\{Q_j\in\F:\,\fint_{Q_j}\mathcal{A}^{M,short}_{Q_j}(\Bb_*)^2d\ttm>\,a\}, 
\]
and
$\F=\{Q_j\}_j$ denotes the collection of sub-cubes of $Q=Q(\sbf)$ that are maximal with respect to the property that $Q_j\notin\sbf$.
\end{lemma}

\begin{proof}
For convenience of notation, we set
\[
\mathcal{H}_Q^M := \mathcal{A}^M_{Q}(\Bb_*)^2 \,,\qquad \mathcal{H}_Q^{M,short} := \mathcal{A}^{M,short}_{Q}(\Bb_*)^2\,,
\]
and similarly with $Q$ replaced by any other cube $Q'\in\dd_Q$.
We also set
\[
\xi_{Q'}:= \iint_{U_{Q'}^M} |\Bb_*(Y)|^2 \delta(Y)^{1-n}\,dY\,, \quad Q'\in\dd_Q\,,
\]
so that, for any $x \in Q$, we have the expansion
\[
\mathcal{H}_Q^M (x)\,=\, \sum_{Q'\in\dd_Q}1_{Q'}(x) \,\xi_{Q'}\,.
\]
Note in particular that
\begin{equation}\label{HQMsplit}
\mathcal{H}_Q^M(x) = \mathcal{H}_Q^{M,short}(x) + \xi_Q\,,\qquad \forall \, x\in Q\,.
\end{equation}
For any sub-cube $Q''\subset Q$, we also define the partial sum from $Q''$ up to $Q$:
\[
\mathcal{H}_{Q'',Q}^M(x):=  \sum_{Q': Q''\subset Q'\subset Q}1_{Q'}(x) \,\xi_{Q'}\,.
\]
Observe that for any $x \in Q''$, $1_{Q'}(x)=1$ for all $Q'$ in the sum, so $\mathcal{H}_{Q'',Q}^M(x)$ is constant on $Q''$. In particular, $\mathcal{H}_{Q,Q}^M(x)=\xi_Q$ for all $x\in Q$.

We consider two cases.

\noindent{\bf Case 1}:  $\xi_Q\geq b$.
In this case, integrating \eqref{HQMsplit} and using hypothesis \eqref{aplusb} implies that
\[
\fint_Q \mathcal{H}_Q^{M,short} d\ttm = \fint_Q \mathcal{H}_Q^M d\ttm - \xi_Q \leq (a+b) - b = a\,,
\]
i.e., \eqref{sq-functionshortbound} holds. The lemma is satisfied in this case.

\noindent{\bf Case 2}:  $\xi_Q< b$.
In this case, we subdivide dyadically to select a family $\F:=\{Q_j\}_j\subset \dd_Q$ of cubes that are maximal with respect to the property that
\begin{equation}\label{stoppingbound}
 \sum_{Q': Q_j\subset Q'\subset Q} \,\xi_{Q'}\,=\,\fint_{Q_j} \mathcal{H}_{Q_j,Q}^M \,d\ttm > 2b\,.
\end{equation}
Set $\sbf:=\{Q'\in\dd_Q: Q' \text{ is not contained in any } Q_j\in\F\}$ to be the ``good" tree.

If $x\in Q\setminus \cup_{\F}Q_j$, then for any dyadic cube $Q''$ such that $x \in Q'' \subseteq Q$, $Q''$ is not in $\F$ nor contained in any cube in $\F$ (by maximality). Thus, the stopping condition \eqref{stoppingbound} has not been met for $Q''$. Therefore,
\begin{equation}\label{prestoppingbound}
\fint_{Q''} \mathcal{H}_{Q'',Q}^M \,d\ttm \leq 2b\,.
\end{equation}
Letting $Q''\downarrow x$, the sums $\mathcal{H}_{Q'',Q}^M(x)$ increase monotonically to $\mathcal{A}^M_{\sbf}(\Bb_*)^2(x)$ and it follows that
\[
\mathcal{A}^M_{\sbf}(\Bb_*)^2(x) = \lim_{Q'' \downarrow x} \mathcal{H}_{Q'',Q}^M(x) \leq 2b \qquad \text{for {\em every} } x \in Q \setminus \cup_{\F}Q_j \,.
\]
On the other hand, suppose $x\in Q_j$ for some $Q_j\in\F$. By definition \eqref{dy-treesqfunction}, the square function restricted to $\sbf$ sums only over ancestors of $Q_j$ which yields
\begin{equation}\label{ASMidentity}
\mathcal{A}^M_{\sbf}(\Bb_*)^2(x) = \sum_{Q'\in\sbf} 1_{Q'}(x) \xi_{Q'} = \sum_{Q': Q^*_j\subset Q'\subset Q} \,\xi_{Q'} = \mathcal{H}_{Q^*_j,Q}^M(x)\,,
\end{equation}
where $Q_j^*$ denotes the dyadic parent of $Q_j$. By the maximality of $Q_j$ in $\F$, the parent $Q_j^*$ does not satisfy \eqref{stoppingbound}. Since $\mathcal{H}_{Q^*_j,Q}^M$ is constant on $Q_j^*$, we have
\[
\mathcal{A}^M_{\sbf}(\Bb_*)^2(x) = \fint_{Q_j^*} \mathcal{H}_{Q^*_j,Q}^M\,d\ttm \leq 2b\,.
\]
Combining these estimates, we obtain \eqref{sq-functionsmall} for every $x \in Q$.

It remains to verify \eqref{Corona-bad-cubes}. For each bad cube $Q_j\in\F_{bad}$, we have by definition that $\fint_{Q_j} \mathcal{A}^{M,short}_{Q_j}(\Bb_*)^2 d\ttm > a$. Combining this with the stopping time condition \eqref{stoppingbound} we get
\begin{align*}
(a+2b) \ttm(Q_j) &< \int_{Q_j} \mathcal{A}^{M,short}_{Q_j}(\Bb_*)^2 \,d\ttm \,+\, \int_{Q_j} \mathcal{H}_{Q_j,Q}^M \, d\ttm
\\[4pt]
&= \int_{Q_j}\Big(\sum_{Q'\in\dd_{Q_j}\setminus \{Q_j\}}1_{Q'}(y) \,\xi_{Q'}\,+\, \sum_{Q': Q_j\subset Q'\subset Q}1_{Q'}(y) \,\xi_{Q'}\Big) d\ttm(y)
\\[4pt]
&=\,\int_{Q_j} \mathcal{H}_Q^M(y)\,d\ttm(y) \,=\,\int_{Q_j} \mathcal{A}^M_{Q}(\Bb_*)^2\,d\ttm\,.
\end{align*}
Summing this inequality over all disjoint cubes $Q_j\in\F_{bad}$ gives us
\[
(a+2b)\sum_{Q_j \in \F_{bad}}\ttm(Q_j) \leq \sum_{Q_j \in \F_{bad}} \int_{Q_j} \mathcal{A}^M_{Q}(\Bb_*)^2\,d\ttm
\leq \int_{Q} \mathcal{A}^M_{Q}(\Bb_*)^2\,d\ttm\leq (a+b)\ttm(Q)\,,
\]
where the last inequality follows from the hypothesis \eqref{aplusb}. Dividing by $(a+2b)$ yields \eqref{Corona-bad-cubes}.
\end{proof}

The next lemma provides control of a square function in a sawtooth region, in terms of a dyadic
square function in the original domain. If $\Omega_{\sbf}$ denotes the sawtooth domain, set
\begin{equation}\label{eqsawtoothconedef}
\Gamma_\star(z) := \{Y\in\Omega_\sbf: |z-Y|< 10\delta_\star(Y)\}\,,\quad z\in\pom_{\sbf}\,,
\end{equation}
where $\delta_\star(Y):= \dist(Y,\pom_{\sbf})$,
and define the corresponding conical square function
\begin{equation}\label{Astardef}
\mathcal{A}_\star(\Bb)^2 (z) := \iint_{\Gamma_\star(z)}|\Bb(Y)|^2\, \delta_\star(Y)^{1-n}\, dY\,.
\end{equation}

Let $M$ denote the parameter in the definition of the dyadic conical square function, as above.

\begin{lemma}\label{lemmaAstarbound}
There is a choice of $M$ large enough, depending only on the
allowable parameters, such that for every $Q_0\in\dd(\pom)$,
and for any tree $\sbf$ with top cube $Q(\sbf)=Q_0$, we have
\begin{equation}\label{squaretosquare}
\|\mathcal A_\star(\Bb)\|_{L^\infty(\pom_\sbf,\hm_{0,\star})}\lesssim
\|\mathcal{A}_{\sbf}^M(\Bb)\|_{L^\infty(Q_0, \ttm)}\,+\esssup_{Y\in\Omega_{\sbf}} \delta(Y)|\Bb(Y)|\,,
\end{equation}
where the implicit constant also depends only on the
allowable parameters, $\hm_{0,\star}$ is the elliptic measure for $L_0$ in $\Omega_{\sbf}$ with any fixed pole in $\Omega_{\sbf}$, and
$\Omega_{\sbf}=\interior\left(\cup_{Q\in \sbf} \,U_Q\right)$
is the usual ``sawtooth domain" associated to $\sbf$.
\end{lemma}

\begin{proof}
We note that since $\Omega_{\sbf}\subset\Omega$, we have the trivial inequality
\[
\delta_\star(Y) \leq \delta(Y)\,,
\]
which we shall use repeatedly without further explanation. We further note that by the properties of sawtooth domains (see \cite[Lemma 2.37]{AHMT_1} and \cite[Proposition 2.12]{AHMT_2}),
\[
\delta(Y) \leq N \ell(Q_0)\,,\qquad \forall \, Y\in \Omega_{\sbf}\,,
\]
for some uniform constant $N$.

Suppose first that $z\in \pom\cap\pom_{\sbf}$.
Let $\F:=\{Q_j\}_j$ denote the collection of sub-cubes of $Q_0$ that are maximal with respect to the property that $Q_j\notin\sbf$. By \eqref{eq5.0} the portion of the inherited boundary outside $Q_0\setminus\bigcup_jQ_j$ lies in $\partial Q_0\cup\bigcup_j\partial Q_j$. Fix a corkscrew point $Y_0 \in \Omega$ with $\delta(Y_0) \approx \diam(\Omega)$. By Lemma \ref{lemmadouble}, Lemma \ref{Bourgainhm}, and Lemma \ref{Moser} (see \eqref{eqHarnack}), the elliptic measure $\hm_0^{Y_0}$ for $L_0$ in $\Omega$ is globally doubling on $\pom$. Hence $\hm_0^{Y_0}(\partial Q_0 \cup \bigcup_j \partial Q_j) = 0$ by Lemma \ref{prop5.0a} and countable subadditivity, and therefore $\hm_0^X(\partial Q_0 \cup \bigcup_j \partial Q_j) = 0$ for every pole $X \in \Omega$ by Lemma \ref{Moser} (see \eqref{eqHarnack}). On the common boundary, the maximum principle gives $\hm_{0,\star}\le\hm_0$ at the same pole. Thus we may assume that $z\in Q_0\setminus\bigcup_jQ_j$. 

Let $Y\in\Gamma_\star(z)$. Then by definition,
\begin{equation}\label{deltacompare}
\delta(Y)\leq |z-Y|<10\delta_\star(Y) \leq 10\delta(Y)
\end{equation}
where in the first inequality we have used that $z\in\pom$.
We can choose a dyadic cube $Q\subset Q_0$ such that $z\in Q$ and
\[
\delta(Y)\leq N \ell(Q)< 2\delta(Y)\,.
\]
For $M$ chosen large enough depending on $N$ and the $1$-sided NTA constants, this implies $Y\in U_{Q}^M$.
Since $z\in Q_0\setminus (\cup_{\F} Q_j)$, any such cube $Q$ containing $z$ must belong to the tree $\sbf$ as otherwise $z$ would be inside some $Q_j \in \F$.
Therefore, we have
\[
\Gamma_\star(z)\subset \Upsilon^M_{\sbf}(z) := \bigcup_{Q \in \sbf, z \in Q} U_Q^M \,.
\]
Moreover, by \eqref{deltacompare}, $\delta_\star(Y) \approx \delta(Y)$. Hence, replacing $\delta_\star$ with $\delta$ in the integral, we obtain
\[
\mathcal{A}_\star(\Bb)(z) \,\lesssim \, \mathfrak{A}_{\sbf}^M({\Bb})(z)\,\lesssim_M\,
\mathcal{A}_{\sbf}^M(\Bb)(z)\,.
\]
as desired.

Let $Q_0 = Q^{(0)} \supset Q^{(1)} \supset \cdots$ be the nested sequence of cubes in $\sbf$ containing $z$. For any integer $l \geq 0$ and every $x \in Q^{(l)}$, we have
\[
\sum_{k=0}^l \iint_{U_{Q^{(k)}}^M} |\Bb(Y)|^2\, \delta(Y)^{1-n}\, dY
\,\leq\, \mathcal{A}_{\sbf}^M(\Bb)^2(x)\,.
\]
Using $\ttm(Q^{(l)}) > 0$ and the fact that the left-hand side does not depend on $x$, it follows that
\[
\sum_{k=0}^l \iint_{U_{Q^{(k)}}^M} |\Bb(Y)|^2\, \delta(Y)^{1-n}\, dY
\,\leq\, \|\mathcal{A}_{\sbf}^M(\Bb)\|_{L^\infty(Q_0, \ttm)}^2\,.
\]
As $l \to \infty$, we obtain $\mathcal{A}_{\sbf}^M(\Bb)(z) \leq \|\mathcal{A}_{\sbf}^M(\Bb)\|_{L^\infty(Q_0, \ttm)}$. Hence $\mathcal{A}_\star(\Bb)(z) \lesssim_M \|\mathcal{A}_{\sbf}^M(\Bb)\|_{L^\infty(Q_0, \ttm)}$.

Next, suppose that $z\in \pom_{\sbf}\setminus \pom$. Then
$z\in \pom_{\sbf}\cap\Omega$, so $\delta(z) >0$. Fix $Z_1\in\Omega_{\sbf}$ such that
$|Z_1-z|<\delta(z)/2000$. Then by definition of $\Omega_{\sbf}$,
$Z_1\in U_{Q_1}$ for some $Q_1\in\sbf$, hence
\begin{equation}\label{zQ1compare}
\ell(Q_1)\approx\delta(Z_1)\approx \delta(z)\approx \dist(z,Q_1)\,.
\end{equation}

Let $Y\in\Gamma_\star(z)$. We consider three cases. 

\noindent{\bf Case 1}: $|z-Y|<\delta(z)/2$. Then $\delta(Y)\approx \delta(z)\approx
\ell(Q_1)$, by \eqref{zQ1compare}.

\noindent{\bf Case 2}:
$|z-Y|\geq \delta(z)/2$, and $\delta(Y) \leq 4\delta(z)$. By definition of $\Gamma_\star(z)$, this means that
\[
\frac18\delta(Y)\leq \frac12\delta(z) \leq |z-Y| <10\delta_\star(Y) \leq 10\delta(Y)\,.
\]
Thus, $\delta(Y) \approx\delta_\star(Y)$, and
$|z-Y|\approx \delta(z)\approx \delta(Y)$,
hence $Y\in U_{Q_1}^M$ for $M$ large enough.

\noindent{\bf Case 3}:
$|z-Y|\geq \delta(z)/2$, and $\delta(Y) > 4\delta(z)$.
In this case, $\delta(Y) <\frac43|z-Y|$, and therefore
\[
 \delta(Y) \lesssim |z-Y| < 10\delta_\star(Y) \leq 10\delta(Y)\,,
\]
since $Y\in\Gamma_\star(z)$. In particular, $\delta(Y) \approx\delta_\star(Y)$.
Choose the first ancestor $Q$ of $Q_1$, possibly $Q_1$ itself, such that $\delta(Y)\leq N\ell(Q)$. Since $\delta(Y) \leq N\ell(Q_0)$, such an ancestor $Q \subset Q_0$ exists, and $\ell(Q_1)\approx\delta(z)<\delta(Y)/4$ gives $\ell(Q)\approx_N\delta(Y)$ also when $Q=Q_1$. Then using \eqref{zQ1compare}, we see that
\[
\delta(Y)\leq \dist(Y,Q)\leq \dist(Y,Q_1)\leq |Y-z| + \dist(z,Q_1) + \diam(Q_1)
\lesssim_N\, \delta(Y)\,.
\]
Thus, $Y\in U_Q^M$ for $M$ chosen large enough.

We now write
\[
\Gamma_\star(z) = \Gamma_1(z) \cup \Gamma_2(z) \cup \Gamma_3(z)\,,
\]
where $\Gamma_1, \Gamma_2$ and $\Gamma_3$ are the subsets of
$\Gamma_\star$ corresponding to Cases 1, 2 and 3, respectively. This induces a corresponding splitting
\[
\mathcal{A}_\star(\Bb)^2 (z) = \sum_{i=1}^3 \mathcal{A}_i(\Bb)^2 (z)
= \sum_{i=1}^3 \iint_{\Gamma_i(z)}|\Bb(Y)|^2\, \delta_\star(Y)^{1-n}\, dY\,.
\]

Observe that for $Y\in \Gamma_2(z) \cup \Gamma_3(z)$,
we have shown that $\delta_\star(Y) \approx \delta(Y)$ and that $Y\in U_Q^M$ for some
$Q$ with $Q_1\subset Q\subset Q_0$, where $Q_1\in \sbf$. Consequently,
for any $x\in Q_1$,
\begin{align*}
\mathcal{A}_2(\Bb)^2 (z) + \mathcal{A}_3(\Bb)^2 (z) & \lesssim \sum_{Q: Q_1\subset Q\subset Q_0} \iint_{U_Q^M}|\Bb(Y)|^2\, \delta(Y)^{1-n}\, dY
\\
&\leq \, \mathcal{A}^M_{\sbf}(\Bb)^2 (x) \, \leq \,\|\mathcal{A}_{\sbf}^M(\Bb)\|^2_{L^\infty(Q_0, \ttm)}\,,
\end{align*}
as desired.

It remains to consider $\mathcal{A}_1(\Bb) (z)$.
Set $\Xi:= \esssup_{Y\in\Omega_{\sbf}} \delta(Y)|\Bb(Y)|$.
In Case 1, we have $|z-Y|<\delta(z)/2$, and $\delta(Y)\approx \delta(z)\approx
\ell(Q_1)$. Moreover,
for $Y\in \Gamma_\star(z)$, we have $|z-Y|\approx \delta_\star(Y)$.
Therefore,
\begin{align*}
\mathcal{A}_1(\Bb)^2 (z)\, &=\,\iint_{\Gamma_\star(z)\cap\{|z-Y|<\,\delta(z)/2\}}|\Bb(Y)|^2\, \delta_\star(Y)^{1-n}\, dY\\
&\lesssim \, \frac{\Xi^2}{\ell(Q_1)^2}\iint_{|z-Y|\,\lesssim \,\ell(Q_1)} |z-Y|^{1-n}\,dY \,\lesssim\,\Xi^2\,,
\end{align*}
since our ambient dimension is $n+1$. 

We conclude by summing our estimates for $\mathcal{A}_i(\Bb)(z)$, $ i = 1,2,3$.
\end{proof}

In the following remark and corollary, we shall continue to use the same notation as in Lemma \ref{lemmaAstarbound}.

\begin{remark}\label{x0fix} Fix a cube $Q_0\in\dd(\pom)$, let $\sbf$ be a tree with top cube
$Q(\sbf)=Q_0$, and consider the associated sawtooth domain $\Omega_\sbf$ and Carleson region $R_{Q_0}$ as in Proposition \ref{sawtoothprop}.
By the properties of the Whitney regions $U_Q$, and of the sawtooth and Carleson regions,
we fix a point $X_0$ in the interior of a Whitney cube of $U_{Q_0}$, so that $X_0\in\Omega_\sbf\subset R_{Q_0}$,
such that
\[
\dist(X_0,\partial U_{Q_0})\approx
\delta_\star(X_0)
\approx \dist(X_0,\partial R_{Q_0}) \approx \delta(X_0)
\approx \ell(Q_0)
\approx \diam(\Omega_\sbf)\approx \diam(R_{Q_0})\,.
\]
Thus, $X_0$ is a corkscrew point for $\Omega_\sbf$ at the
scale $r_0:= \diam (\Omega_{\sbf})\approx \ell(Q_0)$, with respect to any center
$z\in\pom_{\sbf}$. The existence of such a point follows from \cite[Proposition 3.1]{AHMT_2} (see Proposition \ref{prop:Pi-proj}). 
\end{remark}

With the point $X_0$ fixed, we let $\hm_{0,\star}:=
\hm^{X_0}_{L_0,\Omega_{\sbf}}$ and $\mathcal{G}_{0,\star} := G_{L_0,\Omega_{\sbf}} (X_0,\cdot)$
denote the elliptic measure and Green function for the operator $L_0=-\dv A\nabla$, in the domain
$\Omega_{\sbf}$, with pole at $X_0$.

With $M$ now fixed as in Lemma \ref{lemmaAstarbound}, we shall simply write
$\mathcal{A}_{\sbf}(\Bb):= \mathcal{A}_{\sbf}^M(\Bb)$.

\begin{corollary}\label{corsawtooth}
Let $Q_0$, $\sbf$, and $\Omega_{\sbf}$ be as in Lemma \ref{lemmaAstarbound},
and suppose that $\Bb$ is truncated in $\Omega$,
as in Subsection \ref{approxhm}.
Let $X_0$ be the corkscrew point fixed in Remark \ref{x0fix}, and let $\hm_{0,\star}$ and $\mathcal{G}_{0,\star}$ be the elliptic measure and Green function as described above.

Let $\beta > 0$. Suppose that
\begin{equation}\label{eqbetamall0}
\|\mathcal{A}_{\sbf}(\Bb)\|_{L^\infty(Q_0, \ttm)}\,+\esssup_{Y\in\Omega_{\sbf}} \delta(Y)|\Bb(Y)|\,\leq \,\beta\,.
\end{equation}
Then
\begin{equation}\label{eqbetamall1}
|\Bb(Y)| \leq \frac{\beta}{\delta_\star(Y)}\,,\quad \text{for almost every } Y\in\Omega_{\sbf}\,,
\end{equation}
and for every $\Delta_\star=B\cap\pom_{\sbf}$,
 with $B=B(z_0,r)$, $z_0\in\pom_{\sbf}$, $0<r<r_0$,
 \begin{equation}\label{eqbetamall2}
 \iint_{B\cap\Omega_{\sbf}} |\Bb(Y)|^2\, \mathcal{G}_{0,\star}(Y) \,dY\, \leq\, C\beta^2 \hm_{0,\star}(\Delta_\star)\,,
 \end{equation}
where $C\geq 1$ depends only on the allowable parameters.
That is  $\Bb$ is ``$\sqrt{C}\beta$-small with respect to $\hm_{0,\star}$" in the sense of Definition \ref{epsmall}, in the domain $\Omega_{\sbf}$.
\end{corollary}

\begin{proof}
Lemma \ref{lemmaAstarbound} gives
\begin{equation}\label{squaretosquare2}
\|\mathcal A_\star(\Bb)\|_{L^\infty(\pom_\sbf,\hm_{0,\star})}\lesssim
\|\mathcal{A}_{\sbf}(\Bb)\|_{L^\infty(Q_0, \ttm)}\,+\esssup_{Y\in\Omega_{\sbf}} \delta(Y)|\Bb(Y)|
\,\lesssim \beta\,,
\end{equation}
where the second inequality is simply the assumption \eqref{eqbetamall0}.

Now \eqref{eqbetamall1} follows immediately from the assumption \eqref{eqbetamall0} and the fact that $\delta_\star(Y) \leq \delta(Y)$ for all $Y\in \Omega_{\sbf}$.

To establish \eqref{eqbetamall2}, we split the integral into two parts
\begin{align*}
 \iint_{B\cap\Omega_{\sbf}} &|\Bb(Y)|^2\, \mathcal{G}_{0,\star}(Y) \,dY
 \\
& =\,
 \iint_{B\cap\Omega_{\sbf}\cap\{|X_0-Y|>\delta_\star(Y)/4\}} |\Bb(Y)|^2\, \mathcal{G}_{0,\star}(Y)\, dY +
  \iint_{B\cap\Omega_{\sbf}\cap \{|X_0-Y|\leq\delta_\star(Y)/4\}} |\Bb(Y)|^2\, \mathcal{G}_{0,\star}(Y)\, dY
  \\
&  =: I + II\,.
 \end{align*}

We first focus on $II$ and see that $\delta_\star(Y)\ge\delta_\star(X_0)-|X_0-Y|\ge\delta_\star(X_0)-\delta_\star(Y)/4$. It follows that $\delta_\star(Y)\ge\tfrac45\delta_\star(X_0)\ge c'r_0$, where $c'>0$ is the constant of Remark \ref{x0fix}, up to a small factor. Since every $Y\in B\cap\Omega_\sbf$ satisfies $\delta_\star(Y)\le|Y-z_0|<r$, the term $II$ is therefore vacuous unless $r\ge c'r_0$. In the latter case, $\hm_{0,\star}(\Delta_\star)\gtrsim1$.  Indeed $\hm_{0,\star}$ is a doubling  measure on $\pom_\sbf$, and $\diam(\pom_\sbf)\le\diam(\Omega_\sbf)=r_0\lesssim r/c'$, so a bounded number of doubling takes $\Delta_\star$ to all of $\pom_\sbf$. Moreover, we have $|X_0-Y|\le\delta_\star(Y)/4<\delta_\star(Y)/2$, so that we can use Lemma \ref{lemma2.green}, applied to $L_0$ in $\Omega_\sbf$, to get $\mathcal G_{0,\star}(Y)\lesssim|X_0-Y|^{1-n}$ and $|\Bb(Y)|\le\beta/\delta(Y)\le\beta/\delta_\star(Y)\lesssim\beta/r_0$ by \eqref{eqbetamall0}. Hence
 \[
 II\,\lesssim \, \frac{\beta^2}{r_0^2} \iint_{|X_0-Y|\leq r_0} |X_0-Y|^{1-n} dY \,\lesssim \beta^2\,\lesssim\,\beta^2\,\hm_{0,\star}(\Delta_\star)\,.
 \]

Now we return to $I$. We first note from \cite[Lemma 2.37]{AHMT_1} that $\Omega_{\sbf}$ is a $1$-sided NTA domain satisfying the uniform $2$-fatness condition and therefore Lemma~\ref{CFMS-estimates} holds with $\mathcal{G}_{0,\star}$ and $\hm_{0,\star}$. As $|X_0-Y|\ge\delta_\star(Y)/4$, we can use Lemma \ref{CFMS-estimates} to get $\mathcal{G}_{0,\star}(Y) \lesssim \hm_{0,\star}(\Delta_{\star,Y}) \delta_\star(Y)^{1-n}$, where $\Delta_{\star,Y}:= B(Y,10\delta_\star(Y))\cap\pom_{\sbf}$.
Substituting this into $I$ yields
\begin{align*}
I &\lesssim  \iint_{B\cap\Omega_{\sbf}}
|\Bb(Y)|^2\, \hm_{0,\star}(\Delta_{\star,Y})\, \delta_\star(Y)^{1-n} \,dY
\\[4pt]
&= \iint_{B\cap\Omega_{\sbf}} |\Bb(Y)|^2 \delta_\star(Y)^{1-n} \left( \int_{\pom_{\sbf}} 1_{\Delta_{\star,Y}}(z) \, d\hm_{0,\star}(z) \right) \, dY \,.
\end{align*}
We now apply Fubini's theorem. Note that $z \in \Delta_{\star,Y} \iff |z-Y| < 10\delta_\star(Y)$, which implies $Y \in \Gamma_\star(z)$. Furthermore, if $Y \in B$ and $|z-Y| < 10\delta_\star(Y) \le 10r$, then $|z - z_0| \le |z - Y| + |Y - z_0| < 11r$, so $z$ lies in the ball $CB := B(z_0, C r)$ with $C = 11$. It follows that
\begin{align*}
I &\lesssim \int_{C B \cap \pom_{\sbf}} \left( \iint_{\Gamma_\star(z) \cap B} |\Bb(Y)|^2 \delta_\star(Y)^{1-n} \, dY \right) \, d\hm_{0,\star}(z)
\\[4pt]
&\leq \int_{CB \cap \pom_{\sbf}} \mathcal{A}_\star(\Bb)^2(z) \, d\hm_{0,\star}(z)
\\[4pt]
&\lesssim \beta^2 \, \hm_{0,\star}(CB \cap \pom_{\sbf})
\\[4pt]
&\lesssim \beta^2 \, \hm_{0,\star}(B \cap \pom_{\sbf}) = \beta^2 \hm_{0,\star}(\Delta_\star)\,,
\end{align*}
where we used \eqref{squaretosquare2} and the doubling property of $\hm_{0,\star}$.
\end{proof}

\section{An extension of a result of Bennewitz and Lewis}
\label{s:BLlemma}
In this section, we extend a key result of Bennewitz and Lewis \cite{BL} on the weak-$A_\infty$ condition to our rough setting. Although this precise lemma is not explicitly stated in \cite{BL}, it follows by combining the density argument of \cite[Lemma 2.2]{BL} with the localized maximal-function argument of \cite[Lemma 3.1]{BL}. We provide the details needed in the present setting. To this end, we recall that for $X\in\Omega$, we set $\Delta_X:=B\big(X,10\delta(X)\big)\cap\pom$.

\begin{lemma}\label{BLlemma}
Let $\Omega$ be a bounded $1$-sided NTA domain satisfying the uniform $2$-fatness condition, and let $L := -\dv(A\nabla) + \Bb \cdot \nabla$, where $\Bb$ satisfies \eqref{driftsize}. Suppose that the continuous Dirichlet problem (Definition \ref{Dc}) is solvable for $L$ and that its solutions satisfy the weak maximum principle, so that the elliptic measure $\hm$ associated with $L$ exists. Assume that $\mu$ is a doubling measure on $\pom$, and that there exist uniform positive constants $\eta$ and $\gamma$ such that for each $X \in \Omega$ with $\delta(X) < 2 \diam(\pom)$, the following implication holds for all Borel subsets of $\Delta_X$:
\begin{equation}\label{eq3.1b}
E \subset \Delta_X\,, \quad
\mu(E) \geq (1 - \eta)\, \mu(\Delta_X) \,\implies\, \hm^X(E) \geq \gamma\,.
\end{equation}
Then $\hm$ belongs locally to weak-$A_\infty(\pom, d\mu)$ in the sense of Definition \ref{deflocalAinfty}, with constants depending only on $\eta$, $\gamma$, $n$, the ellipticity constants $\lambda$ and $\Lambda$, the doubling constant of $\mu$,  1-sided NTA and uniform $2$-fatness constants of $\Omega$, and the constant in \eqref{driftsize}.
\end{lemma}

\begin{proof}
Fix an arbitrary surface ball $\Delta = B(x, r) \cap \pom$ with $r < \diam(\pom)/4$ and a pole $X_0 \in \Omega \setminus 4B(x, r)$. Set $\hm := \hm^{X_0}$, and write $\Delta(y, t) := B(y, t) \cap \pom$ throughout the proof. It suffices to prove the weak-$A_\infty$ estimate on $\Delta$ for $\hm$. By Lemma \ref{BLlemma2} with $c_0 = \gamma$ and $\theta = \eta$, there exists a fixed constant $\tilde\eta \in (0, 1)$, independent of $s$ and of the ball, with the following property. For every $s \in (0, 1)$, there is $C_s < \infty$ such that $\Delta' = B' \cap \pom$ with $X_0 \notin 2B'$ and radius less than $\frac{1}{2}\diam(\pom)$ satisfies
\begin{equation}\label{eq:BL2-interface}
E \subset \Delta', \quad \mu(E) \geq (1 - \tilde\eta)\,\mu(\Delta') \Longrightarrow \hm\big(\tfrac{1}{2}\Delta'\big) \leq s\,\hm(\Delta') + C_s\,\hm(E).
\end{equation}

We first show that $\hm \ll \mu$ on $4\Delta$. Suppose for the sake of contradiction that there is a Borel set $F \subset 4\Delta$ with $\mu(F) = 0$ and $\hm(F) > 0$. For any $K > 2^{n+1}$, we define
\[
A_K := \left\{y \in \pom : \hm(B(y, 2t)) \geq K\,\hm(B(y, t)) \text{ for all sufficiently small } t > 0\right\}.
\]
By iterating $\hm(B(y,t))\leq K^{-1}\hm(B(y,2t))$ for $t=R/2,R/4,\ldots,2^{-j}R$, we obtain
\[
 \hm(B(y,2^{-j}R))\leq K^{-j}\hm(B(y,R)).
\]
This holds for each $y\in A_K$, all sufficiently small $R>0$ depending on $y$, and every integer $j\geq1$. Set $\alpha=\log_2 K>n+1$. For $2^{-j-1}R<t\leq 2^{-j}R$, we have \[
\hm(B(y,t))(2t)^{-\alpha}\leq\hm(B(y,R))R^{-\alpha}\,
\]
Thus the upper density $\Theta^{*\alpha}(\hm,y):=\limsup_{t\to0}\hm(B(y,t))(2t)^{-\alpha}$ is finite at every $y\in A_K$. By the density comparison theorem (see \cite[Theorem 6.9]{Mattila}), it follows that $\hm\llcorner A_K \ll \mathcal{H}^\alpha$, and since $\mathcal{H}^\alpha \equiv 0$ on $\ree$ for $\alpha > n + 1$, we have $\hm(A_K) = 0$. Setting $K := 2^{n+2}$, we deduce that for $\hm$-a.e.\ $y \in \pom$ there exists a sequence of radii $r_j \to 0$ satisfying
\begin{align}
\label{aradii}
\hm(\Delta(y, 2r_j)) \,<\, K\,\hm(\Delta(y, r_j))\,.
\end{align}
Moreover, by Besicovitch differentiation (see \cite[Corollary 2.14]{Mattila}), for $\hm$-a.e.\ $y \in F$ we have
\begin{align}\label{bdensity}
\frac{\hm(\Delta(y, t) \setminus F)}{\hm(\Delta(y, t))} \,\longrightarrow\, 0 \qquad \text{as } t \to 0\,.
\end{align}
Since $\hm(F) > 0$, we may choose a point $y \in F$ where both \eqref{aradii} and \eqref{bdensity} hold, together with the corresponding sequence $r_j \to 0$. Because $X_0 \in \Omega$ is fixed, we have $X_0 \notin 2B(y, 2r_j)$ for all sufficiently large $j$. Setting $E_j := \Delta(y, 2r_j) \setminus F$, the assumption $\mu(F) = 0$ gives $\mu(E_j) = \mu(\Delta(y, 2r_j)) \geq (1 - \tilde\eta)\mu(\Delta(y, 2r_j))$. By applying \eqref{eq:BL2-interface} on $\Delta(y, 2r_j)$ with $s = \frac{1}{2K}$ and using \eqref{aradii}, we get
\[
\hm(\Delta(y, r_j)) \,\leq\, \frac{1}{2K}\,\hm(\Delta(y, 2r_j)) + C_s\,\hm(E_j)
\,\leq\, \frac{1}{2}\,\hm(\Delta(y, r_j)) + C_s\,\hm(\Delta(y, 2r_j) \setminus F)\,.
\]
Hence $\hm(\Delta(y, r_j)) \leq 2C_s\,\hm(\Delta(y, 2r_j) \setminus F)$. Dividing both sides by $\hm(\Delta(y, 2r_j)) > 0$ and letting $j \to \infty$ leads to a contradiction. Indeed, by \eqref{aradii} the left-hand side stays bounded below by $1/K$, while by \eqref{bdensity} the right-hand side tends to $0$. Therefore $\hm(F) = 0$, and we may write $d\hm = k\,d\mu$ on $4\Delta$ with $k \in L^1_{\mathrm{loc}}(4\Delta, d\mu)$.

Let $N_{db}$ be the doubling constant of $\mu$, set $r_\Delta := r$, and define $\mathcal{M}_\Delta k(y) := \sup_{0 < t \leq r_\Delta} \fint_{\Delta(y, t)} k \, d\mu$. For every $y \in \Delta$ and $t \in (r_\Delta/40, r_\Delta]$, we have $\Delta(y, t) \subset 4\Delta \subset \Delta(y, 5r_\Delta) \subset \Delta(y, 2^8 t)$, so by the doubling property of $\mu$,
\begin{equation}\label{eq:lambda0-bound}
\fint_{\Delta(y, t)} k \, d\mu \leq N_{db}^8 \fint_{4\Delta} k \, d\mu =: \lambda_0.
\end{equation}
Fix $\lambda > \lambda_0$ and set 
\[
\Omega_{\lambda} := \{y \in \Delta : \mathcal{M}_\Delta k(y) > \lambda\}\,. 
\]
For each $y \in \Omega_{\lambda}$, define 
\[
R_y := \sup\{t \leq r_\Delta : \fint_{\Delta(y, t)} k \, d\mu > \lambda\}
\]
and set $B_y := B(y, R_y)$, and $\Delta_y := B_y \cap \pom$. Since $\lambda > \lambda_0$, \eqref{eq:lambda0-bound} implies that $\fint_{\Delta(y, t)} k \, d\mu \leq \lambda_0 < \lambda$ for every $t \in (r_\Delta/40, r_\Delta]$. Consequently, $R_y \leq r_\Delta/40$ and $10B_y \subset 2B(x, r)$. If the supremum is attained in $R_y$ then we have 
\begin{equation}\label{eq:stopping-1}
\hm(\Delta_y) = \int_{\Delta_y} k \, d\mu \geq \lambda\,\mu(\Delta_y)
\end{equation}
Otherwise choose $t_j\uparrow R_y$ such that $\hm(\Delta(y,t_j))>\lambda\mu(\Delta(y,t_j))$. Since $\bigcup_j\Delta(y,t_j)=\Delta_y$ and these sets increase with $j$, we have

\[
 \hm(\Delta_y)=\lim_j\hm(\Delta(y,t_j))
 \geq \lambda\lim_j\mu(\Delta(y,t_j))=\lambda\mu(\Delta_y).
\] 
Since $10R_y \in (R_y, r_\Delta/4]$, the definition of $R_y$ gives $\fint_{10B_y \cap \pom} k \, d\mu \leq \lambda$. Thus
\begin{equation}\label{eq:stopping}
\hm(10B_y \cap \pom) = \int_{10B_y \cap \pom} k \, d\mu \leq \lambda\,\mu(10B_y \cap \pom).
\end{equation}

We next set $s := N_{db}^{-5}/4$, let $\tilde\eta$ and $C_s$ be as in \eqref{eq:BL2-interface}, and put $\eps := N_{db}^{-5}/(4C_s)$. We claim that
\begin{equation}\label{eq:CF-local}
\mu\big(\{z \in 10B_y \cap \pom : k(z) > \eps\lambda\}\big) \,\geq\, \tilde\eta\,\mu(10B_y \cap \pom)\,.
\end{equation}
Indeed, suppose \eqref{eq:CF-local} fails, and set $F_y := \{z \in 10B_y \cap \pom : k(z) \leq \eps\lambda\}$. Then 
\[
\mu(F_y) \geq (1 - \tilde\eta)\mu(10B_y \cap \pom)\quad \mbox{and}\quad \hm(F_y) \leq \eps\lambda\,\mu(10B_y \cap \pom)\,. 
\]
We apply \eqref{eq:BL2-interface} to the ball $10B_y$ with the set $F_y$. By \eqref{eq:stopping-1} and \eqref{eq:stopping}, we obtain
\[
\hm(5B_y \cap \pom) \,\leq\, s\,\hm(10B_y \cap \pom) + C_s\,\hm(F_y) \,\leq\, (s + C_s \eps)\,\lambda\,\mu(10B_y \cap \pom) \,=\, \frac{1}{2} N_{db}^{-5}\,\lambda\,\mu(10B_y \cap \pom)\,.
\]
On the other hand, \eqref{eq:stopping-1} and the doubling property of $\mu$ give $\hm(5B_y \cap \pom) \geq \hm(\Delta_y) \geq \lambda\,\mu(\Delta_y) \geq N_{db}^{-5}\lambda\,\mu(10B_y \cap \pom)$. This is a contradiction, so \eqref{eq:CF-local} holds.

By the Besicovitch covering theorem for $\{10B_y\}_{y \in \Omega_\lambda}$ in $\ree$, there is a countable subfamily $\{10B_{y_i}\}_i$ covering $\Omega_\lambda$ with $\sum_i \mathbf{1}_{10B_{y_i}} \leq P(n+1)$, where $P(n+1)$ depends only on dimension. Combining \eqref{eq:stopping}, \eqref{eq:CF-local}, the bounded overlap, and $10B_{y_i} \subset 2B(x, r)$, we obtain
\begin{align*}
\hm(\Omega_\lambda) &\leq \sum_i \hm(10B_{y_i} \cap \pom) \leq \lambda \sum_i \mu(10B_{y_i} \cap \pom)
\leq \frac{\lambda}{\tilde\eta} \sum_i \mu(\{k > \eps\lambda\} \cap 10B_{y_i} \cap \pom) \\
&\leq \frac{P(n+1)}{\tilde\eta}\,\lambda\,\mu(\{k > \eps\lambda\} \cap 2\Delta).
\end{align*}
Since $\mu$-almost every point of $\{k > \lambda\} \cap \Delta$ is a $\mu$-Lebesgue point of $k$, it belongs to $\Omega_\lambda$, and because $\hm \ll \mu$ on $4\Delta$, we have $\{k > \lambda\} \cap \Delta \subset \Omega_\lambda$ up to a set of measure zero with respect to $\hm$. Setting $A := P(n+1)/\tilde\eta$, we get, for every $\lambda > \lambda_0$,
\begin{equation}\label{eq:goodlambda}
\int_{\{k > \lambda\} \cap \Delta} k \, d\mu \leq \hm(\Omega_\lambda) \leq A\,\lambda\,\mu(\{k > \eps\lambda\} \cap 2\Delta).
\end{equation}
To deduce the local reverse H\"older estimate from \eqref{eq:goodlambda}, we iterate on the balls $D_j := \Delta(x, (2 - 2^{-j})r)$ for $j \geq 0$. Set $M := \hm(2\Delta)/\mu(\Delta)$. We assume $M > 0$, since otherwise there is nothing to prove. Write $r_j := 2^{-j}r/32$. Choose a maximal $r_j$-separated set of centers $z \in D_j$, and cover $D_j$ by the surface balls $D := \Delta(z, r_j)$. For each such $D$, we have $4D \subset D_{j+1} \subset 2\Delta$, and volume comparison gives $\sum_D \mathbf{1}_{2D} \leq C_n$. Since $z \in 2\Delta$ and $2^{j+5}(4r_j) = 4r > 3r$, we have $\Delta \subset \Delta(z, 3r) \subset \Delta(z, 2^{j+5} \cdot 4r_j)$. By the doubling property of $\mu$, it follows that $\mu(\Delta) \leq N_{db}^{j+5} \mu(4D)$, and hence by \eqref{eq:lambda0-bound},
\[
\lambda_0(D) = N_{db}^8 \frac{\hm(4D)}{\mu(4D)} \leq N_{db}^{13+j} M =: \Lambda_j.
\]
Set $A_1 := C_n A$. We sum \eqref{eq:goodlambda} over the balls $D$ to obtain
\begin{equation}\label{eq:DjdjM}
 \int_{D_j \cap \{k > \lambda\}} k\, d\mu
 \leq A_1 \lambda\,\mu(D_{j+1} \cap \{k > \eps\lambda\}),
 \qquad \lambda > \Lambda_j.
\end{equation}
Given $\sigma > 0$ and $N > 0$, define
\[
J_j := \int_{D_j} k \min\{k, N\}^\sigma \, d\mu.
\]
For every $k \geq 0$, we have $\min\{k, N\}^\sigma \leq \Lambda_j^\sigma + \int_{\Lambda_j}^N \sigma \lambda^{\sigma - 1} \mathbf{1}_{\{k > \lambda\}}\, d\lambda$, where the integral is taken to be $0$ if $N \leq \Lambda_j$. We multiply by $k$ and integrate over $D_j$. Using $\hm(D_j) \leq \hm(2\Delta)$ and \eqref{eq:DjdjM}, we obtain
\[
J_j \leq \Lambda_j^\sigma \hm(2\Delta) + A_1 \sigma \int_{\Lambda_j}^N \lambda^\sigma \mu(D_{j+1} \cap \{k > \eps\lambda\})\, d\lambda.
\]
By Fubini's theorem, the second term is at most $\frac{A_1 \sigma}{1+\sigma} \int_{D_{j+1}} \min\{N, k/\eps\}^{1+\sigma}\, d\mu$. Since $\eps \in (0, 1)$, we have $\min\{N, k/\eps\}^{1+\sigma} \leq \eps^{-1-\sigma} k \min\{k, N\}^\sigma$. Set $\beta := A_1 \sigma \eps^{-1-\sigma}$. It follows that
\[
J_j \leq \Lambda_j^\sigma \hm(2\Delta) + \beta J_{j+1}, \qquad j \geq 0.
\]
We pick $\sigma > 0$ small enough so that $N_{db}^\sigma \beta \leq 1/2$. We iterate this bound $K$ times from $j = 0$ and use $J_K \leq N^\sigma \hm(2\Delta)$ to get
\[
J_0 \leq (N_{db}^{13} M)^\sigma \hm(2\Delta) \sum_{j=0}^{K-1} (N_{db}^\sigma \beta)^j + \beta^K N^\sigma \hm(2\Delta)
\leq 2 (N_{db}^{13} M)^\sigma \hm(2\Delta) + 2^{-K} N^\sigma \hm(2\Delta).
\]
First let $K \to \infty$, and then let $N \uparrow \infty$ by monotone convergence. We obtain $\int_\Delta k^{1+\sigma} \, d\mu \leq 2 (N_{db}^{13} M)^\sigma \hm(2\Delta)$. For any Borel set $E \subset \Delta$, H\"older's inequality with $\theta := \sigma / (1 + \sigma)$ gives
\begin{equation}\label{eq:weakAinfty}
\hm(E) \leq C \left(\frac{\mu(E)}{\mu(\Delta)}\right)^{\theta} \hm(2\Delta).
\end{equation}
This verifies the local weak-$A_\infty(\pom, d\mu)$ property of Definition \ref{deflocalAinfty}.
\end{proof}


\section{Proof of Theorem \ref{Tmain}:  the extrapolation argument}
\label{Sgeneral}
In this section, we present the proof of Theorem \ref{Tmain}. As discussed in Section \ref{section2key}, our approach relies on the method of ``extrapolation of Carleson measures".
We begin with some necessary preliminaries. For $X\in\Omega$, let $\hm^X$ denote the elliptic measure at $X$ associated with the operator $L=-\dv A\nabla +\Bb\cdot \nabla$ in $\Omega$.
In our setting, Lemma \ref{Moser} gives Harnack's inequality. For the truncated drifts $\Bb_k$ and operators $L_k$ from Subsection \ref{approxhm}, Lemma \ref{hmkexists} gives the weak maximum principle, solvability of the continuous Dirichlet problem, and the existence of elliptic measure $\hm_k$. Our goal is to verify that \eqref{eq3.1b} holds for each $L_k$ with constants $\eta$ and $\gamma$ independent of $k$ and depending only on the allowable parameters.
Once \eqref{eq3.1b} is verified for each $L_k$ with uniform constants, taking $E = \Delta_X$ gives the uniform lower bound $\hm_k^X(\Delta_X) \geq \gamma$. From this we deduce the uniform lower bound
\[
\hm_k^Y\big(\Delta(x, r)\big) \geq c\gamma, \qquad x \in \pom, \quad 0 < r < \diam(\pom), \quad Y \in \Omega \cap B(x, r/2).
\]
Indeed, if $\delta(Y) < r/40$, then $\Delta_Y \subset \Delta(x, r)$ directly. If instead $\delta(Y) \geq r/40$, we choose a corkscrew point $P$ for $B(x, r/22)$ so that $\Delta_P \subset \Delta(x, r)$, and use Harnack's inequality between $P$ and $Y$. Applying Lemma \ref{BLlemma} to each $L_k$, we obtain \eqref{eq:weakAinfty} for $\hm_k$ with constants independent of $k$.

We use \eqref{eq:weakAinfty} to verify the hypothesis of Lemma \ref{hmklimit}. For $f \in \Lip_c(\pom)$, let $u_{k,f}$ solve $L_k u_{k,f} = 0$ with boundary data $f$. For each compact $K \subset \overline{\Omega}$, we prove \eqref{eqlocalCalpha} for $u_{k,f}$ with an exponent and constant $C_{K,f}$ independent of $k$. Fix $x \in \pom$, $0 < R < \diam(\pom)$, and $\tau \in (0, 1/16)$. Choose a continuous cutoff $\psi \in C(\pom)$ with $0 \leq \psi \leq 1$, $\psi \equiv 1$ on $\Delta(x, \tau R/2)$, and $\supp\psi \subset \Delta(x, \tau R)$. Let $v_k$ solve $L_k v_k = 0$ with boundary data $\psi$. Every $Z \in \Omega \cap \partial B(x, R)$ lies in $\Omega \setminus 4B(x, R/8)$, and $\supp\psi \subset \Delta(x, \tau R) \subset \Delta(x, R/8)$. Since $\hm_k^Z(\Delta(x, R/4)) \leq 1$, applying \eqref{eq:weakAinfty} on $\Delta(x, R/8)$ gives
\begin{equation}\label{eq:vKZTheta}
 v_k(Z) \leq \hm_k^Z\big(\Delta(x, \tau R)\big) \lesssim \left(\frac{\ttm(\Delta(x, \tau R))}{\ttm(\Delta(x, R/8))}\right)^\theta.
\end{equation}

Next, we prove a reverse doubling bound for $\ttm$. Fix $0 < t < \diam(\pom)$. By Definition \ref{def-fatness} and \eqref{cap-Ball}, we have
\[
\Cap\big(\overline{B(x, t/2)} \setminus \Omega,\, B(x, t)\big) \gtrsim t^{n-1}.
\]
On the other hand, for any $c_0 \in (0, 1/4)$, monotonicity of capacity and \eqref{cap-Ball} give
\[
\Cap\big(\overline{B(x, c_0 t)},\, B(x, t)\big)
\leq \Cap\big(\overline{B(x, c_0 t)},\, B(x, 2c_0 t)\big)
\approx (c_0 t)^{n-1}.
\]
Since $n \geq 2$, we can fix a uniform constant $c_0 \in (0, \min\{C_0/4, 1/4\})$ small enough so that $\overline{B(x, t/2)} \setminus \Omega$ is not contained in $\overline{B(x, c_0 t)}$. Hence there exists a point $z_1 \in (\overline{B(x, t/2)} \setminus \Omega) \setminus \overline{B(x, c_0 t)}$. Moreover, a corkscrew point $X_0 \in \Omega \cap B(x, t/2)$ satisfies $|X_0 - x| \geq \delta(X_0) \geq C_0 t/2 > c_0 t$. Since $n \geq 2$, the annulus $B(x, 3t/4) \setminus \overline{B(x, c_0 t)}$ is connected. Thus a path in this annulus from $X_0$ to $z_1$ meets $\pom$ at some point $y$ with $c_0 t < |y - x| < 3t/4$. Set $\sigma := c_0/2 < 1/8$. Then $\Delta(y, \sigma t)$ and $\Delta(x, \sigma t)$ are disjoint subsets of $\Delta(x, t)$, and $\Delta(x, t) \subset \Delta(y, 2t)$. By the doubling property of $\ttm$, we have $\ttm(\Delta(y, \sigma t)) \geq b\,\ttm(\Delta(x, t))$ for a uniform constant $b \in (0, 1)$. Consequently,
\[
 \ttm\big(\Delta(x, \sigma t)\big) \leq (1 - b)\,\ttm\big(\Delta(x, t)\big).
\]
Fix an integer $j \geq 1$. Iterating this inequality $j$ times with $t = R/8, \sigma R/8, \ldots, \sigma^{j-1} R/8$ gives
\[
 \ttm\big(\Delta(x, \sigma^j R/8)\big)
 \leq (1 - b)^j\,\ttm\big(\Delta(x, R/8)\big).
\]
Set $\tau := \sigma^j/8 < 1/16$. Combining this bound with \eqref{eq:vKZTheta}, we obtain
\[
 \sup_{Z \in \Omega \cap \partial B(x, R)} v_k(Z) \lesssim (1 - b)^{j\theta},
\]
with constants independent of $x$, $R$, and $k$. We fix $j \geq 1$ large enough so that $v_k \leq \gamma/2$ on $\Omega \cap \partial B(x, R)$.

On the other hand, for every $Y \in \Omega \cap B(x, \tau R/30)$, we have $\delta(Y) \leq |Y - x| < \tau R/30$ and hence $\Delta_Y \subset \Delta(x, \tau R/2)$. Since $\psi \equiv 1$ on $\Delta(x, \tau R/2)$, it follows that $v_k(Y) \geq \hm_k^Y(\Delta_Y) \geq \gamma$. Now set $M_k(R) := \sup_{\Omega \cap B(x, R)} |u_{k,f} - f(x)|$ and consider
\[
 W_k(Z) := \Lip(f)\,R + M_k(R)\big(1 + \gamma/2 - v_k(Z)\big).
\]
On $\pom \cap \overline{B(x, R)}$, we have 
\[
|u_{k,f} - f(x)| \leq \Lip(f)\,R\quad \mbox{and} \quad 1 + \gamma/2 - v_k \geq \gamma/2 > 0.
\]
On $\Omega \cap \partial B(x, R)$, we have 
\[
|u_{k,f} - f(x)| \leq M_k(R)\quad \mbox{and} \quad 1 + \gamma/2 - v_k \geq 1.
\]
Therefore 
\[
\pm(u_{k,f} - f(x)) \leq W_k \quad \mbox{on}\, \,  \partial(\Omega \cap B(x, R)). 
\]
By the maximum principle, this inequality holds in $\Omega \cap B(x, R)$. Evaluating it on $\Omega \cap B(x, \tau R/30)$, where $v_k \geq \gamma$, gives
\begin{equation}\label{eq:osc-decay}
 M_k(\tau R/30) \leq \Lip(f)\,R + (1 - \gamma/2)\, M_k(R).
\end{equation}
Iterating \eqref{eq:osc-decay} in $R$ gives the boundary H\"older estimate \eqref{eqlocalCalpha} for $u_{k,f}$ with constants uniform in $k$.

By Lemma \ref{hmklimit}, a subsequence $\hm_{k_j}^X$ converges weakly to the limiting elliptic measure $\hm^X$ for $L$. To see that $\hm^X$ inherits \eqref{eq3.1b} with $\eta/2$ in place of $\eta$, take any Borel set $E \subset \Delta_X$ with $\ttm(E) \geq (1 - \eta/2)\ttm(\Delta_X)$. By inner regularity of $\ttm$, we can pick a compact subset $K \subset E$ with $\ttm(K) \geq (1 - \eta)\ttm(\Delta_X)$. Since $\hm_{k_j}^X(K) \geq \gamma$ for every $j$, upper semicontinuity of weak convergence on compact sets gives 
\[
\hm^X(E) \geq \hm^X(K) \geq \limsup_j \hm_{k_j}^X(K) \geq \gamma\, .
\]
In the sequel, we work with the truncated drifts $\Bb_k$ introduced above and suppress the subscript $k$ for notational simplicity, noting that all quantitative estimates proved below depend only on the allowable parameters and the constant $M_1$ in \eqref{driftmax}, and are independent of $k$.

Invoking Lemma \ref{BLlemma} for $\mu=\ttm$, our task reduces to establishing the existence of uniform positive constants $\eta$ and $\gamma$ such that for every $X\in\Omega$ with $\delta(X)<2 \diam(\pom)$, 
the implication
\begin{equation*}
E\subset \Delta_X\,,\quad
\ttm(E)\geq (1-\eta) \ttm(\Delta_X)  \, \, \implies \,\,  \hm^X(E) \geq \gamma
\end{equation*}
holds for any Borel subset $E\subset \Delta_X$, where $\Delta_X$ is defined as in \eqref{DXdef}.
We begin by reducing the problem to a dyadic version of \eqref{eq3.1b}. To this end, let $X\in \Omega$ and let $\hat{x}\in\pom$ be a touching point for $X$, satisfying $|X-\hat{x}|=\delta(X)$. Choose a dyadic cube $Q\in \dd(\pom)$ such that $\hat{x}\in Q$, with side length $\ell(Q)\approx \delta(X)$ chosen sufficiently small so that $Q\subset \Delta_X$.
By the doubling property of $\ttm$, we have $\ttm(\Delta_X)\approx \ttm(Q)$. Consequently, it suffices to verify that there exist uniform positive constants $\eta$ and $\gamma$ such that for any Borel subset $E$ of a dyadic cube $Q\in \dd(\pom)$, the following implication holds:
\begin{equation}\label{eq5.1a}
E\subset Q\,,\quad \ttm(E)\geq (1-\eta) \ttm(Q)  \, \, \implies \,\,  \hm^X(E) \geq \gamma\,.
\end{equation}
Indeed, if \eqref{eq5.1a} holds for some pair $(\eta, \gamma)$ whenever $Q \subset \Delta_X$ is chosen as above, then the original condition \eqref{eq3.1b} follows for the same $\gamma$ and a modified $\eta'$ (where $\eta' \approx c\eta$, with $c$ depending on the doubling constant of $\ttm$).
\begin{remark}\label{XinUQ}
In \eqref{eq5.1a}, the pole $X \in \Omega$ need not lie in the Whitney region $U_Q$ of Proposition \ref{sawtoothprop}. However, it suffices to prove the lower bound in \eqref{eq5.1a} for poles in $U_Q$, as in \eqref{eq5.8} below. Indeed, fixing a point $Z_Q \in U_Q$, the fact that $Q$ contains a touching point $\hat{x}$ of $X$ with $\ell(Q) \approx \delta(X)$ together with Proposition \ref{sawtoothprop}(4) implies $|X - Z_Q| \lesssim \delta(X)$ and $\delta(Z_Q) \approx \ell(Q) \approx \delta(X)$. By Definition \ref{def1.hc} and \eqref{eqHarnack}, we have $\hm^X(E) \approx \hm^{Z_Q}(E)$, so a uniform lower bound at $Z_Q \in U_Q$ transfers directly to $X$.
\end{remark}
Set $\mathcal{A}_{Q}(\cdot):= \mathcal{A}^M_{Q}(\cdot)$, where the latter is defined in \eqref{dy-conesqfunction}, and $M$ has been fixed as in Lemma \ref{lemmaAstarbound}. We let
\[
\Theta(Q):= \fint_Q \mathcal{A}_{Q}({\bf B_*})^2 d\ttm\,.
\]
Recall that by the estimate \eqref{eqAMCM} established previously, we have the uniform bound
\begin{equation}\label{ThetaQdef}
\sup_{Q\in \dd}\Theta(Q) \leq M_2\,,
\end{equation}
where $M_2 = CM_1$, with $M_1$ as in \eqref{driftmax}, and with $C$ depending only on allowable parameters.
The proof will proceed by induction. The inductive parameter will be a number $a\in[0,M_2]$.
\medskip
\null\hskip.1cm \fbox{\rule[8pt]{0pt}{0pt}$H[a]$}\hskip4pt \fbox{\ \parbox[c]{.75\textwidth}{%
\rule[10pt]{0pt}{0pt}\it
There exist positive numbers $\gamma_{a}$ and $\eta_{a}$ such that for any given $Q\in\dd(\pom)$, if
\begin{equation}\label{Mabound}
\Theta(Q)\,\le \, a \,,
\end{equation}
and if $E\subset Q$ is a Borel set, then
\begin{equation}\label{eq5.8}
\ttm(E)\geq (1-\eta_{a}) \ttm(Q)\ \
\implies\ \  \inf_{X\in U_Q} \hm^X(E) \geq \gamma_{a}\,.
\end{equation}
} }

\medskip
Our proof strategy is as follows. We first verify the base case $H[0]$ (this will be straightforward). Then, we show that there exists a uniform increment $b>0$ such that the implication $H[a] \implies H[a+b]$ holds. After iterating this procedure approximately $N \approx M_2/b$ times, we conclude that $H[M_2]$ holds.
Since the condition $\Theta(Q) \leq M_2$ holds unconditionally for every $Q\in\dd(\pom)$ (by \eqref{ThetaQdef}), the validity of $H[M_2]$ implies that the conclusion \eqref{eq5.8} holds for \emph{all} cubes, with uniform constants $\eta=\eta_{M_2}$ and $\gamma =\gamma_{M_2}$. Consequently, as verified in Remark \ref{XinUQ}, we can extend this lower bound from the Whitney region pole $X \in U_Q$ to any pole $X \in \Omega$ (potentially adjusting $\eta$ by a fixed factor). This establishes \eqref{eq3.1b}, and by Lemma \ref{BLlemma}, yields the desired weak-$A_{\infty}(\pom, d\ttm)$ property.
Thus, it remains to verify $H[0]$, and the inductive step $H[a] \implies H[a+b]$, for each $a\in [0,M_2)$, and for some uniform $b>0$.

 \smallskip
\noindent{\em Proof of} $H[0]$.
Fix $Q_0$ such that $\Theta(Q_0) = 0$. Then by definition, $\Bb_* \equiv 0$ in the Carleson box $R_{Q_0}$. 
Consequently, $L \equiv L_0$ in $R_{Q_0}$. Recall (see Proposition \ref{sawtoothprop}(6)) that there is a ball $B = B(x_{Q_0}, s_{Q_0})$ concentric with $B_{Q_0}$, with $s_{Q_0} \approx \ell(Q_0)$, such that
\[
2B \cap \Omega \subset R_{Q_0}\,.
\]
Fix the pole $X_0$ of Remark \ref{x0fix}, and let $\widetilde{\hm}_{L_0}^{X_0}$ be the elliptic measure for $L_0$ in $R_{Q_0}$ with pole at $X_0$. Pick a surface ball $\Delta' := \Delta(x_{Q_0}, \tau s_{Q_0}) \subset Q_0$ with $\tau > 0$ small enough that $X_0 \in \Omega \setminus 4B(x_{Q_0}, \tau s_{Q_0})$. Since $\Delta' \subset \pom \cap \partial R_{Q_0}$, Lemma \ref{Bourgainhm} inside $R_{Q_0}$ at a corkscrew point for $\Delta'$ and a Harnack chain in $R_{Q_0}$ to $X_0$ give $\widetilde{\hm}_{L_0}^{X_0}(\Delta') \geq c_\tau > 0$. Moreover, if $\ttm(Q_0 \setminus E) \leq \eta_0 \ttm(Q_0)$, then doubling of $\ttm$ gives $\ttm(\Delta' \setminus E) / \ttm(\Delta') \lesssim_\tau \eta_0$. Combining this with the maximum principle on $R_{Q_0}$ and the assumption $\hm_0 \in A_\infty(\pom, d\ttm)$ in $\Omega$, we obtain
\begin{equation}\label{eqhmcompare}
\widetilde{\hm}_{L_0}^{X_0}(\Delta' \setminus E) \leq \hm_0^{X_0}(\Delta' \setminus E) \lesssim_\tau \eta_0^\theta.
\end{equation}
Choosing $\eta_0$ sufficiently small gives $\widetilde{\hm}_{L_0}^{X_0}(E \cap \Delta') \geq c_\tau/2$.
Since $L=L_0$ in the Carleson box $R_{Q_0}$, by Harnack's inequality, the Harnack chain condition, and the maximum principle, we have
\[
\inf_{X\in U_{Q_0}}\hm^{X} (E)\,\gtrsim\,
\hm^{X_0} (E) \,\geq \,\widetilde{\hm}_{L_0}^{X_0}(E\cap \Delta') \,\gtrsim \,1\,.
\]
Thus, $H[0]$ holds.

\hfill
The next and main step is to show that $H[a]$ implies $H[a+b]$, for a sufficiently small but uniform choice of $b>0$.  

\smallskip
\noindent{\em Proof of} $H[a] \implies H[a+b]$.
Let $a\geq 0$, let $b$ be a sufficiently small positive number to be chosen, and consider a cube $Q_0 \in \dd(\pom)$ such that
\begin{equation}\label{eqQ0}
\Theta(Q_0) \leq a+b \,,
\end{equation}
with $\Theta(Q)$ defined as in \eqref{ThetaQdef}. We apply Lemma \ref{lemmastoptime} to $Q_0$. Then either the ``short'' stopping condition \eqref{sq-functionshortbound} holds, or both the smallness condition \eqref{sq-functionsmall} and the geometric condition \eqref{Corona-bad-cubes} hold. The former case is easy to handle.
By \eqref{dy-conesqfunctionshort}, the left-hand side of \eqref{sq-functionshortbound} for $Q_0$ equals
\[
\sum_{Q'\in\ch(Q_0)} \frac{\ttm(Q')}{\ttm(Q_0)}\,\Theta(Q').
\]
If \eqref{sq-functionshortbound} holds, this weighted average is at most $a$. Hence $\Theta(Q')\leq a$ for at least one child $Q'$ of $Q_0$, and we apply $H[a]$ to $Q'$.
Suppose that $E\subset Q_0$ satisfies $\ttm(E)\geq (1-\eta)\ttm(Q_0)$. We claim that if $\eta>0$ is chosen sufficiently small (depending only on the doubling constant of $\ttm$), then $E$ must be dense in \textit{every} child of $Q_0$, and in particular we have
\begin{equation}\label{eq:EcapQ'}
\ttm(E\cap Q')\geq (1-\eta_a)\,\ttm(Q')\,.
\end{equation}
This can be seen from the following argument. By the doubling property, there exists a uniform constant $c_{db} \in (0,1]$ such that for any dyadic cube $Q_0$ and any child $Q' \in \ch(Q_0)$, we have the lower bound
\begin{equation}\label{eq:doubling_child}
\ttm(Q') \geq c_{db} \, \ttm(Q_0)\,.
\end{equation}
Let $E \subset Q_0$ be a set satisfying the density condition relative to the parent
\[
\ttm(E) \geq (1-\eta)\ttm(Q_0)\,.
\]
Let $F := Q_0 \setminus E$. The condition above is equivalent to
\begin{equation}\label{eq:hole_bound}
\ttm(F) \leq \eta \, \ttm(Q_0)\,.
\end{equation}
Now consider the intersection $E \cap Q'$. We can express its measure as
\[
\ttm(E \cap Q') = \ttm(Q') - \ttm(Q' \setminus E)\,.
\]
Observe that 
\[
Q' \setminus E = Q' \cap E^c = Q' \cap (Q_0 \cap E^c) = Q' \cap F \subseteq F\,.
\]
Therefore, using monotonicity and \eqref{eq:hole_bound}, it follows that
\[
\ttm(Q' \setminus E) \leq \ttm(F) \leq \eta \, \ttm(Q_0)\,.
\]
We now relate $\ttm(Q_0)$ back to $\ttm(Q')$ using the doubling property \eqref{eq:doubling_child} to get
\[
\ttm(Q_0) \leq \frac{1}{c_{db}} \ttm(Q')\,.
\]
Substituting this into our estimate for $\ttm(E \cap Q')$ gives us
\[
\ttm(E \cap Q') \geq \ttm(Q') - \eta \, \ttm(Q_0) \geq \ttm(Q') - \frac{\eta}{c_{db}} \ttm(Q') = \left(1 - \frac{\eta}{c_{db}}\right) \ttm(Q')\,.
\]
Thus, if we choose $\eta \leq c_{db} \, \eta_a$, we obtain the desired estimate \eqref{eq:EcapQ'}.  Since $c_{db}$ and $\eta_a$ are fixed positive constants depending only on allowable parameters, such an $\eta$ always exists.
Applying $H[a]$ in $Q'$, and using Harnack's inequality to move the pole from $U_{Q'}$ to $U_{Q_0}$, we see that
\[
\inf_{X\in U_{Q_0}} \hm^X(E) \gtrsim  \inf_{X\in U_{Q'}} \hm^X(E\cap Q') \geq \gamma_a\,.
\]
Thus, we obtain $H[a+b]$ in the present case with $\eta_{a+b} = \eta$, and $\gamma_{a+b} = c\gamma_a$, for some $c>0$ depending only on allowable parameters.

To address the main case where both \eqref{sq-functionsmall} and \eqref{Corona-bad-cubes} hold, we require some preliminaries. Recall that $\F =\{Q_j\}_j$ is the family of sub-cubes of $Q_0$ that are maximal with respect to the stopping condition (i.e., $Q_j \notin \sbf$).
We define a projection operator $\P_{\F}$ associated with the family $\F$ and the doubling measure $\ttm$ as follows: given any non-negative Borel measure $\mu$ on $\pom$, and a Borel subset $F\subset\pom$, we set
\begin{equation}\label{pfdef}
\P_\F\mu(F):= \mu\left(F\setminus \bigcup_{Q_j \in \F} Q_j\right) + \sum_{Q_j \in \F} \frac{\ttm(F\cap Q_j)}{\ttm(Q_j)}\, \mu(Q_j)\,.
\end{equation}
We note that in particular,  $\P_\F\ttm(F)=\ttm(F)$. Furthermore, for any dyadic cube $Q$ that is \emph{not} contained in any $Q_j\in\F$, we have 
\begin{equation}\label{mu=pmuoncubes}
\P_\F\mu(Q) = \mu(Q)\,,\quad \text{provided } Q\not\subset Q_j \text{ for any } Q_j\in\F\,.
\end{equation}
A proof of the following lemma can be found in \cite[Lemma 3.2]{AHMT_2} (see also \cite[Lemma 2.52]{AHMT_1}), where Harnack's inequality in both $\Omega$ and $\Omega_{\sbf}$ identifies the common corkscrew pole $Y_{Q_0}$ of Proposition \ref{prop:Pi-proj} with $X_0$ from Remark \ref{x0fix}. 
\begin{lemma}{\em (Dyadic sawtooth lemma for projections).}\label{lemma:DJK-dyadic-proj}
Suppose that $\Omega$ is a bounded 1-sided NTA domain satisfying the uniform 2-fatness condition, and let
$L_0:=-\dv A\nabla$ be uniformly elliptic in $\Omega$.
Fix $Q_0\in\dd(\pom)$,  let $\F=\{Q_j\}\subset \dd_{Q_0}$ be a family of pairwise disjoint dyadic cubes that are maximal with respect to the property that they do not belong to a stopping time tree $\sbf$ with top cube $Q(\sbf)=Q_0$.
Let $\P_\F$ be the corresponding projection operator, and 
fix $X_0 \in U_{Q_0}$ as in Remark \ref{x0fix}.
Let $\hm_0=\hm_{0}^{X_0}$ and $\hm_{0,\star}=\hm_{0,\star}^{X_0}$ denote the respective
elliptic measures for the operator $L_0$ for the domains $\Omega$ and $\Omega_{\sbf}$, 
with fixed pole at $X_0$.  
Let $\nu=\nu^{X_0}$ be the measure on $Q_0$ defined by
\begin{equation}\label{defi:nu-bar}
\nu(F)
=\hm_{0,\star}\left(F\setminus(\cup_{\F} Q_j)\right) +
\sum_{Q_j\in\F} \frac{\hm_0(F\cap Q_j)}{\hm_0(Q_j)}\,
\hm_{0,\star}(P_j),
\qquad F\subset Q_0
\end{equation}
where $P_j\subset \pom_{\sbf}$ is the face cube from Proposition \ref{prop:Pi-proj} satisfying \eqref{eqpj}.
Then
\begin{equation}\label{defi-proj-nubar}
\P_\F \nu(F)
=
\hm_{0,\star}\left(F\setminus(\cup_{ \F} Q_j)\right)+\sum_{Q_j\in\F} \frac{\ttm(F\cap Q_j)}{\ttm(Q_j)}\,
\hm_{0,\star}(P_j),
\qquad F\subset Q_0.
\end{equation}
Moreover, there exists $\rho>0$ 
such that for all  $Q\in\dd_{Q_0}$ and $F\subset Q$, we have
\begin{equation}\label{dyadic-DJK:proj}
\left(\frac{\P_\F \hm_0(F)}{\P_\F \hm_0(Q)}\right)^{\rho}
\lesssim
\frac{\P_\F \nu(F)}{\P_\F \nu(Q)}
\lesssim
\frac{\P_\F \hm_0(F)}{\P_\F \hm_0(Q)}.
\end{equation}
\end{lemma}
\noindent
We remark that in \eqref{defi:nu-bar} and in \eqref{defi-proj-nubar}, we
are using that $Q_0\setminus (\cup_\F Q_j) \subset \pom \cap\pom_\sbf$  so that 
$\hm_{0,\star}(F\setminus (\cup_\F Q_j))$ makes sense.
We now address the case in which both the smallness condition \eqref{sq-functionsmall} and the geometric condition \eqref{Corona-bad-cubes} are satisfied.
Consider the stopping tree $\sbf$ provided by Lemma \ref{lemmastoptime}. By \eqref{sq-functionsmall} and the definition \eqref{dy-treesqfunction} of the truncated square function $\mathcal{A}_{\sbf}(\cdot)=\mathcal{A}^M_{\sbf}(\cdot)$, we have the uniform bound
\begin{equation*}
\iint_{U_{Q}^M} |{\Bb_*}(Y)|^2 \delta(Y)^{1-n}\,dY\,\leq\,
\mathcal{A}_{\sbf}({\bf \Bb_*})^2(x)\,\leq 2b\,, 
\end{equation*}
for a.e. $x \in Q \in \sbf$. Since $U_Q\subset U_Q^M$, this implies
\begin{equation}\label{UQbbound}
\iint_{U_{Q}} |{\Bb_*}(Y)|^2 \delta(Y)^{1-n}\,dY \leq 2b, \qquad \forall \, Q\in\sbf.
\end{equation}
The Whitney region $U_Q$ is a finite union of dilated Whitney cubes, and $\delta(Y) \approx \ell(Q)$ on $U_Q$. We subdivide them into a cover $U_Q = \bigcup_{I \in \mathcal{C}} I$ by closed Euclidean cubes of side length $\ell(I) \approx \ell(Q)/N$. Here $N$ is fixed large enough so that $|Z - Y| < \delta(Y)/4$ for all $Y, Z \in I$. Since $|I| \approx \ell(Q)^{n+1}$ and $\delta(Y) \approx \ell(Q)$ on each $I \in \mathcal{C}$, we rewrite \eqref{UQbbound} as
\[
\frac{1}{|I|} \iint_I |\delta(Y)\, \Bb_*(Y)|^2 \, dY \lesssim b, \qquad I \in \mathcal{C}.
\]
Hence each cube $I$ contains a point $Y_I \in I$ with $\delta(Y_I)\,\Bb_*(Y_I) \lesssim \sqrt{b}$. By our choice of $N$, we have $I \subset B(Y_I, \delta(Y_I)/4)$. Using \eqref{bstardef} and $\delta(Y) \approx \delta(Y_I) \approx \ell(Q)$ on $I$, we obtain
\[
|\Bb(Y)| \leq \Bb_*(Y_I) \lesssim \frac{\sqrt{b}}{\delta(Y_I)} \approx \frac{\sqrt{b}}{\delta(Y)}, \qquad \text{for a.e. } Y \in I.
\]
Since the cubes $I$ cover $U_Q$, this bound holds for a.e.\ $Y \in U_Q$, and hence on $\Omega_{\sbf}$. Moreover, $\delta_\star(Y) := \dist(Y, \pom_{\sbf}) \leq \delta(Y)$, so $|\Bb(Y)| \lesssim \sqrt{b}/\delta_\star(Y)$ for a.e.\ $Y \in \Omega_{\sbf}$. Using this bound, \eqref{sq-functionsmall}, and Corollary \ref{corsawtooth}, we choose $b = c\eps^2$ with a small uniform constant $c > 0$. Then $\Bb$ is $\eps$-small with respect to $\hm_{0,\star} := \hm_{L_0, \Omega_{\sbf}}^{X_0}$ in $\Omega_{\sbf}$ (Definition \ref{epsmall}). For $\eps \leq \eps_0$, Theorem \ref{Tauxsmall} in $\Omega_{\sbf}$ gives
\begin{equation}\label{sawtoothainfinity}
\hm^{X_0}_{L, \Omega_{\sbf}} =: \hm_{\star} \in A_\infty(\pom_{\sbf}, \hm_{0,\star}).
\end{equation}
We let $\hm^X:=\hm^X_{L,\Omega}$ and $\hm_\star^X:=\hm^X_{L,\Omega_{\sbf}}$ denote the elliptic measures for the operator $L$ with pole at $X$, relative to the domain $\Omega$ and the sawtooth domain $\Omega_{\sbf}$, respectively.
Similarly, we let $\hm_0^X:=\hm^X_{L_0,\Omega}$ and $\hm_{0,\star}^X:=\hm^X_{L_0,\Omega_{\sbf}}$ denote the corresponding elliptic measures for the operator $L_0$.
In the specific case where the pole is the fixed reference point $X_0 \in U_{Q_0}$ (as chosen in Remark \ref{x0fix}), we simplify the notation by omitting the superscript and writing
\[
\hm:=\hm^{X_0}, \quad \hm_\star := \hm_\star^{X_0}, \quad \hm_0:=\hm_0^{X_0}, \quad \text{and} \quad \hm_{0,\star} :=\hm_{0,\star}^{X_0}\,.
\]
Proceeding with the proof of Theorem \ref{Tmain}, we assume the validity of the hypothesis $H[a]$. Our goal is to establish the conclusion of $H[a+b]$ for the specific cube $Q_0$ satisfying \eqref{eqQ0}. Recall that we have fixed the increment $b=c\eps^2$, with $\eps\leq \eps_0$ chosen sufficiently small to make sure that we can apply Theorem \ref{Tauxsmall} in the sawtooth domain $\om_{\sbf}$.
Suppose that $E\subset Q_0$ is a Borel set satisfying 
\begin{equation}\label{eqEample}
\ttm(E)\geq (1-\eta)\ttm(Q_0)\,,
\end{equation}
where $\eta \in (0,1)$ is a parameter to be determined (we shall eventually choose $\eta$ sufficiently small to serve as $\eta_{a+b}$).
As established in Remark \ref{x0fix}, let $X_0 \in U_{Q_0}$ be the fixed reference point. Our primary objective is to show the existence of a uniform constant $\gamma>0$ such that
\begin{equation}\label{BLforhm}
\hm(E):=\hm^{X_0}(E)\geq \gamma\,,
\end{equation}
provided that the parameter $\eta = \eta_{a+b}$ appearing in \eqref{eqEample} is chosen sufficiently small.
Once \eqref{BLforhm} is established for the fixed pole $X_0$, the Harnack chain condition combined with Harnack's inequality immediately implies the corresponding lower bound for an arbitrary pole $X \in U_{Q_0}$ (with $\gamma$ replaced by $c\gamma =: \gamma_{a+b}$, where $c$ is a uniform constant). This will complete the verification of the inductive step $H[a+b]$.

We now turn to the proof of \eqref{BLforhm}. Recall that we have applied Lemma \ref{lemmastoptime} to $Q_0$. By the stopping condition \eqref{Corona-bad-cubes} relative to the ``bad'' cubes, and noting that $a$ is bounded by $M_2$ (see \eqref{ThetaQdef}), we have the estimate
\begin{equation*}
\ttm \bigg(\bigcup_{Q_j \in \F_{bad}}Q_j\bigg)
\leq \frac{a+b}{a+2b}\, \ttm(Q_0)\,\leq \,\frac{M_2+b}{M_2+2b}\, \ttm(Q_0)\,=:
(1-\theta)\,\ttm(Q_0)\,,
\end{equation*}
where $\theta = \frac{b}{M_2+2b} \in (0,1)$ is a uniform constant depending only on $M_2$ and $b$.
Since $Q_0$ is the disjoint union of $\bigcup_{Q_j \in \F_{bad}} Q_j$, $\bigcup_{Q_j \in \F_{good}} Q_j$ (where $\F_{good}:= \F \setminus \F_{bad}$), and $Q_0 \setminus \bigcup_{Q_j \in \F} Q_j$, the bound above implies that
\[
\ttm\left(\bigcup_{Q_j \in \F_{good}} Q_j\right) + \ttm\left(Q_0 \setminus \bigcup_{Q_j \in \F} Q_j\right) \geq \theta\,\ttm(Q_0)\,.
\]
Consequently, one of the following two cases must hold.

 \smallskip
\noindent {\bf Case 1}:
\begin{equation}\label{case1}
 \ttm \Big(\bigcup_{Q_j \in \F_{good}}Q_j\Big) \geq \frac{\theta}{2} \ttm (Q_0)\,,
\end{equation}

 \smallskip
\noindent {\bf Case 2}:
\begin{equation}\label{case2}
 \ttm \left(Q_0\setminus \bigcup_{Q_j \in \F} Q_j \right) \geq \frac{\theta}{2} \ttm (Q_0)\,.
\end{equation}

\noindent{\em Proof of $H[a] \!\!\implies \!\!H[a+b]$ in Case 1}.
Suppose that \eqref{eqEample} and \eqref{case1} hold. Note that by definition,
\[
 \F_{good}:=
\left\{Q_j\in\F:\,\fint_{Q_j}\mathcal{A}^{short}_{Q_j}({\bf B_*})^2 d\ttm \leq\,a\right\}\,.
\]
Then for $\eta>0$ sufficiently small, we discard the cubes where the density condition fails, and extract an ``extra good'' subset $\F_{eg}\subset \F_{good}$ such that for each $Q_j\in\F_{eg}$, there is a specific child $Q_j'$ satisfying the following three estimates
\begin{equation}\label{feg}
 \ttm \Big(\bigcup_{Q_j\in \F_{eg}}Q'_j\Big) \gtrsim_{a,\theta,\eta} \ttm(Q_0)\,,
\end{equation}
\begin{equation}\label{feg2}
\fint_{Q'_j}\mathcal{A}_{Q'_j}({\bf B_*})^2 d\ttm \, \leq \, a\,,
\end{equation}
and
\begin{equation}\label{feg3}
\ttm(E\cap Q'_j) \geq (1-\eta_a) \ttm(Q_j')\,.
\end{equation}

To verify \eqref{feg}, \eqref{feg2}, and \eqref{feg3}, recall that every cube $Q_j \in \F_{good}$ satisfies $\fint_{Q_j} \mathcal{A}^{short}_{Q_j}(\Bb_*)^2 \, d\ttm \leq a$, and that in Case 1 we have
\begin{equation}\label{eq:good_mass_assumption}
\ttm\left(\bigcup_{Q_j \in \F_{good}} Q_j\right) \,\geq\, \frac{\theta}{2}\, \ttm(Q_0)\,.
\end{equation}
For each $Q_j \in \F_{good}$, splitting the integral over the dyadic children $\ch(Q_j)$ of $Q_j$ gives
\[
a \,\geq\, \fint_{Q_j} \mathcal{A}^{short}_{Q_j}(\Bb_*)^2 \, d\ttm \,=\, \frac{1}{\ttm(Q_j)} \sum_{Q' \in \ch(Q_j)} \int_{Q'} \mathcal{A}^{short}_{Q_j}(\Bb_*)^2 \, d\ttm\,.
\]
For each $Q_j\in\F_{good}$, choose a child $Q'_j\in\ch(Q_j)$ on which
$\mathcal{A}^{short}_{Q_j}(\Bb_*)^2$ has the smallest $\ttm$-average.
On $Q'_j$ we have
$\mathcal{A}_{Q'_j}(\Bb_*)\leq\mathcal{A}^{short}_{Q_j}(\Bb_*)$.
Thus
\[
\fint_{Q'_j}\mathcal{A}_{Q'_j}(\Bb_*)^2\,d\ttm
\leq \fint_{Q_j}\mathcal{A}^{short}_{Q_j}(\Bb_*)^2\,d\ttm
\leq a.
\]
This proves \eqref{feg2}.

Set $F:=Q_0\setminus E$. By \eqref{eqEample}, we have
$\ttm(F)\leq\eta\,\ttm(Q_0)$. Let $\F_{discard}$ be the subcollection
of cubes $Q_j\in\F_{good}$ for which
$\ttm(F\cap Q'_j)>\eta_a\,\ttm(Q'_j)$. These are exactly the cubes
whose chosen child does not satisfy \eqref{feg3}.
Because $Q'_j$s are pairwise disjoint subsets of $Q_0$, we have
\[
\sum_{Q_j \in \F_{discard}} \ttm(Q'_j) \leq \frac{1}{\eta_a} \sum_{Q_j \in \F_{good}} \ttm(Q'_j \setminus E) \leq \frac{1}{\eta_a}\,\ttm(F) \leq \frac{\eta}{\eta_a}\,\ttm(Q_0).
\]
By the doubling property of $\ttm$, there exists a uniform constant $C_{db} \geq 1$ such that $\ttm(Q_j) \leq C_{db}\,\ttm(Q'_j)$ for every $j$. It then follows that
\[
\sum_{Q_j \in \F_{discard}} \ttm(Q_j) \leq C_{db} \frac{\eta}{\eta_a}\,\ttm(Q_0).
\]
We define $\F_{eg} := \F_{good} \setminus \F_{discard}$. Using \eqref{eq:good_mass_assumption}, we get
\[
\ttm\left(\bigcup_{Q_j \in \F_{eg}} Q_j\right) \geq \ttm\left(\bigcup_{Q_j \in \F_{good}} Q_j\right) - \sum_{Q_j \in \F_{discard}} \ttm(Q_j) \geq \left(\frac{\theta}{2} - C_{db} \frac{\eta}{\eta_a}\right) \ttm(Q_0).
\]
We pick $\eta \leq \frac{\theta \eta_a}{4 C_{db}}$, so that $\ttm(\bigcup_{Q_j \in \F_{eg}} Q_j) \geq \frac{\theta}{4}\ttm(Q_0)$. Using the doubling bound $\ttm(Q'_j) \geq C_{db}^{-1} \ttm(Q_j)$ once more gives \eqref{feg}. By construction, both \eqref{feg2} and \eqref{feg3} also hold for every $Q_j \in \F_{eg}$.

We may therefore apply the hypothesis $H[a]$ to such $Q'_j$ to deduce that
\begin{equation}\label{feg4}
\inf_{X\in U_{Q'_j}}\hm^X(E\cap Q'_j) \geq \gamma_a\,.
\end{equation}

By a standard covering argument, we may extract a further
``extra good separated'' subcollection $\F_{egs}\subset \F_{eg}$, such that
for some sufficiently large constant $N_0\gg 1$ to be chosen momentarily (depending as usual only on allowable parameters),
\begin{equation}\label{eqseparate}
\dist(Q_{j_1},Q_{j_2}) \geq N_0 \max(\diam Q_{j_1},\diam Q_{j_2})
\end{equation}
for distinct $Q_{j_1},Q_{j_2} \in \F_{egs}$, and
\begin{equation}\label{eqegs}
\sum_{Q_j\in \F_{egs}} \ttm(Q_j) =
 \ttm \left(\bigcup_{Q_j\in \F_{egs}}Q_j\right)
 \approx
\sum_{Q_j\in \F_{egs}} \ttm(Q_j') =
 \ttm \left(\bigcup_{Q_j\in \F_{egs}}Q'_j\right) \gtrsim_{a,\theta,\eta,N_0} \ttm(Q_0)\,,
\end{equation}
where we have used the doubling property $\ttm(Q_j) \approx \ttm(Q'_j)$ and the disjointness of the cubes.
We recall the face cubes $P_j\subset \pom_\sbf$ given in Proposition \ref{prop:Pi-proj}.
We choose $N_0$ large enough,
depending on the implicit constants in \eqref{eqpj}, such that
for any distinct $Q_{j_1},Q_{j_2} \in \F_{egs}$, we have
\begin{equation}\label{eqpjseparate}
\dist(P_{j_1},P_{j_2}) \,\geq \, \max(\diam Q_{j_1},\diam Q_{j_2})\,.
\end{equation}
Recall that $E\subset Q_0$ satisfies \eqref{eqEample}. For nonnegative continuous boundary data on $\pom$, restrict the solution to $\Omega_\sbf$ and retain only the contribution of $P_j$ in its representation there. By regularity of the measures this gives $\hm(F)\ge\int_{P_j}\hm^Y(F)\,d\hm_\star(Y)$ for Borel $F$. Using the disjointness of the cubes, we obtain
\begin{equation}
\hm(E) \,\geq\, \sum_{Q_j\in \F_{egs}} \hm(E\cap Q_j')
\,\geq\,
\sum_{Q_j\in \F_{egs}} \int_{P_j} \hm^{Y}(E\cap Q_j') \,
d\hm_\star(Y).
\end{equation}
Next, we invoke the inductive hypothesis estimate \eqref{feg4}. By combining this with Harnack's inequality, we obtain the uniform estimate
\[
\hm^{Y}(E\cap Q_j') \gtrsim \gamma_a \qquad \text{for all } Y \in P_j\,.
\]
Therefore,,  by summing over the collection, we get
\begin{equation}\label{hmotohmos}
\hm(E) \gtrsim \sum_{Q_j\in \F_{egs}} \hm_\star(P_j)
= \hm_\star\left(\bigcup_{Q_j\in \F_{egs}} P_j\right)=:
\hm_\star(E_\sbf)\,,
\end{equation}
where we have defined $E_\sbf:= \bigcup_{Q_j\in \F_{egs}} P_j$.
Thus, in this case, the proof of the induction step reduces to establishing the bound
\begin{equation}\label{eq5.37}
\hm_\star(E_\sbf) \gtrsim 1\,.
\end{equation}

To prove \eqref{eq5.37}, write $\mu := \hm_{0,\star}$ and $\nu := \hm_\star$. Pick a dyadic generation on $\pom_\sbf$ of side length $c\delta_\star(X_0)$, with $c > 0$ small enough so that $X_0 \in \Omega_\sbf \setminus C_1 \widetilde{B}_Q$ for every cube $Q$ in this generation, where $\widetilde{B}_Q = B(x_Q, \Xi r_Q)$ is as in \eqref{deltaQ3} and $C_1 \geq 4$ is a sufficiently large dimensional constant so that both \eqref{sawtoothainfinity} (Definition \ref{deflocalAinfty}) and the doubling property of Lemma \ref{lemmadouble} apply to $\mu$ and $\nu$ on $Q$ and all its dyadic descendants.  Since $\delta_\star(X_0) \approx \diam(\pom_\sbf)$, Lemma \ref{lemma:dyadiccubes} \textup{(b)}, \textup{(d)} imply that this generation consists of a uniformly bounded number $N$ of pairwise disjoint cubes.  Moreover,  $\Bb$ on $\Omega_\sbf$ satisfies \eqref{smallptwise}. For each cube $Q$ in this generation, let $B_Q = B(x_Q, r_Q)$ and $\Delta_Q = B_Q \cap \pom_\sbf \subset Q$ be as in \eqref{deltaQ}--\eqref{cube-ball}, and let $Y_Q \in \Omega_\sbf$ be a corkscrew point relative to $\frac{1}{2}B_Q$. Applying Lemma \ref{Bourgainhm} to $L$ in $\Omega_\sbf$ gives $\hm_\star^{Y_Q}(\Delta_Q) \gtrsim 1$.

Note that $\delta_\star(Y_Q) \approx \delta_\star(X_0) \approx \diam(\pom_\sbf)$. We join $Y_Q$ to $X_0$ by a Harnack chain and apply Lemma \ref{Moser} to obtain $\nu(Q) \geq \nu(\Delta_Q) \gtrsim 1$ uniformly for every cube $Q$ in this generation.  Next, let $Q$ be any dyadic descendant of a cube in this generation. Then $\Delta_Q \subset Q \subset \widetilde{B}_Q \cap \pom_\sbf$. By \eqref{sawtoothainfinity} on $\widetilde{B}_Q \cap \pom_\sbf$ and the doubling property of $\mu$ and $\nu$, we have
\begin{equation}\label{eq:nu-upper}
\frac{\nu(F)}{\nu(Q)} \lesssim \left(\frac{\mu(F)}{\mu(Q)}\right)^\theta, \qquad \forall\, F \subset Q.
\end{equation}
To obtain \eqref{ainfinityforhmstar}, we now prove the reverse bound $\nu(F)/\nu(Q) \gtrsim (\mu(F)/\mu(Q))^\alpha$ by a dyadic stopping-time argument. Let $\mathcal{S}_1(Q)$ be the family of maximal sub-cubes $Q' \subset Q$ such that
\begin{equation}\label{eq:S1-stop}
\frac{\nu(Q')}{\mu(Q')} < \frac{1}{2}\,\frac{\nu(Q)}{\mu(Q)}.
\end{equation}

Put $E_1(Q) := \bigcup_{Q' \in \mathcal{S}_1(Q)} Q'$. Since the cubes in $\mathcal{S}_1(Q)$ are pairwise disjoint subsets of $Q$, summing \eqref{eq:S1-stop} over $Q' \in \mathcal{S}_1(Q)$ gives
\[
 \nu(E_1(Q))=\sum_{Q'\in\mathcal{S}_1(Q)}\nu(Q')
 \leq\frac{\nu(Q)}{2\mu(Q)}\sum_{Q'\in\mathcal{S}_1(Q)}\mu(Q')
 \leq\frac12\nu(Q).
\]
Hence $\nu(Q\setminus E_1(Q))\geq\nu(Q)/2$. Applying \eqref{eq:nu-upper} to $Q \setminus E_1(Q)$, we find a uniform constant $b_1 \in (0, 1)$ such that $\mu(Q \setminus E_1(Q)) \geq b_1\,\mu(Q)$. That is,
\[
\mu(E_1(Q)) \leq (1 - b_1)\,\mu(Q).
\]
For each $Q' \in \mathcal{S}_1(Q)$, maximality implies that its dyadic parent $\widehat{Q'} \subset Q$ satisfies $\nu(\widehat{Q'})/\mu(\widehat{Q'}) \geq \frac{1}{2}\nu(Q)/\mu(Q)$. Since $\nu$ is dyadically doubling and $\mu(Q') \leq \mu(\widehat{Q'})$, there is a uniform constant $c_1 \in (0, 1/2]$ such that
\begin{equation}\label{numuQ}
\frac{\nu(Q')}{\mu(Q')} \geq c_1\,\frac{\nu(Q)}{\mu(Q)}, \qquad \forall\, Q' \in \mathcal{S}_1(Q).
\end{equation}
Set 
\[
\mathcal{S}_0(Q) := \{Q\}\quad \mbox{and}\quad E_0(Q) := Q\, , 
\]
and for $k \geq 1$ define inductively 
\[
\mathcal{S}_k(Q) := \bigcup_{Q' \in \mathcal{S}_{k-1}(Q)} \mathcal{S}_1(Q') \quad \mbox{and}\quad E_k(Q) := \bigcup_{Q' \in \mathcal{S}_k(Q)} Q'\, . 
\]
Iterating $\mu(E_1(Q')) \leq (1 - b_1)\mu(Q')$ and \eqref{numuQ} gives $\mu(E_j(Q)) \leq (1 - b_1)^j \mu(Q)$ and $\nu(Q')/\mu(Q') \geq c_1^k \nu(Q)/\mu(Q)$ for every $Q' \in \mathcal{S}_k(Q)$ and $k \geq 0$. For any $j \geq 1$ and any $x \in Q \setminus E_j(Q)$, there is a unique $0 \leq m \leq j - 1$ and a cube $Q' \in \mathcal{S}_m(Q)$ such that $x \in Q' \setminus E_1(Q')$. By \eqref{eq:S1-stop} applied to $Q'$, every dyadic cube $R \subset Q'$ containing $x$ satisfies
\[
\frac{\nu(R)}{\mu(R)} \geq \frac{1}{2}\,\frac{\nu(Q')}{\mu(Q')} \geq \frac{1}{2}\,c_1^m\,\frac{\nu(Q)}{\mu(Q)} \geq c_1^j\,\frac{\nu(Q)}{\mu(Q)}.
\]
Since $\nu \ll \mu$ on $Q$ by \eqref{eq:nu-upper} and $\mu$ is doubling, \eqref{deltaQ} and the Lebesgue differentiation theorem give $\frac{d\nu}{d\mu}(x) \geq c_1^j \frac{\nu(Q)}{\mu(Q)}$ for $\mu$-almost every $x \in Q \setminus E_j(Q)$. Given a Borel set $F \subset Q$ with $\mu(F) > 0$, choose the smallest integer $j \geq 1$ with $(1 - b_1)^j \leq \frac{1}{2}\mu(F)/\mu(Q)$, so that $\mu(F \setminus E_j(Q)) \geq \frac{1}{2}\mu(F)$. Integrating $d\nu/d\mu$ over $F \setminus E_j(Q)$ gives 
\begin{equation}\label{eq:numu-alpha}
\nu(F)/\nu(Q) \gtrsim (\mu(F)/\mu(Q))^\alpha
\end{equation}
for a uniform exponent $\alpha > 0$.  Since the $N$ cubes in our chosen generation partition $\pom_\sbf$ (see the paragraph below \eqref{eq5.37}), there exists a cube $Q$ in this generation such that $\mu(E_\sbf \cap Q) \geq \frac{1}{N}\,\mu(E_\sbf)$. Applying  \eqref{eq:numu-alpha} to $F = E_\sbf \cap Q$, and using $\mu(Q) \leq \mu(\pom_\sbf)$ together with $\nu(Q) \gtrsim 1 = \nu(\pom_\sbf)$, we obtain
\begin{equation}\label{ainfinityforhmstar}
\hm_\star(E_\sbf) \,\gtrsim\,
\left(\frac{\hm_{0,\star}(E_\sbf)}{\hm_{0,\star}(\pom_{\sbf})}\right)^{\!\alpha}
\hm_{\star}(\pom_{\sbf})\,.
\end{equation}
Since both $\hm_\star$ and $\hm_{0,\star}$ are probability measures supported on $\pom_{\sbf}$, the problem reduces to proving that
\begin{equation}\label{hm0starbound}
\hm_{0,\star}(E_\sbf) \gtrsim 1\,.
\end{equation}
We shall establish this using the projection machinery of Lemma \ref{lemma:DJK-dyadic-proj}.
For this purpose, let $\P_\F$ be the projection operator defined in \eqref{pfdef}, and let $\nu$ be the measure defined in \eqref{defi:nu-bar}, so that its projection $\P_{\F}\nu$ is given by \eqref{defi-proj-nubar}. We set
\begin{equation}\label{eq5.45}
E_1:= E \cap \left(\bigcup_{Q_j\in\F_{egs}} Q_j'\right)\,.
\end{equation}
We then compute the measure of this set under the projection. Recall that for each $Q_j \in \F_{egs}$, the density estimate \eqref{feg3} holds. Combining this with the definition of $\P_\F \nu$ and the disjointness of the face cubes $P_j$ (see \eqref{eqpjseparate}), we obtain
\begin{equation*}
\P_\F\nu(E_1) =
\sum_{Q_j\in\F_{egs}} \frac{\ttm(E\cap Q'_j)}{\ttm(Q_j)}\,
\hm_{0,\star}(P_j) \approx
\sum_{Q_j\in\F_{egs}}
\hm_{0,\star}(P_j) =
\hm_{0,\star}(E_\sbf)\,.
\end{equation*}
Thus, proving \eqref{hm0starbound} is equivalent to showing that
\begin{equation*}
\P_\F\nu(E_1) \gtrsim 1.
\end{equation*}
To achieve this, we first invoke the projection inequality \eqref{dyadic-DJK:proj} with $Q=Q_0$, which gives
\[
\P_\F\nu(E_1) \gtrsim
\left(\frac{\P_\F \hm_0(E_1)}{\P_\F
\hm_0(Q_0)}\right)^{\rho} \P_\F\nu(Q_0)\,.
\]
Consequently, the proof reduces to verifying the following pair of claims (where implicit constants depend only on allowable parameters).

 \smallskip
\noindent{\bf Claim 1A}:
\begin{equation}\label{eq5.47}
\frac{\P_\F \hm_0(E_1)}{\P_\F
\hm_0(Q_0)} \,\gtrsim\, 1\,,
\end{equation}
and

 \smallskip
\noindent{\bf Claim 1B}:
\begin{equation}\label{eq5.48}
\P_\F\nu(Q_0) \gtrsim 1\,.
\end{equation}
\begin{proof}[Proof of Claim 1A]
We use the hypothesis $\hm_0 \in A_\infty(\pom, d\ttm)$ in $\Omega$ with $\hm_0 = \hm_0^{X_0}$. Since $\delta(X_0) \approx \ell(Q_0)$ by Remark \ref{x0fix}, we may subdivide $Q_0$ a fixed number $k_0$ of dyadic generations into a uniformly bounded number $N_1$ of pairwise disjoint sub-cubes $\{R_i\}_{i=1}^{N_1}$ such that $X_0 \in \Omega \setminus C_1 \widetilde{B}_{R_i}$ for every $i = 1, \dots, N_1$, where $\widetilde{B}_{R_i}$ is as in \eqref{deltaQ3} and $C_1 \geq 4$ is a sufficiently large dimensional constant so that both Definition \ref{deflocalAinfty} and Lemma \ref{lemmadouble} apply to $\hm_0$ on $R_i$ and all its dyadic descendants. For each $i$, let $B_{R_i}$ and $\Delta_{R_i} = B_{R_i} \cap \pom \subset R_i$ be as in \eqref{deltaQ}--\eqref{cube-ball}, and let $Y_i \in \Omega$ be a corkscrew point relative to $\frac{1}{2}B_{R_i}$. Applying Lemma \ref{Bourgainhm} to $L_0$ in $\Omega$ gives $\hm_0^{Y_i}(\Delta_{R_i}) \gtrsim 1$. Since $\delta(Y_i) \approx \ell(R_i) \approx \ell(Q_0) \approx \delta(X_0)$, connecting $Y_i$ to $X_0$ by a Harnack chain and applying Lemma \ref{Moser} gives $\hm_0(R_i) \geq \hm_0(\Delta_{R_i}) \gtrsim 1$ for every $i$. On each $R_i$, the same dyadic stopping-time argument used to prove \eqref{ainfinityforhmstar}, now with $\mu = \ttm$ and $\nu = \hm_0$, gives a uniform exponent $\alpha_0 > 0$ such that $\hm_0(F)/\hm_0(R_i) \gtrsim (\ttm(F)/\ttm(R_i))^{\alpha_0}$ for all Borel sets $F \subset R_i$. Consequently, if a Borel set $G \subset Q_0$ satisfies $\ttm(G) \geq c_0\,\ttm(Q_0)$ for some $c_0 \in (0, 1)$, then picking $i \in \{1, \dots, N_1\}$ with $\ttm(G \cap R_i) \geq \frac{1}{N_1}\ttm(G) \geq \frac{c_0}{N_1}\ttm(R_i)$ and using $\hm_0(R_i) \gtrsim 1 \geq \hm_0(Q_0)$, we obtain
\begin{equation}\label{eq:claim1A-lower}
\hm_0(G) \geq \hm_0(G \cap R_i) \gtrsim \left(\frac{\ttm(G \cap R_i)}{\ttm(R_i)}\right)^{\alpha_0} \hm_0(R_i) \gtrsim \left(\frac{c_0}{N_1}\right)^{\alpha_0} \hm_0(Q_0)\,.
\end{equation}
Recall the definition of the set $E_1$ in \eqref{eq5.45} and the projection operator $\P_\F$ in \eqref{pfdef}. Calculating the projection of $\hm_0$ restricted to $E_1$, we find
\begin{align*}
\P_\F \hm_0(E_1) \,&=\,
\sum_{Q_j\in\F_{egs}} \frac{\ttm(E\cap Q'_j)}{\ttm(Q_j)}\,
\hm_0(Q_j)
\\[4pt]
&\approx \sum_{Q_j\in\F_{egs}} \hm_0(Q_j)\, =\,
\hm_0\left(\bigcup_{Q_j \in \F_{egs}} Q_j\right) \\[4pt]
&\gtrsim\, \hm_0(Q_0)
\,=\, \P_\F\hm_0(Q_0)\,.
\end{align*}
In the second line, we used the density estimate \eqref{feg3} to bound the ratio $\ttm(E\cap Q'_j)/\ttm(Q_j)$ from below.
In the third line, we applied \eqref{eq:claim1A-lower} to $G = \bigcup_{Q_j \in \F_{egs}} Q_j$ together with \eqref{eqegs}. Finally, the equality $\hm_0(Q_0) = \P_\F\hm_0(Q_0)$ follows from \eqref{mu=pmuoncubes}, since $Q_0$ is the top cube and is not contained in any stopping cube. Thus Claim 1A holds.
\end{proof}
\begin{proof}[Proof of Claim 1B]
We begin by evaluating the projection measure $\P_\F\nu$ on the top cube $Q_0$. Applying the definition \eqref{defi-proj-nubar} (and noting that the ratio of measures is $1$ for each $Q_j \subset Q_0$), we have
\begin{align} \label{eq5.54}
\P_\F\nu(Q_0)
&= \hm_{0,\star}\left(Q_0\setminus \bigcup_\F Q_j\right) +
\sum_{Q_j \in \F}  \hm_{0,\star}(P_j) \notag \\[4pt]
&\gtrsim \,
\hm_{0,\star}\left(Q_0\setminus \bigcup_\F Q_j\right) +
\sum_{Q_j \in \F}  \hm_{0,\star}(M P_j)\,.
\end{align}
In \eqref{eq5.54}, doubling of $\hm_{0,\star}$ on $\pom_\sbf$ gives $\hm_{0,\star}(M P_j)\lesssim\hm_{0,\star}(P_j)$ for the dilation factor $M$ in Corollary \ref{corPj}.
Let $\Delta_\star \subset \pom_\sbf$ be the surface ball identified in Proposition \ref{prop:Pj2}. According to Corollary \ref{corPj}, the union of the dilated balls $M P_j$ and the set $Q_0 \setminus (\cup_\F Q_j)$ essentially covers $\Delta_\star$. Thus, combining \eqref{eq5.54} with the covering property from Corollary \ref{corPj}, we obtain
\begin{equation}\label{eq5.55a}
\P_\F\nu(Q_0) \gtrsim \hm_{0,\star}(\Delta_\star) \gtrsim 1\,.
\end{equation}
The final inequality follows from Lemma \ref{Bourgainhm} applied to $L_0$ in $\Omega_\sbf$. This establishes Claim 1B.
\end{proof}
We have thus completed the proof of the inductive step in the scenario of Case 1.

\noindent{\em Proof of $H[a] \!\!\implies \!\!H[a+b]$ in Case 2}.
 We now turn to Case 2, where \eqref{case2} holds.
We define the portion of $E$ lying strictly outside the stopping cubes as $E' := E \setminus (\cup_\F Q_j)$. Using \eqref{eqEample} with a sufficiently small $\eta$ depending on $\theta$, we first have
\begin{equation}\label{Ecase2}
\ttm(E') = \ttm\left( E \cap \left(Q_0 \setminus \bigcup_\F Q_j\right) \right) \ge \ttm\left(Q_0 \setminus \bigcup_\F Q_j\right) - \ttm(Q_0 \setminus E) \ge \frac{\theta}{2} \ttm(Q_0) - \eta \ttm(Q_0) \ge \frac{\theta}{4} \ttm(Q_0)\,.
\end{equation}
Since $E'\subset\pom\cap\pom_\sbf$, we have $\hm(E)\ge\hm_\star(E')$. Using the finite partition by dyadic cubes from the proof of \eqref{ainfinityforhmstar}, select a cube $Q_i^\star$ carrying at least $\hm_{0,\star}(E')/N$. The local lower bound applied to $E'\cap Q_i^\star$ and $\hm_\star(Q_i^\star)\gtrsim1$ give
\begin{equation}\label{ainfinityforhmstar2}
\hm(E)\ge\hm_\star(E')\gtrsim \hm_{0,\star}(E')^\alpha .
\end{equation}
Thus, as in Case 1, the proof reduces to establishing the lower bound:
\begin{equation}\label{hm0starbound2}
\hm_{0,\star}(E') \gtrsim 1\,.
\end{equation}
To establish this, observe that for the set $E' \subset \pom \cap \pom_{\sbf}$, the projection measure $\P_\F\nu$ coincides precisely with $\hm_{0,\star}$ (see \eqref{defi-proj-nubar}). Applying the projection inequality \eqref{dyadic-DJK:proj} with $Q=Q_0$, we obtain:
\[
\hm_{0,\star}(E') = \P_\F\nu(E') \gtrsim
\left(\frac{\P_\F \hm_0(E')}{\P_\F
\hm_0(Q_0)}\right)^{\rho} \P_\F\nu(Q_0)\,.
\]
Next, we evaluate the term in the parentheses. Since $E'$ is disjoint from every $Q_j\in\F$, the definition \eqref{pfdef} gives $\P_\F \hm_0(E')=\hm_0(E')$, while the identity \eqref{mu=pmuoncubes}, applied to the top cube $Q_0$, gives $\P_\F\hm_0(Q_0)=\hm_0(Q_0)$. Therefore,
\[
\frac{\P_\F \hm_0(E')}{\P_\F
\hm_0(Q_0)} = \frac{\hm_0(E')}{\hm_0(Q_0)} \approx 1\,.
\]
The final equivalence follows from \eqref{Ecase2} and \eqref{eq:claim1A-lower} applied to $G = E'$. Finally, as established previously in \eqref{eq5.55a}, we have the lower bound $\P_\F\nu(Q_0) \gtrsim 1$. Combining these estimates gives \eqref{hm0starbound2}. This concludes the proof that $H[a]\!\!\implies \!\!H[a+b]$ in Case 2.

Thus, the implication $H[a]\!\!\implies \!\!H[a+b]$ holds in both cases. 
This finishes the proof that $\hm_k \in \text{weak-}A_{\infty}(\pom, d\ttm)$ for each operator $L_k$.

By Lemma \ref{BLlemma} with $\mu = \ttm$, we have $\hm \in \text{weak-}A_\infty(\pom, d\ttm)$ locally, that is, \eqref{eq:weakAinfty} holds. By Corollary \ref{cor:doubling} in Appendix \ref{doublingforhm}, the measure $\hm$ also satisfies the local doubling property \eqref{eq7.hmdouble}. Combining this with Remark \ref{rem:weakAinfty_doubling}, we conclude that $\hm \in A_\infty(\pom, d\ttm)$ locally, and hence $\hm \in RH_q(\pom, d\ttm)$ for some $q > 1$ in the sense of Definition \ref{defRHp}. In particular, $\hm^Y \ll \ttm$ on $\pom$ for every $Y \in \Omega$, and the Poisson kernel $k^Y = d\hm^Y/d\ttm$ satisfies the reverse H\"older estimate of Definition \ref{defRHp} with exponent $q > 1$. Proposition \ref{prop:Lp_solvability} in Appendix \ref{DpRHq} shows that continuous Dirichlet solvability together with this reverse H\"older bound gives the nontangential maximal estimate $\|N_* u\|_{L^s(\pom, d\ttm)} \leq C_s \|g\|_{L^s(\pom, d\ttm)}$ for every $p \leq s < \infty$, where $p = q/(q - 1)$. Hence $(D)_p$ is solvable for $L$, and in fact $(D)_s$ is solvable for every $p \leq s < \infty$. This completes the proof of Theorem \ref{Tmain}. \hfill$\Box$
\section{Proof of Theorem~\ref{TRHp_main}: the perturbation argument}
\label{S:RHp}

Recall that $\Omega \subset \ree$, $n \geq 2$, is a bounded $1$-sided NTA domain satisfying the uniform $2$-fatness condition, and $L = -\dv(A \nabla) + \Bb \cdot \nabla = L_0 + \Bb \cdot \nabla$ is as in \eqref{Ldef} with $A$ satisfying \eqref{uniellip}. As before, $\hm^X_0$ and $\hm^X$ denote the elliptic measures at $X \in \Omega$ associated with $L_0$ and $L$, respectively, and $\ttm$ is a doubling measure on $\pom$. Under the assumption of Theorem \ref{TRHp_main}, the Dirichlet problem $(D)_p(\pom, d\ttm)$ is solvable for $L_0$. Recall also that $\Delta(x, r) = B(x, r) \cap \pom$ for $x \in \pom$ and $r > 0$, and $\Delta_Y = B(Y, 10\delta(Y)) \cap \pom$ for $Y \in \Omega$.

Note that by definition of the non-tangential approach regions (see
Definition \ref{conentmaxdef}),
\begin{equation}\label{zDYconeequiv}
z\in \Delta_Y \,\iff \, Y\in\Gamma(z)\,, \quad z\in\pom\,,\,\,Y\in\Omega\,.
\end{equation}

\begin{remark}\label{NMremark}
For future reference, we record a simple consequence of the latter fact. 
Let $B=B(z_0,r)$ with $z_0\in\pom$, and suppose that
 $\ttm_1$ and $\ttm_2$ are two Radon measures defined on
$\pom$, with $\ttm_1\ll\ttm_2$, and $h:= d\ttm_1/d\ttm_2$,
such that $\ttm_2$ satisfies the (local) doubling estimate
\[
\ttm_2(2\Delta')\lesssim \ttm_2(\Delta')\,,
\]
uniformly for all $\Delta':=B'\cap\pom$ for which
$2B'\subset 50B:=B(z_0,50r)$.
Then \eqref{zDYconeequiv} implies that for  any $z\in\pom$,
\begin{equation}\label{NMestimate}
1_{B\cap\Omega}(Y)\, \frac{\ttm_1(\Delta_Y)}{\ttm_2(\Delta_Y)}
\,\lesssim \, 1_{11\Delta} (z) \M^{20r}_{\ttm_2}\big(h\,1_{11\Delta}\big)(z)\,,
\qquad Y\in\Gamma(z)\,,
\end{equation}
where $11\Delta:= \Delta(z_0,11r)$, and
$\M^{20r}_{\ttm_2}$ denotes the 
Hardy-Littlewood maximal operator truncated at ``height" $20r$, i.e.,
\[
\M^{20r}_{\ttm_2} f(z):= \sup_{\rho: \,0<\rho\leq 20r} \,
 \frac1{\ttm_2\big(\Delta(z,\rho)\big)}
\int_{\Delta(z,\rho)} f d\ttm_2\,.
\]
Indeed, $Y\in B$ implies that $\delta(Y)\leq |Y-z_0|<r$, and therefore,
\[
Y\in B \text{ and } \zeta\in\Delta_Y\implies
|\zeta-z_0|\leq |\zeta-Y|+|Y-z_0|< 10\delta(Y) + r <11r\,,
\]
i.e., $\zeta \in 11\Delta$. Note that in particular, we may take
$\zeta=z$, for $Y\in\Gamma(z)$.  Also, 
\[
Y\in \Gamma(z) \text{ and } \zeta\in\Delta_Y \implies
|z-\zeta|\leq |z-Y|+|Y-\zeta| < 10\delta(Y)+10\delta(Y) \leq 20r\,,
\]
i.e., $\zeta\in \Delta(z,\rho)$, with $\rho=20\delta(Y)\leq 20r$.
The doubling property of $\ttm_2$ then gives us  \eqref{NMestimate}.
\end{remark}
We now present some lemmata that will be useful in the 
proof of Theorem~\ref{TRHp_main}.  
\begin{lemma}\label{lem:carleson_weights}
Let $\ttm$ be a doubling Radon measure on $\pom$.  Suppose that \eqref{driftCarlesonSmall} holds with bound $\epsilon_p$, and that 
$\omega_0^{X}\ll \ttm$, and $k_0^X:=d\hm_0^X/d\ttm \in RH_q(\Delta, d\ttm)$, 
uniformly for every ball $B$ centered on $\pom$, 
and all $X\in \Omega\setminus 4B$, where
 $\Delta=B \cap \pom$, and
$q=p/(p-1)$.
  Then
\begin{equation}\label{eq:w_carleson_concl_balls_hm}
    \sup_{B} \sup_{X\in \Omega\setminus 200B} \,
    \frac{1}{\omega_0^{X}(\Delta)} \iint_{\Omega\cap B} |\Bb(Y)|^2\,
    \delta(Y)^{1-n} \omega_0^{X}(\Delta_Y) \,dY\, \lesssim \, \epsilon_p,
\end{equation}
where the implicit constant depends only on the uniform $RH_q(\pom, d\ttm)$ constant of $\omega_0$, the doubling constant of $\ttm$ and the local doubling constant of $\hm_0^X$ on balls separated from $X$, 
and the structural constants of the domain.  
\end{lemma}
\begin{proof}
Fix a ball $B=B(z_0,r)$  with $z_0\in\pom$,
and let $X\in \Omega\setminus 200B$.  Set $\Delta =\Delta(z_0,r):=B\cap\pom$.
Recall that $N_*$ is the non-tangential maximal operator (see
Definition \ref{conentmaxdef}), and $\M_{\ttm}$ is the Hardy-Littlewood maximal 
operator with respect to the doubling measure $\ttm$.
Then by \eqref{driftCarlesonSmall} and Carleson's lemma with respect to $\ttm$,
and then Remark \ref{NMremark},
\begin{align}\label{eq:w_carleson_concl_balls}
\begin{split}
\iint_{\Omega\cap B} |\Bb(Y)|^2\,
    \delta(Y)^{1-n} &\omega_0^{X}(\Delta_Y) \,dY 
    \,=\,
 \iint_{\Omega\cap B} |\Bb(Y)|^2\,
    \delta(Y)^{1-n}\, \frac{\omega_0^{X}(\Delta_Y)}{\ttm(\Delta_Y)}
 \, \ttm(\Delta_Y)   \,dY    \\
 &\lesssim\, \epsilon_p \int_{\pom}
 N_*\left(\frac{\omega_0^{X}(\Delta_{(\cdot)})}{\ttm(\Delta_{(\cdot)})} 1_{\Omega\cap B}\right) d\ttm \,
 \lesssim\, \epsilon_p \int_{11\Delta}\,\M_{\ttm}(k^X_0 1_{11\Delta})\,
 d\ttm \\
&  \lesssim\, 
  \epsilon_p \,\ttm(\Delta)^{1/p}
  \left( \int_{\pom}\,\left(\M_{\ttm}(k^X_0 1_{11\Delta})\right)^qd\ttm\right)^{1/q}
  \\
  &\lesssim \,   \epsilon_p \,\ttm(\Delta)^{1/p} 
    \left( \int_{11\Delta}\,
    \left(k^X_0 \right)^q d\ttm\right)^{1/q}
  \\
&  \lesssim \,\epsilon_p \,\ttm(\Delta)
     \left( \fint_{11\Delta}\,
    \left(k^X_0 \right)^q d\ttm\right)^{1/q}\,\lesssim
    \epsilon_p\, \hm_0^X(\Delta)
\end{split}
  \end{align}
where we have used 
$L^q$ boundedness
of the maximal operator, the reverse H\"older estimate
for $k_0^X$, and the fact that $\ttm$ and $\hm_0^X$ are
doubling measures.
\end{proof}
We now introduce 
a scale invariant higher integrability property of the Poisson kernel.
Given $q>1$, we say that $(\ast)_q$ holds for an operator $L$, with elliptic measure $\hm$ if for every $X\in\Omega$,
$\hm^X\ll\ttm$, and the Poisson kernel  $k^X:=d\hm^X/d\ttm$ satisfies
\[
   \left(\int_{\Delta_X}  \left(k^X\right)^q \,d\ttm\right)^{1/q} 
   \lesssim \,\ttm(\Delta_X)^{-1/p}\,,
   \leqno(\ast)_q
\]
for some uniform implicit constant where $p=q/(q-1)$. 
Set $D_X := B(X, a\delta(X)) \cap \pom$, where the aperture $a \geq 10$ will be fixed below. We write $(\ast)_{q,a}$ for the same estimate with $D_X$ in place of $\Delta_X$ on both sides. By doubling, we have $\ttm(D_X) \approx_a \ttm(\Delta_X)$. We therefore prove the estimate $(\ast)_{q,a}$ directly. 
\begin{lemma}\label{*q=Dp}
Let $\Omega \subset \ree$, $n \geq 2$, be a bounded $1$-sided NTA domain satisfying the uniform $2$-fatness condition, and let $\ttm$ be a doubling measure on $\pom$. Let $L = L_0 + \Bb \cdot \nabla$ satisfy \eqref{uniellip} and \eqref{smallptwise} with $\eps_0 > 0$ sufficiently small so that Lemma~\ref{proppde} applies.  Let $p\in(1,\infty)$, and set $q:=p/(p-1)$.
Then solvability of $(D)_p$ with respect to $\ttm$
implies $(\ast)_{q,a}$ for every $a \geq 10$. Conversely, for every sufficiently large constant $a \geq 10$, depending only on $n$, ellipticity, and the $1$-sided NTA and uniform $2$-fatness constants of $\Omega$, if $(\ast)_{q,a}$ holds, then for all $f\in C_c(\pom)$, the solution
$u(X) :=\int_{\pom}  f d\hm^X$
\begin{equation}\label{N*Mp}
N_*u(z) \lesssim \left(\M_{\ttm} (|f|^p)(z)\right)^{1/p}\,,\qquad z\in\pom\,.
\end{equation}
\end{lemma}

\begin{remark}\label{remark*q}
It is well-known that 
$(\ast)_{q,a}$ for $L_0$ is equivalent to 
\begin{equation}\label{RHqL0}
 \left(\fint_{\Delta}  \left(k_0^X\right)^q \,d\ttm\right)^{1/q} 
   \lesssim \, \fint_\Delta k_0^Xd\ttm \,= \,\frac{\hm_0^X(\Delta)}{\ttm(\Delta)}\,,
   \quad \forall X\in\Omega\setminus 4B\,,
 \end{equation}
 for any $B$ centered on $\pom$, with $\Delta=B\cap\pom$,
by the change-of-pole formula of Lemma \ref{lemmapolechange} for $L_0$. Here $k_0^X = d\hm_0^X/d\ttm$, and $a > 2/C_0$ is the constant fixed in the proof of Lemma \ref{*q=Dp} (where $C_0$ is the corkscrew constant). Let $K_1 \geq 4$ be the constant in Lemma \ref{lemmapolechange}. To see that $(\ast)_{q,a}$ implies \eqref{RHqL0}, fix a ball $B = B(x, R)$ with $x \in \pom$, $0 < R < \diam(\pom)$, and $\Delta = B \cap \pom$. Consider first any ball $B' = B(y, r)$ with $y \in \pom$, $0 < r < \diam(\pom)$, $\Delta' = B' \cap \pom$, and $X \in \Omega \setminus K_1 B'$. Let $X_{B'} \in \Omega \cap B'$ be a corkscrew point relative to $B'$, so that $\delta(X_{B'}) \geq C_0 r$. For every $z \in \Delta'$ we have $|z - X_{B'}| < 2r \leq \frac{2}{C_0}\delta(X_{B'}) < a\delta(X_{B'})$ and  $\delta(X_{B'}) < r$. Therefore, $\Delta' \subset D_{X_{B'}} \subset (a+1)\Delta'$ and $\ttm(D_{X_{B'}}) \approx_a \ttm(\Delta')$ by doubling of $\ttm$. By Lemma \ref{lemmapolechange}, $k_0^X \approx \hm_0^X(\Delta')\,k_0^{X_{B'}}$ $\ttm$-almost everywhere in $\Delta'$. Applying $(\ast)_{q,a}$ at the pole $X_{B'}$ and using $1/q + 1/p = 1$, we obtain
\begin{align*}
\left(\fint_{\Delta'} (k_0^X)^q \, d\ttm\right)^{1/q}
&\approx \hm_0^X(\Delta')\,\ttm(\Delta')^{-1/q} \left(\int_{\Delta'} (k_0^{X_{B'}})^q \, d\ttm\right)^{1/q} \\
&\leq \hm_0^X(\Delta')\,\ttm(\Delta')^{-1/q} \left(\int_{D_{X_{B'}}} (k_0^{X_{B'}})^q \, d\ttm\right)^{1/q}
\lesssim \frac{\hm_0^X(\Delta')}{\ttm(\Delta')}\,.
\end{align*}
Now let $X \in \Omega \setminus 4B$, and cover $\Delta$ by a uniformly bounded number (depending only on $n$ and $K_1$) of surface balls $\Delta_i = B_i \cap \pom$, where $B_i = B(z_i, r)$ with $z_i \in \Delta$ and $r := 2R/K_1$. Since $|X - z_i| > 3R > K_1 r$ and $r \leq R/2$, we have $X \in \Omega \setminus K_1 B_i$ and $\Delta_i \subset 2\Delta$ for each $i$, with $\ttm(\Delta_i) \approx \ttm(\Delta)$. Applying the estimate above on each $\Delta_i$, summing over $i$, and using Lemma \ref{lemmadouble}, we obtain
\[
\left(\fint_{\Delta} (k_0^X)^q \, d\ttm\right)^{1/q}
\leq \sum_i \left(\frac{\ttm(\Delta_i)}{\ttm(\Delta)}\right)^{1/q} \left(\fint_{\Delta_i} (k_0^X)^q \, d\ttm\right)^{1/q}
\lesssim \frac{\hm_0^X(2\Delta)}{\ttm(\Delta)}
\lesssim \frac{\hm_0^X(\Delta)}{\ttm(\Delta)}\,,
\]
which is \eqref{RHqL0}. To prove the converse direction, suppose \eqref{RHqL0} holds, fix $X \in \Omega$, and set $r := \delta(X)/8 < \diam(\pom)$. We cover $D_X$ by a uniformly bounded number (depending only on $n$ and $a$) of surface balls $\Delta_j = B_j \cap \pom$, where $B_j = B(z_j, r)$ with $z_j \in D_X$. Since $|X - z_j| \geq \delta(X) = 8r$, we have $X \in \Omega \setminus 4B_j$, and doubling of $\ttm$ gives $\ttm(\Delta_j) \approx_a \ttm(D_X)$. Applying \eqref{RHqL0} on each $\Delta_j$ and using $\hm_0^X(\Delta_j) \leq 1$ and $1/q - 1 = -1/p$,  it follows that
\[
\left(\int_{D_X} (k_0^X)^q \, d\ttm\right)^{1/q}
\leq \sum_j \ttm(\Delta_j)^{1/q} \left(\fint_{\Delta_j} (k_0^X)^q \, d\ttm\right)^{1/q}
\lesssim \sum_j \ttm(\Delta_j)^{-1/p}\,\hm_0^X(\Delta_j)
\lesssim_a \ttm(D_X)^{-1/p}\,. 
\]
This proves $(\ast)_{q,a}$.
By Gehring's lemma, we obtain a self-improvement of
the reverse H\"older inequality, 
and hence also of $(\ast)_{q,a}$ for $L_0$. In particular, 
there is an $\varepsilon>0$, depending only on $q$, the structural constants, and
the implicit constant in \eqref{RHqL0}, such that $(\ast)_{q,a}$ for $L_0$ implies
$(\ast)_{q+\varepsilon,a}$ for $L_0$.  Thus, for the operator $L_0$, $(\ast)_{q,a}$ gives an improved version of \eqref{N*Mp}, namely
\begin{equation}\label{N*Mp-}
N_*u(z) \lesssim 
\left(\M_{\ttm} (|f|^{p-\varepsilon'})(z)\right)^{1/(p-\varepsilon')}\,,\qquad z\in\pom\,,
\end{equation}
for $\varepsilon'>0$ such that $p-\varepsilon'$ is dual to $q+\varepsilon$.
In particular, for $L_0$, $(\ast)_{q,a}$ is equivalent to solvability of $(D)_p$,
with $p=q/(q-1)$.
\end{remark}

\begin{proof}[Proof of Lemma \ref{*q=Dp}] 
We first show that $(D)_p \implies (\ast)_{q,a}$.  
Set
\[
u(X)= u_f(X):= \int_{\pom} f d\hm^X\,, \qquad X\in\Omega\,,
\] 
where $0\leq f\in C_c(\pom)$, with
$\|f\|_{L^p(\pom,d\ttm)}\leq 1$.  
Since every $z \in \Delta_X$ satisfies $X \in \Gamma(z)$ by Definition \ref{conentmaxdef}, we have $u(X) \leq N_* u(z)$. Raising this inequality to the power $p$ and averaging over $\Delta_X$ gives
\[
u(X) \,\leq\, \left(\fint_{\Delta_X} \left(N_*u(z)\right)^p d\ttm(z)\right)^{1/p}
\,\lesssim\, \|f\|_{L^p(\pom,d\ttm)}\, \ttm(\Delta_X)^{-1/p}\,,
\]
where in the last step we have used $(D)_p$. Since $\ttm(D_X)\approx_a\ttm(\Delta_X)$, the same bound holds with $\ttm(\Delta_X)$ replaced by $\ttm(D_X)$.
Taking the supremum over all $f$ as above, we obtain
$(\ast)_{q,a}$. In fact we have obtained a stronger version, in which
we control the global $L^q$ norm of $k^X$ on $\pom$, that is, we have shown that
$(D)_p$ implies
\[
   \left(\int_{\pom}  \left(k^X\right)^q \,d\ttm\right)^{1/q} 
   \lesssim \,\ttm(\Delta_X)^{-1/p}\,.
   \leqno(\ast)_{q,\,global}
\]
Next, we show that $(\ast)_{q,a}$ implies \eqref{N*Mp}.  Let $f\in C_c(\pom)$, and set
$u(X) :=\int_{\pom}  f d\hm^X$.  We may assume that $f\geq 0$.
Let $z\in\pom$, and
fix $X\in \Gamma(z)$.  Set $\Delta_0 := \Delta_X$, and for $k\geq 1$, set
\[
\Delta_k := 2^k\Delta_X:= B\left(X,2^k\big(10 \delta(X)\big)\right)\cap\pom\,,
\qquad S_k:= \Delta_k \setminus \Delta_{k-1}\,.
\]
Note that $z\in \Delta_k$ for all $k\geq 0$.
Define $f_0:= f1_{\Delta_0}$, and for $k\geq 1$, let $f_k:= f1_{S_k}$, so that
\[
u(X) = \sum_{k=0}^\infty u^{(k)}(X) := 
\sum_{k=0}^\infty \int_{\pom} f_k \,d\hm^X \, =  
\sum_{k=0}^\infty \int_{\pom} f_k \, k^X \, d\ttm\,.
\]
Then by $(\ast)_{q,a}$, using $\Delta_X\subset D_X$ and $\ttm(\Delta_X)\approx_a\ttm(D_X)$,
\begin{multline}\label{u0est}
u^{(0)}(X) \,\leq \left(\int_{\Delta_X} f^p \, d\ttm\right)^{1/p}
\left(\int_{\Delta_X} \left(k^X\right)^q\, d\ttm\right)^{1/q} \\[4pt]
\lesssim\, \left(\int_{\Delta_X} f^p\, d\ttm\right)^{1/p} \ttm(\Delta_X)^{-1/p}
\,= \, \left(\fint_{\Delta_X} f^p\, d\ttm\right)^{1/p}
\,\lesssim \left(\M_{\ttm}(f^p)(z)\right)^{1/p}\,,
\end{multline}
since $z \in \Delta_X$. To estimate $u^{(k)}(X)$ for $k \geq 1$, set $R := 2^k \delta(X)$ and pick $x \in \pom$ with $|X - x| = \delta(X)$. Note that $f_k$ vanishes on $\Delta(x, 3R)$, and $\tau R < \diam(\pom)$ whenever $S_k$ is nonempty. Let $K > 1$ be the constant in Lemma \ref{proppde}, and fix $\tau := 1/(2K)$ so that $2KB(x, \tau R) = B(x, R) \subset B(x, 2R) \subset B(x, 3R)$. Let $X_k$ be a corkscrew point for $B(x, \tau R)$. We claim that
\begin{equation}\label{eq:uk-decay}
u^{(k)}(X) \lesssim 2^{-k\alpha}\, u^{(k)}(X_k).
\end{equation}
Suppose first that $\delta(X) < \tau R/10$. Since $f_k$ is bounded and vanishes on $\Delta(x, 3R)$, regularity of the finite Radon measure $\hm^X + \hm^{X_k}$ gives nonnegative functions $g_j \in \Lip_c(\pom)$ that vanish on $\Delta(x, 2R)$ and converge to $f_k$ in $L^1(\pom, d\hm^X + d\hm^{X_k})$. Let $w_j(Y) := \int_{\pom} g_j \, d\hm^Y$. Since $2KB(x, \tau R) \cap \pom \subset \Delta(x, 2R)$, each $w_j$ belongs to $W^{1,2}(\Omega)$ with vanishing trace on $2KB(x, \tau R) \cap \pom$. By Lemma \ref{proppde} on $B(x, \tau R)$, we obtain $w_j(X) \lesssim (\delta(X)/(\tau R))^\alpha w_j(X_k) \approx 2^{-k\alpha} w_j(X_k)$ uniformly in $j$. As $j \to \infty$, we have $w_j(X) \to u^{(k)}(X)$ and $w_j(X_k) \to u^{(k)}(X_k)$. This gives \eqref{eq:uk-decay}. For the finitely many indices $k$ with $\delta(X) \geq \tau R/10$, the bound \eqref{eq:uk-decay} follows directly from Harnack's inequality. Since $\delta(X_k) \geq C_0 \tau R$, we fix the aperture $a$ large enough so that $\Delta_k \subset D_{X_k}$ and $\ttm(D_{X_k}) \approx \ttm(\Delta_k)$. We now repeat the estimate \eqref{u0est} with $X_k$ in place of $X$ and $D_{X_k}$ in place of $\Delta_X$ to get
\[
u^{(k)}(X) \lesssim 2^{-k\alpha} \left(\M_{\ttm}(f^p)(z)\right)^{1/p}, \qquad k \geq 1.
\]
Summing in $k$ and combining with \eqref{u0est}, we obtain \eqref{N*Mp}.
\end{proof}
We next state a lemma that is crucial in the proof of Theorem \ref{TRHp_main}.
\begin{lemma}\label{lemmahX}
Suppose that $\hm^X \ll \hm_0^X$ on $\pom$ for every $X \in \Omega$, and set $h^X := d\hm^X / d\hm_0^X$. Assume that \eqref{smallptwise} holds with $\eps_0 > 0$ sufficiently small, depending only on $n$, ellipticity, and the $1$-sided NTA and uniform $2$-fatness constants of $\Omega$. Assume also the reverse H\"older assumption of Lemma \ref{lem:carleson_weights}, whose quantitative constant we include among the allowable parameters. Then for each $s \in [1, \infty)$, there exists $\eps(s) > 0$, depending only on $s$ and the allowable parameters, such that if \eqref{driftCarlesonSmall} holds with $\epsilon_p \leq \eps(s)$, then
\begin{equation}\label{eq.hXLs2}
{\tt T} := \sup_{X \in \Omega} \|h^X\|_{L^s(D_X,\, d\hm_0^X)} \lesssim 1.
\end{equation}
The same estimate holds on $\Delta_X \subset D_X$, and the implicit constant depends only on the aperture $a$, $s$, and the allowable parameters.
\end{lemma}

Let us momentarily take Lemma \ref{lemmahX} for granted, and give the proof of Theorem \ref{TRHp_main}.
\begin{proof}[Proof of Theorem \ref{TRHp_main}]
We work first with the truncated operators $L_k$. By Lemma \ref{lem:trunc-finite}, we have $\hm_k^X \ll \hm_0^X$, and we establish $(\ast)_{q_1,a}$ uniformly in $k$ before passing to the limit from $L_k$ to $L$.
Let $q:=p/(p-1)$. Since $(D)_p$ is solvable for $L_0$, Lemma \ref{*q=Dp} gives $(\ast)_{q,a}$ for $L_0$. By Remark \ref{remark*q} there exists $\varepsilon>0$, depending only on $p$, the $(D)_p$ constant for $L_0$, and the allowable constants, such that $(\ast)_{q+\varepsilon,a}$ holds for $L_0$. Set $q_1:=q+\varepsilon/2 > q$ and $p_1:=q_1/(q_1-1) < p$. If $(\ast)_{q_1,a}$ holds for $L$, then Lemma \ref{*q=Dp} gives $N_* u(z) \lesssim (\M_{\ttm}(|f|^{p_1})(z))^{1/p_1}$. Since $p/p_1 > 1$, the $L^{p/p_1}(\pom,d\ttm)$-boundedness of $\M_{\ttm}$ gives $(D)_p$ for $L$. Moreover, the same bound holds on $L^{s/p_1}(\pom,d\ttm)$ for every $s > p_1$, which gives Remark \ref{rem:open_range} with $\delta':=(p-p_1)/2>0$.

Thus it is enough to show that $(\ast)_{q_1,a}$ holds for $L$, provided that \eqref{driftCarlesonSmall} and \eqref{smallptwise} hold with $\eps_0$ and $\epsilon_p$ small enough.
To this end, fix $X\in\Omega$, and note that it suffices
to show that
\begin{equation}\label{*qf}
u(X) :=\int_{\pom}  
f d\hm^X \lesssim \, \ttm(D_X)^{-1/p_1}\,,
\end{equation}
uniformly for all non-negative
$f\in C_c(D_X)$ such that $\|f\|_{L^{p_1}(d\ttm)}\leq 1$.  Fix any such $f$.
Set
\[
h^X:=\frac{d\hm^X}{d\hm^X_0}\,,
\]
let $s>q_1$, and observe that 
\begin{multline*}
u(X) = \int_{\pom} f h^X k_0^X d\ttm
\,\leq \,\|f\|_{L^{p_1}(d\ttm)} \left(\int_{D_X} \left(h^X\right)^{q_1}
\left(k_0^X\right)^{q_1-1} k_0^Xd\ttm\right)^{1/q_1} \\[4pt]
\leq \,
\left(\int_{D_X} \left(h^X\right)^s d\hm_0^X\right)^{1/s}
\left(\int_{D_X} \left(k_0^X\right)^{\tau(q_1-1)+1} d\ttm\right)^{(s-q_1)/(q_1 s)}\,.
\end{multline*}
Here $\tau^{-1} + q_1/s = 1$, that is, $\tau=s/(s-q_1)$, and
we have used that $\supp(f)\subset D_X$, and
that $\|f\|_{L^{p_1}(d\ttm)}\leq 1$.  Since $(\ast)_{q+\varepsilon,a}$ holds for $L_0$ and $q_1 = q+\varepsilon/2 < q+\varepsilon$, we first fix $s$ large enough (that is, $\tau$ 
close enough to 1) to make that $\tilde{q}:=\tau(q_1-1)+1 \le q+\varepsilon$, so that $(\ast)_{\tilde{q},a}$ holds for $L_0$. 
Then take 
$\epsilon_p\leq \eps(s)$, so that
 by Lemma \ref{lemmahX}, 
\[
u(X) \lesssim \ttm(D_X)^{-\tilde{q}(s-q_1)/(\tilde{p}q_1 s)} 
= \ttm(D_X)^{-1/p_1}\,,
\] 
as desired, where $\tilde{p} =\tilde{q}/(\tilde{q}-1)$, and we have 
made the computations
\[
\tilde{q}:=\tau(q_1-1)+1 = \frac{s(q_1-1) + (s-q_1)}{s-q_1} =\frac{q_1(s-1)}{s-q_1}\,,
\]
\[
\frac{\tilde{q}}{\tilde{p}} = \tilde{q}-1 = \frac{q_1 s-q_1 -(s-q_1)}{s-q_1} = \frac{s(q_1-1)}{s-q_1}\,.
\]
Therefore,
\[
\frac{\tilde{q}(s-q_1)}{\tilde{p}q_1 s} = \frac{s(q_1-1)}{s-q_1} \cdot \frac{s-q_1}{q_1 s}
=\frac{q_1-1}{q_1} = \frac1{p_1}\,.
\]
For each fixed $X \in \Omega$, Lemma \ref{hmklimit} passes the uniform estimate \eqref{*qf} from $L_k$ to $L$ for continuous functions supported in $D_X$. By \eqref{*qf}, the map $g\mapsto\int_{D_X}g\,d\hm^X$ extends to a bounded linear functional on $L^{p_1}(D_X,d\ttm)$. Since $1/p_1+1/q_1=1$, this functional is represented by a function $k^X\in L^{q_1}(D_X,d\ttm)$. Thus $d\hm^X=k^X\,d\ttm$ on $D_X$ and $\|k^X\|_{L^{q_1}(D_X,d\ttm)}\lesssim\ttm(D_X)^{-1/p_1}$.

To prove $\hm^X\ll\ttm$ on $\pom$, choose points $Z_m\in\Omega$, $m\geq1$, that form a dense subset of $\Omega$. For each $z\in\pom$, a corkscrew point $W$ for a ball centered at $z$ satisfies $|z-W|<a\delta(W)$ since $a>1/C_0$. This strict inequality holds with $Z_m$ in place of $W$ for all $Z_m$ sufficiently close to $W$. Hence $\pom=\bigcup_{m\geq1}D_{Z_m}$. Let $E\subset\pom$ be a Borel set with $\ttm(E)=0$. For each $m$, we have $\hm^{Z_m}(E\cap D_{Z_m})=0$ since $\hm^{Z_m}\ll\ttm$ on $D_{Z_m}$. Harnack's inequality applied to $Y\mapsto\hm^Y(E\cap D_{Z_m})$ gives $\hm^X(E\cap D_{Z_m})=0$. Thus $\hm^X(E)=0$.

For $f\in L^p(\pom,d\ttm)$, choose $f_j\in C(\pom)$ converging to $f$ in $L^p(\pom,d\ttm)$. Let $u_j$ be the solution with boundary data $f_j$. Applying \eqref{Dp_constant} to the solution $u_j-u_m$ with data $f_j-f_m$, we obtain
\[
\|N_*(u_j-u_m)\|_{L^p(\pom,d\ttm)}
\leq C_p\|f_j-f_m\|_{L^p(\pom,d\ttm)}.
\]
By \eqref{zDYconeequiv}, $|u_j(Y)-u_m(Y)|\leq \ttm(\Delta_Y)^{-1/p}\|N_*(u_j-u_m)\|_{L^p(\pom,d\ttm)}$. From this we see that $u_j$ converge locally uniformly to a function $u$, and by Lemma \ref{Caccinterior} they converge weakly in $W^{1,2}_{\mathrm{loc}}(\Omega)$ so that $Lu = 0$ weakly in $\Omega$. By Fatou's lemma and \eqref{Dp_constant} for $u_j-u_m$, we obtain $\|N_*(u_j-u)\|_{L^p(\pom,d\ttm)}\leq C_p\|f_j-f\|_{L^p(\pom,d\ttm)}$. We can therefore extract a subsequence $(j_k)$ for which
\[
f_{j_k}(z)\to f(z)
\quad\text{and}\quad
\sup_{Y\in\Gamma(z)}|u_{j_k}(Y)-u(Y)|\to0
\qquad\text{for $\ttm$-almost every }z\in\pom.
\]
Since each $u_{j_k}$ is continuous up to $\pom$ with boundary data $f_{j_k}$, $u$ converges nontangentially to $f$ at these points. By Fatou's lemma, $u$ also satisfies \eqref{Dp_constant}.
\end{proof}

It remains to prove Lemma \ref{lemmahX}. To this end, letting $\Gamma(z)$ denote the non-tangential cone with vertex at $z \in \pom$, we define the conical square function of a function $F$ on $\Omega$ by
\begin{equation}\label{Adef}
\mathcal{A}(F)(z) := \left(\iint_{\Gamma(z)} |F(Y)|^2\, \delta(Y)^{1-n}\, dY\right)^{1/2}.
\end{equation} 
We will use the localized square-function bound of \cite[Theorem 1.2]{AHMT_2} in the following form for poles away from $B$. If $f \in C(\pom)$ and $u_0(Y) := \int_{\pom} f \, d\hm_0^Y$ for $Y \in \Omega$, then for every $t \in (1, \infty)$,
\begin{equation}\label{Abound}
\|\mathcal{A}\big(1_B |\nabla u_0|\big)\|_{L^t(d\hm_0^X)} \lesssim_t \|f\|_{L^t(d\hm_0^X)},
\end{equation}
uniformly for every ball $B$ centered on $\pom$ and every $X \in \Omega \setminus KB$. Here $K$ is a sufficiently large constant depending only on the allowable parameters.

\begin{proof}[Proof of Lemma \ref{lemmahX}]
By H\"older's inequality, we may assume $s>2$, 
since $\hm_0^X$ is a probability measure.
Set $t=s/(s-1)$, fix $X\in \Omega$,
and let $f\in \Lip_c(D_X)$ be nonnegative, 
with $\|f\|_{L^t(d\hm_0^X)}\leq 1$. 
As we have done previously, we work first with the truncation $\Bb_k$. By Lemma \ref{lem:trunc-finite}, $h_k^Z\le C_k$ for all $Z$, so ${\tt T}$ (defined in \eqref{eq.hXLs2}) is finite. All quantitative bounds below will be independent of $k$.
Set 
\begin{equation*}
u(X) :=\int_{\pom}  f\, d\hm^X = \int_{\pom}  f h^X \,d\hm_0^X\,,
\qquad u_0(X) :=\int_{\pom}  f \,d\hm_0^X\,.
\end{equation*}
Since $\hm^X_0$ is a probability measure,
\begin{equation}\label{u0bound}
u_0(X) \leq \left(\int_{\pom}f^{\, t}\,d\hm_0^X\right)^{1/t} \leq 1\,.
\end{equation}
We now claim that
\begin{equation}\label{u-u0bound}
|u(X)-u_0(X)|\lesssim \eps_0+\epsilon_p^{1/2}{\tt T}.
\end{equation}
Assuming the claim momentarily, we first take the supremum over all
$f$ as above, and then over all $X\in\Omega$,
and then hide the small term
(which is finite, by Lemma \ref{lem:trunc-finite}) with $\epsilon_p$ small enough, to deduce that ${\tt T}\lesssim 1$, as desired.
Let us now prove the claim.  We begin by setting some notation.
With $X\in\Omega$ fixed, set $r:=\delta(X)$,
and define
\[
B_0:= B(X,8r)\,,\qquad \Omega_0:=\Omega\cap B_0\,,
\]
and for $k\geq 1$,
\[
B_k :=B(X,2^{k+3} r)\,, \quad
S_k:= B_k\setminus B_{k-1}\,, \quad
\Omega_k:=\Omega\cap S_k\,.
\]
Observe that, since $u_0=u=f$ on $\pom$, the difference $u-u_0$ is the solution, with vanishing boundary data, so that by \eqref{eq:green-compact-forcing} in Section~\ref{S:Estimates_Green}, writing $J_X(Y)=G(X,Y)|\Bb(Y)|\,|\nabla u_0(Y)|$ and $N_X=\{Y:|X-Y|<\delta(Y)/4\}$, we have
\begin{multline*}
|u(X)-u_0(X)|\, = \,\left|\iint_\Omega G(X,Y) \Bb(Y)\cdot \nabla u_0(Y)\, dY\right|
\\[4pt] \leq\,
\iint_{N_X}J_X\,dY+\iint_{\Omega_0\setminus N_X}J_X\,dY
+\sum_{k=1}^{\infty}\iint_{\Omega_k\setminus N_X}J_X\,dY
\\[4pt]
=:\, I \,+\, II\, +\, \sum_{k=1}^\infty III_k\,.
\end{multline*}
We first deal with term $I$. Observe that in the integrand of term $I$, we have $(4/5)r < \delta(Y) < (4/3)r$, where $r = \delta(X)$. Hence, by \eqref{smallptwise} and Lemma \ref{lemma2.green}, for $\eps_0$ small enough we have
\begin{align}\label{termIest}
\begin{split}
I &\lesssim \, \frac{\eps_0}{r} \iint_{|X-Y|<r/3}
|X-Y|^{1-n}\, |\nabla u_0(Y)|\,dY
\\
&\lesssim\,
\frac{\eps_0}{r} \,\sum_{j=1}^\infty
\iint_{2^{-j-1}r\leq |X-Y|<2^{-j} r}
|X-Y|^{1-n}\, |\nabla u_0(Y)|\,dY
\\
&\lesssim\,
\frac{\eps_0}{r} \,\sum_{j=1}^\infty \left(2^{-j}r\right)^{1-n+(n+1)/2}
\left(\iint_{|X-Y|<2^{-j} r}|\nabla u_0|^2 dY\right)^{1/2}
\\
&\lesssim\, \eps_0\,u_0(X)\, \lesssim \,\eps_0 \lesssim 1\,,
\end{split}
\end{align}
where in the last two steps we have used Lemma \ref{Caccinterior} and \eqref{eqHarnack} in Lemma \ref{Moser} and then \eqref{u0bound}. For $j=1$ use the part of the shell in $B(X,r/3)$ and apply Caccioppoli on $B(X,3r/4)$.
Next, we consider term $II$.   Recall that $\delta(X)=r$.
Fix a constant $c$ to be chosen momentarily, 
and then construct a covering $\{B_i\}$ of
$\Omega_0 \cap \{Y:\delta(Y)<cr\} \subset \cup_i B_i$,
with the following properties.
\begin{enumerate}
\item Each $B_i= B(z_i,r_i)$ is centered on $\pom$ and 
has radius $r_i= 10cr$.
\item The collection
$\{B_i\}_i$ has cardinality bounded by a uniform constant depending only
on $c$ and dimension.
\item By choice of
$c$ sufficiently small, we have
that $X\notin K B_i$ for each $i$, and $20B_i\cap\pom\subset\Delta_X$. Here $K$ is a fixed structural dilation constant, chosen large enough so that we can use Lemma \ref{lem:carleson_weights}, the square-function estimate \eqref{Abound} for $L_0$, and Lemma \ref{CFMS-estimates} below. First fix $K$, then $c$.
\end{enumerate}
Note that in the integrand in term $II$, 
we have
$\delta(Y) \leq \delta(X) + |X-Y| < 9r$, and therefore
\[
II\le \iint_{(\Omega_0\setminus N_X)\cap\{\delta(Y)\ge cr\}}J_X(Y)\,dY
+\sum_i\iint_{B_i\cap\Omega}J_X(Y)\,dY=:II'+\sum_i II_i.
\]
Since $\delta(Y)\approx_c r=\delta(X)$ and $|X-Y|\ge\delta(Y)/4$ in term $II'$, the estimate \eqref{eqn:right-CFMS} in Lemma \ref{CFMS-estimates} (together with $\hm^X(\Delta_Y)\leq 1$) gives $G(X,Y)\lesssim_c r^{1-n}$. We now proceed as we did for term $I$, using Lemma \ref{Caccinterior} and \eqref{eqHarnack} in Lemma \ref{Moser} on a bounded cover by interior balls of radius $cr/20$. This gives $II'\lesssim_c\eps_0$.
Since $\#\{B_i\}\lesssim 1$, it is enough to estimate the term $II_i$
for any given index $i$.
By abuse of notation, we now set $H^X(Y):= \frac{\hm^X(\Delta_Y)}{\hm_0^X(\Delta_Y)}$, and observe that for $\eps_0$ small enough, we may invoke 
Lemma \ref{CFMS-estimates} to see that in each term $II_i$,
\begin{equation}\label{HXGG0}
H^X(Y):= \frac{\hm^X(\Delta_Y)}{\hm_0^X(\Delta_Y)}
\approx \frac{G(X,Y)}{G_0(X,Y)}\,,
\end{equation}
where $G_0(X,Y)$ is the Green function for $L_0$. On $B_i$ we use the localized estimate \eqref{NMestimate} of Remark \ref{NMremark}.
Using \eqref{HXGG0} and then \eqref{zDYconeequiv}, we have
\begin{multline}\label{IIiest}
II_i=\iint_{B_i\cap\Omega}\frac{G(X,Y)}{G_0(X,Y)}
|\Bb(Y)|\,|\nabla u_0(Y)|\,G_0(X,Y)\,dY
\\[4pt]
\lesssim \,
\iint_{B_i\,\cap\,\Omega} H^X(Y) \,
|\Bb(Y)|\, |\nabla u_0(Y)|\ \delta(Y)^{1-n}\, \hm_0^X(\Delta_Y)\,dY
\\[4pt]
= \, \int_{\pom} \iint_{\Gamma(z)} 1_{B_i}(Y) H^X(Y) \,
|\Bb(Y)|\, |\nabla u_0(Y)|\, \delta(Y)^{1-n}\, dY\,d\hm_0^X(z)
\\[4pt]
 \leq \, \|\mathcal{A}\big(1_{B_i}H^X|\Bb|\big)\|_{L^s(d\hm_0^X)} \,\,
 \|\mathcal{A}\big(1_{B_i}|\nabla u_0|\big)\|_{L^t(d\hm_0^X)} 
 \,=:\, {\tt A}(i)\cdot{\tt B}(i)\,,
\end{multline}  
By \eqref{Abound}, we see immediately that
${\tt B}(i) \lesssim  \|f\|_{L^t(d\hm_0^X)} \leq 1$.  
Leaving implicit the dependence on $i$, we set ${\tt A}:={\tt A}(i)$,
let $\vp\in C_c(\pom)$ be non-negative, 
with $\|\vp\|_{L^{s/(s-2)}(d\hm_0^X)} \leq 1$, set
\[
\mathcal{P}^X \vp(Y)\,:= \,\frac1{\hm_0^X(\Delta_Y)}
\int_{\Delta_Y} \vp\, d\hm_0^X\,
\]
and observe that by \eqref{zDYconeequiv},
\begin{multline*}
\int_{\pom} \iint_{\Gamma(z)} 1_{B_i}(Y) \left(H^X(Y)\right)^2 \,
|\Bb(Y)|^2\,\, \delta(Y)^{1-n}\, dY\,\vp(z)\,d\hm_0^X(z)
\\[4pt]
=  \iint_{B_i\,\cap\,\Omega} 
 \left(H^X(Y)\right)^2 \,
|\Bb(Y)|^2\,\, \delta(Y)^{1-n}\,\,\mathcal{P}^X \vp(Y)\, \hm_0^X(\Delta_Y) \,dY
\,\leq \,{\tt A}_1\cdot {\tt A}_2\,,
\end{multline*}
where
\begin{equation}\label{ttA1def}
{\tt A}_1\,:=\,
\left(\iint_{\Omega} 
 \left(H^X(Y)\right)^s 1_{B_i}(Y)\,
|\Bb(Y)|^2\, \delta(Y)^{1-n}\, \hm_0^X(\Delta_Y) \,dY\right)^{2/s}\,,
\end{equation}
and 
\begin{equation}\label{ttA2def}
{\tt A}_2\,:=\,
\left(\iint_{\Omega} 
1_{B_i}(Y) \,
|\Bb(Y)|^2\, \delta(Y)^{1-n}\,\left(\mathcal{P}^X \vp(Y)\right)^{s/(s-2)}\, \hm_0^X(\Delta_Y) \,dY\right)^{(s-2)/s}\,.
\end{equation}
Note that
\begin{equation}\label{A2bound}
{\tt A}^2\, \leq\, \sup_{\vp}\,{\tt A}_1\cdot {\tt A}_2\,,
\end{equation}
where the supremum runs over all $\vp$ as above.
To estimate ${\tt A}_1$ and ${\tt A}_2$ in \eqref{ttA1def} and \eqref{ttA2def}, we first prove a localized Carleson embedding estimate on $B_i \cap \Omega$.
On $B_i\cap\Omega$, put $d\nu(Y)=|\Bb(Y)|^2\delta(Y)^{1-n}\hm_0^X(\Delta_Y)\,dY$. Fix $\lambda>0$ and a nonnegative measurable function $F$ on $B_i\cap\Omega$. Set $E_\lambda=\{Y\in B_i\cap\Omega:F(Y)>\lambda\}$ and extend $F$ by zero on $\Omega\setminus B_i$.

Choose $A_0\geq1$ such that $\diam Q\leq A_0\ell(Q)$ for every boundary cube $Q$, as in \eqref{deltaQ}. For $Y\in E_\lambda$, choose $y\in\pom$ with $|Y-y|=\delta(Y)$. Let $Q_Y$ be the cube containing $y$ at the generation for which $\delta(Y)/(2A_0)<\ell(Q_Y)\leq\delta(Y)/A_0$. For $z \in Q_Y$, we have $|Y - z| \leq |Y - y| + |y - z| \leq \delta(Y) + \diam(Q_Y) \leq 2\delta(Y) < 10\delta(Y)$, so $Y \in \Gamma(z)$ by Definition~\ref{conentmaxdef} and hence $N_*(\mathbf{1}_{B_i}F)(z) > \lambda$.

Since every $Y \in E_\lambda \subset B_i \cap \Omega$ satisfies $\delta(Y) \leq |Y - z_i| < r_i$, every cube in $\{Q_Y : Y \in E_\lambda\}$ has length $\ell(Q_Y) \leq \delta(Y)/A_0 < r_i/A_0$. Let $\mathcal{F}$ be the collection of maximal cubes in $\{Q_Y : Y \in E_\lambda\}$, where a cube $Q$ is called maximal if there is no cube $Q'$ in $\{Q_Y : Y \in E_\lambda\}$ with $Q \subset Q'$ and $\ell(Q') > \ell(Q)$. Because the lengths in $\{Q_Y : Y \in E_\lambda\}$ are bounded above by $r_i/A_0$, each $Q_Y$ is contained in a maximal cube $Q \in \mathcal{F}$ with $\ell(Q_Y) \leq \ell(Q)$. By Lemma~\ref{lemma:dyadiccubes} and the disjointness of cubes within each generation, the cubes in $\mathcal{F}$ are pairwise disjoint. For each $Q \in \mathcal{F}$, put $B_Q^* := B(x_Q, 4A_0\ell(Q))$, where $x_Q \in Q$ is the center of $Q$ from \eqref{deltaQ}. Whenever $Q_Y \subset Q \in \mathcal{F}$ with $\ell(Q_Y) \leq \ell(Q)$, both $y$ and $x_Q$ belong to $Q$, so
\[
|Y - x_Q| \leq |Y - y| + |y - x_Q| \leq \delta(Y) + \diam(Q) < 2A_0\ell(Q_Y) + A_0\ell(Q) \leq 3A_0\ell(Q) < 4A_0\ell(Q),
\]
and hence $E_\lambda \subset \bigcup_{Q \in \mathcal{F}} B_Q^*$. Moreover, each $Q \in \mathcal{F}$ equals $Q_{Y_0}$ for some $Y_0 \in E_\lambda \subset B_i \cap \Omega$ with a nearest boundary point $y_0 \in Q$, so $|x_Q - z_i| \leq |x_Q - y_0| + |y_0 - Y_0| + |Y_0 - z_i| < 3r_i$, which gives $x_Q \in 3B_i$, while the radius of $B_Q^*$ satisfies $4A_0\ell(Q) \leq 4\delta(Y_0) < 4r_i$. Taking $K$ large enough before fixing $c$ in the choice of $B_i$ gives $X\notin200B_Q^*$ for every such $Q$.

We next apply \eqref{eq:w_carleson_concl_balls_hm} to $B_Q^*$. By \eqref{deltaQ} and Lemma \ref{lemmadouble}, $\hm_0^X(B_Q^*\cap\pom)\lesssim\hm_0^X(Q)$. Since the maximal cubes lie in $\{N_*(\mathbf{1}_{B_i}F)>\lambda\}$, we obtain
\[
 \nu(E_\lambda)\leq\sum_Q\nu(B_Q^*\cap B_i\cap\Omega)
 \lesssim\epsilon_p\sum_Q\hm_0^X(Q)
 \leq\epsilon_p\,\hm_0^X\big(\{N_*(\mathbf{1}_{B_i}F)>\lambda\}\big).
\]
By integrating this against $\beta\lambda^{\beta-1}\,d\lambda$ for $\beta>0$, we get
\[
 \iint_{\Omega\cap B_i} F^\beta\,d\nu\lesssim\epsilon_p\|N_*(\mathbf{1}_{B_i}F)\|_{L^\beta(d\hm_0^X)}^\beta .
\]
Taking $(F,\beta)=(H^X,s)$ and then $(F,\beta)=(\mathcal P^X\vp,s/(s-2))$ and using \eqref{NMestimate}, we get
\begin{align}\label{ttA12est}
\begin{split}
{\tt A}_1\cdot {\tt A}_2\,& \lesssim \,
\epsilon_p\,\|N_*\left(1_{B_i}\,H^X \right)\|^2_{L^{s}(d\hm_0^X)} \,
\|N_*\left(1_{B_i} \,\mathcal{P}^X\vp \right)\|_{L^{s/(s-2)}(d\hm_0^X)} 
\\ 
\, &\lesssim \,
\epsilon_p\,\|\M^{20r_i}_{\hm_0^X}\left(h^X 1_{11\Delta_i}\right)\|^2_{L^{s}(d\hm_0^X)} \,
\|\M^{20r_i}_{\hm_0^X}(\vp 1_{11\Delta_i})\|_{L^{s/(s-2)}(d\hm_0^X)}  
\\ 
\, &\lesssim \,
\epsilon_p\,\|h^X \|^2_{L^{s}(D_X,\,d\hm_0^X)} \,.
\end{split}
\end{align}
Here $11\Delta_i = 11B_i\cap\pom$, $r_i = 10cr$ is the radius of $B_i$, and in the last step we used $\|\vp \|_{L^{s/(s-2)}(d\hm_0^X)}\leq 1$ together with property (3) in the construction of the balls $B_i$.
By \eqref{A2bound}, and the fact that ${\tt B}\lesssim 1$, we find that
$II_i\lesssim \sqrt{\epsilon_p}\,\|h^X \|_{L^{s}(D_X,\,d\hm_0^X)}$ for
each $i$, and therefore
\[
I + II \,\lesssim \, \eps_0\,+\,
\sqrt{\epsilon_p}\,\|h^X \|_{L^{s}(D_X,\,d\hm_0^X)}
\,\leq \,\eps_0\,+\,
\sqrt{\epsilon_p}\,\,{\tt T}
\,.
\]
It remains to estimate $\sum_{k=1}^\infty III_k$.  
Suppose now that $k\geq 1$, and consider term $III_k$.  
Recall that $S_k$ is the annulus
\[
S_k:= B_k\setminus B_{k-1} = \{Y: 4\cdot 2^k r\leq |X-Y| <8\cdot 2^kr\}\,.
\]
Observe that
the domain of integration in $III_k$ is contained in
\[
\left( S_k\cap\{Y\in\Omega:  c2^kr\leq \delta(Y) \leq 32\cdot 2^k r\}\right)
\bigcup \left(S_k\cap\{Y\in\Omega: \delta(Y) <c2^kr\} \right)
\,=:\, \Omega_k' \cup \Omega_k''\,,
\]
where $c$ is the same constant as in the decomposition of term $II$.
We then have
\begin{align*}
III_k &\leq \iint_{\Omega_k'} G(X,Y)\, |\Bb(Y)|\, |\nabla u_0(Y)|\, dY
\,+\, \iint_{\Omega_k''} G(X,Y)\, |\Bb(Y)|\, |\nabla u_0(Y)|\, dY
\\
&=:\, v_k' (X) + v_k''(X)\,.
\end{align*}
Note that $Lv_k'=0=Lv_k''$ in
$B_{k-1}\cap\Omega=\{Y\in\Omega:|X-Y|<4\cdot2^kr\}$. Both functions are nonnegative and vanish continuously on $B_{k-1} \cap \pom$, since they have zero trace in $W^{1,2}_0(\Omega)$ and satisfy Lemma \ref{proppde}. For $R=2^kr$ and $r<\tau R/10$, let $x \in \pom$ satisfy $|X - x| = r$, pick a corkscrew point $X_k$ of $B(x,\tau R)$ as in the proof of Lemma \ref{*q=Dp}, and apply Lemma \ref{proppde} on $B(x, \tau R)$ inside $B_{k-1}$, where $Lv_k' = Lv_k'' = 0$. For the finitely many remaining $k$, we set $X_k=X$, which increases the constant by a fixed factor. In both cases $\delta(X_k)\gtrsim C_0\tau R/10$ and $|X-X_k|\leq r+\tau R$. Thus we obtain
\[
v_k'(X)\lesssim 2^{-k\alpha} v_k'(X_k)\,,\qquad
v_k''(X)\lesssim 2^{-k\alpha} v_k''(X_k)\,.
\]
If necessary, we choose $a>1000/(C_0\tau)$ from the beginning so that $B(X,10R)\cap\pom\subset D_{X_k}$ in both cases. This choice does not depend on $k$, $X$, or the truncation of $\Bb$.
It is then enough to show that
\begin{equation}\label{eq:vk'vk''}
v_k'(X_k) \lesssim \eps_0, \quad \mbox{and}\quad v_k''(X_k) \lesssim \sqrt{\epsilon_p} \,\,{\tt T}\, .
\end{equation}
To estimate $v_k'(X_k)$, we use an argument similar to, but simpler than, the argument for term $I$ (see \eqref{termIest}), and implicitly term $II'$. In the present case, we have $X_k$ in place of $X$ and $2^k r$ in place of $r$, and matters are simpler since for $Y \in \Omega_k'$ we have $\delta(Y) \approx_c 2^k r$ and \eqref{eqn:right-CFMS} in Lemma \ref{CFMS-estimates} applies. Indeed, $\delta(Y) \le |X_k - Y| + \delta(X_k) \le 4|X_k - Y|$. Thus $|X_k - Y| \approx 2^k r$ and $G(X_k, Y) \lesssim |X_k - Y|^{1-n} \approx (2^k r)^{1-n}$, so there is no need to decompose into dyadic annuli with $|X_k - Y| \approx 2^{-j} 2^k r$ as we did for term $I$ and implicitly for term $II'$. We then find that
\[
v_k'(X_k) \lesssim \eps_0 \,u_0(X_k)\,.
\]
Thus, to prove the first inequality in \eqref{eq:vk'vk''}, it suffices to show that $u_0(X_k) \lesssim 1$. Since the boundary data $f$ are supported in $D_X$, we compare the measures on $B' = B(x, 2ar)$, which contains $D_X$. If $2ar < \diam(\pom)$ and $X_k \in \Omega \setminus K_1 B'$, where $K_1$ is the constant in Lemma \ref{lemmapolechange}, then Lemma \ref{lemmapolechange} on $B'$ and Harnack's inequality between a corkscrew point of $B'$ and $X$ give $d\hm_0^{X_k} \lesssim \hm_0^{X_k}(B' \cap \pom)\,d\hm_0^X \lesssim d\hm_0^X$ on $B' \cap \pom$. Otherwise, either $X_k \in K_1 B'$ (so $\delta(X_k) \leq |X_k - x| < 2K_1 ar$) or $2ar \geq \diam(\pom)$ (so $\delta(X_k) \leq \diam(\pom) \leq 2ar$). Combining this with $\delta(X_k) \gtrsim C_0\tau R$ shows that $R \lesssim r$, and therefore $\delta(X) \approx \delta(X_k) \approx r$ and $|X - X_k| \lesssim r$. Harnack's inequality then gives $d\hm_0^{X_k} \approx d\hm_0^X$. Applying this comparison to $f$ and $f^t$ gives
\[
u_0(X_k)\lesssim 1\quad \mbox{and}\quad \int f^t\,d\hm_0^{X_k}\lesssim 1\, .
\]
This proves the first inequality in \eqref{eq:vk'vk''}.

Turning to $v_k''(X_k)$, we argue as in our treatment of the analogous part of term $II$, and cover $\Omega_k'' = S_k \cap \{Y \in \Omega : \delta(Y) < cR\}$ by a bounded number of balls $B_i^k$ centered on $\pom$ of radius $10cR$ whose centers lie within distance $cR$ of $S_k$. These centers are at distance at least $(4 - c)R - (r + \tau R)$ from $X_k$. Thus, after fixing $K$ and $\tau$ and decreasing $c$ if needed, we have $X_k \notin K B_i^k$ and $20 B_i^k \cap \pom \subset B(X, 10R) \cap \pom \subset D_{X_k}$. We then find that $v_k''(X_k) \leq \sum_i v_{k,i}''(X_k)$, where as in \eqref{IIiest},
\[
 v_{k,i}''(X_k)\,\lesssim\,
  \|\mathcal{A}\big(1_{B^k_i}H^{X_k}|\Bb|\big)\|_{L^s(d\hm_0^{X_k})} \,\,
 \|\mathcal{A}\big(1_{B^k_i}|\nabla u_0|\big)\|_{L^t(d\hm_0^{X_k})} \,=:\, 
 {\tt A}_k(i)\cdot{\tt B}_k(i)\,.
\]
By \eqref{Abound} and the comparison $d\hm_0^{X_k} \lesssim d\hm_0^X$ on $D_X$ established above, we obtain
\[
{\tt B}_k(i)\lesssim
\left(\int f^t\,d\hm_0^{X_k}\right)^{1/t}
\lesssim\|f\|_{L^t(d\hm_0^X)}\le 1\,.
\]
As in \eqref{A2bound}, we have that ${\tt A}_k := {\tt A}_k(i)$ satisfies
\[
{\tt A}_k^2\, \leq\, \sup_{\vp}\,{\tt A}_{k,1}\cdot {\tt A}_{k,2}\,,
\]
where the supremum runs over all non-negative $\vp \in C_c(\pom)$ with $\|\vp\|_{L^{s/(s-2)}(d\hm_0^{X_k})} \leq 1$, and where ${\tt A}_{k,1}$ and ${\tt A}_{k,2}$ are defined as in \eqref{ttA1def} and \eqref{ttA2def}, except with $B_i$ replaced by $B_i^k$ and $X$ replaced by $X_k$. Using Lemma \ref{lem:carleson_weights} as in \eqref{ttA12est}, we obtain
\[
 {\tt A}_{k,1}\cdot {\tt A}_{k,2} \lesssim
 \epsilon_p\,\|h^{X_k} \|^2_{L^{s}(D_{X_k},\,d\hm_0^{X_k})}
 \leq \epsilon_p \,{\tt T}^2\,.
\]
Therefore, ${\tt A}_k(i) \lesssim \sqrt{\epsilon_p}\,{\tt T}$. Since ${\tt B}_k(i) \lesssim 1$ and the number of indices $i$ is uniformly bounded, summing over $i$ proves the second inequality in \eqref{eq:vk'vk''}. Combining \eqref{eq:vk'vk''} with the decay bounds above and summing $2^{-k\alpha}(\eps_0 + \sqrt{\epsilon_p}\,{\tt T})$ over $k \geq 1$, we obtain \eqref{u-u0bound}. This in turn gives \eqref{eq.hXLs2} as noted above.

To pass this uniform estimate from the truncations $L_k$ to $L$, fix $X \in \Omega$ and consider any $f \in \Lip_c(D_X)$ which is extended by zero to $\pom$.

By the uniform bound \eqref{eq.hXLs2} for $L_k$ and H\"older's inequality, we have
\begin{equation}\label{eq:fleqLt}
 \left|\int_{D_X} f \, d\hm_k^X\right| \,\lesssim\, \|f\|_{L^t(D_X,\, d\hm_0^X)}\,,
\end{equation}
with an implicit constant independent of $k$ and $X$.  By passing to the weak limit by Lemma \ref{hmklimit}, we obtain \eqref{eq:fleqLt} for $\hm^X$. By density of $\Lip_c(D_X)$ in $L^t(D_X, d\hm_0^X)$ and duality, we conclude that $\|h^X\|_{L^s(D_X, d\hm_0^X)} \lesssim 1$ uniformly in $X \in \Omega$ which proves \eqref{eq.hXLs2} for all $s > 2$. Finally, the range $1 \leq s \leq 2$ follows immediately from the $s = 3$ bound by H\"older's inequality as $\hm_0^X(D_X) \leq 1$.
\end{proof}
This finishes the proof of $(D)_p$ solvability in Theorem \ref{TRHp_main}.  The reverse H\"older property of Theorem \ref{TRHp_main} will be deduced from the local estimate $(\ast)_{q_1,a}$ in Section \ref{sec:closing}. 

\begin{remark}\label{rem:open_range}
As shown in the proof of Theorem \ref{TRHp_main} above, under the same hypotheses there exists $0 < \delta' < p - 1$, depending only on $p$, the $(D)_p$ constant for $L_0$, and the allowable parameters, such that $(D)_s$ is solvable for $L$ for every $p - \delta' \leq s < \infty$.
\end{remark}

\begin{proof}[Proof of the reverse H\"older conclusion of Theorem \ref{TRHp_main}]
We give a direct proof using $(\ast)_{q_1,a}$, without invoking
the change-of-pole formula of Theorem \ref{T:divfree}.

Suppose now that $(D)_p(\pom, d\ttm)$ is solvable for $L_0$, with $q = p/(p-1)$, and that \eqref{smallptwise} and \eqref{driftCarlesonSmall} hold with $\eps_0$ and $\epsilon_p$ sufficiently small. Then there exists $q_1 > q$ such that $L$ satisfies $(\ast)_{q_1, a}$. Recall that, this means that for every $Y \in \Omega$, we have $\hm^Y \ll \ttm$ on $D_Y = B(Y, a\delta(Y)) \cap \pom$ and the density $k^Y = d\hm^Y/d\ttm$ satisfies
\begin{equation}\label{eq:star_q1_L}
\left(\fint_{D_Y} (k^Y)^{q_1} \, d\ttm\right)^{1/q_1}
\,\lesssim\, \frac{1}{\ttm(D_Y)}\,,
\qquad \forall\, Y \in \Omega\,.
\end{equation}

Let $B = B(x, r)$ with $x \in \pom$ and $0 < r < \diam(\pom)$, set $\Delta := B \cap \pom$, and fix $X \in \Omega \setminus 4B$ (which implies $4r < \diam(\pom)$). Given a nonnegative function $f \in \Lip_c(\Delta)$ (extended by zero to $\pom$), let $\psi \in C_0^\infty(2B)$ be a smooth cutoff with $0 \leq \psi \leq 1$ and $\psi \equiv 1$ on $\tfrac{7}{4}B$, and set $u_f(Z) := \int_{\pom} f \, d\hm^Z$ and $u_\psi(Z) := \int_{\pom} \psi \, d\hm^Z$. Since $f \in \Lip_c(\pom)$, the construction in Subsection \ref{ssy12} gives $u_f \in W^{1,2}(\Omega)$ with vanishing trace on $\pom \setminus \Delta$. We claim that
\begin{equation}\label{eq:closing_sphere_bound}
u_f(Z) \,\lesssim\, u_f(X_B)\, u_\psi(Z)\,, \qquad \forall\, Z \in \Omega \cap \partial\big(\tfrac{3}{2}B\big)\,.
\end{equation}
To verify \eqref{eq:closing_sphere_bound}, choose $\eta$ small depending on $K$ which is the constant in Lemma \ref{proppde}. 

For $Z \in \Omega \cap \partial(\tfrac{3}{2}B)$, we first consider the case $\delta(Z) < \eta r$. In this case, choose $z \in \pom$ with $|Z - z| = \delta(Z)$ and set $B' := B(z, r/(10K))$, so that $Z \in B'$ and $KB'$ is disjoint from $\Delta$. Let $X_{B'}$ be a corkscrew point relative to $B'$. Since $u_f \in W^{1,2}(\Omega)$ is nonnegative and has vanishing trace on $\pom \cap KB'$, Lemma \ref{proppde} gives $u_f(Z) \lesssim u_f(X_{B'})$. Since $\delta(X_{B'}) \geq C_0 r/(10K)$, $\delta(X_B) \geq C_0 r$, and $|X_{B'} - X_B| < 3r$, we can join $X_{B'}$ to $X_B$ in $\Omega$ by a Harnack chain to get $u_f(Z) \lesssim u_f(X_B)$. Moreover, $Z \in \Omega \cap B(z, 3\delta(Z)/2)$ and $\Delta(z, 3\delta(Z)) \subset \Delta_Z \subset \tfrac{7}{4}B \cap \pom$, so $\psi \equiv 1$ on $\Delta(z, 3\delta(Z))$ and Lemma \ref{Bourgainhm} gives $u_\psi(Z) \geq \hm^Z(\Delta(z, 3\delta(Z))) \gtrsim 1$. 

If $\delta(Z) \geq \eta r$ for $Z \in \Omega \cap \partial(\tfrac{3}{2}B)$, let $P$ be a corkscrew point relative to $B(x, r/40)$. Since $\delta(Z) \geq \eta r$, $\delta(X_B) \geq C_0 r$, $\delta(P) \geq C_0 r/40$, and both $|Z - X_B|$ and $|Z - P|$ are bounded by $3r$, Definition \ref{def1.hc} and \eqref{eqHarnack} give $u_f(Z) \approx u_f(X_B)$ and $u_\psi(Z) \approx u_\psi(P)$. Because $P \in \Omega \cap B(x, r/40) \subset \Omega \cap B(x, r/2)$ and $\psi \equiv 1$ on $\Delta$, applying \eqref{eq2.Bourgain1} in Lemma \ref{Bourgainhm} on $\Delta$ yields $u_\psi(P) \geq \hm^P(\Delta) \gtrsim 1$, and therefore $u_\psi(Z) \gtrsim 1$. 

Hence \eqref{eq:closing_sphere_bound} holds in both cases.

Put $V := \Omega \setminus \overline{\tfrac{3}{2}B}$. By \eqref{eq:closing_sphere_bound}, there is a uniform constant $C \geq 1$, independent of $f$, $B$, and $X$, such that $u_f(Z) \leq C u_f(X_B) u_\psi(Z)$ for every $Z \in \Omega \cap \partial(\tfrac{3}{2}B)$. Since $f \in \Lip_c(\Delta)$ and $\psi \in C_0^\infty(2B)$ is nonnegative, both $u_f$ and $u_\psi$ belong to $C(\overline{\Omega})$, with $u_f = 0$ and $u_\psi \geq 0$ on $\pom \setminus \tfrac{3}{2}B$. Because $\partial V \subset (\Omega \cap \partial(\tfrac{3}{2}B)) \cup (\pom \setminus \tfrac{3}{2}B)$, the solution $u_f - C u_f(X_B) u_\psi$ belongs to $C(\overline{V})$ and is nonpositive on $\partial V$. Since $X \in \Omega \setminus 4B \subset V$, the maximum principle on $V$ gives $u_f(X) \leq C u_f(X_B) u_\psi(X)$. Because $0 \leq \psi \leq \mathbf{1}_{2\Delta}$ on $\pom$, we have $u_\psi(X) \leq \hm^X(2\Delta)$, and hence
\[
\int_{\Delta} f \, d\hm^X \lesssim \hm^X(2\Delta) \int_{\Delta} f \, d\hm^{X_B}.
\]
This integral inequality holds for every nonnegative $f \in \Lip_c(\Delta)$ with a uniform constant. It follows that $\hm^X(E) \lesssim \hm^X(2\Delta)\,\hm^{X_B}(E)$ for every Borel set $E \subset \Delta$. Since $\Bb_k\in L^\infty(\Omega)$ and satisfies \eqref{smallptwise}, Lemma \ref{lemmadouble} gives $\hm_k^X(2\Delta) \lesssim \hm_k^X(\Delta)$ with constant independent of $k$. By Lemma \ref{hmklimit}, passing to the weak limit as at the end of Section \ref{S:aux} gives $\hm^X(2\Delta) \lesssim \hm^X(\Delta)$. Hence the Radon--Nikodym derivatives satisfy $k^X \lesssim \hm^X(\Delta)\, k^{X_B}$ at $\ttm$-almost every point of $\Delta$. Moreover, by our choice of the aperture $a$ in Section \ref{S:RHp}, every $y \in \Delta$ satisfies $|y - X_B| < 2r < a\delta(X_B)$. Therefore, $\Delta \subset D_{X_B}$ and $\ttm(D_{X_B}) \approx \ttm(\Delta)$ by doubling of $\ttm$. By \eqref{eq:star_q1_L} at $Y = X_B$, we obtain
\begin{equation}\label{eq:RHqL}
\left(\fint_{\Delta} (k^X)^{q_1} \, d\ttm\right)^{1/q_1}
\lesssim \frac{\hm^X(\Delta)}{\ttm(\Delta)}
= \fint_{\Delta} k^X \, d\ttm.
\end{equation}
Since $B$ and $X \in \Omega \setminus 4B$ were arbitrary, \eqref{eq:RHqL} shows that $\hm \in RH_{q_1}(\pom, d\ttm) \subset RH_q(\pom, d\ttm)$ in the sense of Definition \ref{defRHp}. By Remark \ref{remark*q}, $(D)_p$ solvability for $L_0$ is equivalent to $\hm_0 \in RH_q(\pom, d\ttm)$. 
\end{proof}

\section{Proof of Theorem~\ref{T:divfree}: boundary comparison and change of pole for $L$}\label{sec:divfree}

In this section we prove Theorem \ref{T:divfree} and the $L^p$ solvability consequences stated after it in Section \ref{S:intro}. We first establish the boundary comparison principle of Lemma \ref{lem:drift-comparison} for two positive solutions of $Lu = 0$ by applying \cite[Theorem 5.1]{Hara}. 

\begin{lemma}[Boundary Harnack Principle for $L$]\label{lem:drift-comparison}
Let $\Omega \subset \ree$, $n \geq 2$, be a bounded $1$-sided NTA domain satisfying the uniform $2$-fatness condition, and let $L = L_0 + \Bb \cdot \nabla$, where $A$ satisfies \eqref{uniellip} and $M := \|\delta\Bb\|_{L^\infty(\Omega)} < \infty$. Assume that either \eqref{smallptwise} holds with $\eps_0>0$ sufficiently small (depending only on $n$ the ellipticity constants of $A$ and the uniform $2$-fatness constant of $\Omega$, or \eqref{eq:divfree} holds, or the hypotheses of Theorem \ref{Tmain} hold. Then there exists a constant $K > 1$ such that whenever $B = B(x, r)$ with $x \in \pom$ and $Kr < \diam(\Omega)$, and $u, v$ are positive weak solutions of $Lu = Lv = 0$ in $\Omega \cap KB$ that vanish continuously on $\pom \cap KB$, we have
\[
 \frac{u(Y)}{v(Y)} \,\approx\, \frac{u(X_B)}{v(X_B)}\,
 \qquad \forall\, Y \in \Omega \cap B\,.
\]
Here $X_B$ is a corkscrew point relative to $B$. The constant $K$ and the implicit comparison constants depend only on the dimension $n$, the ellipticity constants of $A$, the $1$-sided NTA and uniform $2$-fatness constants of $\Omega$, and $M$ in the first two cases, and may additionally depend on $M_1$ in \eqref{driftmax}, the doubling constant of $\ttm$, and the $A_\infty(\pom, d\ttm)$ constants of $\hm_0$ in the third case.
\end{lemma}

\begin{proof}
We apply \cite[Theorem 5.1]{Hara} in both directions to $u$ and $v$ on $KB$. To use this result, we need to verify three interior properties for weak solutions of $Lh = 0$ (\cite[Definitions 4.1--4.3]{Hara}), together with the ``boundary upper-contraction estimate" of \cite[Definition 4.3]{Hara} on $KB$ for $w = (u - tv)_+$ and for $(v - tu)_+$, uniformly in $t \geq 0$. More precisely, for every $t \geq 0$ and every ball $D = B(Y_0, s)$ with $Y_0 \in \Omega$, we need to show that $w$ is bounded on $\Omega \cap D$ whenever $2D \subset KB$, and that there is a uniform constant $N \geq 2$ independent of $t$ and $D$ such that whenever $4D \subset KB$ and $\ell > 0$,
\begin{equation}\label{eq:hara-UC-goal}
\big|\{Z \in \Omega \cap 2D : w(Z) > \ell\}\big| \leq \frac{|2D|}{N}
\quad\Longrightarrow\quad
\sup_{\Omega \cap D} w \leq N\ell + \frac{1}{2}\sup_{\Omega \cap 2D} w.
\end{equation}
Notice that whenever $2D \subset KB$, continuity of $u$ and $v$ on $\Omega \cap KB$ and continuous vanishing on $\pom \cap KB$ immediately imply that $w$ is bounded on $\Omega \cap D$ in all three cases. We now verify \eqref{eq:hara-UC-goal} first in the three cases, and then check the interior properties.

\medskip
\noindent{\bf Verifying \eqref{eq:hara-UC-goal} assuming \eqref{smallptwise} or \eqref{eq:divfree}.}
We follow \cite[Lemmas 5.5 and 5.11]{MPDec} and use Theorem~\ref{GHardy} for the drift term $\Bb$. Fix $t \geq 0$ and $k > 0$, and set $F = u - tv$ and $g = (F - k)_+$. By \cite[Lemma 7.6]{GT}, we have $g \in W^{1,2}_{\mathrm{loc}}(\Omega \cap KB)$ and $\nabla g = \mathbf{1}_{\{F > k\}}\nabla F$ almost everywhere. Choose a nonnegative $\eta \in C_0^\infty(KB)$. Since $F = 0$ continuously on $\pom \cap KB$ and $k > 0$, we can pick an open set $U_0 \Subset \Omega \cap KB$ with $\supp(\eta g) \Subset U_0$. Then $\eta^2 g \in W^{1,2}_0(U_0)$. Testing $LF = 0$ with $\eta^2 g$ gives
\begin{equation}\label{eq:drift-comparison-test}
 \iint_\Omega \eta^2 A\nabla g \cdot \nabla g\, dY
 = -2\iint_\Omega \eta g\, A\nabla g \cdot \nabla\eta\, dY - I,
 \qquad
 I := \iint_\Omega \eta^2 g\,(\Bb \cdot \nabla g)\, dY.
\end{equation}
When \eqref{eq:divfree} holds, note that $\nabla((\eta g)^2) = 2\eta g^2\nabla\eta + 2\eta^2 g\nabla g$. Since $g$ and $\Bb$ are bounded on $U_0$, we have $(\eta g)^2 \in W^{1,2}_0(U_0)$. Then using $(\eta g)^2$ as a test function in \eqref{eq:divfree} gives $\iint_\Omega \Bb \cdot \nabla((\eta g)^2)\, dY = 0$. By Cauchy--Schwarz and Theorem~\ref{GHardy}, it follows that
\begin{align*}
|I| &= \left|\iint_\Omega \eta (F - k)_+^2\, (\Bb \cdot \nabla\eta)\, dY\right| \\
&\leq M \left\|\frac{\eta (F - k)_+}{\delta}\right\|_{L^2(\Omega)} \|(F - k)_+ \nabla\eta\|_{L^2(\Omega)} \\
& \lesssim M \|\nabla(\eta (F - k)_+)\|_{L^2(\Omega)} \|(F - k)_+ \nabla\eta\|_{L^2(\Omega)}.
\end{align*}
Using this in \eqref{eq:drift-comparison-test} and applying \eqref{uniellip} and Young's inequality, we obtain the Caccioppoli estimate
\begin{equation}\label{eq:drift-comparison-level}
 \|\nabla(\eta (F - k)_+)\|_{L^2(\Omega)}^2 \leq C \|(F - k)_+ \nabla\eta\|_{L^2(\Omega)}^2.
\end{equation}
In the case \eqref{smallptwise} holds, Cauchy--Schwarz and Theorem~\ref{GHardy} give
\begin{align*}
 |I| &\leq M \|\eta \nabla (F - k)_+\|_{L^2(\Omega)} \left\|\frac{\eta (F - k)_+}{\delta}\right\|_{L^2(\Omega)} \\
 &\lesssim M \|\eta \nabla (F - k)_+\|_{L^2(\Omega)} \big(\|\eta \nabla (F - k)_+\|_{L^2(\Omega)} + \|(F - k)_+ \nabla\eta\|_{L^2(\Omega)}\big).
\end{align*}
Here the implicit constant depends only on the constant in \eqref{eq:GlobalHardy}. By \eqref{smallptwise}, we have $M \leq \eps_0$. Substituting this bound for $|I|$ into \eqref{eq:drift-comparison-test} and taking $\eps_0 > 0$ sufficiently small, depending only on $\lambda$ and the constant in \eqref{eq:GlobalHardy}, we can absorb the first term into the left-hand side of \eqref{eq:drift-comparison-test} and again obtain \eqref{eq:drift-comparison-level} by \eqref{uniellip} and Young's inequality.

Set $w = F_+$ and extend it by zero outside $\Omega$. Fix $Y \in \Omega$ and $s > 0$ with $\overline{B(Y, 2s)} \subset KB$. For $j \geq 0$ and $k_0 > 0$, we set 
\[
r_j = s(1 + 2^{-j}), \quad B_j = B(Y, r_j), \quad  k_j = k_0(2 - 2^{-j}),\quad \mbox{and} \quad E_j = |B(Y, 2s)|^{-1}\iint_{B_j}(w - k_j)_+^2\, dZ\, . 
\]
Since $r_j - r_{j+1} = 2^{-j-1}s$, we choose $\eta_j \in C_0^\infty(B_j)$ with
\[
 0 \leq \eta_j \leq 1,\qquad \eta_j = 1\ \text{on } B_{j+1},\qquad
 |\nabla\eta_j| \leq C 2^j/s.
\]
We write $v_j = (w - k_{j+1})_+$, and recall from \eqref{2starupdown} that $2^* = 2(n+1)/(n-1)$. Since $k_{j+1} > 0$ and $F$ vanishes continuously on $\pom \cap KB$,  we first have $\eta_j v_j = \eta_j(F - k_{j+1})_+\in W^{1,2}_0(\Omega \cap B_j)$, and by extending it by zero outside $\Omega \cap B_j$, we have $\eta_j v_j\in W^{1,2}(\ree)$. By the Sobolev inequality on $\ree$, \eqref{eq:drift-comparison-level}, and $v_j \leq (w - k_j)_+$, we obtain
\begin{equation}\label{Bj+1forvj}
 \left(\iint_{B_{j+1}} v_j^{2^*}\, dZ\right)^{2/2^*}
 \leq C \iint_{\ree} |\nabla(\eta_j v_j)|^2\, dZ
 \leq C \frac{4^j}{s^2} \iint_{B_j} (w - k_j)_+^2\, dZ.
\end{equation}
Using H\"older's inequality in \eqref{Bj+1forvj}, it follows that
\begin{equation}\label{Bj+1Bj}
 \iint_{B_{j+1}} v_j^2\, dZ
 \leq \left(\iint_{B_{j+1}} v_j^{2^*}\, dZ\right)^{2/2^*}
 \big|B_{j+1} \cap \{w > k_{j+1}\}\big|^{2/(n+1)}.
\end{equation}
Combining \eqref{Bj+1forvj} and \eqref{Bj+1Bj}, dividing by $|B(Y, 2s)|$, and using $|B(Y, 2s)|^{2/(n+1)} \approx s^2$, we get
\begin{equation}\label{Ej+1Ej}
 E_{j+1} \leq C 4^j E_j
 \left(\frac{|B_{j+1} \cap \{w > k_{j+1}\}|}{|B(Y, 2s)|}\right)^{2/(n+1)}.
\end{equation}
On $B_{j+1} \cap \{w > k_{j+1}\}$, we have $(w - k_j)_+ > k_{j+1} - k_j = 2^{-j-1} k_0$. Since $B_{j+1} \subset B_j$, the definition of $E_j$ gives
\begin{equation}\label{B_j+1E_j}
 \frac{|B_{j+1} \cap \{w > k_{j+1}\}|}{|B(Y, 2s)|}
 \leq \frac{E_j}{(k_{j+1} - k_j)^2}
 = \frac{4^{j+1} E_j}{k_0^2}.
\end{equation}
Set $e_j = E_j / k_0^2$. Combining \eqref{Ej+1Ej} and \eqref{B_j+1E_j}, we get $e_{j+1} \leq C b^j e_j^{1 + 2/(n+1)}$ with $b := 4^{1 + 2/(n+1)} > 1$. Since $w$ vanishes continuously on $\pom \cap KB$ and equals zero outside $\Omega$, $w$ is continuous on $B(Y, 2s)$. If $\fint_{B(Y, 2s)} w^2\, dZ = 0$, then $w = 0$ on $B(Y, 2s)$. Otherwise, we set 
\[
k_0 := C_1 \left(\fint_{B(Y, 2s)} w^2\, dZ\right)^{1/2}
\]
so that $e_0 \leq C_1^{-2}$. By following the iteration in the proof of \cite[Lemma 5.11, (5.13)--(5.14)]{MPDec} (with ambient dimension $n + 1$) and taking $C_1$ sufficiently large,  we get $e_j \to 0$ as $j \to \infty$. Since $B(Y, s) \subset B_j$ and $k_j \leq 2k_0$, we have
\[
 \iint_{B(Y, s)} (w - 2k_0)_+^2\, dZ \leq |B(Y, 2s)| E_j \to 0 \quad \mbox{as } j\to\infty.
\]
By continuity of $w$, it follows that $w \leq 2k_0$ on $\Omega \cap B(Y, s)$. Substituting the definition of $k_0$ into $w \leq 2k_0$ gives
\begin{equation}\label{eq:w-L2-sup}
 \sup_{\Omega \cap B(Y, s)} w
 \leq C \left(\frac{1}{|B(Y, 2s)|} \iint_{\Omega \cap B(Y, 2s)} w^2 \, dZ\right)^{1/2}.
\end{equation}
We put $S := \sup_{\Omega \cap 2D} w$. Under the assumption in \eqref{eq:hara-UC-goal}, we split the integral over $\{w \leq \ell\}$ and $\{w > \ell\}$ to obtain
\begin{equation}\label{eq:w-level-split}
\begin{aligned}
 \frac{1}{|2D|}\iint_{\Omega \cap 2D} w^2\, dZ
 &= \frac{1}{|2D|}\iint_{\Omega \cap 2D \cap \{w \leq \ell\}} w^2\, dZ
  + \frac{1}{|2D|}\iint_{\Omega \cap 2D \cap \{w > \ell\}} w^2\, dZ \\
 &\leq \ell^2 + \frac{S^2}{N}.
\end{aligned}
\end{equation}
Substituting \eqref{eq:w-level-split} into \eqref{eq:w-L2-sup} and using $(\ell^2 + S^2/N)^{1/2} \leq \ell + N^{-1/2} S$, we get
\[
 \sup_{\Omega \cap D} w \leq C\ell + C N^{-1/2} S.
\]
Taking $N$ large enough, we arrive at \eqref{eq:hara-UC-goal} with $N$ independent of $t$ and $D$, following the calculation after \cite[(8.1)]{Hara} verbatim.

\medskip
\noindent{\bf Verifying \eqref{eq:hara-UC-goal} under the hypotheses of Theorem \ref{Tmain}.}
Fix $q \in \pom$ and $0 < R < \diam(\pom)$ with $\overline{B(q, R)} \subset KB$. Let $\psi$ be the cutoff from the proof of \eqref{eq:osc-decay}, with $0 \leq \psi \leq 1$, $\psi = 1$ on $\Delta(q, \tau R/2)$, and $\supp\psi \subset \Delta(q, \tau R)$. Let $h_k$ and $h$ solve $L_k h_k = 0$ and $Lh = 0$, respectively, with boundary data $\psi$. By Lemma \ref{hmklimit}, a subsequence of $h_k$ converges pointwise to $h$ in $\Omega$. Hence $0 \leq h \leq 1$, $h \leq \gamma/2$ on $\Omega \cap \partial B(q, R)$, and $h \geq \gamma$ in $\Omega \cap B(q, \tau R/30)$, with $\gamma$ and $\tau$ independent of $q$ and $R$.

Set $F = u - tv$, $w = F_+$, and $S_R = \sup_{\Omega \cap B(q, R)} w$. On $\pom \cap \overline{B(q, R)}$, we have $F = 0$. On $\Omega \cap \partial B(q, R)$, we have $F \leq S_R$ and $h \leq \gamma/2$. Thus
\[
 F \leq S_R\big(1 + \gamma/2 - h\big) \qquad \text{on } \partial\big(\Omega \cap B(q, R)\big).
\]
Notice that if $V \subset \Omega$ is bounded and open, and $W \in W^{1,2}_{\mathrm{loc}}(V) \cap C(\overline{V})$ satisfies $LW = 0$ in $V$ and $W \leq 0$ on $\partial V$, then $W \leq 0$ in $V$. Indeed, if $m := \max_{\overline{V}} W > 0$, then $W(P) = m$ for some $P \in V$, so $m - W \geq 0$ vanishes at $P$ and hence throughout the component of $V$ containing $P$ by \eqref{eqHarnack}, contradicting $W \leq 0$ on its boundary. We apply this maximum principle to $W = F - S_R(1 + \gamma/2 - h)$ on $V = \Omega \cap B(q, R)$. Since $h \geq \gamma$ in $\Omega \cap B(q, \tau R/30)$, we obtain
\begin{equation}\label{eq:w-one-step-decay}
 \sup_{\Omega \cap B(q, \tau R/30)} w \leq (1 - \gamma/2)\, S_R.
\end{equation}
At each radius $R_j=(\tau/30)^j R$, we choose the cutoff $\psi$ with $\psi=1$ on $\Delta(q,\tau R_j/2)$ and $\supp\psi\subset\Delta(q,\tau R_j)$. Since $\gamma$ and $\tau$ do not depend on $j$, iterating \eqref{eq:w-one-step-decay} gives
\begin{equation}\label{eq:w-holder-decay}
 \sup_{\Omega \cap B(q, \rho)} w \leq C (\rho/R)^\alpha S_R, \qquad 0 < \rho < R,
\end{equation}
with uniform constants independent of $t$.

Let $h$ be a weak solution of $Lh = 0$ in a ball $B(Y, \rho) \subset \Omega$ with $\delta \geq \rho$ on $B(Y, \rho)$. Rescaling $h$ to $B(0, 1)$ by $h_\rho(\xi) = h(Y + \rho\xi)$, $A_\rho(\xi) = A(Y + \rho\xi)$, and $\Bb_\rho(\xi) = \rho\Bb(Y + \rho\xi)$, we conclude that 
\[
-\dv_\xi(A_\rho\nabla_\xi h_\rho) + \Bb_\rho \cdot \nabla_\xi h_\rho = 0\quad \mbox{with}\quad \|\Bb_\rho\|_{L^\infty(B(0, 1))} \leq M.
\]
We can then apply \cite[Theorem 8.17]{GT} with exponent $2$ to $h_\rho$ to get
\begin{equation}\label{eq:interior-pos-moser}
 h_+(Y) \leq C \left(\fint_{B(Y, \rho)} h_+^2\, dZ\right)^{1/2}.
\end{equation}
Here $C$ depends only on $n$, the ellipticity constants of $A$, and $M$.

To verify \eqref{eq:hara-UC-goal} under the hypotheses of Theorem \ref{Tmain}, we use the same notation $D$ and $S$ as above and assume the hypothesis in \eqref{eq:hara-UC-goal}. Fix $a \in (0, 1/8)$ small enough that $C(4a)^\alpha \leq 1/2$. 

If $Y \in \Omega \cap D$ satisfies $\delta(Y) < as$, pick $q \in \pom$ with $|Y - q| = \delta(Y)$. Then $\overline{B(q, s/2)} \subset 2D$ and $4s \leq Kr < \diam(\pom)$, so \eqref{eq:w-holder-decay} with $R = s/2$ and $\rho = 2as$ gives $w(Y) \leq S/2$. 

If $Y \in \Omega \cap D$ satisfies $\delta(Y) \geq as$, set $\rho = as/4$. Then $B(Y, \rho) \subset \Omega \cap 2D$ and $\delta(Z) \geq 3\rho \geq \rho$ on $B(Y, \rho)$. Since $B(Y, \rho) \subset \Omega \cap 2D$ and $|2D|/|B(Y, \rho)| = (8/a)^{n+1}$, splitting the integral on $B(Y, \rho)$ over $\{w \leq \ell\}$ and $\{w > \ell\}$ as in \eqref{eq:w-level-split}, we get 
\[
|B(Y, \rho)|^{-1}\iint_{B(Y, \rho)} w^2\, dZ \leq \ell^2 + (|2D|/|B(Y, \rho)|)(S^2/N).
\]
By applying \eqref{eq:interior-pos-moser} to $F$, it follows that
\[
 w(Y) \leq C \left(\fint_{B(Y, \rho)} w^2 \, dZ\right)^{1/2}
 \leq C\ell + C_a N^{-1/2} S.
\]
Taking $N$ sufficiently large, we obtain $\sup_{\Omega \cap D} w \leq N\ell + S/2$, which verifies \eqref{eq:hara-UC-goal}. Interchanging $u$ and $v$ gives the same bound for $(v - tu)_+$ for all $t \geq 0$ in all three cases.

We now verify the interior hypotheses of \cite[Theorem 5.1]{Hara}. On each open set $U\subset\Omega$, take all three classes in \cite[Definition 4.1]{Hara} to be the continuous representatives of weak solutions of $Lh=0$ in $U$. These classes satisfy \cite[Definition 4.1]{Hara} by linearity and \eqref{eqHolder}. For \cite[Definition 4.2]{Hara}, take dilation $4$ and let $D$ satisfy $4D\subset U$. If a nonnegative solution $h$ satisfies $h\geq\ell$ on a set of positive measure in $D$, then \eqref{eqHarnack} gives $\ell\leq\sup_D h\leq C\inf_{D/2}h$. 

For the interior upper-contraction condition of \cite[Definition 4.3]{Hara}, let $h$ be weak solution of $Lh = 0$ in $U$, and set $h_- := (-h)_+ = \max\{-h, 0\}$. If $D = B(Y_0, s)$ satisfies $2D \subset U$, then $h_-$ is bounded on $D$ by continuity on $\overline{D}$. Suppose next that $4D \subset U$. For every $Y \in D$, we have $B(Y, s/2) \subset 2D$ and $\delta \geq 5s/2 \geq s/2$ on $B(Y, s/2)$. By applying \eqref{eq:interior-pos-moser} to $-h$ on $B(Y, s/2)$, using $|2D| = 4^{n+1}|B(Y, s/2)|$, and taking the supremum over $Y \in D$, we get
\begin{equation}\label{eq:h-h-2}
 \sup_D h_- \leq C \left(\fint_{2D} h_-^2\, dZ\right)^{1/2}.
\end{equation}
Note that $C$ in \eqref{eq:h-h-2} is independent of $h$, $Y_0$, and $s$. As in \eqref{eq:w-level-split}, choosing $N$ sufficiently enough, we have 
\[
\sup_D h_- \leq N\ell + \frac{1}{2}\sup_{2D} h_- \quad \mbox{whenever}\quad |2D \cap \{h_- > \ell\}| \leq |2D|/N.
\] 
In particular, for every nonnegative solution $H$ of $LH = 0$ in $U$ and every $c \geq 0$, taking $h = c - H$ gives $h_- = (H - c)_+$. This completes the proof of the interior condition of \cite[Definition 4.3]{Hara}.

Finally, every $1$-sided NTA domain is uniform and hence diameter-uniform. Fix $K$ as in \cite[Theorem 5.1]{Hara}. Applying the theorem in both directions and using \cite[(4.11)]{Hara} at its reference point $a$, we get $u(Y)/v(Y)\approx u(a)/v(a)$ almost everywhere in $\Omega\cap B$. By continuity this holds at every $Y\in\Omega\cap B$, in particular at $X_B$.
\end{proof}

\begin{proof}[Proof of Theorem \ref{T:divfree} assuming \eqref{eq:divfree}]
In this case, since $|\Bb(Y)| \lesssim \delta(Y)^{-1}$ for almost every $Y \in \Omega$, we have $\Bb \in L^\infty_{\mathrm{loc}}(\Omega)$.
Let $U \subset \Omega$ be open, $v \in W^{1,2}_{\mathrm{loc}}(U)$, and $\vp \in C_0^\infty(U)$. Pick an open set $U' \Subset U$ containing $\supp\vp$. Then $v\vp \in W^{1,2}_0(U')$ and $\Bb \in L^\infty(U')$ and using \eqref{eq:divfree}, we have
\[
0 = \iint_U \Bb \cdot \nabla(v\vp) \, dY
  = \iint_U (\Bb \cdot \nabla v)\,\vp \, dY + \iint_U (\Bb \cdot \nabla\vp)\, v \, dY.
\]
Hence
\begin{equation}\label{eq:Lstar_id}
\iint_U \big(A^{\tt T}\nabla v + \Bb\, v\big) \cdot \nabla\vp \, dY
= \iint_U \big(A^{\tt T}\nabla v \cdot \nabla\vp - (\Bb \cdot \nabla v)\vp\big) \, dY.
\end{equation}
By \eqref{eq:Lstar_id}, $L^*v=-\dv(A^{\tt T}\nabla v)-\Bb\cdot\nabla v$ weakly in $\Omega$. Note that $A^{\tt T}$ satisfies \eqref{uniellip} with the same $\lambda$ and $\Lambda$ as $A$. Moreover, $-\Bb$ satisfies \eqref{driftsize} with the same constant $M$ as $\Bb$. By \eqref{driftsize}, Cauchy--Schwarz, and \eqref{eq:GlobalHardy}, the bilinear form $(u,v)\mapsto\iint_\Omega(\Bb\cdot\nabla u)v\,dY$ is bounded on $Y^{1,2}_0(\Omega)\times Y^{1,2}_0(\Omega)$. Using $\vp\in C_0^\infty(\Omega)$ as a test function in \eqref{eq:divfree} it follows that
\[
\iint_\Omega (\Bb\cdot\nabla\vp)\vp\,dY = \frac12\iint_\Omega \Bb\cdot\nabla(\vp^2)\,dY=0.
\]
Using this, we obtain
\begin{equation}\label{eq:divfree-skew}
\iint_\Omega (\Bb \cdot \nabla u) u \, dY = 0, \qquad \forall\, u \in Y^{1,2}_0(\Omega).
\end{equation}
Since $\Omega$ is bounded, H\"older's inequality and the Sobolev inequality show that $W^{1,2}_0(\Omega) = Y^{1,2}_0(\Omega)$ with equivalent norms. By \eqref{uniellip}, \eqref{eq:divfree-skew}, and the Sobolev inequality, the bilinear forms of $L$ and $L^*$ are coercive on $Y^{1,2}_0(\Omega)$, which proves part \textup{(a)} of Theorem \ref{T:divfree}.
\end{proof}

\begin{proof}[Proof of (b) in Theorem \ref{T:divfree}]
We first prove solvability of the continuous Dirichlet problem. We also prove $\hm^Z(\pom) = 1$ for every $Z \in \Omega$, and the uniform lower bound $\hm^{X_B}(\Delta) \geq c > 0$ for every ball $B = B(x, r)$ centered on $\pom$ with $0 < r < \diam(\pom)$ and every corkscrew point $X_B$ relative to $B$, in each of the three cases of part \textup{(b)} in Theorem \ref{T:divfree}.

{\bf Proof of (b) in case \textup{(iii)}:} In this case, $\Bb$ satisfies \eqref{driftsize} and \eqref{eq:divfree}. We follow the boundary estimates and logarithmic test function argument of \cite[Lemmas 5.5, 5.11, and 5.24, equations (5.27)--(5.29)]{MPDec}, Theorem \ref{GHardy} and Lemma \ref{localHardy} in our setting. To this end, for any $f_0 \in \Lip(\pom)$, choose an extension $f \in \Lip_c(\ree)$ with $f|_{\pom} = f_0$. As in Subsection \ref{ssy12}, the coercivity of part \textup{(a)} and the Lax--Milgram theorem give a unique $w \in Y^{1,2}_0(\Omega)$ solving $Lw = Lf$ weakly in $\Omega$. Setting $u_{f_0} := f - w \in Y^{1,2}(\Omega) \cap W^{1,2}(\Omega)$, we have a weak solution of $Lu_{f_0} = 0$ in $\Omega$ with $u_{f_0} - f \in Y^{1,2}_0(\Omega) = W^{1,2}_0(\Omega)$, independent of the choice of Lipschitz extension $f$. To check the weak maximum principle, let $K_0 := \sup_{\pom} f_0$. Replacing $f$ by $\min\{f, K_0\}$ if necessary, we have $f \leq K_0$ in $\Omega$. Choose $\vp_m \in C_0^\infty(\Omega)$ converging to $w = f - u_{f_0}$ in $W^{1,2}(\Omega)$. Since $f - K_0 \leq 0$ in $\Omega$, each function $h_m := (f - K_0 - \vp_m)_+$ has compact support inside $\supp\vp_m \Subset \Omega$ and therefore $h_m\in W^{1,2}_0(\Omega)$. By \cite[Lemma 7.6]{GT}, $\{h_m\}$ is bounded in $W^{1,2}(\Omega)$ and converges in $L^2(\Omega)$ to $(u_{f_0} - K_0)_+$. It follows that $v := (u_{f_0} - K_0)_+ \in W^{1,2}_0(\Omega) = Y^{1,2}_0(\Omega)$. By using $v$ as a test function for $Lu_{f_0} = 0$, using $\nabla u_{f_0} = \nabla v$ almost everywhere on $\{u_{f_0} > K_0\}$ by \cite[Lemma 7.6]{GT}, and using \eqref{eq:divfree-skew} with $u = v$, we obtain
\[
\lambda \|\nabla v\|_{L^2(\Omega)}^2 \leq \iint_\Omega A\nabla v \cdot \nabla v\, dY = -\iint_\Omega (\Bb \cdot \nabla v) v\, dY = 0.
\]
Thus $v = 0$ in $Y^{1,2}_0(\Omega)$, and by Lemma \ref{Moser} we have $u_{f_0} \leq K_0$ everywhere in $\Omega$. Applying the same bound to $-f_0$ gives $\inf_{\pom} f_0 \leq u_{f_0} \leq \sup_{\pom} f_0$ everywhere in $\Omega$. In particular, we have $u_1 \equiv 1$ in $\Omega$.

We are still in case \textup{(iii)} and we fix $x_0 \in \pom$ and $0 < r < \diam(\pom)$. As before, we write $B_\rho := B(x_0, \rho)$, $\Omega_\rho := \Omega \cap B_\rho$, and $\Delta_\rho := B_\rho \cap \pom$. Let $u \in W^{1,2}(\Omega_{2r})$ be a weak solution of $Lu = 0$ in $\Omega_{2r}$ with $0 \leq u \leq 1$ in $\Omega_{2r}$. Assume that $u$ has vanishing Sobolev trace on $\Delta_{2r}$ in the sense of Lemma \ref{localHardy}, so that $u\zeta \in W^{1,2}_0(\Omega_{2r})$ for every $\zeta \in C_0^\infty(B_{2r})$. By \eqref{uniellip}, \eqref{driftsize}, Cauchy--Schwarz, and Theorem \ref{GHardy}, the linear functional 
\[
\Phi \mapsto \iint_{\Omega_{2r}} (A\nabla u \cdot \nabla\Phi + (\Bb \cdot \nabla u)\Phi)\, dY
\]
is bounded on $W^{1,2}_0(\Omega_{2r})$ and therefore it vanishes for every $\Phi \in W^{1,2}_0(\Omega_{2r})$. Now fix any $k \geq 0$ and any nonnegative cutoff $\eta \in C_0^\infty(B_{2r})$, and set $g := (u - k)_+$. Pick $\zeta \in C_0^\infty(B_{2r})$ with $\zeta \equiv 1$ on $\supp\eta$, so that $u\zeta \in W^{1,2}_0(\Omega_{2r})$, and choose $\vp_m \in C_0^\infty(\Omega_{2r})$ converging to $u\zeta$ in $W^{1,2}(\Omega_{2r})$. Since $k \geq 0$, $\eta(\vp_m - k)_+$ has compact support in $\Omega_{2r}$,  $\eta(\vp_m - k)_+\in W^{1,2}_0(\Omega_{2r})$,  and it is uniformly bounded in $W^{1,2}(\Omega_{2r})$ by \cite[Lemma 7.6]{GT}, and converges in $L^2(\Omega_{2r})$ to $\eta(u\zeta - k)_+ = \eta g$. It follows that $\eta g \in W^{1,2}_0(\Omega_{2r})$, and the same argument gives $\eta^2 g \in W^{1,2}_0(\Omega_{2r})$. Extending $h := \eta g$ by zero to $\Omega$ gives $h \in W^{1,2}_0(\Omega) = Y^{1,2}_0(\Omega)$,. Then by \eqref{eq:divfree-skew}, we get $\iint_{\Omega_{2r}} (\Bb \cdot \nabla h) h\, dY = 0$. 

By \eqref{driftsize} and Theorem \ref{GHardy} applied to $h=\eta g$, we have
\[
\|\Bb\,\eta g\|_{L^2(\Omega_{2r})}
\leq M\|\eta g/\delta\|_{L^2(\Omega_{2r})}
\lesssim M\|\nabla(\eta g)\|_{L^2(\Omega_{2r})}.
\]
Using $\nabla h=\eta\nabla g+g\nabla\eta$ in \eqref{eq:divfree-skew},
we get
\[
I:=\iint_{\Omega_{2r}}(\Bb\cdot\nabla g)\,\eta^2g\,dY
=-\iint_{\Omega_{2r}}(\Bb\cdot\nabla\eta)\,\eta g^2\,dY.
\]
By Cauchy--Schwarz, it follows that
\[
|I|\lesssim M\|\nabla(\eta g)\|_{L^2(\Omega_{2r})}
               \|g\nabla\eta\|_{L^2(\Omega_{2r})}.
\]

We use $\eta^2g\in W^{1,2}_0(\Omega_{2r})$ as a test function in $Lu=0$.
Since $\nabla g=\nabla u$ almost everywhere on $\{u>k\}$, we obtain
\[
\iint_{\Omega_{2r}}\eta^2 A\nabla g\cdot\nabla g\,dY
=-2\iint_{\Omega_{2r}}\eta g\,A\nabla g\cdot\nabla\eta\,dY-I.
\]
Using the bound for $|I|$, \eqref{uniellip}, and Young's inequality
as in the proof of \eqref{eq:drift-comparison-level}, we get
\begin{equation}\label{eq:divfree-cacc-k}
\|\nabla(\eta(u-k)_+)\|_{L^2(\Omega_{2r})}^2
\leq C\|(u-k)_+\nabla\eta\|_{L^2(\Omega_{2r})}^2,
\qquad k\geq0.
\end{equation}
Here $C$ depends only on $n$, the ellipticity constants of $A$, $M$,
and the uniform $2$-fatness constant of $\Omega$.

Next choose $\eta \in C_0^\infty(B_{2r})$ with $0 \leq \eta \leq 1$, $\eta \equiv 1$ on $B_r$, and $|\nabla\eta| \lesssim r^{-1}$.
Fix $\varepsilon \in (0, 1/4)$, set $a := 1 + \varepsilon$, and define
\[
v := \log\!\left(\frac{a}{a - u}\right), \qquad \Phi := \eta^2 \left(\frac{1}{a - u} - \frac{1}{a}\right).
\]
For fixed $\varepsilon > 0$, it can be shown that the functions $t \mapsto \log(a/(a-t))$ and $t \mapsto (a-t)^{-1} - a^{-1}$ extend from $[0, 1]$ to bounded $C^1(\mathbb{R})$ functions that vanish at $0$ and have bounded derivatives.
Since $0 \leq u \leq 1$ in $\Omega_{2r}$, using \cite[Theorem 7.8]{GT}, we get $v \in W^{1,2}(\Omega_{2r})$ with $\nabla v = (a - u)^{-1}\nabla u$ almost everywhere, and approximating $u\zeta \in W^{1,2}_0(\Omega_{2r})$ by functions in $C_0^\infty(\Omega_{2r})$ as above shows that $\Phi \in W^{1,2}_0(\Omega_{2r})$ and that $v\chi \in W^{1,2}_0(\Omega_r)$ for every $\chi \in C_0^\infty(B_r)$. From this, we first see that $v$ has vanishing Sobolev trace on $\Delta_r$. Note that $(a - u)^{-1} - a^{-1} = u/(a(a - u))$. Hence
\[
\nabla\Phi = \eta^2 (a - u)^{-2}\nabla u + 2\eta\left(\frac{1}{a - u} - \frac{1}{a}\right)\nabla\eta,
\qquad
\left(\frac{1}{a - u} - \frac{1}{a}\right)\nabla u = \frac{u}{a}\nabla v.
\]
We use $\Phi \in W^{1,2}_0(\Omega_{2r})$ as a test function in $Lu = 0$ to get
\[
\iint_{\Omega_{2r}} \eta^2 A\nabla v \cdot \nabla v\, dY
= -\frac{2}{a}\iint_{\Omega_{2r}} \eta u\, A\nabla v \cdot \nabla\eta\, dY
-\frac{1}{a}\iint_{\Omega_{2r}} (\Bb \cdot \nabla v)\,\eta^2 u\, dY.
\]
Using \eqref{uniellip}, $a > 1$, Cauchy--Schwarz, and Young's inequality yields
\begin{equation}\label{eq:divfree-log-grad}
\|\eta\nabla v\|_{L^2(\Omega_{2r})}^2 \lesssim \|u\nabla\eta\|_{L^2(\Omega_{2r})}^2 + \|\Bb \eta u\|_{L^2(\Omega_{2r})}^2.
\end{equation}
By \eqref{driftsize}, Theorem \ref{GHardy} applied to $\eta u \in W^{1,2}_0(\Omega_{2r})$, and the $k = 0$ case of \eqref{eq:divfree-cacc-k}, we have
\[
\|\Bb \eta u\|_{L^2(\Omega_{2r})}^2
\leq M^2 \left\|\frac{\eta u}{\delta}\right\|_{L^2(\Omega)}^2
\leq M^2 C \|\nabla(\eta u)\|_{L^2(\Omega_{2r})}^2
\leq C \|u\nabla\eta\|_{L^2(\Omega_{2r})}^2.
\]
Using this in \eqref{eq:divfree-log-grad}, and the fact that $\eta \equiv 1$ on $B_r$, $0 \leq u \leq 1$, and $|\nabla\eta| \lesssim r^{-1}$ with $\supp\eta \subset B_{2r}$, we obtain 
\[
\iint_{\Omega_r} |\nabla v|^2\, dY \leq C r^{n-1},
\] 
with $C$ independent of $\varepsilon$, $x_0$, $r$, and $u$. We next apply Lemma \ref{localHardy} to $v$ on $\Omega_{r/2} \subset \Omega_r$ (recall that $0 < r/2 < \diam(\pom)$) and using $\delta(Y) \leq |Y - x_0| < r/2$ for every $Y \in \Omega_{r/2}$ to get
\begin{equation}\label{eq:divfree-log-L2}
\frac{1}{|B_{r/2}|} \iint_{\Omega_{r/2}} v^2\, dY
\leq \frac{r^2}{4|B_{r/2}|} \iint_{\Omega_{r/2}} \left(\frac{v}{\delta}\right)^2 dY
\lesssim \frac{r^2}{|B_{r/2}|} \iint_{\Omega_r} |\nabla v|^2\, dY
\leq C,
\end{equation}
where $C$ is independent of $\varepsilon$, $x_0$, $r$, and $u$.

Now set $w := (u - (1 - \varepsilon))_+$ on $\Omega_{2r}$ and extend $w$ by zero outside $\Omega$. Since $(w - k)_+ = (u - (1 - \varepsilon + k))_+$ in $\Omega_{2r}$, for every $k > 0$ and every nonnegative $\eta \in C_0^\infty(B_{2r})$ we have $\eta(w - k)_+ \in W^{1,2}_0(\Omega_{2r})$ and \eqref{eq:divfree-cacc-k} holds at level $1 - \varepsilon + k$. Running the iteration \eqref{Bj+1forvj}--\eqref{B_j+1E_j} from Lemma \ref{lem:drift-comparison} with center $Y = x_0$ and radius $s = r/4$ gives the corresponding essential supremum bound on $\Omega_{r/4}$. By Lemma \ref{Moser}, it follows that we have
\begin{equation}\label{eq:ptwisew}
\sup_{\Omega_{r/4}} w
\leq C \left(\frac{1}{|B_{r/2}|} \iint_{\Omega_{r/2}} w^2\, dZ\right)^{1/2},
\end{equation}
with $C$ independent of $\varepsilon$, $x_0$, $r$, and $u$. Since $0 \leq u \leq 1$ and $a = 1 + \varepsilon$, we get
\[
0 \leq w \leq \frac{\varepsilon v}{\log((1 + \varepsilon)/(2\varepsilon))}
\qquad \text{in } \Omega_{r/2}.
\]
Indeed, $w=0$ on $\{u\leq1-\varepsilon\}$. On $\{u>1-\varepsilon\}$, we have $w\leq\varepsilon$ and $a-u<2\varepsilon$, so $v>\log((1+\varepsilon)/(2\varepsilon))$. Using $w \leq \varepsilon v / \log((1 + \varepsilon)/(2\varepsilon))$ in \eqref{eq:ptwisew} and applying \eqref{eq:divfree-log-L2}, we get
\[
\sup_{\Omega_{r/4}} w
\leq \frac{C_2\,\varepsilon}{\log((1 + \varepsilon)/(2\varepsilon))}.
\]
Here $C_2$ depends only on $n$, the ellipticity constants of $A$, $M$, and the uniform $2$-fatness constant of $\Omega$. We fix $\varepsilon$ small enough that $C_2 / \log((1 + \varepsilon)/(2\varepsilon)) \leq 1/2$, which gives $\sup_{\Omega_{r/4}} u \leq 1 - \varepsilon/2$. By scaling, every bounded nonnegative weak solution $u \in W^{1,2}(\Omega_{2r})$ of $Lu = 0$ with vanishing Sobolev trace on $\Delta_{2r}$ satisfies
\begin{equation}\label{eq:divfree-contraction}
\sup_{\Omega_{r/4}} u \leq \left(1 - \frac{\varepsilon}{2}\right) \sup_{\Omega_{2r}} u.
\end{equation}

We next fix any $x \in \pom$ and $0 < r < \diam(\pom)$, and write $B := B(x, r)$ and $\Delta := B \cap \pom$. Choose a Lipschitz function $\psi \in \Lip_c(\ree)$ with $0 \leq \psi \leq 1$, $\psi \equiv 1$ on $B(x, r/2)$, and $\supp\psi \subset B(x, r)$. Let $u_\psi \in Y^{1,2}(\Omega)$ be the solution constructed above with boundary trace $\psi|_{\pom}$, so that $0 \leq u_\psi \leq 1$ in $\Omega$, and set $h := 1 - u_\psi$.
Since $1 - \psi \equiv 0$ on $B(x, r/2)$ and $u_\psi - \psi \in Y^{1,2}_0(\Omega) = W^{1,2}_0(\Omega)$, we have $h\zeta = -(u_\psi - \psi)\zeta \in W^{1,2}_0(\Omega \cap B(x, r/2))$ for every $\zeta \in C_0^\infty(B(x, r/2))$, so $h$ has vanishing Sobolev trace on $\Delta(x, r/2)$. We iterate \eqref{eq:divfree-contraction} with $8^{-(j-1)}(r/4) < \diam(\pom)$ for $j \geq 1$ to get
\[
\sup_{\Omega \cap B(x, 8^{-j}(r/2))} h \leq \left(1 - \frac{\varepsilon}{2}\right)^j.
\]
From this we conclude that $h(Y) \to 0$ as $Y \to x$ in $\Omega$. Given any $f \in \Lip(\pom)$, let $u_f \in Y^{1,2}(\Omega)$ be the solution with boundary trace $f$, and fix $x \in \pom$ and $\tau > 0$. Choose $r \in (0, \diam(\pom))$ small enough that $|f(y) - f(x)| \leq \tau$ for every $y \in \Delta(x, r)$, and form $\psi$ and $h = 1 - u_\psi$ as above. Then 
\[
|f(y) - f(x)| \leq \tau + 2\|f\|_{L^\infty(\pom)}(1 - \psi(y))\quad  \mbox{for every}\, \, y \in \pom.
\]
So the weak maximum principle gives 
\[
|u_f(Y) - f(x)| \leq \tau + 2\|f\|_{L^\infty(\pom)} h(Y)\quad \mbox{for every} Y \in \Omega.
\]
Letting $Y \to x$ and then $\tau \to 0$, we get $u_f(Y) \to f(x)$ as $Y \to x$. Using Lemma \ref{Moser}, this shows that $u_f \in C(\overline{\Omega})$ with $u_f|_{\pom} = f$. For arbitrary $f \in C(\pom)$, we approximate $f$ uniformly by $f_m \in \Lip(\pom)$. 

As in the proof of Lemma \ref{hmexistssmall},  we have $u_{f_m} \to u \in C(\overline{\Omega})$ uniformly with $u|_{\pom} = f$.  Moreover,   Lemma \ref{Caccinterior} gives weak convergence in $W^{1,2}_{\mathrm{loc}}(\Omega)$ so that $Lu = 0$ weakly in $\Omega$. Uniqueness for $f \in C(\pom)$ follows from the maximum principle. Since $u_1 \equiv 1$, the Riesz representation theorem gives for each $Z \in \Omega$ a unique Borel probability measure $\hm^Z$ on $\pom$ such that 
\[
u_f(Z) = \int_{\pom} f\, d\hm^Z \quad \mbox{for every}\, \,f \in C(\pom).
\] 
Since $0 \leq h \leq 1$ on $\Omega \cap B(x, r/2)$, by applying \eqref{eq:divfree-contraction} at radius $r/4$, we get $\sup_{\Omega \cap B(x, r/16)} h \leq 1 - \varepsilon/2$. Hence $u_\psi(Y) = 1 - h(Y) \geq \varepsilon/2$ for every $Y \in \Omega \cap B(x, r/16)$. Let $W$ be a corkscrew point relative to $B(x, r/16)$. For any corkscrew point $X_B$ relative to $B$, we first have $u_\psi(X_B) \approx u_\psi(W) \geq \varepsilon/2$. Since $0 \leq \psi \leq \mathbf{1}_\Delta$ on $\pom$, we conclude that
\[
\hm^{X_B}(\Delta) \geq \int_{\pom} \psi\, d\hm^{X_B} = u_\psi(X_B) \geq c > 0,
\]
where $c$ depends only on $n$, the ellipticity constants of $A$, $M$, and the $1$-sided NTA and uniform $2$-fatness constants of $\Omega$. This finishes the proof of (iii) in (b) of Theorem~\ref{T:divfree}. 

{\bf Proof of (b) in cases \textup{(i)} and \textup{(ii)}:} The continuous Dirichlet problem for $L$ is solvable by Lemma \ref{hmexistssmall} in case \textup{(i)} and by iterating \eqref{eq:osc-decay} to obtain \eqref{eqlocalCalpha} uniformly and applying Lemma \ref{hmklimit} in case \textup{(ii)}, so in both cases $\hm^Z(\pom) = 1$ for every $Z \in \Omega$. To establish the uniform lower bound for $\hm^{X_B}(\Delta)$ when $B = B(x, r)$ with $0 < r < \diam(\pom)$, choose a corkscrew point $W$ relative to $B(x, r/40)$ and take $0 \leq \psi \leq 1$ continuous on $\pom$, equal to $1$ on $\Delta(x, r/2)$, and supported in $\Delta$. In case \textup{(i)}, we apply \eqref{eq2.Bourgain1} to the ball $B(x, r/2)$, and since $W \in \Omega \cap B(x, r/4)$, we obtain $\hm^W(\Delta(x, r/2)) \geq c$. In case \textup{(ii)}, $\overline{\Delta_W} \subset \Delta(x, r/2)$ by \eqref{DXdef}, and \eqref{eq3.1b} gives $\hm^W(\Delta_W) \geq \gamma$. In both cases, setting $u_\psi(Z) := \int_{\pom} \psi\, d\hm^Z$, we have $u_\psi(W) \geq \hm^W(\Delta(x, r/2))$, so $u_\psi(W) \geq c$ in case \textup{(i)} and $u_\psi(W) \geq \gamma$ in case \textup{(ii)}. By \eqref{eqHarnack}, we obtain 
\[
\hm^{X_B}(\Delta) \geq u_\psi(X_B) \geq c > 0.
\]
{\bf Proof of \eqref{eq:polechangeL} simultaneously in all three cases \textup{(i)}, \textup{(ii)}, and \textup{(iii)}:}. We follow the proof of \cite[Corollary 8.13, (8.15)--(8.16), and Remark 8.17]{MPDec}. To this end, fix $B = B(x, r)$ centered on $\pom$ and $X \in \Omega \setminus 2B$, so that $2r \leq |X - x| < \diam(\pom)$. Write $u_f(Z) := \int_{\pom} f \, d\hm^Z$, and take nonnegative functions $f, g \in C_c(\Delta)$ with $u_g(X_B) > 0$. We claim that
\begin{equation}\label{eq:polechange-sphere}
\frac{u_f(Z)}{u_g(Z)} \approx \frac{u_f(X_B)}{u_g(X_B)}, \qquad \forall\, Z \in \Omega \cap \partial\big(\tfrac{3}{2}B\big),
\end{equation}
with implicit constants independent of $f$ and $g$. If $u_f(X_B) = 0$, then $u_f \equiv 0$ by Harnack's inequality and \eqref{eq:polechange-sphere} holds. We can therefore assume that both $u_f>0$ and $u_g>0$ in $\Omega$. Fix $\eta \in (0, 1/(10K))$, where $K$ is the constant from Lemma \ref{lem:drift-comparison}. For any $Z\in\Omega\cap\partial(\tfrac32 B)$ with $\delta(Z)\geq\eta r$, we have $\dist(Z,\pom)\approx\dist(X_B,\pom)\approx r$. For $h=u_f,u_g$, \eqref{eqHarnack} gives $h(Z)\approx h(X_B)$. From this we get \eqref{eq:polechange-sphere}.

If $\delta(Z)<\eta r$, choose $z\in\pom$ with $|Z-z|=\delta(Z)$ and set $B'=B(z,r/(10K))$. Then $Z\in B'$ and $KB'$ is disjoint from $\Delta$. Since $f,g\in C_c(\Delta)$, both $u_f$ and $u_g$ vanish continuously on $\pom\cap KB'$. Also $K r_{B'}=r/10<\diam(\Omega)$ since $X\notin 2B$. Let $X_{B'}$ be a corkscrew point relative to $B'$. By Lemma \ref{lem:drift-comparison} applied on $B'$, we have $u_f(Z)/u_g(Z) \approx u_f(X_{B'})/u_g(X_{B'})$. By the corkscrew condition, $\delta(X_{B'})\geq C_0 r/(10K)$ and $\delta(X_B)\geq C_0 r$. Since $|X_{B'}-X_B|<3r$, \eqref{eqHarnack} gives $u_f(X_{B'})\approx u_f(X_B)$ and $u_g(X_{B'})\approx u_g(X_B)$. This also proves \eqref{eq:polechange-sphere}.

We let $b := u_f(X_B)/u_g(X_B) > 0$ and using \eqref{eq:polechange-sphere}, we see that there is a uniform constant $C \geq 1$, independent of $f$ and $g$, such that $C^{-1}b\,u_g(Z) \leq u_f(Z) \leq Cb\,u_g(Z)$ for every $Z \in \Omega \cap \partial(\tfrac{3}{2}B)$. Since $f, g \in C_c(\Delta)$ and $\Delta \subset \tfrac{3}{2}B$, both $u_f$ and $u_g$ are continuous on $\overline{\Omega}$ and vanish on $\pom \setminus \tfrac{3}{2}B$. Because $\partial\big(\Omega \setminus \overline{\tfrac{3}{2}B}\big) \subset \big(\Omega \cap \partial(\tfrac{3}{2}B)\big) \cup \big(\pom \setminus \tfrac{3}{2}B\big)$, both $u_f - Cb\,u_g$ and $C^{-1}b\,u_g - u_f$ are continuous on $\overline{\Omega \setminus \overline{\tfrac{3}{2}B}}$ and nonpositive on $\partial\big(\Omega \setminus \overline{\tfrac{3}{2}B}\big)$. By the maximum principle, for every $X\in\Omega\setminus2B$ we have
\[
 C^{-1}\frac{u_f(X_B)}{u_g(X_B)}\,u_g(X)\leq u_f(X)
 \leq C\frac{u_f(X_B)}{u_g(X_B)}\,u_g(X).
\]
We next choose nonnegative $g_j \in C_c(\Delta)$ which increases pointwise to $\mathbf{1}_\Delta$ as $j\to\infty$. Since $\hm^{X_B}(\Delta) \geq c > 0$, we have $u_{g_j}(X_B) > 0$ for all sufficiently large $j$, and hence $u_{g_j}(X) > 0$ by \eqref{eqHarnack}. Letting $j \to \infty$, we get $u_{g_j}(Z) \to \hm^Z(\Delta)$ for $Z = X, X_B$. Applying the comparison above with $g = g_j$ and letting $j \to \infty$, we obtain for every nonnegative $f \in C_c(\Delta)$ that 
\[
C^{-1}\hm^{X_B}(\Delta)^{-1}\int_\Delta f\, d\hm^{X_B} \leq \hm^X(\Delta)^{-1}\int_\Delta f\, d\hm^X \leq C\hm^{X_B}(\Delta)^{-1}\int_\Delta f\, d\hm^{X_B}.
\] 
Using this and as $\hm^X$ and $\hm^{X_B}$ are finite Borel regular measures on $\Delta$, it follows that for every Borel set $E \subset \Delta$,
\begin{equation}\label{eq:polechange-ratio}
 C^{-1}\frac{\hm^{X_B}(E)}{\hm^{X_B}(\Delta)}
 \leq \frac{\hm^X(E)}{\hm^X(\Delta)}
 \leq C\frac{\hm^{X_B}(E)}{\hm^{X_B}(\Delta)}.
\end{equation}
Since $c \leq \hm^{X_B}(\Delta) \leq 1$, \eqref{eq:polechange-ratio} gives $C^{-1}\hm^X(\Delta)\hm^{X_B}(E) \leq \hm^X(E) \leq (C/c)\,\hm^X(\Delta)\hm^{X_B}(E)$ for every Borel set $E \subset \Delta$. In particular, 
\[
\hm^X \ll \hm^{X_B}\quad \mbox{on}\, \, \Delta \quad \mbox{and}\quad C^{-1}\hm^X(\Delta) \leq d\hm^X/d\hm^{X_B} \leq C\,\hm^X(\Delta)
\]
for $\hm^{X_B}$-almost every point of $\Delta$. This proves \eqref{eq:polechangeL}.
\end{proof}

\begin{proof}[Proof of the $L^p$ solvability in (b) of Theorem \ref{T:divfree}]
Assume that one of the conditions \textup{(i)}, \textup{(ii)}, or \textup{(iii)} in (b) of Theorem \ref{T:divfree} holds, and let $\ttm$ be a doubling measure on $\pom$. Fix $1 < p < \infty$ and $q = p/(p-1)$.

Suppose first that $(D)_p(\pom, d\ttm)$ is solvable for $L$, with constant $C_p$ in \eqref{Dp_constant}. Fix a ball $B = B(x, r)$ with $x \in \pom$ and $0 < r < \diam(\pom)$, set $\Delta := B \cap \pom$, and let $X_B$ be a corkscrew point relative to $B$. Given any $f \in C(\pom)$, let $u_f(Z) := \int_{\pom} f\, d\hm_L^Z$. By Definition \ref{conentmaxdef}, every $z \in \Delta_{X_B} := B(X_B, 10\delta(X_B)) \cap \pom$ satisfies $X_B \in \Gamma(z)$, and therefore $|u_f(X_B)| \leq N_* u_f(z)$. Using this and \eqref{Dp_constant}, we get
\[
|u_f(X_B)|
\leq \left(\fint_{\Delta_{X_B}} (N_* u_f)^p\, d\ttm\right)^{1/p}
\leq C_p\,\ttm(\Delta_{X_B})^{-1/p}\,\|f\|_{L^p(\pom, d\ttm)}.
\]
Let $\hat{x}_B \in \pom$ satisfy $|X_B - \hat{x}_B| = \delta(X_B)$. Since $C_0 r \leq \delta(X_B) < r$ and $|X_B - x| < r$, the triangle inequality gives $\Delta(\hat{x}_B, 9C_0 r) \subset \Delta_{X_B} \subset 11\Delta$ and $\Delta \subset \Delta(\hat{x}_B, 3r)$. By the doubling property of $\ttm$, we have $\ttm(\Delta_{X_B}) \approx \ttm(\Delta)$. Thus
\[
\left|\int_{\pom} f\, d\hm_L^{X_B}\right|
\lesssim C_p\,\ttm(\Delta)^{-1/p}\,\|f\|_{L^p(\pom, d\ttm)},
\qquad \forall\, f \in C(\pom).
\]
By density of $C(\pom)$ in $L^p(\pom, d\ttm)$ and duality between $L^p(\pom, d\ttm)$ and $L^q(\pom, d\ttm)$, we obtain $\hm_L^{X_B} \ll \ttm$ on $\pom$ and $\|k^{X_B}\|_{L^q(\pom, d\ttm)} \lesssim C_p\,\ttm(\Delta)^{-1/p}$ for $k^{X_B} := d\hm_L^{X_B}/d\ttm$. Now let $X \in \Omega \setminus 4B$, so in particular $X \in \Omega \setminus 2B$. By \eqref{eqHarnack}, $\hm_L^X$ and $\hm_L^{X_B}$ are mutually absolutely continuous on $\pom$, so $\hm_L^X \ll \ttm$ with Radon--Nikodym derivative $k^X := d\hm_L^X/d\ttm$. By \eqref{eq:polechangeL} in (b) of Theorem \ref{T:divfree}, every Borel set $E \subset \Delta$ satisfies $\hm_L^X(E) \approx \hm_L^X(\Delta)\,\hm_L^{X_B}(E)$, and therefore $k^X \approx \hm_L^X(\Delta)\,k^{X_B}$ for $\ttm$-almost every point of $\Delta$. Using $1/p + 1/q = 1$, we obtain
\[
\left(\fint_\Delta (k^X)^q\, d\ttm\right)^{1/q}
\lesssim \hm_L^X(\Delta)\,\ttm(\Delta)^{-1/q}\,\|k^{X_B}\|_{L^q(\pom, d\ttm)}
\lesssim C_p \frac{\hm_L^X(\Delta)}{\ttm(\Delta)}
= C_p \fint_\Delta k^X\, d\ttm.
\]
This proves that $\hm_L \in RH_q(\pom, d\ttm)$ in the sense of Definition \ref{defRHp}. Conversely, suppose that $\hm_L \in RH_q(\pom, d\ttm)$. For each $Y\in\Omega$, cover $\pom$ by finitely many surface balls of radius $\delta(Y)/8$. By Definition \ref{defRHp}, $\hm_L^Y\ll\ttm$ on each ball and hence on $\pom$. By part \textup{(b)}, the continuous Dirichlet problem is solvable. Thus Proposition \ref{prop:Lp_solvability} in Appendix \ref{DpRHq} (applied with $H = 4$) yields an exponent $p_0 \in (1, p)$ such that $(D)_s(\pom, d\ttm)$ is solvable for $L$ for every $p_0 < s < \infty$. Taking $s = p$ proves the converse implication, and choosing $0 < \varepsilon < p - p_0$ shows that solvability of $(D)_p(\pom, d\ttm)$ implies solvability of $(D)_{p - \varepsilon}(\pom, d\ttm)$ with $0 < \varepsilon < p - 1$.
\end{proof}

\begin{proof}[Proof of doubling of $\hm_L^X$] We first note that $\hm_L$ satisfies local doubling. Given any ball $B = B(x, r)$ centered on $\pom$ with $\Delta = B \cap \pom$ and any $X \in \Omega \setminus 4B$, we have $4r \leq |X - x| < \diam(\Omega) = \diam(\pom)$, so $2r < \diam(\pom)$ and $X \in \Omega \setminus 2(2B)$. We apply \eqref{eq:polechangeL} on $2B$ to the Borel subset $\Delta \subset 2\Delta$ to get $\hm_L^X(\Delta)/\hm_L^X(2\Delta) \approx \hm_L^{X_{2B}}(\Delta)$. Since $X_B$ and $X_{2B}$ are joined in $\Omega$ by a Harnack chain of uniformly bounded length, we can apply \eqref{eqHarnack} to $u_{g_j}$ for nonnegative $g_j \in C_c(\Delta)$ increasing pointwise to $\mathbf{1}_\Delta$ and letting $j \to \infty$ to get $\hm_L^{X_{2B}}(\Delta) \approx \hm_L^{X_B}(\Delta) \geq c > 0$ by the  lower bound proved in the proof of (b) of Theorem \ref{T:divfree}. Hence $\hm_L^X(2\Delta) \lesssim \hm_L^X(\Delta)$ for every $X \in \Omega \setminus 4B$.

Fix now $X_0 \in \Omega$ with $\delta(X_0) \approx \diam(\pom)$. We check that $\hm_L^{X_0}$ is a doubling measure on $\pom$ in the sense of Definition \ref{defdouble}. Take any ball $B = B(x, r)$ with $x \in \pom$ and $r > 0$, and set $\Delta := B \cap \pom$. If $X_0 \in \Omega \setminus 4B$, then local doubling gives $\hm_L^{X_0}(2\Delta) \lesssim \hm_L^{X_0}(\Delta)$, we get $\hm_L^{X_0}(\Delta) > 0$ from $\hm_L^{X_B}(\Delta) \geq c > 0$. If instead $X_0 \in 4B$, then $r > \delta(X_0)/4 \approx \diam(\pom)$. Put $\tilde{r} := \min\{r, \tfrac{1}{2}\diam(\pom)\} \approx \diam(\pom)$ and let $W$ be a corkscrew point relative to $\widetilde{B} := B(x, \tilde{r})$. Then $\delta(W) \approx \delta(X_0) \approx \diam(\pom)$ and $|X_0 - W| < \diam(\pom)$. In this case, we also get $\hm_L^{X_0}(\Delta) \geq \hm_L^{X_0}(\widetilde{B} \cap \pom) \approx \hm_L^W(\widetilde{B} \cap \pom) \geq c > 0$. Since $\hm_L^{X_0}(2\Delta) \leq \hm_L^{X_0}(\pom) = 1$, it follows that $\hm_L^{X_0}(2\Delta) \lesssim \hm_L^{X_0}(\Delta)$. Thus $\hm_L^{X_0}$ is a doubling measure with full support on $\pom$.
\end{proof}

\begin{proof}[Proof of $(D)_p(\pom,d\hm_L^{X_0})$ solvability for every $1<p<\infty$]
Finally, fix any ball $B = B(x, r)$ with $x \in \pom$ and $0 < r < \diam(\pom)$. Set $\Delta := B \cap \pom$, and let $X \in \Omega \setminus 4B$. Since $X \in \Omega \setminus 2B$, \eqref{eq:polechangeL} gives $\hm_L^X(E) \approx \hm_L^X(\Delta)\,\hm_L^{X_B}(E)$ for every Borel set $E \subset \Delta$. If $X_0 \in \Omega \setminus 2B$, then \eqref{eq:polechangeL} applies directly at the pole $X_0$ and we conclude that $\hm_L^{X_0}(E) \approx \hm_L^{X_0}(\Delta)\,\hm_L^{X_B}(E)$ for every Borel set $E \subset \Delta$. Otherwise, i.e., $X_0 \in 2B$, then $2r > \delta(X_0) \approx \diam(\pom)$, so $\delta(X_B) \geq C_0 r \approx \diam(\pom) \approx \delta(X_0)$ and $|X_0 - X_B| < \diam(\pom)$. Applying \eqref{eqHarnack} to $u_f$ for every nonnegative $f \in C(\pom)$, we get $\hm_L^{X_0}(E) \approx \hm_L^{X_B}(E)$ for every Borel set $E \subset \pom$. Taking $E = \Delta$ and using $c \leq \hm_L^{X_B}(\Delta) \leq 1$, we first conclude $\hm_L^{X_0}(\Delta) \approx 1$ and second $\hm_L^{X_0}(E) \approx \hm_L^{X_0}(\Delta)\,\hm_L^{X_B}(E)$ holds for every Borel set $E \subset \Delta$ in this case as well. Combining the comparisons for $X$ and $X_0$, we obtain
\[
\hm_L^X(E) \approx \frac{\hm_L^X(\Delta)}{\hm_L^{X_0}(\Delta)}\,\hm_L^{X_0}(E),
\qquad \forall\text{ Borel } E \subset \Delta,
\]
with uniform implicit constants independent of $B$ and $X$. Hence $\hm_L^X \ll \hm_L^{X_0}$ on $\Delta$, and the Radon--Nikodym derivative $k^X := d\hm_L^X/d\hm_L^{X_0}$ satisfies $k^X(z) \approx \hm_L^X(\Delta)/\hm_L^{X_0}(\Delta)$ for $\hm_L^{X_0}$-almost every $z \in \Delta$. In particular, $\hm_L \in RH_q(\pom, d\hm_L^{X_0})$ for every $1 < q < \infty$. Applying Proposition \ref{prop:Lp_solvability} with $\ttm = \hm_L^{X_0}$ shows that $(D)_p(\pom, d\hm_L^{X_0})$ is solvable for $L$ for every $1 < p < \infty$.
\end{proof}

\begin{remark}
Case \textup{(ii)} in (b) of Theorem \ref{T:divfree} gives another way to finish the proof of Theorem \ref{Tmain}. Under the hypotheses of Theorem \ref{Tmain}, Section \ref{Sgeneral} gives the local weak-$A_\infty$ estimate \eqref{eq:weakAinfty} for $\hm_L$. The estimates used to prove \eqref{eq:osc-decay} also give boundary comparison in Lemma \ref{lem:drift-comparison} by the argument of \cite{Hara}. 

Boundary comparison gives the change-of-pole formula \eqref{eq:polechangeL}, which implies the local doubling bound $\hm_L^X(2\Delta) \lesssim \hm_L^X(\Delta)$ proved above. By Remark \ref{rem:weakAinfty_doubling}, combining this bound with \eqref{eq:weakAinfty} gives $\hm_L \in A_\infty(\pom, d\ttm)$, and hence $\hm_L \in RH_q(\pom, d\ttm)$ for some $q > 1$. Proposition \ref{prop:Lp_solvability} then gives solvability of $(D)_p(\pom, d\ttm)$ for $p = q/(q-1)$. This proves Theorem \ref{Tmain} without using the CFMS estimates for the large drifts in Appendix \ref{doublingforhm}. By contrast, Appendix \ref{doublingforhm} keeps the proof of Theorem \ref{Tmain} self-contained without invoking \cite{Hara}.
\end{remark}

\section{Closing remarks}\label{sec:closing}

We now deduce the reverse H\"older property in Theorem \ref{TRHp_main} directly from the local estimate $(\ast)_{q_1,a}$ proved in Section \ref{S:RHp}, without using the change-of-pole formula of Section \ref{sec:divfree}.

For drift-free operators $L_0$, global $(D)_p$ solvability and the global $RH_q$ property of elliptic measure are equivalent. That is, we estimate the perturbation locally at varying boundary scales and local corkscrew poles, and then invoke the change-of-pole formula of Lemma \ref{lemmapolechange} to transfer those bounds back to a fixed remote pole, and this proves a scale-invariant $RH_q$ estimate. For the drift operator $L u = -\dv(A\nabla u) + \Bb \cdot \nabla u$, the formal adjoint is
\begin{equation}\label{eq:adjoint_operator}
L^* v \,=\, -\dv\big(A^{\tt \!T} \nabla v + \Bb\, v\big)\,,
\end{equation}
which in general is no longer of the same structural type as $L$ because the singular coefficient $\Bb$ (with $|\Bb| \lesssim \delta^{-1}$) sits inside the divergence. In Section \ref{sec:divfree}, we bypassed boundary estimates for $L^*$ by working directly with $L$ itself. Compare \cite[Remark 8.17 and Corollary 8.18]{MPDec} in the Ahlfors regular setting.

\begin{remark}
Local doubling passes directly from $\hm_k^X$ to the weak limit $\hm^X$. In contrast, to obtain the two-sided estimate of Lemma \ref{CFMS-estimates} (see also Lemma \ref{lemma7.CFMS}),
\begin{equation}\label{eq:CFMS_limit}
\delta(Y)^{n-1} G(X, Y) \approx \hm^X(\Delta_Y),
\qquad |X - Y| \geq 200\delta(Y),
\end{equation}
by passing to the limit, we would need to identify the limit of the Green functions $G_k$ of $L_k$ with the Green function $G$ of $L$. Even in the unit ball, \cite[Theorem 2]{PathakGreen} shows that a bound on $\delta|\Bb|$ alone does not give a uniform upper bound for the Green function (see also \cite{PathakDoubling} and Appendix \ref{doublingforhm}).
\end{remark}

\appendix
\section{Auxiliary results}\label{Appendix}

\subsection{Proof that \eqref{driftmax} implies \eqref{driftsize} and \eqref{driftCarleson}}\label{app:bstar}
We verify that \eqref{driftmax} implies both \eqref{driftsize} and \eqref{driftCarleson}, with $M_0 \lesssim M_1$.

\begin{proof}
From \eqref{bstardef}, we have $|\Bb(X)| \leq \Bb_*(X)$ for a.e.\ $X \in \Omega$. Squaring and integrating against $\delta(X)^{1-n} \ttm(\Delta_X)$ over any Carleson box gives $\|\Bb\|_{T^{2,\infty}(\Omega, \ttm)}^2 \leq \|\Bb_*\|_{T^{2,\infty}(\Omega, \ttm)}^2 = M_1$, which proves \eqref{driftCarleson} with $M_0 \leq M_1$.

To obtain \eqref{driftsize} from \eqref{driftmax}, fix $X \in \Omega$ and set $r := \delta(X)$. Pick $\hat x \in \pom$ with $|X - \hat x| = r$, and let $B := B(\hat x, 2r)$. By \eqref{driftmax},
\begin{equation}\label{eq:carleson_applied}
\iint_{\Omega \cap B} \Bb_*(Z)^2\, \delta(Z)^{1-n}\, \ttm(\Delta_Z) \, dZ \leq M_1\, \ttm(B \cap \pom).
\end{equation}
We restrict the integral to the ball $B_X := B(X, r/8) \subset \Omega \cap B$. Every $Z \in B_X$ satisfies $\delta(Z) \approx r$. Therefore, $\delta(Z)^{1-n} \approx r^{1-n}$ and $\ttm(\Delta_Z)\geq\ttm(B\cap\pom)$ since $B\cap\pom\subset\Delta_Z$. Moreover, $B(X, 3r/32) \subset B(Z, \delta(Z)/4)$, which gives $\Bb_*(Z) \geq \esssup_{B(X, 3r/32)} |\Bb| \geq |\Bb(X)|$ for a.e.\ $X \in \Omega$.  Using these in \eqref{eq:carleson_applied} and using $|B_X| \approx r^{n+1}$, we obtain
\[
|\Bb(X)|^2\, r^{1-n}\, r^{n+1}\, \ttm(B \cap \pom) \lesssim M_1\, \ttm(B \cap \pom).
\]
Cancelling $\ttm(B \cap \pom)$ gives $|\Bb(X)| \lesssim \sqrt{M_1}\, r^{-1} = \sqrt{M_1}\, \delta(X)^{-1}$.
\end{proof}

\subsection{(Weak)-$RH_q$ implies solvability of $(D)_p$ Dirichlet problem for $L$}
\label{DpRHq}
In this part, we prove the direction of Remark \ref{Dp=Ainfty} asserting that solvability of the Dirichlet problem $(D)_p$ for some finite $p$ follows from the property that the Poisson kernel $k^X := d\omega^X/d\ttm$ satisfies the weak reverse H\"older condition $RH_q(\pom,d\ttm)$ with exponent $q=p/(p-1)$.

To this end, we adapt the argument from \cite[Section 4]{HLe} to our setting. We fix a collection of standard Whitney cubes $\mathcal{W}$ for $\Omega$. For $x\in\pom$, define the collection $\mathcal{W}(x)$ by
\[
\mathcal{W}(x) := \big\{ I \in \mathcal{W} : \operatorname{dist}(x, I) \le 500 \operatorname{diam}(I) < 1000 \operatorname{diam}(\pom) \big\},
\]
and the non-tangential cone with vertex at $x$ by
\begin{equation}\label{eq:NT_cone}
\Upsilon(x) := \bigcup_{I \in \mathcal{W}(x)} I^*
\end{equation}
where $I^*$ is the ``fattening" of the cube $I$ as in Section \ref{section:prelim}. Let
\begin{equation}\label{eq:NT_max}
\widetilde N_*u(x) := \sup_{Y\in\Upsilon(x)} |u(Y)|
\end{equation}
denote the corresponding non-tangential maximal function. By the Whitney estimates and \eqref{eq:NT_cone}, we have $\Gamma(x)\subset\Upsilon(x)$ for the cone of Definition~\ref{conentmaxdef}. Thus it suffices to bound $\widetilde N_*u$. We let $\mathcal{M}_{\ttm}$ denote the (non-centered) Hardy-Littlewood maximal operator on $\pom$ with respect to the doubling measure $\ttm$.

\begin{proposition}\label{prop:Lp_solvability}
Let $\Omega \subset \ree$ be a bounded open set and let $L = -\dv(A\nabla) + \Bb\cdot\nabla$ satisfy \eqref{uniellip} and \eqref{driftsize}. Suppose that the continuous Dirichlet problem for $L$ is represented by elliptic measures $\hm^Y$ of mass at most one and that $\ttm$ is doubling with full support. Suppose that $\hm^Y \ll \ttm$ on $\pom$ for every $Y \in \Omega$, and that for some $q>1$ and fixed $H\ge4$ the Poisson kernel $k^Y=d\hm^Y/d\ttm$ satisfies
\begin{equation}\label{eq:weak_RHq_hyp}
\left(\fint_{\Delta}(k^Y)^q\,d\ttm\right)^{1/q}
\lesssim\frac{\hm^Y(2\Delta)}{\ttm(\Delta)},
\qquad \Delta=B\cap\pom,\quad Y\in\Omega\setminus HB,
\end{equation}
for every ball $B$ centered on $\pom$.

Given $g \in C(\pom)$, let $u$ be the solution of the continuous Dirichlet problem for $L$ with data $g$. Set $p := q/(q-1)$. Then there exists an exponent $p_0 \in (1, p)$, depending only on $n$, $q$, $H$, the doubling constant of $\ttm$, and the implicit constant in \eqref{eq:weak_RHq_hyp}, such that for all $x\in\pom$,
\begin{equation}\label{eq:NT_bound}
N_*u(x) \lesssim \big( \mathcal{M}_{\ttm}(|g|^{p_0})(x) \big)^{1/p_0} \leq \big( \mathcal{M}_{\ttm}(|g|^p)(x) \big)^{1/p}.
\end{equation}
Thus, for every $p_0 < s < \infty$ (and in particular for every $p \leq s < \infty$), the Dirichlet problem $(D)_s(\pom, d\ttm)$ is solvable for $L$, with
\begin{equation}\label{eq:Ls_solvable}
\|N_*u\|_{L^s(\pom, d\ttm)} \le C_s \|g\|_{L^s(\pom, d\ttm)}.
\end{equation}
\end{proposition}

\begin{proof}
Splitting the data $g$ into its positive and negative parts, we may suppose without loss of generality that $g\ge 0$, hence also $u\ge 0$. Let $x\in\pom$, $Y\in\Upsilon(x)$, and let $\hat{y}\in\pom$ be a touching point, i.e., $|Y-\hat{y}|=\delta(Y)$. Set $r := \delta(Y)$, and define
\[ \Delta_{Y}^* := \Delta(\hat{y}, 1000r), \qquad B_{Y}^* := B(\hat{y}, 1000r). \]
By the Whitney estimates $|x-Y|<1000r$ and $x\in\Delta_Y^*$. For each integer $k \geq 1$, set $\mathcal{R}_k := 2^{k+2}\Delta_Y^* \setminus 2^k\Delta_Y^*$, so that $\pom = 4\Delta_Y^* \cup \bigcup_{k\geq 1} \mathcal{R}_k$.
Fix a ball $D=B(z,R)$ centered on $\pom$ and set $\Delta_D=D\cap\pom$. Let $H_1=8H+5$ and fix $Y\in\Omega\setminus H_1D$. If $\Delta'=B'\cap\pom$ and $2\Delta'\subset 4\Delta_D$, we may take $r_{B'}\leq 8R$. Indeed, reducing a larger radius to $8R$ does not change $\Delta'$ or $2\Delta'$, since both sets lie in $4\Delta_D$ and the center of $B'$ lies in $4\Delta_D$. Then $HB'\subset H_1D$, so \eqref{eq:weak_RHq_hyp} applies. We apply \cite[Lemma 4.1]{KNPC} to $(k^Y)^q$ on $4\Delta_D$ with exponent $1/q$ and dilation $2$. Using \eqref{eq:weak_RHq_hyp} on $2D$ and doubling of $\ttm$, we get $q_1>q$ and $J=4$ such that
\begin{equation}\label{eq:gehring-RHq1}
\left(\fint_{\Delta_D}(k^Y)^{q_1}\,d\ttm\right)^{1/q_1}
\lesssim \frac{\hm^Y(J\Delta_D)}{\ttm(\Delta_D)}, \qquad Y\in\Omega\setminus H_1D.
\end{equation}
Set $p_0 := q_1 / (q_1 - 1) < p$. We cover $4\Delta_Y^*$ by a uniformly bounded number of surface balls $\Delta_D = D \cap \pom$ of radius $r/(2H_1)$. For each $k \geq 1$, we also cover the annulus $\mathcal{R}_k$ by a uniformly bounded number of surface balls $\Delta_D = D \cap \pom$ centered on $\mathcal{R}_k$ of radius $c\, 2^k \cdot 1000r$, where $c > 0$ is fixed small enough that $c\max\{H_1, J\} < 1/8$. Every ball $D$ in these covers satisfies $Y \notin H_1 D$, and $x$ lies within a uniform multiple of $r_D$ from its center. Using H\"older's inequality, \eqref{eq:gehring-RHq1}, and doubling of $\ttm$, we obtain
\[
 \int_{\Delta_D} g \, d\hm^Y
 \lesssim \big(\mathcal{M}_\ttm(g^{p_0})(x)\big)^{1/p_0}\, \hm^Y(J\Delta_D).
\]
The cover of $4\Delta_Y^*$ has uniformly bounded cardinality. For $k \geq 1$, the balls $JD$ stay at distance comparable to $2^k \cdot 1000r$ from $\hat{y}$, so they have bounded overlap even after summing over all $k \geq 1$. Summing over all balls in both covers at the pole $Y$ and using $\hm^Y(\pom) \leq 1$, we get
\[
 \widetilde{N}_* u(x) \lesssim \big(\mathcal{M}_{\ttm}(g^{p_0})(x)\big)^{1/p_0}.
\]
Since $N_* u \leq \widetilde{N}_* u$, this gives the first inequality in \eqref{eq:NT_bound}, and the second follows by Jensen's inequality. Since $(\pom, |\cdot|, \ttm)$ is a space of homogeneous type and $s > p_0$, applying the $L^{s/p_0}(\pom, d\ttm)$ boundedness of $\mathcal{M}_{\ttm}$ (see \cite{CW}) to $|g|^{p_0}$ gives \eqref{eq:Ls_solvable}. Finally, for general $g \in L^s(\pom, d\ttm)$, we choose $g_j\in C(\pom)$ converging to $g$ in $L^s(\pom,d\ttm)$ such that
\[
 \sum_{j=1}^{\infty}\|g_{j+1}-g_j\|_{L^s(\pom,d\ttm)}<\infty.
\]
The estimate \eqref{eq:Ls_solvable} gives convergence in the non-tangential maximal norm, so the limit attains the boundary trace $g$ nontangentially almost everywhere. Applying Lemma \ref{Caccinterior} on balls whose triples lie in $\Omega$ gives local gradient bounds and weak compactness, and since $\Bb$ is bounded on compact subsets of $\Omega$, local uniform convergence shows that the limit is a weak solution of $Lu = 0$.
\end{proof}

\subsection{Doubling Property of the Elliptic Measure}
\label{doublingforhm}
In this section, we prove that the elliptic measures $\hm_k$ of the truncated operators $L_k$ are doubling. We then pass this property to the weak limit.
Let $\Omega$ be as in Theorem \ref{Tmain},
and assume that $A$ and $\Bb$ satisfy \eqref{uniellip} and
\eqref{driftsize}, respectively. Fix $k$ in \eqref{bbkdef} and write
$L$, $\Bb$, $G$, and $\hm$ for $L_k$, its drift, its Green function,
and its elliptic measure. We use $\Delta_Y$ as defined in \eqref{DXdef}.
We assume \eqref{eq7.Bourgain1} holds
with $\gamma$ independent of $k$, and we prove the CFMS
estimates with constants independent of $k$.

We first record extensions of \eqref{eq2.14} and Lemma \ref{CFMS-estimates}.

\begin{lemma}\label{lemma7.CFMS}
Suppose that $\Omega\subset \ree,\, n\geq 2$, is a bounded 1-sided NTA domain satisfying the uniform 2-fatness condition, equipped with a doubling measure $\ttm$ on $\pom$, and that 
$\Bb$ is bounded and compactly supported in $\Omega$. Fix $d_{\Bb}>0$ such that $\Bb=0$ a.e.\ on $\{Z\in\Omega:\delta(Z)<d_{\Bb}\}$.
Then for $\Phi\in C_c^\infty(\mathbb R^{n+1})$ and a pole $X\in\Omega$ near which $\Phi$ is constant, we have the integral representation
\begin{equation}\label{eq7.rieszformula}
u(X) \,-\, \Phi(X)
=
-\iint_\Omega
\big[A^{\tt \!T}(Z)\nabla_Z G(X,Z) \,+\, \Bb(Z) G(X,Z)\big]\cdot\nabla\Phi(Z)\, dZ\,,
\end{equation}
where $u \in Y^{1,2}(\Omega) \cap C(\overline{\Omega})$ is the solution of the Dirichlet problem $Lu=0$ in $\Omega$ with $u\lfloor_{\pom}=\Phi\lfloor_{\pom}$, and $A^{\tt \!T}$ denotes the transpose of $A$.

Suppose, in addition, that there is a uniform $\gamma>0$ such that
\begin{equation}\label{eq7.Bourgain1}
\omega^Y(\Delta_Y)\geq\gamma,
\qquad Y\in\Omega.
\end{equation}
Then
\begin{equation}\label{7.eqn:right-CFMS}
G(X,Y)\leq C\,\delta(Y)^{1-n}\omega^X(\Delta_Y),
\qquad |X-Y|\geq\delta(Y)/4.
\end{equation}
Moreover,
\begin{equation}\label{7.eqn:left-CFMS}
\omega^X(\Delta_Y)
\leq C\,\delta(Y)^{n-1}G(X,Y),
\qquad |X-Y|\geq100\delta(Y).
\end{equation}
The constants depend only on $n$, ellipticity, $M_0$, $\gamma$,
and the geometric constants of $\Omega$. In particular, they are
independent of $\|\Bb\|_\infty$ and $d_{\Bb}$.
\end{lemma}

\begin{remark}
Here we assume \eqref{eq7.Bourgain1} in place of the smallness condition \eqref{smallptwise} in Lemma \ref{CFMS-estimates}. For $L_0$ and in the small-constant case, \eqref{eq7.Bourgain1} follows from the uniform $2$-fatness of $\pom$ (the capacity density condition) by Lemma \ref{Bourgainhm}. In the large-drift case of Theorem \ref{Tmain}, it follows instead from \eqref{eq3.1b} by taking $E = \Delta_X$ and using Harnack's inequality, as shown in Corollary \ref{cor:doubling} below.
\end{remark}

\begin{proof}[Proof of Lemma \ref{lemma7.CFMS}]
Under our qualitative assumptions on the fixed truncation $\Bb$, the work in \cite{S,KS} applies directly. Let $\mathcal{E}$ denote the bilinear form associated with $L$ and let $g_\tau \geq 0$ be the averaged adjoint Green function satisfying $\mathcal{E}(h, g_\tau) = \fint_{B(X, \tau)} h$ for all $h \in W^{1,2}_0(\Omega)$. Away from $X$, the functions $g_\tau$ converge locally uniformly to $G(X, \cdot)$ and weakly in $W^{1,2}$ after multiplication by a smooth cutoff vanishing near $X$. 

Indeed, for any $f \in L^2(\Omega)$ whose support is away from $X$,  using $w$ as a test function in $Lw = f$, we get $|\iint_\Omega f g_\tau| \leq C\|f\|_{L^2(\Omega)}$ for small $\tau$ by interior boundedness of $w$ near $X$. By Caccioppoli's inequality, we then get a uniform $W^{1,2}$ bound with vanishing boundary trace.  Using $u - \Phi$ as test function and letting $\tau \to 0$ gives \eqref{eq7.rieszformula}.

\noindent\textbf{Proof of \eqref{7.eqn:right-CFMS}.}
By \eqref{eq7.Bourgain1} and regularity of $\hm^Y$, choose $\psi\in C_c^\infty(B(Y,10\delta(Y)))$ with $0\leq\psi\leq1$ and $u_\psi(Y)=\int_{\pom}\psi\,d\hm^Y\geq\gamma/2$. By \eqref{eqHarnack},
\begin{equation}\label{eq7.Bourgain1a}
\hm^{X}(\Delta_Y) \geq u_\psi(X) \,\gtrsim\, \gamma\,,
\qquad \forall\, X \in \Omega \text{ such that } |X - Y| \leq \delta(Y)/4\,.
\end{equation}
The function $G(\cdot,Y)$ vanishes continuously on $\pom$ by its zero trace and \eqref{holderatbdry} on small balls where $\Bb=0$. By \eqref{eq7.Bourgain1a} and the maximum principle in $\Omega\setminus\overline{B(Y,\delta(Y)/4)}$, we may compare $G(\cdot,Y)$ with $C_\gamma\delta(Y)^{1-n}u_\psi$ as in \cite[Proof of Lemma 1.3.3]{K}. It suffices to prove
\begin{equation}\label{eq7.ptwisegreen}
G(X, Y) \,\lesssim_\gamma\, |X - Y|^{1-n}\,, \qquad \text{for } |X - Y| = \delta(Y)/4\,,
\end{equation}
where the implicit constant may depend on $\gamma$ and the allowable parameters.

To prove \eqref{eq7.ptwisegreen}, we follow the argument of \cite[Ch. III, Proof of Lemma 4.3]{HL}. Fix $Y \in \Omega$, set $R := \delta(Y)$, let $X \in \Omega$ satisfy $|X - Y| = R/4$, and choose $q \in \pom$ with $|Y - q| = R$. As shown at the beginning of Section \ref{Sgeneral}, there exists a uniform constant $\theta \in (0, 1/4)$ such that for every $0 < t < \diam(\pom)$, the surface ball $\Delta(q, t)$ intersects the complement of $B(q, \theta t)$. Since $R=\delta(Y)$ and $\Omega$ is bounded, we have $2R\leq\diam(\pom)$.
Let $N$ be the smallest integer greater than $2/\gamma$, and set
$r_j=(\theta/4)^jR/8$ for $1\leq j\leq N$. For each $j$, we can choose
$q_j\in\Delta(q,r_j)$ with $|q_j-q|\geq\theta r_j$ and it can be easily seen that they
lie in $\Delta(q,R/8)$. If $i<j$, then $r_j\leq\theta r_i/4$, so
\[
|q_i-q_j|\geq |q_i-q|-|q_j-q|\geq \theta r_i-r_j
\geq 3\theta r_i/4.
\]
Thus the points are separated by at least $cR$, where $c>0$ depends
only on $\theta$ and $\gamma$. We take $s=cR/8$ so that the balls
$B(q_i,2s)$ are pairwise disjoint. For each $i$, we choose
$\xi_i\in C_0^\infty(B(q_i,2s))$ with $0\leq\xi_i\leq1$ and
$\xi_i=1$ on $B(q_i,s)$.

Let $v_i(Z) := \int_{\pom} \xi_i \, d\hm^Z$. Since $\sum_{i=1}^N v_i \leq 1$, there is an index $i$ such that $v := v_i$ has average at most $1/N < \gamma/2$ on $D_0 := B(Y, R/16)$. Let $D_i$ be a small interior ball centered at a corkscrew point for $B(q_i, s/40)$. Then every $Z \in D_i$ satisfies $\Delta_Z \subset B(q_i, s)$, and hence $v(Z) \geq \gamma$ by \eqref{eq7.Bourgain1}. Since $D_0$ and $D_i$ both have radii comparable to $R$, we may connect them by a bounded chain of overlapping interior balls of comparable radii whose concentric doubles are disjoint from $X$ (just as in the proof of Lemma \ref{CFMS-estimates}). Let $U$ be the union of the balls in this chain. Then Poincar\'e's inequality gives
\begin{equation}\label{eq7.lowerbound1}
\frac{\gamma}{2} \,\leq\, |v_{D_i} - v_{D_0}|
\,\lesssim\, R \left(R^{-1-n} \iint_U |\nabla v|^2 \, dZ\right)^{1/2}\,,
\end{equation}
and Harnack's inequality for the adjoint solution $G(X, \cdot)$ along the same chain gives $G(X, Z) \gtrsim G(X, Y)$ for all $Z \in U$.

For this calculation take any $f\in\Lip(\pom)$ with $|f|\leq1$, and let $v$ and $u$ solve $Lv=Lu=0$ with boundary data $f$ and $f^2$, respectively. Put $h:=u-v^2\in W^{1,2}_0(\Omega)$ and $T_m:=\min\{g_\tau,m\}$. Using $T_m$ and $2v T_m$ (both with vanishing boundary trace) as test functions in $Lu = 0$ and $Lv = 0$, the product rule gives $\mathcal{E}(h, T_m) = 2\iint_\Omega T_m A \nabla v \cdot \nabla v \, dZ$. Letting $m \uparrow \infty$ gives $\mathcal{E}(h, g_\tau) = \fint_{B(X, \tau)} h$ on the left-hand side. Since $h$ is continuous at $X$, letting $\tau \to 0$ and applying Fatou's lemma gives
\begin{equation}\label{app:quadratic-energy}
 2\iint_\Omega G(X, Z)\, A(Z)\nabla v \cdot \nabla v \, dZ
 \,\leq\, u(X) - v(X)^2 \,\leq\, 1\,.
\end{equation}
Taking $f=\xi_i|_{\pom}$, squaring \eqref{eq7.lowerbound1} and combining it with \eqref{app:quadratic-energy} and $G(X, Z) \gtrsim G(X, Y)$ on $U$ implies $\gamma^2 G(X, Y) \lesssim R^{1-n}$, which proves \eqref{eq7.ptwisegreen} and hence \eqref{7.eqn:right-CFMS}.

\noindent\textbf{Proof of \eqref{7.eqn:left-CFMS}.}
Fix $a_0 > 0$ small and following \cite[Ch. III, Section 4]{HL} (compare \cite[Lemma 7.2]{H25}) define
\begin{equation}\label{eq7.UBa}
U_B^a \,:=\, B \cap \{Z \in \Omega : \delta(Z) > ar\}\,,
\qquad U_B \,:=\, U_B^{a_0}\,,
\end{equation}
for any ball $B = B(x, r)$ centered on $\pom$ (so that $U_B$ is nonempty whenever $0 < r < \diam(\pom)$). We shall prove that for every surface ball $\Delta = B(x, r) \cap \pom$,
\begin{equation}\label{eq7.ball-left-CFMS}
\hm^X(\Delta) \,\leq\, C\, r^{n-1} G(X, Y)\,,
\qquad X \in \Omega \setminus 4B\,, \quad Y \in U_B\,.
\end{equation}
To this end, for $s > 0$ define
\begin{equation}\label{eq7.Xis}
\Xi(s) \,:=\,
\sup_{\substack{x \in \pom,\ 0 < r < \diam(\pom),\ r \leq s\\
                X \in \Omega \setminus 4B(x, r),\
                Y \in U_{B(x, r)}}}
\frac{\hm^X(\Delta_{B(x, r)})}{r^{n-1} G(X, Y)}\,,
\end{equation}
with the convention that empty families are omitted from the supremum.

Set $\rho_{\Bb} := d_{\Bb}/4$, and let $K$ be the constant in Lemma \ref{proppde}. Whenever $r \leq \rho_{\Bb}$, we cover $\Delta_{B(x, r)}$ by a uniformly bounded number of surface balls $\Delta_{D_i} = D_i \cap \pom$ centered on $\Delta_{B(x, r)}$ of radius $cr$, with $c := 1/(8K)$, so that $4K D_i \subset 2B(x, r)$ for each $i$. Since $2r < d_{\Bb}$, the truncated drift $\Bb$ vanishes almost everywhere in $2B(x, r) \cap \Omega$, and $X \notin 2B(x, r)$ because $X \in \Omega \setminus 4B(x, r)$. Thus $G(X, \cdot)$ is a solution of the adjoint elliptic operator without a drift term in that region, with vanishing trace on the boundary. Using \eqref{eq7.rieszformula}, Lemma~\ref{Cacc}, and the Carleson estimate for this adjoint operator, we get $\hm^X(\Delta_{D_i}) \lesssim (cr)^{n-1} G(X, P_i)$ at a corkscrew point $P_i$ for $D_i$. Connecting each $P_i$ to $Y$ by a Harnack chain in $\Omega \setminus \{X\}$ (as in the proof of Lemma \ref{CFMS-estimates}), we get $G(X, P_i) \lesssim G(X, Y)$. Summing over $i$, we obtain
\begin{equation}\label{eq7.Xibase}
\Xi(\rho_{\Bb}) \,\leq\, \widetilde{C}_0\,,
\end{equation}
where $\widetilde{C}_0$ is independent of $d_{\Bb}$ and the truncation index $k$.

Now fix a ball $B = B(x, R)$ with $0 < R < \diam(\pom)$, set $\Delta := B \cap \pom$, and let $X \in \Omega \setminus 4B$ and $Y \in U_B$. Choose a cutoff $\Phi \in C_c^\infty(2B)$ obeying
\[
0 \leq \Phi \leq 1\,, \qquad \Phi \equiv 1 \text{ on } B\,, \qquad |\nabla\Phi| \lesssim R^{-1}\,,
\]
and for a small parameter $\eps > 0$ split $2B \cap \Omega$ into
\[
U_{2B}^{\eps} \,:=\, 2B \cap \{Z \in \Omega : \delta(Z) > 2\eps R\}\,,
\qquad
L_{2B}^{\eps} \,:=\, (2B \cap \Omega) \setminus U_{2B}^{\eps}\,.
\]
Since $\Phi(X) = 0$, the representation formula \eqref{eq7.rieszformula} yields
\[
\begin{aligned}
\hm^X(\Delta)
&\,\leq\, \int_{\pom} \Phi \, d\hm^X
\,\lesssim\, \frac{1}{R} \iint_{\Omega \cap 2B}
\big(|\nabla_Z G(X, Z)| + |\Bb(Z)|\, G(X, Z)\big) \, dZ
\\
&\,=\,
\frac{1}{R} \iint_{U_{2B}^{\eps}} \cdots \, dZ
+ \frac{1}{R} \iint_{L_{2B}^{\eps}} \cdots \, dZ
\,=:\, \mathsf A + \mathsf B\,.
\end{aligned}
\]
We further split $\mathsf A = \mathsf A_1 + \mathsf A_2$ and $\mathsf B = \mathsf B_1 + \mathsf B_2$, where $\mathsf A_1$ and $\mathsf B_1$ are the integrals of $|\nabla_Z G(X, Z)|$ over $U_{2B}^{\eps}$ and $L_{2B}^{\eps}$ with the factor $1/R$, and $\mathsf A_2$ and $\mathsf B_2$ are the corresponding integrals of $|\Bb(Z)|\, G(X, Z)$ with the same factor $1/R$.

We treat $\mathsf A_1$ first. Let $\mathcal{W}_{2B}^{\eps}$ be a covering of $U_{2B}^{\eps}$ by Whitney cubes constructed so that
\[
\bigcup_{I \in \mathcal{W}_{2B}^{\eps}} 2I
\,\subset\, \Omega \cap 3B \cap \{\delta(Z) > \eps R/2\}\,,
\]
with bounded overlap of the doubled cubes and $\diam(I) \approx \delta(Z)$ for all $Z \in 2I$. By Cauchy--Schwarz, interior Caccioppoli's inequality, and Harnack's inequality, we find that
\[
\mathsf A_1
\,\lesssim\,
R^{-1+(n+1)/2}
\left(\sum_{I \in \mathcal{W}_{2B}^{\eps}} \iint_{2I} \left(\frac{G(X, Z)}{\delta(Z)}\right)^2 dZ\right)^{1/2}
\,\lesssim_{\eps}\, R^{n-1} G(X, Y)\,.
\]
A similar argument using \eqref{driftsize} gives $\mathsf A_2 \lesssim_{\eps} R^{n-1} G(X, Y)$, so that
\begin{equation}\label{eq7.Aestimate}
\frac{R^{1-n}}{G(X, Y)}\, \mathsf A \,\leq\, C_{\eps}\,.
\end{equation}

To control $\mathsf B$, let $\mathcal{W}$ be a Whitney decomposition of $\Omega$ into cubes with disjoint interiors whose sufficiently small fixed dilates satisfy $2I \subset \Omega$. Every cube $I \in \mathcal{W}$ meeting $L_{2B}^{\eps}$ satisfies
\[
\ell(I) \,\lesssim\, \eps R\,,
\qquad
\delta(Z) \,\approx\, \ell(I) \qquad \text{for } Z \in 2I\,.
\]
Associating to each such cube a nearby boundary point $q_I \in \pom$, we define the surface ball $\Delta_I := B(q_I, C\ell(I)) \cap \pom$ with a fixed large constant $C$ so that, provided $\eps$ is sufficiently small,
\begin{equation}\label{eq7.DeltaZDeltaI}
\Delta_Z \subset \Delta_I \quad \text{for } Z \in 2I\,,
\qquad
\Delta_I \subset 3\Delta\,.
\end{equation}
Because $X \notin 4B$, combining \eqref{7.eqn:right-CFMS} with the first inclusion in \eqref{eq7.DeltaZDeltaI} for every $Z \in 2I$ yields
\begin{equation}\label{eq7.rightCFMSonI}
\sup_{Z \in 2I} G(X, Z) \,\lesssim\, \ell(I)^{1-n} \hm^X(\Delta_I)\,.
\end{equation}
By Cauchy--Schwarz, interior Caccioppoli's inequality for $L^*$,  \eqref{driftsize} on $2I$, and \eqref{eq7.rightCFMSonI}, we obtain
\begin{equation}\label{eq7.Bcube}
\iint_I \bigl(|\nabla_Z G(X, Z)| + |\Bb(Z)|\, G(X, Z)\bigr) \, dZ
\,\lesssim\, \ell(I)^n \sup_{2I} G(X, \cdot)
\,\lesssim\, \ell(I)\, \hm^X(\Delta_I)\,.
\end{equation}
Focusing on the Whitney cubes which meet $L_{2B}^{\eps}$ by dyadic scale, we set
\[
\mathcal{W}_{\eps, 2B}^{j}
\,:=\,
\left\{ I \in \mathcal{W} : I \cap L_{2B}^{\eps} \neq \emptyset\,, \,\, 2^{-j-1} R < \ell(I) \leq 2^{-j} R \right\}\,.
\]
Note that only indices with $2^{-j} \lesssim \eps$ can be nonempty. Since any $I \in \mathcal{W}_{\eps, 2B}^j$ with $z \in \Delta_I$ lies within distance $C 2^{-j} R$ of $z$, the cubes of this generation have disjoint interiors and comparable side lengths, and $\Delta_I \subset 3\Delta$ by \eqref{eq7.DeltaZDeltaI}, we have the bounded-overlap inequality
\begin{equation}\label{eq7.fixedgeneration}
\sum_{I \in \mathcal{W}_{\eps, 2B}^{j}} \mathbf{1}_{\Delta_I} \,\leq\, C\, \mathbf{1}_{3\Delta}\,.
\end{equation}
Summing \eqref{eq7.Bcube} over $I \in \mathcal{W}_{\eps, 2B}^j$ and $j$, integrating \eqref{eq7.fixedgeneration} against $\hm^X$, and summing the resulting geometric series in $j$ therefore gives
\begin{equation}\label{eq7.Bestimate}
\begin{split}
\mathsf B
&\,\lesssim\, \sum_{j:\, 2^{-j} \lesssim \eps} 2^{-j} \sum_{I \in \mathcal{W}_{\eps, 2B}^{j}} \hm^X(\Delta_I)
\,\lesssim\, \sum_{j:\, 2^{-j} \lesssim \eps} 2^{-j} \hm^X(3\Delta)
\,\lesssim\, \eps\, \hm^X(3\Delta)\,.
\end{split}
\end{equation}
Combining \eqref{eq7.Aestimate} and \eqref{eq7.Bestimate}, we arrive at
\begin{equation}\label{eq7.scale-estimate}
\hm^X(\Delta) \,\leq\, C_\eps R^{n-1} G(X, Y) + C_1 \eps\, \hm^X(3\Delta)\,,
\end{equation}
where the fixed constants here and below depend only on $M_0$ and the other allowable parameters.

We now cover $3\Delta$ by a dimensionally bounded number of surface balls $\Delta_{B_i} = B_i \cap \pom$ of radius $R/8$ centered at points $x_i \in 3\Delta$, and choose $Y_i \in U_{B_i}$ for each $i$. Since $X \notin 4B$ implies $X \notin 4B_i$, the definition \eqref{eq7.Xis} of $\Xi$ and Harnack chains in $\Omega \setminus \{X\}$ give
\[
\hm^X(3\Delta) \,\leq\, \sum_i \hm^X(\Delta_{B_i}) \,\leq\, \Xi(R/8)\, (R/8)^{n-1} \sum_i G(X, Y_i) \,\leq\, C_2\, \Xi(R/8)\, R^{n-1} G(X, Y)\,.
\]
Substituting this upper bound for $\hm^X(3\Delta)$ into \eqref{eq7.scale-estimate}, we get
\begin{equation}\label{eq7.Xirecursion}
\frac{\hm^X(\Delta)}{R^{n-1} G(X, Y)} \,\leq\, C_\eps + C_3 \eps\, \Xi(R/8)\,.
\end{equation}
Fixing $\eps > 0$ small enough that $\theta := C_3 \eps < 1$ and setting $S_j := 8^j \rho_{\Bb}$ for $j \geq 0$, we note that every radius $R \in (S_{j-1}, S_j]$ satisfies $R/8 \leq S_{j-1}$. Then by induction from \eqref{eq7.Xibase} using \eqref{eq7.Xirecursion}, it follows that
\[
\Xi(S_j) \,\leq\, \max\left\{\widetilde{C}_0\,,\, \frac{C_\eps}{1 - \theta}\right\}\,, \qquad j \geq 0\,,
\]
uniformly in $j$ and $d_{\Bb}$. Taking $j$ large enough that $S_j \geq \diam(\pom)$ establishes \eqref{eq7.ball-left-CFMS}.

Finally, given $Y \in \Omega$, let $R := \delta(Y)$, pick $q \in \pom$ with $|Y - q| = R$, and set $B^* := B(q, 12R)$, so that $\Delta_Y \subset \Delta_{B^*}$ and $Y \in U_{B^*}$. Whenever $|X - Y| \geq 100R$, we have $X \notin 4B^*$ and $12R < \diam(\pom)$ (as $100R \leq |X - Y| \leq \diam(\Omega) = \diam(\pom)$), so \eqref{eq7.ball-left-CFMS} gives
\[
\hm^X(\Delta_Y) \,\leq\, \hm^X(\Delta_{B^*}) \,\lesssim\, R^{n-1} G(X, Y)\,,
\]
which completes the proof of \eqref{7.eqn:left-CFMS}.
\end{proof}

\begin{corollary}\label{cor:doubling}
Suppose that the hypotheses of Lemma \ref{lemma7.CFMS} hold for a fixed truncation. Then $\hm$ satisfies the doubling property
\begin{equation}  \label{eq7.hmdouble}
\hm^X(2\Delta) \,\lesssim\, \hm^X(\Delta)\,,\qquad \forall\, X\in\Omega\setminus 4B\,,
\end{equation}
for every surface ball $\Delta = B \cap \pom$, where $B$ is centered on $\pom$ with radius $r_B < \diam(\pom)$, and the implicit constant depends only on the allowable parameters in Lemma \ref{lemma7.CFMS}. In particular, whenever \eqref{eq7.Bourgain1} holds uniformly for the operators $L_k$, the bound \eqref{eq7.hmdouble} holds uniformly in $k$ and passes to their polewise weak limits.
\end{corollary}

\begin{proof}
Fix $B = B(x, r)$ with $x \in \pom$ and $0 < r < \diam(\pom)$, and let $X \in \Omega \setminus 4B$. We cover $2\Delta$ by a uniformly bounded number of surface balls $\Delta_i$ of radius $r/16$ centered in $2\Delta$, with corkscrew points $Y_i$. Applying \eqref{eq7.ball-left-CFMS} on each $\Delta_i$ gives $\hm^X(2\Delta) \lesssim r^{n-1} \sum_i G(X, Y_i)$. Pick a corkscrew point $P$ for $B(x, r/40)$ so that $\Delta_P \subset \Delta$. We connect each $Y_i$ to $P$ by a Harnack chain in $\Omega \setminus \{X\}$ and use \eqref{7.eqn:right-CFMS} at $P$ to get $r^{n-1} G(X, Y_i) \lesssim \hm^X(\Delta_P) \leq \hm^X(\Delta)$. This gives \eqref{eq7.hmdouble}.

In the context of Theorem \ref{Tmain}, taking $E = \Delta_X$ in \eqref{eq3.1b} gives \eqref{eq7.Bourgain1} uniformly in $k$, so \eqref{eq7.hmdouble} holds uniformly for the truncated elliptic measures $\hm_k^X$. To pass \eqref{eq7.hmdouble} to a weak limit $\hm^X$, we pick radii $r_j \uparrow r$ such that the boundary spheres of radii $r_j$ and $2r_j$ have $\hm^X$-measure zero, pass to the weak limit in $k$ at each fixed $r_j$, and then let $j \to \infty$ using continuity of $\hm^X$ from below.
\end{proof}

\section{Examples on sharpness}
\label{app:sharpness}

We give two examples showing how the size of the drift affects
solvability at a fixed exponent in Theorems \ref{Tmain} and
\ref{TRHp_main}.

\subsection{Radial drift in Theorems \ref{Tmain} and \ref{TRHp_main}}
\label{app:radial-example}

Let $\Omega\subset\mathbb R^{n+1}$, $n\geq2$, be a bounded
$1$-sided NTA domain satisfying uniform $2$-fatness condition.
Assume that $\Omega$ agrees with a half-space in a neighborhood of
some point of $\pom$. After a translation, rotation, and dilation,
we may assume that
\[
\Omega\cap B(0,4)=\mathbb R^{n+1}_+\cap B(0,4).
\]
For example, let $S\subset\mathbb R^2$ be the interior of the Koch
snowflake and put $Q=(0,1)^{n-1}$. Take $\Omega=S\times Q$.
We choose the origin on $S\times F$, where $F$ is the relative
interior of a face of $\overline Q$. Near this point, $\Omega$
agrees with a half-space.  Since $S$ and $Q$ are bounded 1-sided NTA domains, their product 
is also a $1$-sided NTA domain.

Fix $(x,y)\in\pom$ and $0<r<\diam(\Omega)$. If
$(x,y)\in\partial S\times Q$, choose an exterior corkscrew disk
$B_{\mathbb R^2}(x_r,cr)$ for $S$ in $B_{\mathbb R^2}(x,r)$.
Then $B((x_r,y),cr)$ is an exterior corkscrew ball for $\Omega$
in $B((x,y),r)$.

If $y\in\partial Q$, choose a face of $\overline Q$ containing $y$
and let $\nu$ be its outward unit normal. Then
\[
B\big((x,y+(r/2)\nu),r/4\big)
\subset B((x,y),r)\setminus\overline\Omega.
\]
Thus $\Omega$ satisfies \eqref{eqn:uniform-2-fatness-condition}
by Remark \ref{rem:thickness_characterization}.

The boundary $\partial S$ is $d$-Ahlfors regular with
$d=\log 4/\log 3$. Hence $\partial S\times Q$ has Hausdorff
dimension $d+n-1>n$. Since $\partial S\times Q\subset\pom$,
$\pom$ is not $n$-Ahlfors regular.

Write $R_\Omega=\diam(\Omega)$ and choose $X_0\in\Omega$ with
$\delta(X_0)\approx R_\Omega$. Set $\mu=\hm_{-\Delta}^{X_0}$.
By Section \ref{sec:divfree} applied to $L_0=-\Delta$, $\mu$ is a
doubling probability measure on $\pom$.

Also, $(D)_s(\pom,d\mu)$ is solvable
for $L_0$ for every $1<s<\infty$. The implicit constants may depend
on $n$, $\Omega$, and $X_0$. We indicate any dependence on $p$.

\begin{example}\label{ex:radial-sharpness}
For $b>0$, let
\[
\Bb_b(X):=b\frac{X}{|X|^2},
\qquad
L_b:=-\Delta+\Bb_b\cdot\nabla.
\]
Then $|\Bb_b(X)|\leq b\,\delta(X)^{-1}$ on $\Omega$, and
$\Bb_b$ satisfies \eqref{driftmax} with
\[
M_1=\|\Bb_{b,*}\|_{T^{2,\infty}(\Omega,\mu)}^2\approx b^2.
\]
By Theorem \ref{Tmain}, the elliptic measure $\hm_b$ for $L_b$
belongs to $A_\infty(\pom,d\mu)$. By \textup{(b)(ii)} of Theorem
\ref{T:divfree}, the continuous Dirichlet problem is solvable for $L_b$.

Set
\begin{equation}\label{eq:radial-exponents}
\begin{aligned}
\alpha(b)&:=\frac{b-(n-1)+\sqrt{(n-1-b)^2+4n}}{2},\\
\beta(b)&:=\frac{n}{\alpha(b)}
=\frac{n-1-b+\sqrt{(n-1-b)^2+4n}}{2}.
\end{aligned}
\end{equation}
Then $(D)_p(\pom,d\mu)$ fails for $L_b$ whenever $1<p\leq\alpha(b)$.
This gives the following conclusions.

\begin{enumerate}
\item[(a)]
Since $\alpha(b)\sim b\approx\sqrt{M_1}$ as $b\to\infty$,
the solvability exponent in Theorem \ref{Tmain} cannot be chosen
independently of $M_1$.

\item[(b)]
Fix $1<p<\infty$ and put $b_p:=(p-1)(1+n/p)$. Then
$\alpha(b_p)=p$, so $(D)_p(\pom,d\mu)$ fails for $L_{b_p}$.
For $p$ close to $1$, $\Bb_{b_p}$ satisfies \eqref{smallptwise} and
\[
\|\Bb_{b_p}\|_{T^{2,\infty}(\Omega,\mu)}^2
\lesssim (p-1)^2.
\]
Thus any $\epsilon_p$ in Theorem \ref{TRHp_main} on $\Omega$ with
$L_0=-\Delta$ and $\ttm=\mu$ satisfies $\epsilon_p\lesssim(p-1)^2$ as
$p\downarrow1$.

\item[(c)]
Fix $1<p<\infty$ and put $q=p/(p-1)$. For $0<\eta<n(p-1)$, let
\begin{equation}\label{eq:radial-eta-parameters}
\begin{aligned}
\gamma_\eta&:=n(p-1)-\eta,
&d\ttm_\eta(z)&:=|z|^{\gamma_\eta}\,d\mu(z),\\
\beta_\eta&:=n-\frac{\eta}{p},
&b_\eta&:=n-1-\beta_\eta+\frac{n}{\beta_\eta}.
\end{aligned}
\end{equation}
For $0<\eta\leq n(p-1)/2$, the doubling constants of $\ttm_\eta$
are uniformly bounded in $\eta$.

For these values of $\eta$, $(D)_p(\pom,d\ttm_\eta)$ is solvable
for $L_0=-\Delta$. The best constant in \eqref{Dp_constant} is at
least $c_p\eta^{-1/q}$, where $c_p>0$ is independent of $\eta$.

For the perturbed operator $L_{b_\eta}$, we have $b_\eta\approx_p\eta$
and $|\Bb_{b_\eta}(X)|\leq b_\eta/\delta(X)$ for every $X\in\Omega$.
Moreover,
\[
\|\Bb_{b_\eta}\|_{T^{2,\infty}(\Omega,\ttm_\eta)}^2
\leq \|\Bb_{b_\eta,*}\|_{T^{2,\infty}(\Omega,\ttm_\eta)}^2
\lesssim_p \eta^2.
\]
However, $(D)_p(\pom,d\ttm_\eta)$ is not solvable for $L_{b_\eta}$.
To see this, for all sufficiently small $\eta$,
\eqref{smallptwise} holds. Hence any choice of $\epsilon_p(\eta)$
in Theorem \ref{TRHp_main} must satisfy
\[
\epsilon_p(\eta)
< \|\Bb_{b_\eta}\|_{T^{2,\infty}(\Omega,\ttm_\eta)}^2
\lesssim_p \eta^2.
\]
For fixed $p$, the doubling constants stay bounded as $\eta\to0$,
but the constant $\epsilon_p(\eta)$ in \eqref{driftCarlesonSmall}
must tend to zero.
\end{enumerate}
\end{example}

\begin{proof}
Let $G_0$ be the Green function of $-\Delta$ in $\Omega$.
Near $0$, the function $G_0(X_0,\cdot)$ is positive and harmonic
and vanishes on the flat boundary. By odd reflection and the Hopf
lemma, we get $G_0(X_0,t e_{n+1})\approx t$ for all sufficiently
small $t>0$. For such $t$, the point $Y=t e_{n+1}$ satisfies
$\delta(Y)=t$ and $\Delta_Y=\Delta(0,\sqrt{99}\,t)$.
Choose $t$ small enough that $|X_0-Y|>200t$. By
\eqref{eqn:right-CFMS} and \eqref{eqn:left-CFMS}, we get
\[
\mu(\Delta(0,\sqrt{99}\,t))
\approx t^{n-1}G_0(X_0,Y)\approx t^n.
\]
Thus there is $s_0>0$ such that $\mu(\Delta(0,s))\approx s^n$
for $0<s\leq s_0$. For $s_0\leq s\leq12R_\Omega$, we have
$\mu(\Delta(0,s_0))\leq\mu(\Delta(0,s))\leq1$. It follows that
\begin{equation}\label{eq:radial-mass-origin}
\mu(\Delta(0,s))\approx s^n,\qquad 0<s\leq12R_\Omega.
\end{equation}

Fix $p>1$. For $0\leq\gamma\leq n(p-1)$,  we let
$d\nu_\gamma(w)=|w|^\gamma\,d\mu(w)$, so $\nu_0=\mu$.
Using \eqref{eq:radial-mass-origin}, we prove that for every
$\Delta=\Delta(z,r)$ with $0<r\leq6R_\Omega$,
\begin{equation}\label{eq:radial-weight-ball}
\nu_\gamma(\Delta)\approx_p (|z|+r)^\gamma\mu(\Delta).
\end{equation}
The upper bound in \eqref{eq:radial-weight-ball} follows from $|w|\leq|z|+r$ for $w\in\Delta$.
If $|z|>2r$, then $|w|\geq(|z|+r)/3$ on $\Delta$, which gives
the lower bound in \eqref{eq:radial-weight-ball} since $\gamma\leq n(p-1)$.

Suppose now that $|z|\leq2r$. By doubling of $\mu$ and
\eqref{eq:radial-mass-origin}, we have
$\mu(\Delta)\approx\mu(\Delta(0,r))\approx r^n$.
We can therefore fix $a\in(0,1)$, independently of $z$ and $r$,
so that $\mu(\Delta(0,ar))\leq\mu(\Delta)/2$.
On $\Delta\setminus\Delta(0,ar)$ we have $|w|\geq ar$.
Since $|z|+r\leq3r$, we get
\[
\nu_\gamma(\Delta)
\geq (ar)^\gamma\mu(\Delta\setminus\Delta(0,ar))
\geq \frac12(a/3)^{n(p-1)}(|z|+r)^\gamma\mu(\Delta).
\]
This proves \eqref{eq:radial-weight-ball} with constants independent
of $\gamma$. By \eqref{eq:radial-weight-ball} and doubling of $\mu$,
the doubling constants of $\nu_\gamma$ are bounded independently
of $\gamma$. Taking $z=0$ and using \eqref{eq:radial-mass-origin},
we get
\begin{equation}\label{eq:radial-weight-origin}
\nu_\gamma(\Delta(0,r))\approx_p r^{n+\gamma},
\qquad 0<r\leq6R_\Omega.
\end{equation}
When $\gamma=0$, the constants in \eqref{eq:radial-weight-ball} and
\eqref{eq:radial-weight-origin} do not depend on $p$.

Next we prove \eqref{driftmax} for $\nu=\nu_\gamma$. Since
$0\in\pom$, we have $\delta(X)\leq|X|$ and $|\Bb_b(X)|\leq b/\delta(X)$.
If $|Y-X|<\delta(X)/4$, then $|Y|\geq3|X|/4$. Hence
$\Bb_{b,*}(X)\leq4b/(3|X|)$ by \eqref{bstardef}.
Fix $B=B(z,r)$ with $z\in\pom$. For $X\in\Omega\cap B$ and
$w\in\Delta_X$, we have $|X-w|<10\delta(X)\leq10r$ and $|w-z|<11r$.
By Fubini's theorem,
\begin{equation}\label{eq:radial-fubini}
\begin{aligned}
\iint_{\Omega\cap B}\delta(X)^{1-n}\nu(\Delta_X)\,dX
&\leq 10^{n-1}\int_{\Delta(z,11r)}
        \iint_{B(w,10r)} |X-w|^{1-n}\,dX\,d\nu(w) \\
&\lesssim r^2\nu(\Delta(z,11r))\lesssim_p r^2\nu(\Delta(z,r)).
\end{aligned}
\end{equation}
It suffices to consider $r\leq2R_\Omega$ since
$\overline\Omega\subset B(z,2R_\Omega)$.
If $|z|>2r$, then $|X|>r$ on $B$, and \eqref{eq:radial-fubini} gives
\[
\iint_{\Omega\cap B}\Bb_{b,*}(X)^2\delta(X)^{1-n}\nu(\Delta_X)\,dX
\lesssim_p b^2\nu(\Delta(z,r)).
\]
If $|z|\leq2r$, set $s_j=3r\,2^{-j}$ for $j\geq0$. On
$s_j/2<|X|\leq s_j$, we have $\Bb_{b,*}(X)\lesssim b/s_j$.
We apply \eqref{eq:radial-fubini} on $B(0,s_j)$ and sum over the annuli
$s_j/2<|X|\leq s_j$. Since $s_j=3r\,2^{-j}$, we get
\[
\begin{aligned}
\iint_{\Omega\cap B} \Bb_{b,*}(X)^2 \delta(X)^{1-n}
    \nu(\Delta_X)\,dX
&\lesssim_p b^2\sum_{j\geq0}\nu(\Delta(0,s_j)) \\
&\lesssim_p b^2\nu(\Delta(0,3r))
    \sum_{j\geq0}2^{-j(n+\gamma)},
\end{aligned}
\]
where the second inequality follows from \eqref{eq:radial-weight-origin}.
Since $\gamma\geq0$, the sum is at most $\sum_{j\geq0}2^{-jn}$.
Also, $|z|\leq2r$ gives $\Delta(0,3r)\subset\Delta(z,5r)$.
By doubling,  we have $\nu(\Delta(0,3r))\lesssim_p\nu(\Delta(z,r))$.

Thus in both cases we have
\[
\iint_{\Omega\cap B} \Bb_{b,*}(X)^2 \delta(X)^{1-n}
    \nu(\Delta_X)\,dX
\lesssim_p b^2\nu(\Delta(z,r)).
\]
We divide by $\nu(\Delta(z,r))$ and take the supremum over $B$ to get
\begin{equation}\label{eq:radial-carleson-upper}
\|\Bb_{b,*}\|_{T^{2,\infty}(\Omega,\nu_\gamma)}^2
\lesssim_p b^2,
\qquad 0\leq\gamma\leq n(p-1).
\end{equation}
Note that the constant in \eqref{eq:radial-carleson-upper} is independent of $p$ when $\gamma=0$

To prove $M_1\gtrsim b^2$, take $P=e_{n+1}/2$.  We have $\delta(X)\approx |X|\approx 1$ for $X$ near $P$. Since
$|\Bb_b(X)|=b/|X|$, we get $\delta(X)|\Bb_b(X)|\gtrsim b$ at such points.
By Appendix \ref{app:bstar}, we have 
\[
b\lesssim \|\delta\Bb_b\|_{L^\infty(\Omega)}
\lesssim \sqrt{M_1}.
\]
Thus $b^2\lesssim M_1$. For $\gamma=0$, \eqref{eq:radial-carleson-upper}
gives $M_1\lesssim b^2$, so $M_1\approx b^2$.

To prove \eqref{eq:radial-hm-lower} at $P=e_{n+1}/2$, we first look
for solutions of the form $u_s(X)=t|X|^{s-1}$, where $X=(x,t)$.
By simple calculations, we have
\[
\Delta u_s=(s-1)(s+n)t|X|^{s-3},
\qquad X\cdot\nabla u_s=su_s.
\]
Using this and $\Bb_b(X)=bX/|X|^2$, we get
\begin{equation}\label{eq:radial-powers}
L_bu_s=-\big(s^2+(n-1-b)s-n\big)t|X|^{s-3}.
\end{equation}
By \eqref{eq:radial-exponents}, the roots are $\alpha(b)$ and
$-\beta(b)$. Thus $u_{\alpha(b)}$ and $u_{-\beta(b)}$ both solve
$L_bu=0$ in $\mathbb R^{n+1}_+$.

Fix $0<\rho<1/2$. Choose $f\in C(\pom)$ with $0\leq f\leq1$,
$f=1$ on $\Delta(0,3\rho/4)$, and $\supp f\subset\Delta(0,\rho)$.
Let $u_f$ solve $L_bu_f=0$ in $\Omega$ with boundary data $f$.
We show that there is a constant $c_1>0$, independent of $\rho$
and $f$, such that
\begin{equation}\label{eq:ufbdduni}
u_f(X)\geq c_1
\qquad\text{for every } X=(x,t) \text{ with } |X|=\rho/2
\text{ and } t>0.
\end{equation}
To prove \eqref{eq:ufbdduni}, we first construct a positive solution $w$ on
\[
H=\{X=(x,t)\in\mathbb R^{n+1}_+ : 1/4<|X|<3/4\}.
\]
We choose $\phi\in C(\partial H)$ with $0\leq\phi\leq1$,
$\phi=1$ on $\{(x,0):|x|=1/2\}$, and $\phi=0$ on both hemispheres.
In $H$ we have
\[
L_bw=-|X|^b\dv\big(|X|^{-b}\nabla w\big).
\]
Note that $|X|^{-b}$ is bounded above and below by positive
constants in $H$. Since $H$ is Lipschitz, we can solve $L_bw=0$
in $H$ with $w\in C(\overline H)$ and $w=\phi$ on $\partial H$.
By the maximum principle and \eqref{eqHarnack}, we have $0<w\leq1$
in $H$. On $\{(x,0):|x|=1/2\}$, we have $w=1$.
Thus $w$ is positive on the entire closed hemisphere, and by continuity,
\[
c_1:=\min_{\{|X|=1/2,\ t\geq0\}}w(X)>0.
\]
Note that $c_1$ is independent of $\rho$ and $f$.

Set $w_\rho(X)=w(X/\rho)$. Since $\Bb_b(\rho X)=\rho^{-1}\Bb_b(X)$,
we have $L_bw_\rho=0$ in $\rho H$. On the flat part of
$\partial(\rho H)$, we have $w_\rho\leq1=u_f$ since $f=1$ on
$\Delta(0,3\rho/4)$. On both hemispheres, we have $w_\rho=0\leq u_f$.
By the maximum principle, $u_f\geq w_\rho$ in $\rho H$. In particular,
\[
u_f(X)\geq w(X/\rho)\geq c_1
\qquad\text{when } |X|=\rho/2 \text{ and } t>0.
\]
This proves \eqref{eq:ufbdduni}.

We now use \eqref{eq:ufbdduni} to bound $u_f$ from below at
$P=\tfrac12 e_{n+1}$. In the half-annulus
$A_\rho=\{X\in\mathbb R^{n+1}_+:\rho/2<|X|<1\}$, set
\[
v_\rho(X)=
c_1\frac{|X|^{-\beta(b)}-|X|^{\alpha(b)}}
         {(\rho/2)^{-\beta(b)}-(\rho/2)^{\alpha(b)}}
    \frac{t}{|X|}.
\]
By \eqref{eq:radial-powers}, $L_bv_\rho=0$ in $A_\rho$.
On the flat boundary and on $|X|=1$, we have $v_\rho=0\leq u_f$.
On $|X|=\rho/2$ with $t>0$, \eqref{eq:ufbdduni} gives
\[
v_\rho(X)=c_1\frac{t}{|X|}\leq c_1\leq u_f(X).
\]
By the maximum principle, $u_f\geq v_\rho$ in $A_\rho$.
Since $0\leq f\leq\mathbf{1}_{\Delta(0,\rho)}$, evaluating at $P$ gives
\begin{equation}\label{eq:radial-hm-lower}
\hm_b^P(\Delta(0,\rho))
\geq u_f(P)\geq v_\rho(P)
\geq c_1 2^{-\beta(b)}
     \big(2^{\beta(b)}-2^{-\alpha(b)}\big)\rho^{\beta(b)}
\end{equation}
whenever $0<\rho<1/2$. We next use \eqref{eq:radial-hm-lower} to show that
$(D)_p(\pom,d\mu)$ fails for $L_b$ when $1<p\leq\alpha(b)$.
We first give a necessary condition for $(D)_p(\pom,d\nu)$.
We use it with $\nu=\mu$ here and with $\nu=\ttm_\eta$ in \textup{(c)}.

Suppose $(D)_p(\pom,d\nu)$ holds for $L_b$ with constant $C_p$
and $\nu(\Delta_P)>0$. For every $z\in\Delta_P$, we have
$P\in\Gamma(z)$ by \eqref{DXdef} and Definition \ref{conentmaxdef}.
For $g\in C(\pom)$ and its solution $u_g$, \eqref{Dp_constant} gives
\[
\left|\int_{\pom}g\,d\hm_b^P\right|
=|u_g(P)|
\leq \nu(\Delta_P)^{-1/p}\|N_*u_g\|_{L^p(\pom,d\nu)}
\leq C_p\nu(\Delta_P)^{-1/p}\|g\|_{L^p(\pom,d\nu)}.
\]
By $L^p$ duality, $\hm_b^P\ll\nu$ and
\begin{equation}\label{eq:radial-density-bound}
\|k_b^P\|_{L^q(\pom,d\nu)}\leq C_p\nu(\Delta_P)^{-1/p},
\qquad k_b^P=\frac{d\hm_b^P}{d\nu}.
\end{equation}
If $(D)_p(\pom,d\nu)$ holds for $L_0$, the same argument gives
\eqref{eq:radial-density-bound} with $d\hm_0^P/d\nu$ in place of $k_b^P$.
If $\nu(\{0\})=0$, then $\int_{\Delta(0,\rho)}(k_b^P)^q\,d\nu\to0$
as $\rho\downarrow0$. By H\"older's inequality,
\begin{equation}\label{eq:radial-Dp-necessary}
\hm_b^P(\Delta(0,\rho))
\leq
\left(\int_{\Delta(0,\rho)}(k_b^P)^q\,d\nu\right)^{1/q}
\nu(\Delta(0,\rho))^{1/p}
=o\big(\nu(\Delta(0,\rho))^{1/p}\big).
\end{equation}
For $\nu=\mu$, \eqref{eq:radial-mass-origin} gives
$\mu(\Delta(0,\rho))\approx\rho^n$. By \eqref{eq:radial-Dp-necessary},
solvability would imply $\hm_b^P(\Delta(0,\rho))=o(\rho^{n/p})$.
By \eqref{eq:radial-hm-lower}, this requires $\beta(b)>n/p$.
Thus $p>n/\beta(b)=\alpha(b)$. Since
$\alpha(b)\sim b$ as $b\to\infty$ and $M_1\approx b^2$, this proves
\textup{(a)}.

For \textup{(b)}, take $b_p=(p-1)(1+n/p)$.  Note that
\eqref{eq:radial-powers} factors as $s^2+(n-1-b_p)s-n=(s-p)(s+n/p)$.
Its positive root is $p$, so $\alpha(b_p)=p$ by
\eqref{eq:radial-exponents}. We have just proved that solvability
of $(D)_p(\pom,d\mu)$ for $L_b$ requires $p>\alpha(b)$.
Thus $(D)_p(\pom,d\mu)$ fails for $L_{b_p}$.

Since $|\Bb_{b_p}(X)|\leq b_p\,\delta(X)^{-1}$ and $b_p\to0$
as $p\downarrow1$, \eqref{smallptwise} holds for $p$ sufficiently
close to $1$. For these $p$, \eqref{driftCarlesonSmall} cannot hold.
To see this, note that $(D)_p(\pom,d\mu)$ is solvable for $L_0=-\Delta$, so
Theorem \ref{TRHp_main} would give solvability for $L_{b_p}$ as well.
Using \eqref{eq:radial-carleson-upper} with $\gamma=0$, we get
\[
\epsilon_p
<\|\Bb_{b_p}\|_{T^{2,\infty}(\Omega,\mu)}^2
\lesssim b_p^2
\lesssim (p-1)^2.
\]
This proves \textup{(b)}. 

We now prove \textup{(c)}. Fix $p>1$ and $0<\eta\leq n(p-1)/2$.
Take $\gamma=\gamma_\eta$ in \eqref{eq:radial-eta-parameters}.
Then $\ttm_\eta=\nu_\gamma$. By
\eqref{eq:radial-weight-ball}, the doubling constants of $\ttm_\eta$
do not depend on $\eta$.

Consider $L_0=-\Delta$ first. Put $q=p/(p-1)$ and $a=\gamma/(p-1)$,
so $0<a<n$ and $n-a=\eta/(p-1)$. For $0<s\leq3R_\Omega$,
\eqref{eq:radial-mass-origin} and Fubini's theorem give
\begin{equation}\label{eq:radial-negative-moment}
\begin{aligned}
\int_{\Delta(0,s)}|w|^{-a}\,d\mu(w)
&=s^{-a}\mu(\Delta(0,s))
   +a\int_0^s v^{-a-1}\mu(\Delta(0,v))\,dv\\
&\approx \left(1+\frac{a}{n-a}\right)s^{n-a}
=\frac{n(p-1)}{\eta}s^{n-a}.
\end{aligned}
\end{equation}
Let $B=B(z,r)$, $\Delta=B\cap\pom$, and $X\in\Omega\setminus4B$.
By Section \ref{sec:divfree}, the measures $\hm_0^X$ and
$\mu=\hm_0^{X_0}$ satisfy
\begin{equation}\label{eq:radial-pole-density}
\frac{d\hm_0^X}{d\mu}\approx\frac{\hm_0^X(\Delta)}{\mu(\Delta)}
\qquad\mu\text{-almost everywhere on }\Delta.
\end{equation}
Write $k_\eta^X=d\hm_0^X/d\ttm_\eta$. Then
$k_\eta^X(w)=|w|^{-\gamma}(d\hm_0^X/d\mu)(w)$ for
$\ttm_\eta$-almost every $w\in\Delta$. If $|z|>2r$, then
$|w|^\gamma\approx_p|z|^\gamma$ on $\Delta$. By
\eqref{eq:radial-weight-ball} and \eqref{eq:radial-pole-density},
we get $k_\eta^X\lesssim_p\hm_0^X(\Delta)/\ttm_\eta(\Delta)$
$\ttm_\eta$-almost everywhere on $\Delta$.
If $|z|\leq2r$, then $\Delta\subset\Delta(0,3r)$,
$\mu(\Delta)\approx r^n$, and $\ttm_\eta(\Delta)\approx_p r^{n+\gamma}$.
Since $\gamma(1-q)=-a$, we use \eqref{eq:radial-pole-density} and
\eqref{eq:radial-negative-moment} with $s=3r$ to get
\[
\left(\fint_\Delta(k_\eta^X)^q\,d\ttm_\eta\right)^{1/q}
\lesssim_p \frac{\hm_0^X(\Delta)}{\mu(\Delta)}
       \left(\frac{r^{n-a}}{\eta\,\ttm_\eta(\Delta)}\right)^{1/q}
\lesssim_p \eta^{-1/q}\frac{\hm_0^X(\Delta)}{\ttm_\eta(\Delta)}.
\]
Thus $\hm_0\in RH_q(\pom,d\ttm_\eta)$, and by Proposition
\ref{prop:Lp_solvability}, $(D)_p(\pom,d\ttm_\eta)$ is solvable for
$L_0$.

To bound $C_p$ below for $L_0$, we apply \eqref{eqHarnack} between
$P$ and $X_0$. This gives $d\hm_0^P/d\mu\approx1$
$\mu$-almost everywhere on $\pom$. Since $\gamma(1-q)=-a$, we get
from \eqref{eq:radial-negative-moment} with $s=1/2$ that
\[
\|k_\eta^P\|_{L^q(\pom,d\ttm_\eta)}^q
\gtrsim \int_{\Delta(0,1/2)} |w|^{-a}\,d\mu(w)
\gtrsim_p \eta^{-1}.
\]
By \eqref{eq:radial-weight-origin} and
$\Delta(0,1/2)\subset\Delta_P$, we have
$\ttm_\eta(\Delta_P)\gtrsim_p 1$. Applying
\eqref{eq:radial-density-bound} to $L_0$ with $\nu=\ttm_\eta$, we get
\[
C_p\geq \ttm_\eta(\Delta_P)^{1/p}
         \|k_\eta^P\|_{L^q(\pom,d\ttm_\eta)}
\gtrsim_p \eta^{-1/q}.
\]

By \eqref{eq:radial-eta-parameters}, $\beta_\eta=n-\eta/p>n/2$ and
\[
b_\eta=(n-\beta_\eta)\left(1+\frac{1}{\beta_\eta}\right)
\approx_p\eta.
\]
By \eqref{eq:radial-exponents},
$\beta(b_\eta)=\beta_\eta=(n+\gamma_\eta)/p$.
By taking $b=b_\eta$ and $\nu_\gamma=\ttm_\eta$ in
\eqref{eq:radial-carleson-upper}, we get
\begin{equation}\label{eq:Bbbetasmall}
\|\Bb_{b_\eta,*}\|_{T^{2,\infty}(\Omega,\ttm_\eta)}^2
\lesssim_p b_\eta^2\lesssim_p\eta^2.
\end{equation}
Since $\delta(X)\leq|X|$, we have
$\delta(X)|\Bb_{b_\eta}(X)|\leq b_\eta$ for every $X\in\Omega$.
Using this and \eqref{eq:Bbbetasmall},  we see that \eqref{smallptwise} holds for all sufficiently small $\eta$.
If $(D)_p(\pom,d\ttm_\eta)$ held for $L_{b_\eta}$, then
\eqref{eq:radial-Dp-necessary} and \eqref{eq:radial-weight-origin}
would give
\[
\hm_{b_\eta}^P(\Delta(0,\rho))
=o\big(\rho^{(n+\gamma_\eta)/p}\big)=o(\rho^{\beta_\eta})
\quad\text{as }\rho\downarrow0.
\]
This contradicts \eqref{eq:radial-hm-lower}.  Therefore, $(D)_p(\pom,d\ttm_\eta)$ fails for $L_{b_\eta}$. As in
\textup{(b)}, we conclude that any $\epsilon_p(\eta)$ in \eqref{driftCarlesonSmall}
for $\ttm_\eta$ must satisfy
\[
\epsilon_p(\eta)
< \|\Bb_{b_\eta}\|_{T^{2,\infty}(\Omega,\ttm_\eta)}^2
\lesssim_p \eta^2
\]
for all sufficiently small $\eta>0$.
\end{proof}

\subsection{A divergence-free drift for which $(D)_p$ fails at a prescribed exponent}
\label{app:mp-example}

\begin{example}\label{ex:mp-iterated}
We take $n=2$ and use the domain $\Omega=S\times(0,1)$ from
Subsection \ref{app:radial-example}, where $S$ is the interior of
the planar Koch snowflake. This is a bounded $1$-sided NTA domain
satisfying \eqref{eqn:uniform-2-fatness-condition}, and $\pom$ is
not $2$-Ahlfors regular.

Choose $X_0\in\Omega$ with $\delta(X_0)\approx\diam(\pom)$ and take
a point of $S\times\{0\}$ as the origin. After dilating $\Omega$
and $X_0$ about the origin, we may assume that
\begin{equation}\label{eq:mp-flat-half-ball}
\Omega\cap B(0,40)=\mathbb R^3_+\cap B(0,40),
\qquad X_0\notin\overline{B(0,40)}.
\end{equation}
Set $\ttm=\hm_{-\Delta}^{X_0}$. By Lemmas \ref{lemmadouble}
and \ref{lemmapolechange} and Remark \ref{Dp=Ainfty}, $\ttm$ is
doubling and $(D)_s(\pom,d\ttm)$ is solvable for $-\Delta$ for
every $1<s<\infty$.

By \eqref{eq:mp-flat-half-ball}, $G_0(X_0,\cdot)$ is positive and
harmonic in $\mathbb R^3_+\cap B(0,40)$ and vanishes continuously
on $\{(x,0):|x|<40\}$. By odd reflection across
$\{t=0\}$, its inward normal derivative $\partial_tG_0(X_0,(x,0))$
is continuous for $|x|<40$. By Green's formula, this derivative is
the density of $\ttm$ with respect to area $dx$ on the disk.
The Hopf lemma gives $\partial_tG_0(X_0,(x,0))>0$ for $|x|<40$.
By continuity on the closed disk $|x|\leq20$, we get constants
$0<c_{\ttm}<C_{\ttm}<\infty$ such that
\begin{equation}\label{eq:mp-flat-measure}
c_{\ttm}\leq \frac{d\ttm}{dx}(x,0)
=\partial_tG_0(X_0,(x,0))\leq C_{\ttm},
\qquad |x|\leq20.
\end{equation}

In \cite[Theorem 9.4 and Remark 9.47]{MPDec}, the elliptic measure
in $\mathbb R^3_+$ is singular with respect to area on $\mathbb R^2$.
The Carleson integral of that drift is infinite. 

Let $\Psi$ be as in \eqref{eq:mp-stream} from
\cite[(9.5)--(9.6)]{MPDec}. We multiply $\Psi$ by a smooth cutoff
$\chi$ supported in $B(0,3/4)$ and a smooth cutoff $\zeta_h$ that
vanishes for $t\leq h^2$. We then set
\[
\mathbf b_h
=\big(-\partial_t(\chi\zeta_h\Psi),\,0,\,
       \partial_{x_1}(\chi\zeta_h\Psi)\big).
\]
Thus $\mathbf b_h$ is divergence-free and compactly supported in
$D=B(0,1)\cap\mathbb R^3_+$. Fix $1<p<\infty$ and $\varepsilon>0$. 
We use rescaled copies of $\mathbf b_h$ in $D$ to construct 
a smooth divergence-free drift $\Bb$ in $\Omega$ satisfying 
$\|\delta\Bb\|_{L^\infty(\Omega)} \leq\varepsilon$, \eqref{smallptwise}, 
and \eqref{driftmax}. For $L=-\Delta+\Bb\cdot\nabla$, 
we have $\hm_L\in A_\infty(\pom,d\ttm)$ and \eqref{eq:polechangeL} holds. 
However, $(D)_p(\pom,d\ttm)$ fails for $L$ and $\hm_L\notin RH_{p/(p-1)}(\pom,d\ttm)$. 
Therefore, finiteness in \eqref{driftmax} is not enough. We still need the smallness condition in \eqref{driftCarlesonSmall}, even when \(\dv\Bb=0\) and \eqref{smallptwise} holds.
\end{example}

\begin{proof}
Write $X=(x,t)$ with $x=(x_1,x_2)$, and put
\[
D_{1/2}=B(0,1/2)\cap\mathbb R^3_+,
\qquad P=\tfrac14e_3.
\]
Choose $\eps_0>0$ small enough that the estimates in Section
\ref{S:Estimates_Green} under \eqref{smallptwise} hold in $D$,
$D_{1/2}$, and $\Omega$. Let $\sigma$ denote area on $\{t=0\}$.

For $a>0$ and an integer $\NN\geq2$, we write the drift in
\cite[(9.5)--(9.6)]{MPDec} as
\begin{equation}\label{eq:mp-stream}
\mathbf b_{\mathrm{MP}}=(-\partial_t\Psi,0,\partial_{x_1}\Psi),
\quad \mbox{and} \quad \Psi(x_1,t)=a\sum_{j=0}^{\infty}e^{-\NN^jt}\sin(\NN^jx_1).
\end{equation}
Note that by \cite[(9.15)]{MPDec}, $t|\nabla\Psi|\leq2a$. Since
$|\Psi(x_1,1)|\lesssim a$, integration this from $t$ to $1$ gives
\begin{equation}\label{eq:mp-stream-size}
|\Psi(x_1,t)|\lesssim a\big(1+\log(1/t)\big),
\qquad 0<t<1.
\end{equation}
We next choose $0\leq\chi\leq1$ in $C_c^\infty(B(0,3/4))$
with $\chi=1$ on $B(0,1/2)$ and $|\nabla\chi|\lesssim1$.
For $0<h<1/4$,  let $\eta$ be a smooth cutoff $0\leq\zeta_h\leq1$ satisfying
\[
\zeta_h(t)=0 \ \text{for } t\leq h^2,\qquad
\zeta_h(t)=1 \ \text{for } t\geq h,\qquad
t|\zeta_h'(t)|\lesssim \frac{1}{\log(1/h)}.
\]
Let $\zeta_0=1$.  For $0\leq h$ small enough,  we set
\[
\mathbf b_h:
=\big(-\partial_t(\chi\zeta_h\Psi),\,0,\,
       \partial_{x_1}(\chi\zeta_h\Psi)\big).
\]
Then $\dv\mathbf b_h=0$. We can easily see that, for $h>0$,  $\mathbf b_h$ is smooth
and compactly supported in $D$. Moreover, For $h>0$, the derivative $\zeta_h'$ vanishes outside $h^2<t<h$.
On this interval, $\log(1/t)\leq2\log(1/h)$. By
\eqref{eq:mp-stream-size}, we get
\[
t|\zeta_h'(t)\Psi(x_1,t)|
\lesssim a\,\frac{1+\log(1/t)}{\log(1/h)}
\lesssim a.
\]
Notice that $h=0$, this term is zero since $\zeta_0=1$. Using
$|\nabla\chi|\lesssim1$ and $t|\Psi|+t|\nabla\Psi|\lesssim a$ in $D$,
we obtain
\begin{equation}\label{eq:bh-ptwise}
t|\mathbf b_h(X)|\leq C_*a,
\qquad X=(x,t)\in D,\quad 0\leq h<1/4.
\end{equation}
Here $C_*$ is independent of $a$, $\NN$, and $h$.

We next choose $a>0$ so that $C_*a\leq\min\{\varepsilon,\eps_0\}$.
For each $U\in\{D,D_{1/2},\Omega\}$ and $X=(x,t)\in U$, we have
$\dist(X,\partial U)\leq t$. With $a$ fixed, we choose $\NN$ large enough to apply \cite[Theorem 9.4]{MPDec}. The set $F$ in \cite[(9.7)--(9.8)]{MPDec} satisfies $\sigma(F)=0$ and $\omega_{\mathrm{MP}}^P(F)=1$.

Since $\chi=1$ in $D_{1/2}$ and $\zeta_0=1$, we have
$\mathbf b_0=\mathbf b_{\mathrm{MP}}$ in $D_{1/2}$. By
\eqref{eq:bh-ptwise} and Lemma \ref{hmexistssmall}, the elliptic
measure $\nu^P$  for $-\Delta+\mathbf b_0\cdot\nabla$ in $D_{1/2}$ exists.
Set $\Delta=\Delta(0,1/8)$ and for $0\leq f\in C_c(\Delta)$, extend $f$
by zero on the rest of each boundary. Since $\chi=1$ in $D_{1/2}$,
both solutions have the same drift there and agree on the flat disk.
On the hemisphere the half-ball solution is zero and the half-space
solution is nonnegative. By the maximum principle,
\[
\int_\Delta f\,d\nu^P\leq\int_\Delta f\,d\omega_{\mathrm{MP}}^P.
\]
Thus $\nu^P\leq\omega_{\mathrm{MP}}^P$ on $\Delta$ by regularity.
Also, $\nu^P(\Delta)>0$ by Lemma \ref{Bourgainhm} and \eqref{eqHarnack}.
Since $\nu^P\leq\omega_{\mathrm{MP}}^P$ on $\Delta$, we have $\nu^P(\Delta\setminus F)=0$. By inner regularity, we choose a compact set $E_0\subset\Delta\cap F$ with $\nu^P(E_0)=2c>0$. In particular, $\sigma(E_0)=0$.

By Lemma \ref{Moser}, there is a constant $c_1\in(0,1)$ with the
following property. Let $w\geq0$ solve
$-\Delta w+\widetilde{\Bb}\cdot\nabla w=0$ in $D$ with
$t|\widetilde{\Bb}|\leq\eps_0$. For $0<s<1/16$ and
$|x|,|z|<1/4$ with $|x-z|\leq s$, we have
\begin{equation}\label{eq:mp-harnack-height}
w(x,s)\geq c_1 w(z,s/40).
\end{equation}
Indeed, we can join $(x,s)$ and $(z,s/40)$ 
by a bounded number of balls whose radius is comparable to $s$.
Set $\kappa=c_1c/2$ and choose $\eta>0$ so that
\begin{equation}\label{eq:eta-kappa}
\frac{\eta}{\pi}<\min\{\kappa^p,1/4\}.
\end{equation}
We choose an open $O$ with $E_0\subset O\subset\Delta(0,1/8)$ and
$\sigma(O)<\eta$. Take $g\in\Lip_c(O)$ with $0\leq g\leq1$ and
$g=1$ on $E_0$, extended by $0$ to $\partial D$. For $0\leq h<1/4$,
let $v_h$ solve
\[
-\Delta v_h+\mathbf b_h\cdot\nabla v_h=0
\quad\text{in }D,
\qquad v_h=g\quad\text{on }\partial D.
\]
Comparing on $D_{1/2}$, we get
$v_0(P)\geq\int g\,d\nu^P\geq2c$.

We next show that $v_h(P)\to v_0(P)$ as $h\downarrow0$.
By the maximum principle, $0\leq v_h\leq1$. By \eqref{eq:bh-ptwise},
Lemma \ref{localCalpha}, and Corollary \ref{corlocCalpha}, the functions
$v_h$ are equicontinuous on $\overline D$. Given any sequence
$h_j\downarrow0$, we can extract a subsequence for which $v_{h_j}$
converges uniformly on $\overline D$ to some $u$. Hence $u=g$
on $\partial D$. On each compact subset of $D$, we have
$\mathbf b_{h_j}=\mathbf b_0$ for all sufficiently large $j$.
Passing to the limit as in the proof of Lemma \ref{hmklimit}, we get
$-\Delta u+\mathbf b_0\cdot\nabla u=0$ in $D$. By uniqueness,
$u=v_0$. Thus $v_h(P)\to v_0(P)$ as $h\downarrow0$.
Since $v_0(P)\geq2c$, we fix $h\in(0,1/4)$ with $v_h(P)\geq c$
and write $v=v_h$.

We set $K:=\{x\in\Delta(0,1/8):g(x)\geq c/4\}$. Since $g\in\Lip_c(O)$,
$K$ is a compact subset of $O$.  Since $v$ is uniformly continuous on $\overline D$ and $v(x,0)=g(x)$,
we can choose $s$ small enough
so that $|v(x,s)-g(x)|\leq c/4$ whenever $(x,s)\in D$.
For $x\notin K$, we have $g(x)<c/4$. Thus
\begin{equation}\label{eq:mp-v-bounds}
v(P)\geq c,\qquad
v(x,s)\leq c/2 \quad\text{whenever }(x,s)\in D,\ x\notin K.
\end{equation}
We choose points $z_1,\ldots,z_N\in K$ with $|z_i-z_j|\geq s$
for $i\neq j$ until no further point of $K$ can be added.
Since $K$ is compact, this process stops after finitely many steps.
Thus, for every $x\in K$, we have $|x-z_i|\leq s$ for some
$1\leq i\leq N$. Set $\lambda=s/10$. The disks $\Delta(z_i,\lambda)$
are pairwise disjoint and lie in $O$. By \eqref{eq:eta-kappa},
\begin{equation}\label{eq:mp-disk-area}
N\lambda^2\leq\frac{\sigma(O)}{\pi}
<\frac{\eta}{\pi}<\min\{\kappa^p,1/4\}.
\end{equation}
We identify each $z\in\mathbb R^2$ with $(z,0)\in\mathbb R^3$.
Start with $z_{\emptyset}=0$ and $r_{\emptyset}=1$, so the first
half-ball is $D$. For each index $\alpha=(i_1,\ldots,i_k)$ of length
$k$, set $r_\alpha=\lambda^k$. Here each $i_j$ belongs to
$\{1,\ldots,N\}$. Appending $i$ to $\alpha$ gives the index
$(\alpha,i)$ with center
\[
z_{(\alpha,i)}=z_\alpha+r_\alpha z_i,
\qquad 1\leq i\leq N.
\]
The map $T_\alpha Y=z_\alpha+r_\alpha Y$ sends $D$ to the half-ball
$D_\alpha=T_\alpha D$ of radius $r_\alpha$ centered at $z_\alpha$.

We extend $\mathbf b_h$ by zero outside $D$. In each $D_\alpha$ we
place the field $r_\alpha^{-1}\mathbf b_h(T_\alpha^{-1}X)$.
Adding these fields gives
\begin{equation}\label{eq:mp-drift-sum}
\Bb(X)=\sum_{k=0}^{\infty}
\sum_{\alpha\in\{1,\ldots,N\}^k}
r_\alpha^{-1}\mathbf b_h(T_\alpha^{-1}X),
\qquad X\in\Omega.
\end{equation}

If $Y=(y,\tau)$ lies in the support of the sum indexed by
$\alpha$, then
\begin{equation}\label{eq:mp-copy-support}
|Y-z_\alpha|<3r_\alpha/4,\qquad
h^2r_\alpha\leq\tau\leq3r_\alpha/4.
\end{equation}
Since $|z_i|<1/8$ and $\lambda=s/10$, we have
$D_{(\alpha,i)}\subset D_\alpha$.

For $k\geq1$, we claim that
\begin{equation}\label{eq:mp-center-separation}
|z_\alpha-z_\beta|\geq10\lambda^k,\qquad
\alpha,\beta\in\{1,\dots,N\}^k,\quad \alpha\neq\beta.
\end{equation}
For centers with the same parent, this follows from
$|z_i-z_j|\geq s=10\lambda$ for $i\neq j$. This also proves
\eqref{eq:mp-center-separation} for $k=1$. 
Now let $\alpha$ and $\beta$ be distinct indices of length $k-1$.
By induction, $|z_\alpha-z_\beta|\geq 10\lambda^{k-1}$.
Since $|z_i|<1/8$ for every $i$, we get
\[
|z_{(\alpha,i)}-z_{(\beta,j)}|
\geq |z_\alpha-z_\beta|-2\lambda^{k-1}/8
\geq (10-1/4)\lambda^{k-1}>10\lambda^k.
\]
This proves \eqref{eq:mp-center-separation}.

Set
\[
E_\alpha=B(z_\alpha,r_\alpha)
\cap\{4h^2r_\alpha/5\leq t\leq r_\alpha\}.
\]
Within each generation, the balls $B(z_\alpha,r_\alpha)$ are
pairwise disjoint by \eqref{eq:mp-center-separation}. If $\beta$
belongs to a later generation than $\alpha$, then
$r_\beta\leq\lambda r_\alpha<4h^2r_\alpha/5$.
Thus $E_\alpha$ and $E_\beta$ are disjoint in this case as well.

The support of the function
$X\mapsto r_\alpha^{-1}\mathbf b_h(T_\alpha^{-1}X)$ is
$T_\alpha(\supp\mathbf b_h)$. By \eqref{eq:mp-copy-support}, this set
is contained in $E_\alpha$. Since the sets $E_\alpha$ are pairwise
disjoint, at most one term in \eqref{eq:mp-drift-sum} is nonzero
at each $X\in\Omega$.

For a fixed $\tau>0$, if $\alpha$ has length $k$, then $t\leq r_\alpha=\lambda^k$
on $E_\alpha$. Thus the indices with $\lambda^k<\tau$ contribute
nothing on $\Omega\cap\{t>\tau\}$. Since $\lambda^k\to0$ and each
generation contains only finitely many indices, $\Bb$ is a finite sum
of smooth divergence-free fields on $\Omega\cap\{t>\tau\}$.
As $\tau>0$ is arbitrary,  we see that $\Bb$ is smooth and divergence-free in $\Omega$.

If $X=(x,t)\in E_\alpha$, then $T_\alpha^{-1}X$ has height
$t/r_\alpha$. By \eqref{eq:bh-ptwise},
\[
t|\Bb(X)|
=\frac{t}{r_\alpha}\big|\mathbf b_h(T_\alpha^{-1}X)\big|
\leq C_*a.
\]
Outside $\bigcup_\alpha E_\alpha$, we have $\Bb=0$.
Using $\delta(X)\leq t$ and our choice of $a$, we get
\begin{equation}\label{eq:mp-drift-size}
\delta(X)|\Bb(X)|\leq t|\Bb(X)|\leq C_*a
\leq\min\{\varepsilon,\eps_0\},
\qquad X=(x,t)\in\Omega.
\end{equation}

To prove \eqref{driftmax}, we first estimate $\Bb_*(X)$. To this end,
fix $X=(x,t)\in\Omega$ and $Y=(y,\tau)\in B(X,\delta(X)/4)$.
Since $\delta(X)\leq t$, we have $3t/4<\tau<5t/4$.

Suppose $\mathbf b_h(T_\alpha^{-1}Y)\neq0$. By
\eqref{eq:mp-copy-support}, we first have $h^2r_\alpha\leq\tau\leq 3r_\alpha/4$
and $|Y-z_\alpha|<3r_\alpha/4$ and by comparing the bounds on $\tau$,  we second get
$4h^2r_\alpha/5<t<r_\alpha$. Also,
\[
|X-z_\alpha|
\leq |X-Y|+|Y-z_\alpha|
<\frac{t}{4}+\frac{3r_\alpha}{4}
<r_\alpha.
\]
Therefore, $X\in E_\alpha$. In particular, if $X\notin E_\alpha$, then
$\mathbf b_h(T_\alpha^{-1}Y)=0$ for every $Y\in B(X,\delta(X)/4)$.

Also, \eqref{eq:mp-drift-size} gives
$|\Bb(Y)|\leq C_*a/\tau\leq 4C_*a/(3t)$  in $B(X,\delta(X)/4)$.
Taking the essential supremum over $Y\in B(X,\delta(X)/4)$, we get
\begin{equation}\label{eq:mp-max-drift}
\Bb_*(X)\leq \frac{4C_*a}{3t},
\qquad
\Bb_*(X)=0\quad\text{if }X\notin\bigcup_\alpha E_\alpha.
\end{equation}
Note that $E_\alpha\subset D$ for each $\alpha$. For $X=(x,t)\in D$, \eqref{eq:mp-flat-half-ball}
gives $\delta(X)=t$. Observe that $\Delta_X$ is the planar disk centered at
$(x,0)$ of radius $\sqrt{99}\,t$ and $\Delta_X \subset \Delta(0,20)$.
By \eqref{eq:mp-flat-measure}, $\delta(X)^{-1}\ttm(\Delta_X)\approx t$.
Using \eqref{eq:mp-max-drift} and integrating in $t$, we get
\begin{equation}\label{eq:mp-one-integral}
\iint_{\Omega\cap E_\alpha}
\Bb_*(X)^2\,\delta(X)^{-1}\ttm(\Delta_X)\,dX
\lesssim a^2 r_\alpha^2 \log(C/h).
\end{equation}

Let $B=B(x_0,R)$ with $x_0\in\pom$. Since $\ttm(\pom)=1$ and $\ttm$
is doubling, $\inf_{z\in\pom}\ttm(\Delta(z,1/16))>0$.
By \eqref{eq:mp-disk-area}, we have
\[
\sum_\alpha r_\alpha^2
=\sum_{k=0}^{\infty}(N\lambda^2)^k<\infty.
\]
For $R>1/16$, we sum \eqref{eq:mp-one-integral} over $\alpha$ and
divide by $\ttm(B\cap\pom)\geq\ttm(\Delta(x_0,1/16))$.
This proves \eqref{driftmax} for $R>1/16$.
Suppose now that $R\leq1/16$ and $\Bb_*(X)\neq0$ for some
$X\in\Omega\cap B$. Since $\delta(X)\leq R$ and
$\supp\Bb\subset B(0,3/4)$, we get $|x_0|\leq3/4+5R/4<1$.

Since $x_0\in\pom$ and $|x_0|<1$, \eqref{eq:mp-flat-half-ball} gives
$x_0\in\{t=0\}$. Thus $0<t<R$ on $\Omega\cap B$. Since $R\leq1/16$,
\eqref{eq:mp-flat-measure} gives $\ttm(B\cap\pom)\approx R^2$.

We first consider $E_\alpha$ with $r_\alpha>R$. If
$X=(x,t)\in B\cap E_\alpha$, then $t\geq 4h^2r_\alpha/5>4h^2R/5$.
On $E_\alpha$ we have $\delta(X)^{-1}\ttm(\Delta_X)\approx t$.
Using \eqref{eq:mp-max-drift}, we get
\[
\Bb_*(X)^2\,\delta(X)^{-1}\ttm(\Delta_X)\lesssim \frac{a^2}{t}.
\]
For each $t$, the area of $B$ in $\bigcup_{r_\alpha>R}E_\alpha$
is at most $\pi R^2$. Integrating over $4h^2R/5<t<R$, we get
\begin{equation}\label{eq:mp-large-radii}
\iint_{\Omega\cap B\cap\bigcup_{r_\alpha>R}E_\alpha}
\Bb_*(X)^2\,\delta(X)^{-1}\ttm(\Delta_X)\,dX
\lesssim a^2R^2\int_{4h^2R/5}^{R}\frac{dt}{t}
\lesssim a^2R^2\log(C/h).
\end{equation}

We next focus on $E_\alpha$ with $r_\alpha\leq R$. Choose $j$ so that
$\lambda^j\leq R<\lambda^{j-1}$. Consider the disks
$\Delta(z_\beta,\lambda^j)$ with $\beta\in\{1,\ldots,N\}^j$
that meet $\Delta(x_0,R)$. By
\eqref{eq:mp-center-separation}, $\Delta(z_\beta,\lambda^j)$ are disjoint. Moreover $\Delta(z_\beta,\lambda^j)$ lie in
$\Delta(x_0,3R)$, so their squared radii sum to at most $9R^2$.
If $E_\alpha$ meets $B$ with $r_\alpha\leq R$, pick
$X\in E_\alpha\cap B$. Its horizontal projection lies in both
$\Delta(x_0,R)$ and $\Delta(z_\beta,r_\beta)$, where $\beta$ consists
of the first $j$ entries of $\alpha$. By \eqref{eq:mp-disk-area},
the sum of $r_\alpha^2$ over $\beta$ and its descendants is
\[
r_\beta^2\sum_{m=0}^{\infty}(N\lambda^2)^m\lesssim r_\beta^2.
\]
Summing \eqref{eq:mp-one-integral} first over these descendants
and then over $\beta$, we get
\[
\iint_{\Omega\cap B\cap\bigcup_{r_\alpha\leq R}E_\alpha}
\Bb_*(X)^2\,\delta(X)^{-1}\ttm(\Delta_X)\,dX
\lesssim a^2 R^2\log(C/h).
\]
We add \eqref{eq:mp-large-radii} and divide by $\ttm(B\cap\pom)\approx R^2$.
Since $h>0$ is fixed, this proves \eqref{driftmax}. By Theorem
\ref{Tmain}, $\hm_L\in A_\infty(\pom,d\ttm)$. By
\eqref{eq:mp-drift-size}, we also have \eqref{smallptwise}.
Since $\dv\Bb=0$, all three cases in \textup{(b)} of Theorem \ref{T:divfree}
apply. In particular, we have \eqref{eq:polechangeL}.

We now prove that $(D)_p(\pom,d\ttm)$ fails.
For each $\alpha$ and every $Y\in D$,
\begin{equation}\label{eq:mp-rescaling}
r_\alpha\Bb(T_\alpha Y)=\Bb(Y).
\end{equation}
By \eqref{eq:mp-copy-support}, the terms for proper ancestors of
$\alpha$ vanish in $D_\alpha$ since $\lambda<h^2$. By nesting and
\eqref{eq:mp-center-separation}, only $\alpha$ and its descendants
can contribute there. Write $\alpha\beta$ for the sequence $\alpha$
followed by $\beta$. Then
$T_{\alpha\beta}=T_\alpha\circ T_\beta$ and
$r_{\alpha\beta}=r_\alpha r_\beta$. 

Substituting in \eqref{eq:mp-drift-sum}
gives \eqref{eq:mp-rescaling}. 
We choose $\phi_0\in C(\mathbb R^2)$ with $0\leq\phi_0\leq1$,
$\phi_0=1$ on $\Delta(0,1/4)$, and $\supp\phi_0\subset\Delta(0,1/2)$.
For $k\geq1$, define $f_k$ on $\Delta(0,1)$ by
\[
f_k(x,0)=\sum_{\alpha\in\{1,\dots,N\}^k}
\phi_0\big((x-z_\alpha)/r_\alpha\big).
\]
We set $f_k=0$ on $\pom\setminus\Delta(0,1)$.

By \eqref{eq:mp-center-separation},
$\Delta(z_\alpha,r_\alpha)$ in generation $k$ are pairwise disjoint.
Note that there are $N^k$ such disks. On each disk$\Delta(z_\alpha,r_\alpha)$, the change of variables
$x=z_\alpha+r_\alpha y$ gives $dx=r_\alpha^2\,dy=\lambda^{2k}\,dy$.
Using \eqref{eq:mp-flat-measure} and \eqref{eq:mp-disk-area}, we get
\begin{equation}\label{eq:mp-fk-Lp}
\|f_k\|_{L^p(\pom,d\ttm)}
\leq C_{\ttm}^{1/p}(N\lambda^2)^{k/p}
     \|\phi_0\|_{L^p(\mathbb R^2,dx)}
\leq C_{\ttm}^{1/p}(\eta/\pi)^{k/p}
     \|\phi_0\|_{L^p(\mathbb R^2,dx)}.
\end{equation}
Let $u_k$ solve $Lu_k=0$ in $\Omega$ with boundary data $f_k$.
For $0\leq j\leq k$, set
\[
m_j=\min_{\beta\in\{1,\dots,N\}^j}u_k(T_\beta P).
\]
To bound $m_k$ from below independently of $k$, we use the same
solution in $D$ for every $\alpha$. By Lemma \ref{hmexistssmall}, there is a solution $w_*\in C(\overline D)$
of $Lw_*=0$ in $D$ with $w_*(x,0)=\phi_0(x)$ for $|x|<1$ and
$w_*=0$ on $\partial D\cap\{t>0\}$. By the maximum principle,
$w_*\geq0$ in $D$.

Since $\phi_0=1$ on $\Delta(0,1/4)$, $w_*$ is not identically zero.
By \eqref{eqHarnack}, we get $c_2:=w_*(P)>0$, where $c_2$ is
independent of $k$.

Fix $\alpha\in\{1,\dots,N\}^k$. By \eqref{eq:mp-rescaling},
we have $L(u_k\circ T_\alpha)=0$ in $D$.
Since the disks $\Delta(z_\alpha,r_\alpha)$ are pairwise disjoint
by \eqref{eq:mp-center-separation}, we get
\[
u_k(T_\alpha(x,0))=f_k(T_\alpha(x,0))
=\phi_0(x)=w_*(x,0),\qquad |x|<1.
\]
On $\partial D\cap\{t>0\}$, we have $u_k\circ T_\alpha\geq0=w_*$.
By the maximum principle, $u_k\circ T_\alpha\geq w_*$ in $D$.
In particular, $u_k(T_\alpha P)\geq w_*(P)=c_2$ for every
$\alpha\in\{1,\dots,N\}^k$. Thus $m_k\geq c_2$.

We next show that $m_{j-1}\geq\kappa m_j$ for every $1\leq j\leq k$.
Fix $\beta\in\{1,\dots,N\}^{j-1}$ and set $w=u_k\circ T_\beta$.
By \eqref{eq:mp-rescaling}, $Lw=0$ in $D$.
Since $P=e_3/4$ and $\lambda=s/10$, we have
\[
w(z_i,s/40)=u_k(T_{(\beta,i)}P)\geq m_j,
\qquad 1\leq i\leq N.
\]
For every $x\in K$, we can choose $z_i$ with $|x-z_i|\leq s$.
By \eqref{eq:mp-harnack-height}, we get
\[
w(x,s)\geq c_1w(z_i,s/40)\geq c_1m_j,
\qquad x\in K.
\]

Set $D_s=D\cap\{t>s\}$. For every $\alpha\neq\emptyset$,
we have $r_\alpha\leq\lambda=s/10$. Hence, by
\eqref{eq:mp-copy-support},
\[
\mathbf b_h(T_\alpha^{-1}X)=0,\qquad X\in D_s,
\]
since $3r_\alpha/4<s$. Thus \eqref{eq:mp-drift-sum} gives
$\Bb=\mathbf b_h$ in $D_s$. In particular, both $w$ and $v$
solve $-\Delta u+\mathbf b_h\cdot\nabla u=0$ in $D_s$.

We claim that
\[
w\geq c_1m_j(v-c/2)\qquad\text{on }\partial D_s.
\]
Indeed, $v=0$ on $\partial D_s\cap\partial D$, and
$v(x,s)\leq c/2$ for $x\notin K$ by \eqref{eq:mp-v-bounds}.
In both cases, the claim follows from $w\geq0$.
For $x\in K$, we use $v(x,s)\leq1$ to get
\[
c_1m_j\big(v(x,s)-c/2\big)\leq c_1m_j\leq w(x,s).
\]
By the maximum principle, $w\geq c_1m_j(v-c/2)$ in $D_s$.
Since $P\in D_s$ and $v(P)\geq c$ by \eqref{eq:mp-v-bounds}, we get
\[
u_k(T_\beta P)=w(P)
\geq c_1m_j\big(v(P)-c/2\big)
\geq \frac{c_1c}{2}m_j=\kappa m_j.
\]
Taking the minimum over $\beta$, we get
\begin{equation}\label{eq:mp-level-recursion}
m_{j-1}\geq\kappa m_j,\qquad 1\leq j\leq k.
\end{equation}
Since $m_k\geq c_2$, iterating \eqref{eq:mp-level-recursion} gives
$u_k(P)=m_0\geq c_2\kappa^k$. By \eqref{eq:mp-fk-Lp} and
\eqref{eq:eta-kappa}, we get
\begin{equation}\label{eq:mp-ratio-limit}
\frac{u_k(P)}{\|f_k\|_{L^p(\pom,d\ttm)}}
\geq
\frac{c_2}{C_{\ttm}^{1/p}\|\phi_0\|_{L^p(\mathbb R^2,dx)}}
\left(\frac{\kappa}{(\eta/\pi)^{1/p}}\right)^k
\longrightarrow\infty.
\end{equation}

Finally, $P\in\Gamma(z)$ for every $z\in\Delta_P$, and
$\ttm(\Delta_P)>0$ by \eqref{eq:mp-flat-measure}. If
$(D)_p(\pom,d\ttm)$ held for $L$, \eqref{Dp_constant} would give
\[
\ttm(\Delta_P)^{1/p}u_k(P)
\leq\|N_*u_k\|_{L^p(\pom,d\ttm)}
\leq C_p\|f_k\|_{L^p(\pom,d\ttm)}
\]
with $C_p$ independent of $k$. This contradicts \eqref{eq:mp-ratio-limit}.
Hence $(D)_p(\pom,d\ttm)$ fails for $L$. By Section \ref{sec:divfree},
$\hm_L\notin RH_q(\pom,d\ttm)$ for $q=p/(p-1)$.
\end{proof}

\begin{remark}
We keep $\Omega$ from Example \ref{ex:mp-iterated} and take
$\Bb=\mathbf b_{\mathrm{MP}}$ in \eqref{eq:mp-stream} without the cutoff.

Fix $a>0$, choose an odd integer $\NN$ large enough for
\cite[Theorem 9.4]{MPDec}, and set $L=-\Delta+\Bb\cdot\nabla$. Since
$\delta(x,t)\leq t$ and $t|\Bb(x,t)|\leq 2a$, both $\Bb$ and $-\Bb$
satisfy \eqref{driftsize}. Also, $\dv\Bb=0$, so part \textup{(a)} of
Theorem \ref{T:divfree} gives
\[
L^*=-\Delta-\Bb\cdot\nabla.
\]
We first work in $\mathbb R^3_+$. Set $T(x_1,x_2,t)=(x_1+\pi,x_2,t)$,
and write $T(x_1,x_2)=(x_1+\pi,x_2)$ on $\mathbb R^2$. Let $S_m(x_1)$
be the cosine sums and
$F=\{(x_1,x_2)\in\mathbb R^2:\liminf_{m\to\infty}S_m(x_1)/m\geq\gamma\}$
be the Borel set in \cite[(9.6)--(9.8)]{MPDec}, where $\gamma>0$.
Since every $\NN^j$ is odd, \cite[(9.6)--(9.7)]{MPDec} gives
\[
\Bb(TX)=-\Bb(X),
\qquad S_m(x_1+\pi)=-S_m(x_1).
\]
For $(x_1,x_2)\in F$, the limit superior of $S_m(x_1+\pi)/m$ is at most
$-\gamma$. Thus $F\cap T^{-1}F=\emptyset$.

By \cite[(9.8)]{MPDec}, $\hm_{L,\mathbb R^3_+}^X(F)=1$ for every
$X\in\mathbb R^3_+$. Since $\Bb(TX)=-\Bb(X)$, if $Lu=0$ in
$\mathbb R^3_+$, then $L^*(u\circ T)=0$ there. Hence
\[
\hm_{L^*,\mathbb R^3_+}^{X}(T^{-1}F)
=\hm_{L,\mathbb R^3_+}^{TX}(F)=1,
\qquad X\in\mathbb R^3_+.
\]

We now return to $\Omega$. Fix $X_0\in\Omega$ with
$\delta(X_0)\approx\diam(\pom)$, and set
$\mu_+=\hm_L^{X_0}$ and $\mu_-=\hm_{L^*}^{X_0}$.
By part \textup{(b)(iii)} of Theorem \ref{T:divfree} and
Section \ref{sec:divfree}, both measures are doubling. For every
$1<p<\infty$, $(D)_p(\pom,d\mu_+)$ is solvable for $L$, and
$(D)_p(\pom,d\mu_-)$ is solvable for $L^*$.

We show that there is no doubling measure $m$ with full support on
$\pom$ for which both $(D)_{p_+}(\pom,dm)$ is solvable for $L$ and
$(D)_{p_-}(\pom,dm)$ is solvable for $L^*$, even if $p_+$ and $p_-$
are different exponents in $(1,\infty)$.

Fix an open disk $\Delta_0$ whose closure lies in the flat bottom face
of $\Omega$. Let $\mathcal L$ be either $L$ or $L^*$. For
$0\leq f\in C_c(\Delta_0)$, extend $f$ by zero to $\pom$ and to
$\mathbb R^2$. Let $u$ and $v$ be the solutions with these boundary
data for $\mathcal L$ in $\Omega$ and $\mathbb R^3_+$, respectively.

Since $\Omega\subset\mathbb R^3_+$, both $u$ and $v$ solve
$\mathcal L u=0$ in $\Omega$. 

On $\Delta_0$, we have $u=v=f$. On $\pom\setminus\Delta_0$,
we have $u=0\leq v$. By the maximum principle, $u\leq v$
in $\Omega$. Evaluating at $X_0$, we get
\[
\int_{\Delta_0} f\,d\hm_{\mathcal L,\Omega}^{X_0}
\leq
\int_{\Delta_0} f\,d\hm_{\mathcal L,\mathbb R^3_+}^{X_0}.
\]
By regularity of the measures, we obtain
\begin{equation}\label{eq:mp-measure-comparison}
\hm_{\mathcal L,\Omega}^{X_0}(E)
\leq \hm_{\mathcal L,\mathbb R^3_+}^{X_0}(E),
\qquad \forall\, E\subset\Delta_0 \text{ Borel}.
\end{equation}
We apply \eqref{eq:mp-measure-comparison} with
$\mathcal L=L$ and $E=\Delta_0\setminus F$, and then with
$\mathcal L=L^*$ and $E=\Delta_0\setminus T^{-1}F$.
Since the corresponding half-space elliptic measures vanish
on these sets, we get
\[
\mu_+(\Delta_0\setminus F)=0,
\qquad
\mu_-(\Delta_0\setminus T^{-1}F)=0.
\]

Suppose that $(D)_{p_+}(\pom,dm)$ is solvable for $L$ and
$(D)_{p_-}(\pom,dm)$ is solvable for $L^*$ for some
$1<p_+,p_-<\infty$. Set $q_\pm=p_\pm/(p_\pm-1)$ and
$k_\pm=d\mu_\pm/dm$. By Section \ref{sec:divfree}, $k_\pm$
satisfy the reverse H\"older estimates of Definition \ref{defRHp}
with exponents $q_\pm$.

Let $\Delta=B\cap\pom\subset\Delta_0$ be a disk with
$X_0\notin4B$. For every Borel set $E\subset\Delta$, we use
H\"older's inequality and Definition \ref{defRHp} to get
\[
\begin{aligned}
\mu_\pm(E)
&=\int_E k_\pm\,dm\\
&\leq m(E)^{1/p_\pm}
\left(\int_\Delta k_\pm^{q_\pm}\,dm\right)^{1/q_\pm}\\
&\leq C_\pm
\left(\frac{m(E)}{m(\Delta)}\right)^{1/p_\pm}
\mu_\pm(\Delta).
\end{aligned}
\]
Since $\mu_+(F\cap\Delta)=\mu_+(\Delta)>0$ and
$\mu_-(T^{-1}F\cap\Delta)=\mu_-(\Delta)>0$, we obtain
\begin{equation}\label{eq:mp-two-measures}
m(F\cap\Delta)\geq c_+m(\Delta),
\qquad
m(T^{-1}F\cap\Delta)\geq c_-m(\Delta).
\end{equation}
Here $c_+,c_->0$ are independent of $\Delta$.

By differentiation with respect to $m$, the first inequality gives
$m(\Delta_0\setminus F)=0$, and the second gives
$m(\Delta_0\setminus T^{-1}F)=0$. This is impossible since
$F\cap T^{-1}F=\emptyset$ and $m(\Delta_0)>0$.
\end{remark}

\end{document}